\documentclass[11pt,letterpaper,preprint]{imsart}
\usepackage[margin=1in]{geometry}
\usepackage{amsmath,amssymb,amsthm,mathtools,mathrsfs}
\usepackage[numbers]{natbib}
\usepackage{comment}
\usepackage{todonotes}
\usepackage{iftex}
\IfFileExists{bbm.sty}{%
  \usepackage{bbm}
  \newcommand{\Ind}{\mathbbm{1}}
}{%
  \ifPDFTeX
    \newcommand{\Ind}{\mathbf{1}}
  \else
    \usepackage{fontspec}
    \newfontface\IndicatorFont{Latin Modern Math}
    \newcommand{\Ind}{\mathord{\text{\IndicatorFont\symbol{"1D7D9}}}}
  \fi
}
\usepackage[colorlinks=true,allcolors=blue]{hyperref}
\startlocaldefs
\newcommand{\msversion}{240}
\newcommand{\msdate}{November 30, 2026}
\numberwithin{equation}{section}
\theoremstyle{plain}
\newtheorem{theorem}{Theorem}[section]
\newtheorem{proposition}[theorem]{Proposition}
\newtheorem{lemma}[theorem]{Lemma}
\newtheorem{corollary}[theorem]{Corollary}
\theoremstyle{definition}

\newtheoremstyle{boldremark}
  {\medskipamount}{\medskipamount}{\normalfont}{}{\bfseries}{.}{.5em}{}
\theoremstyle{boldremark}
\newtheorem{remark}[theorem]{Remark}
\newcommand{\E}{\mathbf{E}}
\newcommand{\Pp}{\mathbf{P}}
\newcommand{\R}{\mathbb{R}}
\newcommand{\tr}{\operatorname{tr}}
\newcommand{\Var}{\operatorname{Var}}
\newcommand{\Cov}{\operatorname{Cov}}
\newcommand{\op}{\mathrm{op}}
\newcommand{\HS}{\mathrm F}
\newcommand{\sr}{\operatorname{sr}}
\newcommand{\EE}{\mathscr{E}}
\newcommand{\DE}{\Delta_{\mathscr{E}}}
\newcommand{\norm}[1]{\lVert#1\rVert}

\endlocaldefs
\hypersetup{pdftitle={Sharp Berry--Esseen inequalities over ellipsoids},pdfauthor={Mayya Zhilova},pdfsubject={IMS preprint, Version \msversion, \msdate}}
\begin{document}
\pagestyle{plain}
\setlength{\emergencystretch}{1em}
\begin{frontmatter}
\title{Sharp Berry--Esseen inequalities over ellipsoids\thanksref{A1}}
\runtitle{Normal approximation over ellipsoids}
\thankstext{A1}{First appeared on arXiv on Nov. 30, 2026.}
\begin{aug}
\author{\fnms{Mayya} \snm{Zhilova}\thanksref{a2}}%\ead[label=e1]{mzhilova@math.gatech.edu}}
\runauthor{M. Zhilova}

\thankstext[\ensuremath{\ast\ast}]{a2}{Support by the National Science Foundation Award CAREER DMS-2048028 is gratefully acknowledged.} 
\address{School of Mathematics\\ Georgia Institute of Technology\\
Atlanta, GA 30332-0160 USA\\
 e-mail: \href{mailto:mzhilova@math.gatech.edu}{\texttt{mzhilova@math.gatech.edu}}}%\printead[presep={}]{e1}}
%Atlanta, GA 30332-0160 USA \\\printead{e1}}
\end{aug}
\begin{abstract}
We establish explicit Berry–Esseen bounds for sums of \(n\) independent random vectors with finite \(p\)th moments, for every real \(p\ge3\), uniformly over ellipsoids of arbitrary center and shape. The summands may have unequal or singular covariance matrices. The bounds are \(n^{-1/2}\) times a moment factor that accounts for both the lengths and the directions of the summands. We define this factor using aggregated ellipsoidal moments, which can be substantially smaller than the radial moments used in earlier bounds over Euclidean balls.

We identify a threshold at order four in the choice of moment that yields the sharp dependence on dimension. For each prescribed ellipsoidal moment bound and each common covariance of rank at least two, matching lower bounds are attained already over Euclidean balls, even for identically distributed summands. We also obtain sharp dimension dependence under coordinate and
directional moment assumptions. 

The proofs combine direct replacement with convolution with Gaussian densities. Ellipsoidal brackets bound the Gaussian
measure of Euclidean neighborhoods of ellipsoid boundaries. Truncation based on a quadratic form extends the argument to moment orders below four.

\end{abstract}
\end{frontmatter}

\section{Introduction}\label{sec:intro}

\begin{comment} 
Bienaym\'e~\cite[Section~II, pp.~55--60]{Bienayme1852} used a large-sample
Gaussian expansion for ellipsoidal regions in least-squares estimation.
Rayleigh~\cite[p.~77]{Rayleigh1880} derived the large-sample approximation
$1-e^{-r^2/n}$ for the probability that a sum of $n$ unit vectors with independent
uniform directions in the plane lies within distance $r$ of the origin.

Esseen \cite[Ch.~VII, Theorem~1 and corollary]{Esseen1945} bounded the
approximation error uniformly over ellipsoids $\{x:x^T\Sigma^{-1}x\le r\}$
centered at zero, where $\Sigma$ is the covariance matrix. These sets
become balls under $\Sigma^{-1/2}$. 
\end{comment}
%We study the problem of normal approximation over and ellipsoids and Euclidean balls. 

Ellipsoid probabilities and their normal approximation arise in various applied and theoretical problems in probability, statistics and related fields. Some of the major statistical applications include classical elliptical confidence sets, score tests, log-likelihood ratio-based inference (see, e.g. \cite{Zhilova2022,Zhilova2020},\cite{SpokoinyZhilova2015}). A nonasymptotic and high-dimensional/multivariate set-up for this problem is especially important for modern applications in statistics and machine learning.  An overview of the related literature on this problem is available in Section \ref{sec:related-work} below.

We establish explicit and sharp finite-sample bounds for Gaussian approximation of sums of independent random vectors, under very general conditions, uniformly over
ellipsoids of arbitrary center and shape. The bounds use aggregated
ellipsoidal moments and have explicit dimension-independent coefficients, including the case
of unequal or singular covariances. For a common covariance of rank at least two, lower bounds over Euclidean balls show that the rate at each prescribed moment level is sharp up to numerical constants.

%We study the problem of Gaussian approximation of sums of independent random vectors, uniformly over ellipsoids of arbitrary center and shape in finite-sample and the miltivariate or high-dimensional set-up.

For the closed Euclidean unit ball $B_0=\{x\in\R^d:\|x\|\le1\}$, the class $$\mathscr B=\{a+rB_0:
a\in\R^d,\ r\ge0\}$$ consists of the closed Euclidean balls with arbitrary
centers.  The class of all closed ellipsoids is
\[
 \mathscr E=\bigl\{a+T B_0:
   a\in\R^d,\ T\in\R^{d\times d},\ T=T^{T}\succeq0\bigr\}.
\]
Invertible affine maps preserve $\mathscr E$. Singular $T$ define lower-dimensional ellipsoids, including singletons.
%The singular value decomposition shows that allowing arbitrary $T$ leaves the class unchanged. 
For any real $d\times d$ matrix $T$, the singular value decomposition gives
$TB_0=(TT^T)^{1/2}B_0$, where $(TT^T)^{1/2}$ is symmetric and positive
semidefinite. 
A full-dimensional ellipsoid has the form
\[
 E(a,H,t)=\{x\in\R^d:(x-a)^{T}H(x-a)\le t\},
 \qquad a\in\R^d,\quad H=H^{T}\succ0,\quad t>0.
\]
Here $H$ determines the shape and $t$ is the level of the quadratic
form. For $H=I_d$ the radius is $\sqrt t$, and $t=0$ defines the singleton
$\{a\}$.

For any class $\mathscr A$ of Borel subsets of $\R^d$, we write
\[
 \Delta_{\mathscr{A}}(U,V)=\sup\nolimits_{B\in\mathscr{A}}
       |\Pp(U\in B)-\Pp(V\in B)|\leq 1.
\]
\begin{comment}
For $U,V$ taking values in $\mathbb R^d$, the classes $\mathscr E$ and
$\mathscr B$ consist of ellipsoids and balls in $\mathbb R^d$, respectively.
 Every $\Delta_{\mathscr A}$ is at most $1$.
\end{comment}
The supremum defining $\DE$ can be restricted to full-dimensional ellipsoids.
Indeed, $a+(T^2+m^{-1}I_d)^{1/2}B_0\downarrow a+TB_0$ as $m\to\infty$,
so the probabilities under both distributions converge from above.

For independent summands $X_1,\ldots,X_n$ with finite second moments, and expectations of $X_i$  $\mu_i=\E[X_i]$,
we define the average covariance as
\[
% \mu_i=\E[X_i],\qquad
 \Sigma=n^{-1}\sum\nolimits_{i=1}^n\Cov(X_i).
\]
If $\Sigma$ is nonsingular, affine invariance allows us to use the
standardized summands $$Y_i=\Sigma^{-1/2}(X_i-\mu_i).$$
Then $\E[Y_i]=0$ and
$n^{-1}\sum_{i=1}^n\Cov(Y_i)=I_d$. Hence, by the affine invariance,  it holds for
\begin{equation}\label{eq:main-normalization}
% C_i=\Cov(Y_i/\sqrt n)=\frac{1}{n}\Sigma_i,\qquad \sum\nolimits_{i=1}^nC_i=I_d,
 %\qquad 
 S_n=n^{-1/2}\sum\nolimits_{i=1}^nY_i,
 \qquad Z\sim \mathcal N(0,I_d),\qquad Z_\Sigma\sim\mathcal N(0,\Sigma)
\end{equation}
%If $Z_\Sigma\sim\mathcal N(0,\Sigma)$, then $\Sigma^{-1/2}Z_\Sigma$ has the
%same distribution as $Z$. Affine invariance therefore yields
\begin{equation}\label{eq:intro-dist}
 \DE\left(n^{-1/2}\sum\nolimits_{i=1}^n(X_i-\mu_i),Z_\Sigma\right)=\DE(S_n,Z).
\end{equation}
The bounds in main results in Section \ref{sec:main-results} apply to this common distance.

We normalize the quadratic forms using the class
\[
 \mathcal Q_d=\{H\in\R^{d\times d}:H=H^T\succeq0,\ \|H\|_{\mathrm F}=1\},
\]
where $\|H\|_{\mathrm F}=(\tr H^2)^{1/2}$ is the Frobenius norm for symmetric
$H$. For positive definite $H$, its eigenvectors give the principal
directions of the ellipsoid $\{y:y^THy\le1\}$, and its semiaxis lengths are
the inverse square roots of the corresponding eigenvalues. The normalization
fixes the scale of the quadratic form.

We define the \emph{aggregated ellipsoidal moment} $\overline M_p$ for $p\ge3$
and the \emph{weighted aggregated ellipsoidal moment} $\overline M_p^{\mathrm w}$
for $p\ge4$ by
\begin{equation}\label{eq:main-moments}
 \overline M_p=\sup_{H\in\mathcal Q_d}\frac1n\sum\nolimits_{i=1}^n
 \E[(Y_i^THY_i)^{p/2}],\qquad
 \overline M_p^{\mathrm w}=\sup_{H\in\mathcal Q_d}\frac1n\sum\nolimits_{i=1}^n
 \E[\|Y_i\|^{p-4}(Y_i^THY_i)^2].
\end{equation}
We use the same quadratic form $H$ for every summand and take the supremum
after averaging. The matrices that maximize individual moments can differ
even when the summands have the same covariance. The example at the end of
Subsection~\ref{sec:explicit-ellipsoid-bounds} shows that maximizing separately
for each summand can increase the fourth-moment bound by a factor of order
$\sqrt d$.

At $p=4$ the weight is identically one and the two moments agree. For i.i.d.\
standardized summands with common distribution $\mathcal L(Y)$,
the aggregated moments in \eqref{eq:main-moments} reduce to the
ellipsoidal moments $M_p(Y)$ for $p\ge3$ and $M_p^{\mathrm w}(Y)$ for $p\ge4$,
where
\begin{equation}\label{eq:main-moments_iid}
 M_p(Y)=\sup_{H\in\mathcal Q_d}\E[(Y^{T} HY)^{p/2}],\qquad
 M_p^{\mathrm w}(Y)=\sup_{H\in\mathcal Q_d}
           \E[\|Y\|^{p-4}(Y^{T} HY)^2].
\end{equation}
Theorem \ref{thm:main-upper} and other main results establish sharp normal approximation bounds for the distance \eqref{eq:intro-dist} in terms of the ellipsoidal moments \eqref{eq:main-moments} and \eqref{eq:main-moments_iid} that are sharper than the bounds based on the \emph{radial moments}:
\begin{equation}\label{def:m_p}
 m_p(Y)=\E[\|Y\|^p],\qquad
 \overline m_p=\frac1n\sum\nolimits_{i=1}^n m_p(Y_i),
\end{equation}
which determine the approximation accuracy in some of the existing literature establishing approximation bounds for Euclidean balls or convex sets:  see e.g. Bentkus~\cite{Bentkus2003}, Zhilova~\cite{Zhilova2022,Zhilova2020,ZhilovaConvex2026}, \cite{SpokoinyZhilova2015}, Rai\v c~\cite{Raic2019}.
Indeed, because $y^THy\le\|y\|^2$ for $H\in\mathcal Q_d$ and considering the quadratic-form matrix $H=I_d/\sqrt d$, we have (see also Corollary~\ref{m:pooled-comparisons})
\begin{equation}\label{eq:radial-moment-comparison}
 \begin{aligned}
 d^{-p/4}\overline m_p&\le\overline M_p\le\overline m_p,\qquad 3\le p<4,\\
 d^{-1}\overline m_p&\le\overline M_p^{\mathrm w}\le\overline m_p,\qquad p\ge4.
 \end{aligned}
\end{equation}
%%%%%%%
From the geometric point of  view, the radial moment $m_p(Y)=\E[\|Y\|^p]$ depends only on the distribution
of the length of $Y$. For a fixed ellipsoid based on the quadratic-form matrix $H$, $\E[(Y^THY)^{p/2}]$ also
accounts for direction because the quadratic form weights the squared
projections of $Y$ along the principal directions by the corresponding
eigenvalues of $H$.

Furthermore, taking the supremum after averaging in the aggregated ellipsoidal moments \eqref{eq:main-moments} is an important part of the sharp results established in this paper. Indeed, the maximizing $H$ for an individual summand can vary across summands
even when their covariances agree. The example in the end of 
Section~\ref{sec:explicit-ellipsoid-bounds} shows that taking the supremum
separately for each summand can increase the fourth-moment bound by a factor
of order $\sqrt d$.

%%%%%%
\begin{comment}
The radial moment depends only on the distribution of the length of $Y$.
The ellipsoidal moments account for direction by weighting the squared
projections of $Y$ onto the eigenvectors of $H$ by the corresponding
eigenvalues.
%

For a full-dimensional ellipsoid
with semiaxis lengths $r_1,\ldots,r_d$ in orthonormal directions
$u_1,\ldots,u_d$, the normalized form $y^THy$ weights each $(u_j^Ty)^2$
by $r_j^{-2}/(\sum_{k=1}^d r_k^{-4})^{1/2}$. Radial moments use
$\|y\|^2=\sum_{j=1}^d(u_j^Ty)^2$, with equal weights in all directions.
\end{comment}
%

\begin{comment}
Earlier bounds over all Euclidean balls use radial moments. For isotropic
i.i.d.\ summands, Bentkus~\cite[Theorem~1.1]{Bentkus2003} bounds the error by a
constant times $m_3(Y)/\sqrt n$. Zhilova~\cite[Theorem~2.1 and Corollary~1]{Zhilova2022}
has a term of order $\sqrt{m_4(Y)/n}$ in this setting, alongside a separate
term involving the third-moment tensor.
\end{comment}

The aggregated ellipsoidal moments yield explicit and sharp normal approximation
bounds over  $\mathscr E$, including bounds in various special cases. 
%
%When the summands have a common covariance of rank at least two, matching lower bounds on balls establish the sharp rate at each prescribed moment.
%
%Under a bounded $p$th  coordinate moments of the standardized summands, the worst-case
%rate over ellipsoids is attained already over Euclidean balls. 
The dependence on dimension exhibits a fourth-moment threshold (see also Section~\ref{sec:threshold-geometry}). 
%assumptions on the moments of individual coordinates or of all one-dimensional projections.
%For a prescribed moment bound and common covariance of rank at least two, lower bounds over Euclidean balls attain the same order.
%
% For isotropic summands whose aggregate moment is bounded by a fixed multiple \(K>1\) of its minimum, the sharp dimension factor in the \(n^{-1/2}\) bound decreases from \(d^{3/4}\) at \(p=3\) to \(\sqrt d\) at \(p=4\) and remains \(\sqrt d\) for all higher orders.
%
%For independent summands with arbitrary covariances, the general boundchanges form at order four, where the two moments coincide. The weighted moments of higher order control the fourth-moment bound by interpolation.
%
%\todo{...} Section~\ref{sec:threshold-geometry} shows how the choice of moment affects the sharp dependence on dimension. 
%
%Under a fixed bound $K>1$ on the coordinate $p$th moments of the standardized summands, the worst-case rate over ellipsoids is attained already over Euclidean balls. Its dimension exponent continues to decrease above order four.
Subsection~\ref{sec:contributions} below summarizes our main results.

\subsection{Main contributions}\label{sec:contributions}
\begin{enumerate}
\item \textbf{Explicit bounds in terms of aggregated ellipsoidal moments.}
For every real $p\ge3$, Theorem~\ref{thm:main-upper} bounds the Gaussian
approximation error uniformly over all ellipsoids for sums of independent
random vectors with finite $p$th moments. The summands may have different
distributions and covariance matrices, and the coordinates within each
summand may be dependent. After standardization, the bound is a numerical
coefficient times $\overline M_p^{1/(p-2)}/\sqrt n$ for $3\le p<4$
and $(\overline M_p^{\mathrm w})^{1/(p-2)}/\sqrt n$ for $p\ge4$.
For $p\ge4$, the coefficient can be taken to be $864.84$ in the general
case, $280$ for independent summands with a common covariance, and $94$
for i.i.d.\ summands. If the average covariance is singular, the same
bounds apply on its range (Proposition~\ref{d-support-reduction}).

\item \textbf{Sharpness over Euclidean balls.}
For each common covariance of rank at least two and each admissible
bound on the standardized ellipsoidal moment, the worst-case errors over
balls and over ellipsoids have the same sharp order. A single distribution
of finite support with the prescribed covariance and moment attains this
order over balls for every $n\ge1$ under i.i.d.\ sampling
(Theorem~\ref{thm:refined-level} and Corollary~\ref{d-prescribed-level}).
Theorem~\ref{l-heterogeneous} also gives a matching lower bound over
ellipsoids for independent summands drawn alternately from two distinct
isotropic distributions.

\item \textbf{Fourth-moment threshold.}
The two ellipsoidal moments agree at $p=4$. Below four,
$\overline M_p^{\mathrm w}\le\overline M_p$, with the weighted moment
defined as in Section~\ref{threshold:choice}. Above four, the inequality
reverses and the weighted moment controls the fourth moment by
interpolation. For fixed $p\ne4$, using the smaller moment at the same
power $1/(p-2)$ in the $n^{-1/2}$ bound requires an additional factor
of order $d^{|p-4|/[4(p-2)]}$, even for i.i.d.\ summands over Euclidean
balls (Section~\ref{threshold:choice}).

\item \textbf{Sharp rates under coordinate and directional moment bounds.}
For fixed $p\ge3$ and $K>1$, if $\E|Y_{ij}|^p\le K$ for all
$1\le i\le n$ and $1\le j\le d$, the worst-case error over ellipsoids
has order $\min\{1,d^{p/[2(p-2)]}/\sqrt n\}$. The upper bound allows
arbitrary summand covariances, and i.i.d.\ examples attain this order
over Euclidean balls (Section~\ref{l-coordinate-examples}).
At $p=4$, the dimension factor is $d$. For independent isotropic
summands, a uniform fourth-moment bound on all unit projections reduces
this factor to $\sqrt d$. The resulting rate is sharp over balls even
for i.i.d.\ summands with uniformly sub-Gaussian projections
(Theorems~\ref{s-directional-rate-prop} and~\ref{s-directional-sharp}).

\item \textbf{Coordinate tails, independent coordinates, and Gaussian components.}
For i.i.d.\ isotropic summands, a fixed coordinatewise $\psi_\alpha$
bound above its smallest admissible value yields the sharp rate
$\min\{1,\sqrt{d/n}\,[\log(ed)]^{1/\alpha}\}$ over ellipsoids
for fixed $\alpha\ge1$ (Theorem~\ref{psi:thm}).
For summands with independent coordinates in a common orthonormal basis,
uniformly bounded fourth moments of the standardized coordinates suffice
for a dimension-free $O(n^{-1/2})$ bound (Theorem~\ref{prod:upper}).
For sums with an independent nondegenerate Gaussian component, the error
is $O(n^{-1})$ if the averaged third-moment tensor vanishes and the
aggregated fourth ellipsoidal moment is bounded after standardization by
the covariance of the Gaussian component (Theorem~\ref{thm:gaussian-component}).

\item \textbf{Gaussian boundary estimates for ellipsoids.}
For every ellipsoid $E$ and $t>0$, Theorem~\ref{gm:prop:brackets}
constructs an ellipsoid containing the Euclidean $t$-neighborhood of $E$
and a second, possibly empty ellipsoid whose points are all at least $t$
from the complement of $E$.
The standard Gaussian probability of each differs from that of $E$ by at
most a universal multiple of $t$, uniformly in the dimension, center,
and shape. This yields a bound for the effect of random perturbations
(Corollary~\ref{gm:cor:perturbation}). For Gaussian quadratic forms,
Theorem~\ref{gm:prop:density} bounds short-interval probabilities in
every positive rank and the density in rank at least two.
Theorem~\ref{gm:prop:bands} treats boundary regions of variable width.
\end{enumerate}

\subsection{Related work}\label{sec:related-work}
The early work on this problem has its roots in nineteenth-century applications of probability and statistics.  
%Laplace~\cite{Laplace1811} used Gaussian approximation to study the accuracy of estimates obtained by combining observations. 
Motivated by hydrographic surveying, Bravais~\cite{Bravais1846} studied Gaussian error ellipses and
ellipsoids. Seeking to improve error estimates in the observational sciences, Bienaym\'e~\cite{Bienayme1852} used a large-sample Gaussian
expansion to approximate the probability that the vector of estimation
errors lies in an ellipsoid. He illustrated the problem by revisiting
Laplace's estimate of Jupiter's mass. 
%\todo{...} Bienaym\'e~\cite{Bienayme1852} used a large-sample Gaussian expansion for ellipsoidal regions in estimation problems. 
In optics, Rayleigh~\cite{Rayleigh1880} established  Gaussian approximation over disks, motivated by problems of interference of waves with random phases. 

%\paragraph*{Normal approximation over balls and ellipsoids.}
For centered i.i.d.\ summands with nonsingular covariance $\Sigma$ and finite
fourth moment, Esseen~\cite{Esseen1945}
obtained an $O(n^{-d/(d+1)})$ error over centered ellipsoids for 
fixed $d\ge2$.
For lattice summands, Yarnold~\cite{Yarnold1972} derived a lattice-point
correction for this family. Nagaev and Chebotarev~\cite{NagaevChebotarev1999}
refined the dependence on the covariance eigenvalues for centered balls.

G\"otze~\cite{Gotze1979} studied Gaussian
approximation on centered ellipsoids, and Bentkus~\cite{Bentkus1984}
derived expansions for balls with a fixed center. 
Yurinskii~\cite{Yurinskii1981,Yurinskii1983} obtained $O(n^{-1/2})$ bounds in Hilbert space,
under moment and spectral assumptions, with coefficients depending on the
center and the covariance spectrum. 
For isotropic i.i.d.\
summands, Senatov~\cite{Senatov1984} obtained an \(O(n^{-1/2})\) bound uniform over both the
center and the radius of a Euclidean ball under finite third absolute moment. 
Bentkus and G\"otze~\cite{BentkusGotze1996,BentkusGotze1997}
proved an $O(n^{-1})$ bound for centered balls under an independence
condition on coordinate sums, and then for centered
ellipsoids of fixed shape under Esseen's assumptions in
$d\ge9$. G\"otze and Zaitsev~\cite{GotzeZaitsev2008,GotzeZaitsev2014} extended the
$O(n^{-1})$ bound for centered ellipsoids of fixed shape to $d\ge5$, with a coefficient depending on the
shape and covariance. 

For isotropic i.i.d.\ summands in $\R^d$,
Bentkus~\cite{Bentkus2003} bounded the error uniformly over all
Euclidean balls by $C m_3(Y_1)/\sqrt n$ with an absolute constant $C$. Rai\v c~\cite{Raic2019} gave an explicit
bound over the same class for independent summands in terms of their
radial third moments $\overline m_3/\sqrt n$. 
In the analysis of likelihood confidence sets, \cite{SpokoinyZhilova2015Supplement} studied Gaussian approximation of sums of independent vectors on Euclidean balls. Zhilova~\cite{Zhilova2020,Zhilova2022} established explicit higher-order approximation bounds for i.i.d. summands on Euclidean balls, accounting for impact of higher-order moments on the approximation accuracy. For the normal approximation result, an explicit error term in \cite{Zhilova2022} is bounded by \(\sqrt{m_4/n}\)  with known constant. 
Under the same moment condition, \cite{FangKoike2024} obtained a result with additional logarithmic factor for standardized sums of independent vectors over all Euclidean balls: their error is bounded by $Ca|\log a|$, where $a=\min\{\sqrt{\overline m_4/n},e^{-1}\}$ and $C$ is an absolute constant.  The convex-set bound of Zhilova~\cite{ZhilovaConvex2026} implies the rate \((\sqrt{\overline m_4/n})\) in this setting.

Thus the radial-moment benchmarks over all Euclidean balls as well as convex sets are \(\overline m_3/\sqrt n\) under a third-moment assumption and \(\sqrt{\overline m_4/n}\) under a fourth-moment assumption. Our Theorem  \ref{thm:main-upper}  gives an explicit bound for every real \(p\ge3\), uniformly over all ellipsoids, for independent summands with arbitrary covariances. The bound is proportional to \(\overline M_p^{1/(p-2)}/\sqrt n\) for \(3\le p<4\) and to \((\overline M_p^{\mathrm w})^{1/(p-2)}/\sqrt n\) for \(p\ge4\). At \(p=3\) and \(p=4\), these bounds replace the radial moments in the preceding benchmarks by aggregated ellipsoidal moments, which can be substantially smaller.

%At \(p=4\), our Theorem \ref{thm:main-upper} replaces \(\overline m_4\) by the aggregated ellipsoidal moment \(\overline M_4^{\mathrm w}\), which can be substantially smaller, and the bound holds uniformly over all ellipsoids.
%%%%%%%%%%%
\begin{comment}
Let us summarize that the radial-moment benchmarks for Gaussian approximation
uniformly over all Euclidean balls are $\overline m_3/\sqrt n$ under a
third-moment assumption and $\sqrt{\overline m_4/n}$ under a fourth-moment
assumption. Bentkus~\cite{Bentkus2003} and Rai\v{c}~\cite{Raic2019} obtained
the third-moment bound. The fourth-moment bound follows from
Zhilova~\cite{Zhilova2022} for i.i.d.\ summands and from the recent convex-set
bound by Zhilova~\cite{ZhilovaConvex2026} for general independent summands.
\end{comment}
\section*{Notation}

\paragraph*{Standardization and moments.}
The standardized summands $Y_i$ and sum $S_n$ are as in Section~\ref{sec:intro}.
For the normalization in \eqref{eq:main-normalization}, we set
$\Sigma_i=\Cov(Y_i)$ and $C_i=\Cov(Y_i/\sqrt n)=\Sigma_i/n$.
Then $\sum_{i=1}^n C_i=I_d$.
The $j$th coordinates of $X_i$ and $Y_i$ are $X_{ij}$ and $Y_{ij}$.
A centered vector with identity covariance is isotropic.
Section~\ref{sec:degenerate} defines the centered sum $\widetilde S_n$ on
the original scale and uses $r_\Sigma=\operatorname{rank}(\Sigma)$ for
the dimension of the covariance range. The aggregated ellipsoidal moments
are defined in \eqref{eq:main-moments}, and the ellipsoidal moments of a
single vector in \eqref{eq:main-moments_iid}. The radial moments are defined
in \eqref{def:m_p}. In Theorem~\ref{thm:main-upper},
the superscripts $\mathrm{ind}$, $\mathrm{com}$, and $\mathrm{iid}$ refer
to independent summands with arbitrary covariances, independent summands
with a common covariance, and i.i.d.\ summands, respectively.

\paragraph*{Vector and random-variable norms.}
The symbols $\|x\|$ and $\|x\|_r$ denote the Euclidean and coordinate
$\ell_r$ norms. For scalars, $|x|$ is the modulus and $x_+=\max\{x,0\}$
for real $x$. We write $e_j$ for the $j$th standard basis vector and
$\mathbb S^{d-1}=\{u\in\R^d:\|u\|=1\}$ for the Euclidean unit sphere.
For vectors, matrices, and tensors of the same shape, $\langle A,B\rangle$
denotes the sum of the products of corresponding entries, with conjugation
in the first argument for complex entries. For $x,y\in\mathbb C^d$ this gives
$\langle x,y\rangle=\sum_{j=1}^d\overline{x_j}\,y_j$.
For random vectors, $\|X\|_{L_p}=(\E[\|X\|^p])^{1/p}$ for $1\le p<\infty$,
with $|X|$ in place of $\|X\|$ for scalars. For $1\le\alpha<\infty$ and
$t\ge0$, $\psi_\alpha(t)=e^{t^\alpha}-1$. The Luxemburg norm of a scalar $X$
is defined by
\[
 \|X\|_{\psi_\alpha}
 =\inf\{s>0:\E[\psi_\alpha(|X|/s)]\le1\}
 =\inf\{s>0:\E[\exp((|X|/s)^\alpha)]\le2\}.
\]
See Vershynin~\cite[Remark~2.8.9 and Exercises~2.42--2.43]{Vershynin2026}.

\paragraph*{Matrices and tensors.}
We write $A^T$, $A^*$, and $\tr A$ for transpose, conjugate transpose, and
trace, respectively. The operators $\operatorname{Re}$ and
$\operatorname{Im}$ act entrywise. The matrix modulus is
$|B|=(B^*B)^{1/2}$, so $|H|=(H^2)^{1/2}$ for real symmetric $H$.
We write $I_d$ for the identity matrix, $I_{\mathcal H}$ for the identity on
a Hilbert space $\mathcal H$, and $\mathrm{Sym}_d$ for the space of real
symmetric $d\times d$ matrices. For self-adjoint matrices or operators,
$A\succeq B$ and $A\succ B$ mean that $A-B$ is positive semidefinite or
positive definite, respectively. The symbols $\preceq,\prec$ reverse
these orders. For self-adjoint matrices, $\lambda_{\min}$ and $\lambda_{\max}$
denote the smallest and largest eigenvalues.

The Frobenius norm $\|\cdot\|_{\mathrm F}$ is the Euclidean norm of the
entries of a matrix or tensor, using moduli for complex entries.
The Hilbert--Schmidt norm $\|\cdot\|_{\mathrm{HS}}$ is the Frobenius norm
in orthonormal coordinates for an operator or a tensor in a Hilbert
tensor product. We denote the operator norm by $\|\cdot\|_{\mathrm{op}}$.
For real matrices of the same size, $\langle B,C\rangle=\tr(B^TC)$.
We write $\otimes$ for the tensor product and $B^{\otimes k}$
for the $k$-fold tensor power. For a tensor $L$, $\operatorname{sym}(L)$
is the average over all permutations of its indices. For a real symmetric
cubic tensor $T$, its mode-one unfolding $T_{(1)}$ is the $d\times d^2$
matrix with entries $(T_{(1)})_{i,(j,k)}=T_{ijk}$, $1\le i,j,k\le d$.
Its operator norm is
\begin{equation}\label{eq:cubic-norm}
 \|T_{(1)}\|_{\mathrm{op}}
 =\sup\nolimits_{u\in\mathbb S^{d-1}}\|T(u,\cdot,\cdot)\|_{\mathrm F}.
\end{equation}

\paragraph*{Probability and distances.}
$\overset{d}{=}$ denotes equality in distribution. We denote the probability distribution of $X$ as $\mathcal L(X)$. 
A subscript on $\E$ specifies the variable or measure of integration.
The indicator of a set $B$ is $\Ind_B(x)=\Ind_{\{x\in B\}}$, and
$\E[X;A]=\E[X\Ind_A]$. The arguments of $\Delta_{\mathscr A}$ can be random
vectors or their distributions. In particular, $\mathscr B$ and $\mathscr E$
denote the classes of balls and ellipsoids, respectively.

\paragraph*{Gaussian distribution and convolution.}
The measure $\gamma_d$ is $\mathcal N(0,I_d)$ on $\R^d$, and
$Z_Q\sim\mathcal N(0,Q)$. We write $\Phi$ and $\varphi_1$ for the standard
normal distribution function and density, and $\overline\Phi=1-\Phi$.
The probabilists' Hermite polynomials are
$H_j(x)=(-1)^j\varphi_1^{(j)}(x)/\varphi_1(x)$. For $Z\sim\gamma_d$ and
$h>0$, Gaussian convolution with variance parameter $h$ is written as 
$P_hf(x)=\E[f(x+\sqrt h\,Z)]$ whenever the expectation exists. For an
ellipsoid $E$, $h_{E,h}(x)=P_h\Ind_E(x)=\Pp(x+\sqrt h\,Z\in E)$.

\paragraph*{Derivatives.}
We write $f^{(k)}(x)[z_1,\ldots,z_k]$ for the $k$th spatial derivative
evaluated on $z_1,\ldots,z_k$. For scalar $f$, the second derivative is
the Hessian. The $k$th derivative along the line $t\mapsto x+tz$ is
\[
 \partial_z^k f(x)=\left.\frac{d^k}{dt^k}f(x+tz)\right|_{t=0}
 =(z^T\nabla)^k f(x)=\langle f^{(k)}(x),z^{\otimes k}\rangle.
\]
For vector- and matrix-valued functions, the derivatives are taken entrywise

%\clearpage
\section{Main results}\label{sec:main-results}

\subsection{Explicit Berry--Esseen inequalities over ellipsoids}\label{sec:explicit-ellipsoid-bounds}

\begin{theorem}
\label{thm:main-upper}
For independent centered random vectors $Y_1,\ldots,Y_n$ in $\R^d$ with
$n^{-1}\sum_{i=1}^n\Cov(Y_i)=I_d$ and finite $p$th moments for some real $p\ge3$,
the sum $S_n$ and its Gaussian counterpart $Z$ defined in \eqref{eq:main-normalization}
satisfy
\begin{equation}\label{eq:main-upper}
 \DE(S_n,Z)\le\frac{C_p^{\mathrm{ind}}}{\sqrt n}
 \begin{cases}
  (\overline M_p^{\mathrm w})^{1/(p-2)},&p\ge4,\\
  \overline M_p^{1/(p-2)},&3\le p<4.
 \end{cases}
\end{equation}
Here $C_p^{\mathrm{ind}}\le864.84$ for $p\ge4$, $C_p^{\mathrm{ind}}\le2191$
for $25/8\le p<4$, and $C_p^{\mathrm{ind}}\le2350$ for $3\le p<25/8$.

For independent summands with a common covariance, \eqref{eq:main-upper}
holds with $C_p^{\mathrm{com}}$ in place of $C_p^{\mathrm{ind}}$,
where $C_p^{\mathrm{com}}\le280$ for $p\ge4$ and
$C_p^{\mathrm{com}}\le871$ for $3\le p<4$.

For i.i.d.\ summands with common distribution $\mathcal L(Y)$, the bound is
\[
 \DE(S_n,Z)\le\frac{C_p^{\mathrm{iid}}}{\sqrt n}
 \begin{cases}
  (M_p^{\mathrm w}(Y))^{1/(p-2)},&p\ge4,\\
  M_p(Y)^{1/(p-2)},&3\le p<4,
 \end{cases}
 \qquad C_p^{\mathrm{iid}}\le
 \begin{cases}94,&p\ge4,\\143,&3\le p<4.\end{cases}
\]
The coefficient $C_p^s$ depends only on $p$ and $s$.
For $p\ge4$, $C_p^s=C_4^s$ in each of the three cases.
The defining formulas are listed in \eqref{eq:main-coefficients}.
\end{theorem}

\begin{equation}\label{eq:main-coefficients}
\renewcommand{\arraystretch}{1.14}
\begin{array}{c|c|c}
 s & C_p^s,\quad 3\le p<4 & C_4^s,\quad p\ge4 \\ \hline
 \mathrm{ind} & \eqref{fr:eq:row-coefficients} & \eqref{eq:cal-ind-fourth}\\
 \mathrm{com} & \eqref{fr:eq:row-coefficients} & \eqref{eq:common-fourth-coefficient}\\
 \mathrm{iid} & \eqref{iid:eq:fractional-map} & \eqref{iid:eq:fourth-map}
\end{array}
\end{equation}

Appendix~\ref{fr:section} proves Theorem~\ref{thm:main-upper} for all three
covariance settings and all $p\ge3$. For $p<4$ sufficiently close to $4$, the
bounds in Theorem~\ref{thm:main-upper} hold with the coefficient $\widehat C_p(C_4^{\mathrm{ret}})$
defined in \eqref{fr:eq:near-four-coeff}, where $C_4^{\mathrm{ret}}=94$ for i.i.d.\ summands,
$C_4^{\mathrm{ret}}=280$ for independent summands with a common covariance, and $C_4^{\mathrm{ret}}=864.84$
for independent summands with arbitrary covariances. In each case,
$\widehat C_p(C_4^{\mathrm{ret}})\to C_4^{\mathrm{ret}}$ as $p\uparrow4$.

In dimension one each aggregated ellipsoidal moment equals $\overline m_p$ in its stated range. Lemma~\ref{m:scalar-interval}
establishes a sharper bound over intervals using the scalar Berry--Esseen inequality
\cite{Berry1941,Esseen1942} with Shevtsova's constants \cite{Shevtsova2013}.

\paragraph*{Effect of averaging on the fourth-moment bound.}
The maximizing quadratic form in \eqref{eq:main-moments} can vary across summands with the same covariance.
This example quantifies the gain from using a common quadratic form and shows
that the resulting bound has the correct order even for balls.

For $d\ge3$, suppose $m=d-1$ divides $n$ and $L\ge\sqrt d$. The summands
are independent, with $n/m$ of each type $j\in\{2,\ldots,d\}$. A summand $Y_i$
of type $j$ assigns mass $1/(2a_{jk}^2)$ to each of $\pm a_{jk}e_k$,
$1\le k\le d$, where $a_{jj}=\sqrt m\,L$ and $a_{jk}=L$ for $k\ne j$.
The remaining mass is at zero, since $\sum_{k=1}^d a_{jk}^{-2}\le d/L^2\le1$. Hence
\[
 \E[Y_i]=0,\qquad \Cov(Y_i)=I_d,\qquad
 \E[(Y_i^THY_i)^2]=\sum\nolimits_{k=1}^d a_{jk}^2 H_{kk}^2.
\]
For $H\in\mathcal Q_d$, we have $\sum_{\ell=1}^d H_{\ell\ell}^2\le1$.
Choosing $H=e_ke_k^T$ implies $Y_i^THY_i=Y_{ik}^2$, so for a summand
of type $j$ we have $\E[(Y_i^THY_i)^2]=\E[Y_{ik}^4]=a_{jk}^2$. Therefore
%For $H\in\mathcal Q_d$, $\sum_{k=1}^dH_{kk}^2\le1$, and $H=e_ke_k^T$ attains the coefficient of $H_{kk}^2$. Each $k\ge2$ has $a_{jk}=\sqrt m\,L$in exactly one type, so
\[
 \overline M_4^{\mathrm w}=(2-1/m)L^2,\qquad
 n^{-1}\sum\nolimits_{i=1}^n\sup\nolimits_{H\in\mathcal Q_d}\E[(Y_i^THY_i)^2]=mL^2.
\]
The ratio of the bound using separate suprema to the aggregate bound is
$m/\sqrt{2m-1}\sim\sqrt{d/2}$ as $d\to\infty$.
Since $e_1^TY_i\in L\mathbb Z$ almost surely for every $i$,
Lemma~\ref{l-lattice} gives
\[
 \DE(S_n,Z)\ge\tfrac13\min\{1,L/\sqrt n\},\qquad
 \Delta_{\mathscr B}(S_n,Z)\ge\tfrac16\min\{1,L/\sqrt n\}.
\]

\subsection{Sharp bounds under a moment constraint}\label{sec:refined-level}
Consider the case of independent summands with a common covariance. This implies that the standardized $Y_i$ are isotropic.
For $3\le p<4$, Jensen's inequality at $H=I_d/\sqrt d$ in \eqref{eq:main-moments} implies
\[
 \overline M_p\ge d^{-p/4}n^{-1}\sum\nolimits_{i=1}^n\E[\|Y_i\|^p]
                  \ge d^{p/4}.
\]
The next theorem refines the moment term in the upper bound near
this minimum. Its matching lower bound is for the distance over balls.

\begin{theorem}[Approximation under a prescribed moment bound]\label{thm:refined-level}
The following bounds hold in dimension $d\ge2$ for independent
centered vectors $Y_1,\ldots,Y_n$ with $\Cov(Y_i)=I_d$ for every $i$ and
finite $p$th moments. The sum $S_n$ and the Gaussian $Z$ are as in
\eqref{eq:main-normalization}.
\begin{enumerate}
\item[(i)] For $3\le p<4$ and a prescribed bound $\widetilde M_p$ satisfying
$\overline M_p\le\widetilde M_p<\infty$, we set
\begin{equation}\label{eq:refined-R}
 \begin{gathered}
 k={4(p-2)}/{(4-p)},\qquad M=\widetilde M_p^{1/(p-2)},\qquad M_0=d^{1/2+1/k},\\
 R=R_{p,d}(M)=\bigl[d^{k/2}+M^k-M_0^k\bigr]^{1/k}.
 \end{gathered}
\end{equation}
Then $M\ge M_0$ and
\begin{equation}\label{eq:refined-upper}
 \Delta_{\mathscr B}(S_n,Z)\le\DE(S_n,Z)
       \le C_{p,\mathrm{lev}}^s R/\sqrt n.
\end{equation}
The coefficient is $C_{p,\mathrm{lev}}^s=G_{\mathrm{lev}}(K_{\mathrm{ret}}^s)$.
It is uniform in $d$, $n$, and the prescribed bound $\widetilde M_p$.
Here $K_{\mathrm{ret}}^s$ is the fourth-moment coefficient for the
conditional sum in \eqref{level:ret-inputs}, and $G_{\mathrm{lev}}$ in
\eqref{level:scalar-bound} combines the conditional Gaussian comparison
with the error from the discarded summands. Equation~\eqref{level:coefficient-values}
shows that $C_{p,\mathrm{lev}}^{\mathrm{iid}}<222$ and $C_{p,\mathrm{lev}}^{\mathrm{com}}<871$.
\item[(ii)] For $p\ge4$ and a prescribed bound $\widetilde M_p^{\mathrm w}$
satisfying $\overline M_p^{\mathrm w}\le\widetilde M_p^{\mathrm w}<\infty$,
we have $R=R_{p,d}(M)=M\ge\sqrt d$, where
$M=(\widetilde M_p^{\mathrm w})^{1/(p-2)}$. The upper bound \eqref{eq:refined-upper}
holds with $C_{p,\mathrm{lev}}^s=C_4^s$ as in Theorem~\ref{thm:main-upper},
where $C_4^{\mathrm{iid}}\le94$ and $C_4^{\mathrm{com}}\le280$.
The same two coefficients apply in part~(i) at $M=M_0$, where $R=\sqrt d$.
\item[(iii)] For each fixed $d,p$ and each prescribed bound
$d^{p/4}\le\widetilde M_p<\infty$ in part~(i) or
$d^{(p-2)/2}\le\widetilde M_p^{\mathrm w}<\infty$ in part~(ii), there is a
centered isotropic probability law of finite support with
$M_p(Y)=\widetilde M_p$ or $M_p^{\mathrm w}(Y)=\widetilde M_p^{\mathrm w}$,
respectively.
The coefficient in the lower bound is
$c_{\mathrm{atom}}=(2/\pi)\int_0^{\pi/2}\cos^4\theta\,d\theta=3/8$.
For every $n\ge1$, the normalized sum of $n$ independent draws from
this distribution satisfies
\begin{equation}\label{eq:refined-lower}
 \DE(S_n,Z)\ge c_{\mathrm{atom}}\min\{1,R/\sqrt n\},\qquad
 \Delta_{\mathscr B}(S_n,Z)\ge\tfrac12c_{\mathrm{atom}}\min\{1,R/\sqrt n\}.
\end{equation}
\end{enumerate}
\end{theorem}

Appendix~\ref{sec:refined-level-proof} proves all three parts of
Theorem~\ref{thm:refined-level}. At $p=3$ the quantity $R$ is
\[
 R=(\widetilde M_3^{\,4}-d^3+d^2)^{1/4}.
\]
It equals $\sqrt d$ when $\widetilde M_3=d^{3/4}$. For $3\le p<4$, the
smallest admissible bound $\widetilde M_p=d^{p/4}$ forces
$\overline M_p=d^{p/4}$ and $\|Y_i\|=\sqrt d$ almost surely for every $i$,
so the fourth moments are finite. For $M\ge(1+\varepsilon)M_0$,
the quantities $R$ and $M$ are comparable with constants depending
only on $\varepsilon>0$. At $p\ge4$ one can use
$\sqrt{\overline M_4^{\mathrm w}}$ when it is strictly below $M$.

\begin{remark}[Sharpness for Euclidean balls]\label{rem:refined-balls}
For the distribution in part~(iii), the mass at zero in the first coordinate
of $S_n$ is at least $c_{\mathrm{atom}}\min\{1,R/\sqrt n\}$ by
\eqref{level:atom-bound}, since the first coordinate of a summand lies
in a lattice of spacing $L\ge R$. Disks in the hyperplane $x_1=0$
capture this mass in the limit and have Gaussian probability zero.
For balls, \eqref{l-projection-balls} gives half the atom
mass, hence the coefficient $c_{\mathrm{atom}}/2=3/16$. A single summand distribution suffices for both bounds for every $n$. Corollary~\ref{d-prescribed-level} transfers the
construction to any prescribed common covariance of rank at least two.
\end{remark}

\subsection{Singular covariance}\label{sec:degenerate}

When $\Sigma$ is singular, the centered sum and its
Gaussian counterpart are supported on the range of that covariance. 
The ellipsoid distance can therefore be computed on the
$r_\Sigma$-dimensional range of $\Sigma$, for $r_\Sigma=\operatorname{rank}\Sigma$. 

For independent $X_1,\ldots,X_n$ with finite second moments and
means $\mu_i$, we write
\[
 \widetilde S_n=n^{-1/2}\sum\nolimits_{i=1}^n(X_i-\mu_i),\qquad
 \Cov(\widetilde S_n)=\Sigma,\qquad
 Z_\Sigma\sim\mathcal N(0,\Sigma).
\]
If $r_\Sigma=\operatorname{rank}\Sigma=0$, then
$\widetilde S_n=Z_\Sigma=0$ almost surely. For $r_\Sigma>0$, the
decomposition $\Sigma=U\Lambda U^T$ has $U$ with orthonormal columns
and $\Lambda$ diagonal with the positive eigenvalues. The corresponding
standardized variables are
\begin{equation}\label{d-standardized}
 Y_i=\Lambda^{-1/2}U^T(X_i-\mu_i),\qquad
 S_n=n^{-1/2}\sum\nolimits_{i=1}^nY_i,\qquad Z\sim\mathcal N(0,I_{r_\Sigma}).
\end{equation}

\begin{proposition}[Reduction to the covariance range]\label{d-support-reduction}
For $r_\Sigma\ge1$, the $Y_i$ have average covariance $I_{r_\Sigma}$ and
\begin{equation}\label{d-distance-equality}
 \DE(\widetilde S_n,Z_\Sigma)=\DE(S_n,Z).
\end{equation}
The suprema are taken over ellipsoids in \(\mathbb R^d\) on the left and in \(\mathbb R^{r_\Sigma}\) on the right. 
 If the summands have finite $p$th moments for some $p\ge3$,
the coefficient $C_p^s$ in Theorem~\ref{thm:main-upper} applies on this range.
The moment in \eqref{eq:main-upper} is evaluated on the $Y_i$ of
\eqref{d-standardized}, with $H\in\mathcal Q_{r_\Sigma}$.
\end{proposition}

\begin{corollary}[Prescribed moments for a common covariance]\label{d-prescribed-level}
For summands with $\Cov(X_i)=\Sigma$ for every $i$, $r_\Sigma\ge2$,
and finite $p$th moments for some $p\ge3$, Theorem~\ref{thm:refined-level}
\textup{(i), (ii)} applies to $(\widetilde S_n,Z_\Sigma)$ for ellipsoids and
balls in $\R^d$. The moment constraints apply to the standardized
summands in \eqref{d-standardized}, with $r_\Sigma$ in place of $d$.

For each such covariance $\Sigma$ and each admissible bound from
part~(iii) of that theorem in dimension $r_\Sigma$, there is a centered
probability law of finite support with covariance $\Sigma$ whose
ellipsoidal moment after whitening equals the prescribed bound.
For every $n\ge1$, independent draws from this distribution satisfy
\[
 \DE(\widetilde S_n,Z_\Sigma)\ge c_{\mathrm{atom}}\min\{1,R/\sqrt n\},\qquad
 \Delta_{\mathscr B}(\widetilde S_n,Z_\Sigma)
      \ge\tfrac12 c_{\mathrm{atom}}\min\{1,R/\sqrt n\}.
\]
\end{corollary}
Section~\ref{d-section} proves both statements.

\subsection{Matching lower bounds}\label{sec:matching-lower}

Our first construction attains prescribed moments with a single
summand distribution. The second uses independent summands with two alternating
distributions. In both cases the distributions can be fixed as $n$ varies. 

The following corollary specializes the lower bound in
Theorem~\ref{thm:refined-level}(iii).

\begin{corollary}[Matching lower bounds in terms of $M_p$ and $M_p^{\mathrm w}$]\label{l-summary}
For each $d\ge2$ and each $M$ in the ranges below, there is a centered
isotropic probability law of finite support with the indicated moment. For every
$n\ge1$, the normalized sum of $n$ independent draws from this distribution
satisfies the corresponding distance bound.
\begin{enumerate}
\item[(i)] If $p\ge4$ and $M\ge\sqrt d$, then $M_p^{\mathrm w}(Y)=M^{p-2}$ and
$\DE(S_n,Z)\ge\tfrac13\min\{1,M/\sqrt n\}$.
\item[(ii)] For $3\le p<4$ and $M\ge2^{1/4}d^{p/[4(p-2)]}$, we have
$M_p(Y)=M^{p-2}$ and $\DE(S_n,Z)\ge\tfrac14\min\{1,M/\sqrt n\}$.
\end{enumerate}
\end{corollary}

\begin{theorem}[Matching lower bounds for nonidentically distributed summands]\label{l-heterogeneous}
For each $p\geq3$ and $d\geq2$, there are distinct centered isotropic
finitely supported probability laws $\nu_1,\nu_2$ such that independent summands with distributions
alternating between $\nu_1$ and $\nu_2$ satisfy, for all $n\geq2$,
\begin{equation}\label{l-heterogeneous-lower}
 \DE(S_n,Z)
 \geq
 \begin{cases}
 \displaystyle 8^{-1}\min\{1,\overline M_p^{1/(p-2)}/\sqrt n\},&3\leq p<4,\\[3pt]
 \displaystyle 6^{-1}\min\{1,(\overline M_p^{\mathrm w})^{1/(p-2)}/\sqrt n\},&p\geq4.
 \end{cases}
\end{equation}
The two distributions can be chosen so that the corresponding moment
$\overline M_p$ or $\overline M_p^{\mathrm w}$ is arbitrarily large.
\end{theorem}
Section~\ref{l-section} proves Corollary~\ref{l-summary} and
Theorem~\ref{l-heterogeneous}. Proposition~\ref{l-high-axis} extends the
i.i.d.\ lower-bound construction to dimension one for $p\ge4$.
\begin{comment}
Section~\ref{l-section} proves both lower bounds. For i.i.d.\ summands,
Theorem~\ref{thm:refined-level}(iii) establishes the larger coefficients
$c_{\mathrm{atom}}$ and $2^{-1/k}c_{\mathrm{atom}}$ in the respective
ranges of Corollary~\ref{l-summary}. For the alternating distributions the
coefficients before rounding are $c_{\mathrm{lat}}/2$ for $p\ge4$ and
$c_{\mathrm{lat}}/2^{1+1/k}$ for $3\le p<4$, where
$c_{\mathrm{lat}}=\Phi(1)-1/2$ as in Lemma~\ref{l-lattice}.
Proposition~\ref{l-high-axis} extends the i.i.d.\ construction to $d=1$ for $p\ge4$.
For $3\le p<4$ and a moment at or near its minimum,
Theorem~\ref{thm:refined-level} establishes the matching rate over balls.

\paragraph*{Dependence on dimension.}
The mixed absolute moments $\E[\prod_{j=1}^d |Y_j|^{a_j}]$, with
$a_j\ge0$ and $\sum_{j=1}^d a_j=p$, are assumed uniformly bounded.
The worst-case dependence on dimension, up to constants depending on $p$, is
\[
 {d^{p/[2(p-2)]}}/{\sqrt n}.
\]
A bound on fourth moments in every direction yields a smaller
dimension factor. In the i.i.d.\ case the condition
\[
 \E[(u^{T} Y)^4]\le L_{4,\mathrm{dir}}\|u\|^4,\quad u\in\R^d,
\]
gives \eqref{s-directional-rate} with coefficient $C_4^{\mathrm{iid}}\le94$.
Theorem~\ref{s-directional-sharp} establishes the matching lower bound of
order $\min\{1,\sqrt{d/n}\}$ over balls even under
$\sup_{u\in\mathbb S^{d-1}}\|u^TY\|_{\psi_2}\le2$.
\end{comment}

\paragraph*{Dependence on dimension.}
For isotropic i.i.d.\ summands with coordinate $p$th moments bounded
by a fixed $K>1$, the sharp worst-case error has order
$\min\{1,d^{p/[2(p-2)]}/\sqrt n\}$, already over Euclidean balls
(Section~\ref{l-coordinate-examples}). At $p=4$, a uniform bound on
the fourth moments of all unit projections yields the sharper order
$\min\{1,\sqrt{d/n}\}$, which is also attained over balls
(Section~\ref{s-directional}).

\section{Bounds in special cases}\label{sec:special-cases}

We use coordinatewise exponential moment bounds, directional fourth-moment
bounds, and independence of the coordinates to estimate the aggregated
ellipsoidal moments in Theorem~\ref{thm:main-upper}. We also give matching
lower bounds in several of these settings. For sums with an independent
Gaussian component, we bound the contribution of the third-moment tensor
separately from the remainder, which is controlled by the aggregated
ellipsoidal moment of order four.

\subsection{Coordinatewise exponential moments}\label{psi:section}

In a fixed orthonormal basis we bound the Luxemburg norm of each
coordinate by
\begin{equation}\label{psi:cap}
 \max_{1\le j\le d}\|Y_{ij}\|_{\psi_\alpha}\le L_i,
 \qquad i=1,\ldots,n .
\end{equation}
The coordinates may be dependent. Markov's inequality yields the
sub-Weibull bound $\Pp(|Y_{ij}|>t)\le2e^{-(t/L_i)^\alpha}$ for $t\ge0$.
The cases $\alpha=2$ and $\alpha=1$ correspond to sub-Gaussian and sub-exponential
tails, respectively.

For $\alpha\ge1$ and $k>0$, we define the margin in the exponential-moment constraint $\eta_\alpha(k)$ in the
exponential-moment constraint and, when $\eta_\alpha(k)\ge0$, the
approximation scale $r_{\alpha,d}(k)$ by
\begin{equation}\label{psi:scale}
 \eta_\alpha(k)=2-\inf_{\substack{T\text{ real-valued}\\ \E[T^2]=1}}
   \E[\exp((|T|/k)^\alpha)],\qquad
 r_{\alpha,d}(k)=k\sqrt d\,[\log(e+dk^2\eta_\alpha(k))]^{1/\alpha}.
\end{equation}
The condition $\eta_\alpha(k)\ge0$ holds precisely when there exists
a centered real random variable $T$ with variance one and
$\|T\|_{\psi_\alpha}\le k$ (Section~\ref{psi:proof}).
Under a common coordinate bound $k$, the worst-case normal approximation
error over ellipsoids is of order
$\min\{1,r_{\alpha,d}(k)/\sqrt n\}$, with a matching lower bound for
i.i.d.\ summands.

\begin{comment}
For $\alpha\ge1$ and $k>0$ introduce the following parameters 
\begin{equation}\label{psi:scale}
 \eta_\alpha(k)=2-\inf_{\substack{T\text{ real}\\ \E[T^2]=1}}
   \E[\exp((|T|/k)^\alpha)],\qquad
 r_{\alpha,d}(k)=k\sqrt d\,[\log(e+dk^2\eta_\alpha(k))]^{1/\alpha}.
\end{equation}
The condition $\eta_\alpha(k)\ge0$ holds precisely when there exists
a centered real random variable $T$ with variance one and
$\|T\|_{\psi_\alpha}\le k$ (Section~\ref{psi:proof}). 
The quantity $\eta_\alpha(k)$ measures the slack in the exponential-moment
constraint. It is the difference between the upper bound $2$ and the
smallest possible value of $\mathbb E\exp((|T|/k)^\alpha)$ among real
random variables $T$ with $\mathbb E T^2=1$. For a common coordinate bound
$k$, the worst-case normal approximation error over ellipsoids has sharp
order $\min\{1,r_{\alpha,d}(k)/\sqrt n\}$.
\end{comment}
\begin{theorem}\label{psi:thm}
The row $s\in\{\mathrm{iid},\mathrm{com},\mathrm{ind}\}$ of
Theorem~\ref{thm:main-upper} is determined by the assumptions on the
summands. Denote  $c_\alpha^s=\sqrt2\,5^{1/\alpha}C_4^s$ using $C_4^s$ from Theorem~\ref{thm:main-upper}. 
%\begin{equation}\label{psi:coeff}
%
%\end{equation}
In parts~\textup{(i)--(iii)} the $Y_i$ are independent and centered,
with $\Sigma_i=\Cov(Y_i)$ and $n^{-1}\sum_{i=1}^n\Sigma_i=I_d$.
The sum $S_n$ and $Z$ are as in \eqref{eq:main-normalization}.
\begin{enumerate}
\item[(i)] Under \eqref{psi:cap} with $L_i>0$, the average coordinate
variance of summand $i$ is $v_i=\tr(\Sigma_i)/d$. The corresponding
scale is $r_i=\sqrt{v_i}\,r_{\alpha,d}(L_i/\sqrt{v_i})$ for $v_i>0$
and $r_i=0$ otherwise. The bounds use
\begin{equation}\label{psi:eq:moment-inputs}
 M_{\alpha,n}=\frac1n\sum\nolimits_{i=1}^n r_i^2\Sigma_i,\qquad
 B_{p,\alpha}=2d^{p/2}\left(\frac{p}{\alpha e}\right)^{p/\alpha}
                       \frac1n\sum\nolimits_{i=1}^n L_i^p.
\end{equation}
Then
\begin{equation}\label{psi:exponential-upper}
 \DE(S_n,Z)\le
 \frac{c_\alpha^s}{\sqrt n}
        \|M_{\alpha,n}\|_{\op}^{1/2}.
\end{equation}
When every $\Sigma_i=I_d$, the operator-norm factor is
$(n^{-1}\sum_{i=1}^n r_{\alpha,d}(L_i)^2)^{1/2}$. The $L_i$ alone also suffice for
\begin{equation}\label{psi:cap-only}
 \DE(S_n,Z)\le\frac{1}{\sqrt n}\inf_{p\ge3}
 C_p^s B_{p,\alpha}^{1/(p-2)}.
\end{equation}
\item[(ii)] For $K$ with $\eta_\alpha(K)\ge0$ and corresponding scale
$r=r_{\alpha,d}(K)$, the upper bound $c_\alpha^s r/\sqrt n$ holds under
the condition
\[
 \max_{1\le j\le d} n^{-1}\sum\nolimits_{i=1}^n\E[\exp((|Y_{ij}|/K)^\alpha)]\le2.
\]
In particular it holds under \eqref{psi:cap} with $L_i=K$ for all $i$.
For i.i.d.\ centered isotropic $Y^{(1)},\ldots,Y^{(n)}$ with distribution
$\mathcal{L}(Y)$, the normalized sum is
$S_n(Y)=n^{-1/2}\sum_{i=1}^nY^{(i)}$. The class
$\mathcal P_{\alpha,d}(K)$ consists of the distributions of centered
isotropic vectors $Y$ satisfying $\|Y_j\|_{\psi_\alpha}\le K$ for each
$1\le j\le d$. Then
\begin{equation}\label{psi:rate}
 \frac1{18\sqrt2}\min\{1,r/\sqrt n\}
 \le \sup_{\mathcal{L}(Y)\in\mathcal P_{\alpha,d}(K)}
                  \DE(S_n(Y),Z)
 \le c_\alpha^{\mathrm{iid}} r/\sqrt n.
\end{equation}
The order is sharp after capping the upper bound at $1$. One finitely supported distribution suffices for the lower bound for every $n$.
\item[(iii)] \textup{Common covariance and a common bound $K$.}
For original summands $X_i$ with common mean $\mu$ and covariance
$\Sigma\succ0$ whose standardized vectors $Y_i=\Sigma^{-1/2}(X_i-\mu)$
satisfy \eqref{psi:cap} with $L_i=K$ for all $i$, we have
\[
 \DE(S_n,Z)\le\min\left\{\frac{c_\alpha^s r_{\alpha,d}(K)}{\sqrt n},
 \frac{1}{\sqrt n}\inf_{p\ge3} C_p^s
 \left[2(K\sqrt d)^p\left(\frac{p}{\alpha e}\right)^{p/\alpha}
 \right]^{1/(p-2)}\right\}.
\]
The order $\min\{1,r_{\alpha,d}(K)/\sqrt n\}$ is sharp under these
common bounds. For each admissible $K$, independent draws from a single distribution satisfy
the lower bound in \eqref{psi:rate} for every $n$.

\item[(iv)] \textup{The case of a singular average covariance.}
For independent $X_i$ with finite second moments, the notation
$\widetilde S_n,\Sigma,Z_\Sigma$ is as in Section~\ref{sec:degenerate}.
Here the rank $r_\Sigma=\operatorname{rank}(\Sigma)$ is less than $d$.
If $r_\Sigma=0$, then $\DE(\widetilde S_n,Z_\Sigma)=0$.
For $r_\Sigma\ge1$, we express the standardized vectors $Y_i$ in
\eqref{d-standardized} in a fixed orthonormal basis of $\R^{r_\Sigma}$.
In this dimension the parameters of part~(i) are
\[
 \Sigma_i=\Cov(Y_i),\qquad v_i=\frac{\tr(\Sigma_i)}{r_\Sigma},\qquad
 r_i=\begin{cases}
 \sqrt{v_i}\,r_{\alpha,r_\Sigma}(L_i/\sqrt{v_i}),&v_i>0,\\
 0,&v_i=0.
 \end{cases}
\]
If $\max_{1\le j\le r_\Sigma}\|Y_{ij}\|_{\psi_\alpha}\le L_i$ with
$L_i>0$ for every $i$, the stronger of the two bounds in part~(i)
implies
\[
\begin{aligned}
 \DE(\widetilde S_n,Z_\Sigma)\le
 &\min\Bigg\{\frac{c_\alpha^s}{\sqrt n}
        \left\|\frac1n\sum\nolimits_{i=1}^n r_i^2\Sigma_i\right\|_{\op}^{1/2},\\
 &\hspace{1.5em}\frac{1}{\sqrt n}\inf_{p\ge3} C_p^s
 \left[2r_\Sigma^{p/2}\left(\frac p{\alpha e}\right)^{p/\alpha}
             \frac1n\sum\nolimits_{i=1}^n L_i^p\right]^{1/(p-2)}\Bigg\}.
\end{aligned}
\]
For common covariance $\Sigma$ and common $L_i=K$, this recovers
part~\textup{(iii)} with $r_\Sigma$ in place of $d$.

The averaged bound in part~(ii) likewise applies on the covariance
range. For $K>0$ with $\eta_\alpha(K)\ge0$,
\[
 \max_{1\le j\le r_\Sigma}\frac1n\sum\nolimits_{i=1}^n\E[\exp((|Y_{ij}|/K)^\alpha)]\le2
 \quad\Longrightarrow\quad
 \DE(\widetilde S_n,Z_\Sigma)\le
 \frac{c_\alpha^s r_{\alpha,r_\Sigma}(K)}{\sqrt n}.
\]
For each $\Sigma$ of rank $r_\Sigma\ge1$ and each such $K$, there is a probability law
with finite support with covariance $\Sigma$ whose standardized coordinates
satisfy $\max_{1\le j\le r_\Sigma}\|Y_{1j}\|_{\psi_\alpha}\le K$.
For every $n\ge1$, independent draws from this distribution satisfy
\[
 \DE(\widetilde S_n,Z_\Sigma)\ge
 \frac1{18\sqrt2}\min\left\{1,\frac{r_{\alpha,r_\Sigma}(K)}{\sqrt n}\right\}.
\]
\end{enumerate}
\end{theorem}

The aggregated fourth-moment estimate \eqref{psi:fourth-moment} implies
$\sqrt{\overline M_4^{\mathrm w}}\le\sqrt2\,5^{1/\alpha}\|M_{\alpha,n}\|_{\op}^{1/2}$,
and the scalar exponential moment estimate \eqref{psi:eq:cap-moment-proof}
yields $\overline m_p\le B_{p,\alpha}$, which bounds the moment used in
Theorem~\ref{thm:main-upper}. In the
lower bound, Lemma~\ref{l-lattice} and the spacing estimate
$L/r\ge1/(6\sqrt2)$ in Section~\ref{psi:proof} yield the coefficient
$c_{\mathrm{lat}}/(6\sqrt2)>1/(18\sqrt2)$.
In \eqref{psi:cap-only}, if $d=1$, $\alpha=2$, $L_1=n^{3/10}$ and
$L_i=2$ for $i\ge2$, taking $p=3$ leads to a bound of order $n^{-1/2}$. Restricting
the infimum to $p\ge4$ results in order $n^{-2/5}$.

For $1\le m\le n$ and $k$ with $\eta_\alpha(k)\ge0$, the construction
applies if at least $m$ caps satisfy $L_i\ge\sqrt{n/m}\,k$. With $m$
independent copies of a vector drawn from the distribution in part~(ii) at $k$, each
scaled by $\sqrt{n/m}$, and $n-m$ zero summands, the normalized sum satisfies
\[
 \DE(S_n,Z)\ge (18\sqrt2)^{-1}\min\{1,r_{\alpha,d}(k)/\sqrt m\}.
\]
For these summands, the upper bound in part~(i) has the same order when the
$m$ active caps equal $\sqrt{n/m}\,k$.

For fixed $\alpha,K$ with $\eta_\alpha(K)>0$, the sharp order is
$\min\{1,\sqrt{d/n}[\log(ed)]^{1/\alpha}\}$. At the smallest admissible $K$,
$\eta_\alpha(K)=0$ and the sharp order is $\min\{1,\sqrt{d/n}\}$.
For $\alpha\ge2$, Jensen's inequality gives
$\eta_\alpha(K)=2-\exp(K^{-\alpha})$. Section~\ref{psi:proof} contains the proof.

\subsection{Directional fourth moments}\label{s-directional}
A uniform fourth-moment bound on variance-normalized projections allows
us to bound the aggregated ellipsoidal moment $\overline M_4^{\mathrm w}$
in terms of the summand covariances. For independent summands with a
common covariance, this yields the sharp worst-case rate
$\min\{1,\sqrt{d/n}\}$ over ellipsoids. The same rate holds under the
stronger assumption of uniform sub-Gaussianity in every direction.
Indeed, Theorem~\ref{s-directional-sharp}(ii) attains this order over
Euclidean balls for i.i.d.\ isotropic summands satisfying
$\sup_{\|u\|=1}\|u^TY\|_{\psi_2}\le2$.

%The summand covariances and a directional fourth-moment bound control the aggregated ellipsoidal moment $\overline M_4^{\mathrm w}$.

\begin{proposition}\label{s-directional-fourth}
Let $Y_1,\ldots,Y_n$ be centered, with $\Sigma_i=\Cov(Y_i)$ and
$n^{-1}\sum_{i=1}^n\Sigma_i=I_d$. Assume
\begin{equation}\label{s-directional-assumption}
 \E[(u^TY_i)^4]\le L_{4,\mathrm{dir}}(u^T\Sigma_i u)^2,
 \qquad u\in\R^d,\quad i=1,\ldots,n.
\end{equation}
For $Z_{\Sigma_i}\sim\mathcal N(0,\Sigma_i)$, define
\[
 \begin{aligned}
 V_4=V_4(\Sigma_1,\ldots,\Sigma_n)
 &=\sup_{H\in\mathcal Q_d}\frac1n\sum_{i=1}^n\E[(Z_{\Sigma_i}^THZ_{\Sigma_i})^2]=\sup_{H\in\mathcal Q_d}\frac1n\sum_{i=1}^n
    \bigl\{(\tr H\Sigma_i)^2+2\tr(H\Sigma_iH\Sigma_i)\bigr\}.
 \end{aligned}
\]
Then
\begin{equation}\label{s-directional-pooled-exact}
 \overline M_4^{\mathrm w}\le {L_{4,\mathrm{dir}}}V_4/3.
\end{equation}
For the Gram matrix $B=(n^{-1}\tr(\Sigma_i\Sigma_j))_{i,j=1}^n$, we have
\begin{equation}\label{s-directional-gram}
 \|B\|_{\op}\le V_4
 \le \min\left\{3\|B\|_{\op},\
          \|B\|_{\op}+2\left\|\frac1n\sum\nolimits_{i=1}^n \Sigma_i^2\right\|_{\op}\right\}.
\end{equation}
With $L_\Sigma=\max_{1\le i\le n}\|\Sigma_i\|_{\op}$,
\begin{equation}\label{s-directional-pooled}
 d+2\le V_4\le \max_{1\le i\le n}\tr\Sigma_i+2L_\Sigma\le (d+2)L_\Sigma.
\end{equation}
For common covariance, $\Sigma_i=I_d$ for every $i$ and $V_4=d+2$.
In particular, a single centered isotropic $Y$ satisfying
\eqref{s-directional-assumption} with $n=1$ has $M_4^{\mathrm w}(Y)\le L_{4,\mathrm{dir}}(d+2)/3$.
\end{proposition}

\begin{theorem}\label{s-directional-rate-prop}
Let $Y_1,\ldots,Y_n$ be independent and satisfy the hypotheses of
Proposition~\ref{s-directional-fourth}. For $S_n,Z$ as in
\eqref{eq:main-normalization},
\[
 \DE(S_n,Z)
 \le \frac{C_4^s}{\sqrt n}\sqrt{\overline M_4^{\mathrm w}}
 \le \frac{C_4^s}{\sqrt n}\sqrt{\frac{L_{4,\mathrm{dir}}V_4}{3}}
 \le \frac{C_4^s}{\sqrt n}\sqrt{\frac{L_{4,\mathrm{dir}}(d+2)L_\Sigma}{3}}.
\]
The coefficient $C_4^s$ is the corresponding fourth-moment coefficient
in Theorem~\ref{thm:main-upper}. For common covariance,
\begin{equation}\label{s-directional-rate}
 \DE(S_n,Z)\le \frac{C_4^s}{\sqrt n}\sqrt{\frac{L_{4,\mathrm{dir}}(d+2)}{3}},
 \qquad s\in\{\mathrm{iid},\mathrm{com}\}.
\end{equation}
\end{theorem}

For $n=md$, suppose each covariance $d\,e_je_j^T$, $j=1,\ldots,d$, occurs $m$ times.
Then $V_4=3d$, whereas $(d+2)L_\Sigma=d(d+2)$.
With common covariance and fixed $L_{4,\mathrm{dir}}$, the
$\sqrt{d/n}$ rate in \eqref{s-directional-rate} is sharp even when every unit
projection is sub-Gaussian.

\begin{theorem}[Sharpness under sub-Gaussian tails]\label{s-directional-sharp}
\textup{(i)} For each $d\ge2$ and $L_{4,\mathrm{dir}}\ge15/4$ there is a centered isotropic
vector $Y$ whose distribution depends only on $d$ and $L_{4,\mathrm{dir}}$ and for which
\[
 \sup_{u\in\mathbb S^{d-1}}\E[|u^TY|^4]=L_{4,\mathrm{dir}},\qquad
 \sup_{u\in\mathbb S^{d-1}}\|u^TY\|_{\psi_2}\le4\sqrt{L_{4,\mathrm{dir}}/15}.
\]
For the normalized sum $S_n$ of independent copies of $Y$ and
$Z\sim\mathcal N(0,I_d)$,
\[
 \DE(S_n,Z)\ \ge\ \Delta_{\mathscr B}(S_n,Z)
 \ \ge\ \frac1{100\sqrt{15}}\sqrt{\frac{L_{4,\mathrm{dir}} d}{n}},
 \quad n\ge n_0(d-1,15/(4L_{4,\mathrm{dir}})),
\]
where $n_0(m,\theta)=\lceil1/\theta\rceil$ for $1\le m\le7$, and
\eqref{eq:directional-n0} defines $n_0(m,\theta)$ for $m\ge8$.
Thus $n\ge\lceil4L_{4,\mathrm{dir}}/15\rceil$ suffices in dimensions $2\le d\le8$.
In particular, for $L_{4,\mathrm{dir}}=15/4$ we have $\|u^TY\|_{\psi_2}\le2$ for
every unit vector $u$, and the lower bound is $\sqrt{d/n}/200$.

\textup{(ii)} For every $d,n\ge1$ there is a centered isotropic vector $Y$
with $\sup_{u\in\mathbb S^{d-1}}\|u^TY\|_{\psi_2}\le2$ and
$\sup_{u\in\mathbb S^{d-1}}\E[|u^TY|^4]\le15/4$. The normalized sum of $n$
independent copies of $Y$ satisfies
\[
 \DE(S_n,Z)\ \ge\ \Delta_{\mathscr B}(S_n,Z)
 \ \ge\ \frac1{24000}\min\{1,\sqrt{d/n}\}.
\]
The coefficient $1/24000$ satisfies \eqref{dir:eq:uniform-lower}.
Here the distribution of $Y$ may depend on $d$ and $n$.
\end{theorem}

Integrating $\Pp(|u^TY|>x)\le2e^{-x^2/4}$ for unit $u$ yields
\[
 \sup_{u\in\mathbb S^{d-1}}\E[|u^TY|^q]\le2^{q+1}\Gamma(1+q/2),\qquad q>0.
\]
Thus the rate remains sharp even with moment bounds of every order for
projections onto unit vectors. At $L_{4,\mathrm{dir}}=15/4$, the proof of part~(i) uses the first-coordinate lattice
for $2\le d\le8$ and the mixed third moments
$\E[Y_1Y_j^2]=1/2$ ($2\le j\le d$) in higher dimensions.

For unequal covariances, $V_4$ can grow with $n$. For example, take $m$ of
the $Y_i$ to be independent copies of $\sqrt{n/m}\,Y$ and the remaining
$n-m$ to be zero. Then $L_\Sigma=n/m$ and $V_4=(d+2)n/m$, so the upper
bound in Theorem~\ref{s-directional-rate-prop} depends on $m$ through $m^{-1/2}$.
For $d\ge2$ and $n\ge m\ge n_0(d-1,15/(4L_{4,\mathrm{dir}}))$, part~(i) yields the lower
bound $(100\sqrt{15})^{-1}\sqrt{L_{4,\mathrm{dir}} dL_\Sigma/n}$ over balls.
Part~(ii) yields $\min\{1,\sqrt{dL_\Sigma/n}\}/24000$ for all $d\ge1$
and $1\le m\le n$.
The proofs are in Subsection~\ref{s-directional-proof}.

\subsection{Independent coordinates}\label{prod:section}

When the coordinates of each centered summand are independent in a
common orthonormal basis, Proposition~\ref{d-support-reduction}
allows us to discard coordinates of zero average variance. We normalize
the others so that $n^{-1}\sum_{i=1}^n\E[Y_{ij}^2]=1$ for each $j$.
For $p\ge3$ the coordinate moments and the corresponding norm index are
\begin{equation}\label{prod:coordinate-moments}
 b_p=(b_{p,1},\ldots,b_{p,d}),\qquad b_{p,j}=\frac1n\sum\nolimits_{i=1}^n\E[|Y_{ij}|^p],\qquad
 r=\begin{cases}4/(4-p),&3\le p<4,\\ \infty,&p\ge4.\end{cases}
\end{equation}
Here $\|\cdot\|_r$ is the usual $\ell_r$ norm and the sum is normalized
as in \eqref{eq:main-normalization}. Coordinate independence lets us
apply Theorem~\ref{thm:main-upper} to the $nd$ independent vectors
$V_{ij}=\sqrt d\,Y_{ij}e_j$ supported on the corresponding axes.
The aggregated ellipsoidal moments of the $V_{ij}$ are given by \eqref{prod:axis-moments}.

\begin{theorem}[Upper bound for independent coordinates]\label{prod:upper}
Let $Y_1,\ldots,Y_n$ be independent centered random vectors whose coordinates
within each vector are independent in a common orthonormal basis. Suppose
that $p\ge3$ and that, in this basis, $n^{-1}\sum_{i=1}^n\E[Y_{ij}^2]=1$
and $b_{p,j}<\infty$ for each $1\le j\le d$. With $b_p$ and $r$ as
in \eqref{prod:coordinate-moments},
\begin{equation}\label{prod:eq:upper}
 \DE(S_n,Z)\le \frac{C_p^{\mathrm{ind}}}{\sqrt{n}}\|b_p\|_r^{1/(p-2)}.
\end{equation}
The coefficient $C_p^{\mathrm{ind}}$ from Theorem~\ref{thm:main-upper}
applies because the coordinate summands $V_{ij}$ can have different
covariances even when the $Y_i$ are identically distributed.
For $p\ge4$ the following bound is at least as strong.
\begin{equation}\label{prod:eq:fourth}
 \DE(S_n,Z)\le
 \frac{C_4^{\mathrm{ind}}}{\sqrt n}\,\|b_4\|_\infty^{1/2}.
\end{equation}
\end{theorem}

\begin{samepage}
\begin{remark}[Singular covariance]\label{rem:singular-covariance}
In the given orthonormal basis the average coordinate variances are
$\sigma_j^2=n^{-1}\sum_{i=1}^n\Var(X_{ij})$, with positive entries
indexed by $J=\{j:\sigma_j>0\}$.
The centered coordinates outside $J$ vanish almost surely, and
$|J|=\operatorname{rank}(\Sigma)$. By
Proposition~\ref{d-support-reduction}, \eqref{prod:eq:upper} and
\eqref{prod:eq:fourth} apply in the original coordinates. In these
bounds the norm and maximum range over $j\in J$, using
$Y_{ij}=(X_{ij}-\E[X_{ij}])/\sigma_j$. If $J=\varnothing$, the distance
is zero.
\end{remark}
\end{samepage}

Our bound \eqref{prod:eq:fourth} depends only on the largest coordinate fourth moment.
A common sub-Gaussian or sub-exponential norm bound therefore yields
a constant independent of dimension and of the ellipsoid's orientation.
The next theorem identifies cases in which the dependence on the
coordinate moments is sharp.

\begin{theorem}[Lower bounds for independent coordinates]\label{prod:lower}
\begin{enumerate}
\item[(i)] For $d\ge1$, $p\ge3$, and $\tilde{b}\ge d^{1/r}$, with
$d^{1/\infty}=1$, there is a centered isotropic product distribution of finite
support with $\|b_p\|_r=\tilde{b}$. For every $n\ge1$, the normalized sum of
$n$ independent draws from this distribution satisfies
 \[
 \DE(S_n,Z)\ge\tfrac13\min\{1,L/\sqrt n\},\qquad
 \Delta_{\mathscr B}(S_n,Z)\ge\tfrac16\min\{1,L/\sqrt n\},
 \]
 where
 \[
 L=\begin{cases}
 (\tilde{b}^r-d+1)^{1/[r(p-2)]},&3\le p<4,\\
 \tilde{b}^{1/(p-2)},&p\ge4.
 \end{cases}
 \]
\item[(ii)] For \(3\le p<4\), \(K>1\), and integers \(d,n\ge1\),
 there is a centered, variance-one probability law of finite support such that,
 when all \(nd\) scalar entries have this distribution and are independent,
 \(\E[|Y_{ij}|^p]\le K\) and, for some centered Euclidean ball \(B\),
 \begin{equation}\label{prod:eq:cap-lower}
 \big|\Pp(S_n\in B)-\Pp(Z\in B)\big|
 \ge 16^{-p}\min\left\{1,\frac{(K-1)d^{(4-p)/4}}{n^{(p-2)/2}}\right\}.
 \end{equation}
 The univariate distribution in this part may depend on \(d,n\).
\end{enumerate}
\end{theorem}

In part~(i) Lemma~\ref{l-lattice} and \eqref{l-projection-balls}
yield the coefficients $c_{\mathrm{lat}}>1/3$ and $c_{\mathrm{lat}}/2>1/6$.
In part~(ii) the factor $16^{-p}$ comes from the $p$th moment of the rare
coordinate value in the proof in Section~\ref{prod:proof}.

At a prescribed $\tilde{b}$, part~(i) matches \eqref{prod:eq:upper} and
\eqref{prod:eq:fourth} for all $\tilde{b}$ when $p\ge4$, and
\eqref{prod:eq:upper} when $3\le p<4$ and $\tilde{b}^r\ge2(d-1)$. At the minimum
$\tilde{b}=d^{1/r}$ in the latter range, equality in Jensen's inequality
forces the standardized entries to be Rademacher, so
\eqref{prod:eq:fourth} applies.

Under a uniform cap $b_{p,j}\le K$ and $3\le p<4$, the upper bound is
$C_p^{\mathrm{ind}} K^{1/(p-2)}d^{(4-p)/[4(p-2)]}/\sqrt n$.
For $p=3$ and fixed $K>1$, the lower bound \eqref{prod:eq:cap-lower}
matches this rate capped at $1$, for all $d,n$. For $3<p<4$, choosing
$n$ of order $d^{(4-p)/[2(p-2)]}$ shows that the same dimension
exponent is necessary for bounds with $n^{-1/2}$ dependence.
The worst-case rate as a joint function of $d$ and $n$ remains open
in this range. Section~\ref{prod:proof} contains the proofs.

\subsection{An independent Gaussian component}\label{sec:independent-gaussian}
For sums with an independent Gaussian component of positive definite
covariance, we bound the normal approximation error over ellipsoids
in two terms. The first depends on the averaged third-moment tensor.
The second is bounded by a constant times the aggregated ellipsoidal
moment of order four divided by $n$, and suffices when the averaged
tensor vanishes.

We use the centered sum $\widetilde S_n$ and its covariance $\Sigma$
from Section~\ref{sec:degenerate}. For an independent Gaussian component
$Z\sim\mathcal N(0,\Sigma_z)$ with $\Sigma_z\succ0$, we standardize by
its covariance, writing $Y_{i,z}=\Sigma_z^{-1/2}(X_i-\mu_i)$.
The averaged third-moment tensor and the aggregated fourth moment are
\begin{equation}\label{gauss:eq:pooled-moments}
\begin{aligned}
 \overline T_z&=\frac1n\sum\nolimits_{i=1}^n\E[Y_{i,z}^{\otimes3}],\quad 
 \overline M_{4,z}^{\mathrm w} =\sup_{H\in\mathcal Q_d}\frac1n\sum\nolimits_{i=1}^n
                    \E[(Y_{i,z}^THY_{i,z})^2].
\end{aligned}
\end{equation}
The second formula is the definition of $\overline M_p^{\mathrm w}$ in \eqref{eq:main-moments} at $p=4$ for these standardized summands.
When $\Sigma_z=\Sigma\succ0$, $\overline M_{4,z}^{\mathrm w}=\overline M_4^{\mathrm w}$.

\begin{theorem}[Normal approximation for sums with an independent Gaussian component]\label{thm:gaussian-component}
For independent $X_i$ with finite fourth moments and an independent
$Z\sim\mathcal N(0,\Sigma_z)$ with $\Sigma_z\succ0$, the moments in
\eqref{gauss:eq:pooled-moments} yield
\begin{equation}\label{gauss:eq:normalized-bound}
 \DE\!\left(\widetilde S_n+Z,Z_{\Sigma+\Sigma_z}\right)
 \le \frac{C_3^{\mathrm G}}{\sqrt n}\,\|(\overline T_z)_{(1)}\|_{\mathrm{op}}
   +C_4^{\mathrm G}\!\left({\overline M_{4,z}^{\mathrm w}}/n\right)
                   \frac{\overline M_{4,z}^{\mathrm w}}n ,
\end{equation}
where $(\overline T_z)_{(1)}$ is the mode-one unfolding defined in Notation.
Using $c_{\mathrm{cub}}$
from \eqref{eq:frac-cubic-coefficient} and $P_{\mathrm G}$ from
\eqref{eq:gauss-coefficient-proof}, we define the coefficients $ C_3^{\mathrm G}$, $C_4^{\mathrm G}(a)$ as follows
\begin{equation}\label{gauss:eq:coefficient-def}
 C_3^{\mathrm G}=\frac{c_{\mathrm{cub}}}{6},\qquad
 C_4^{\mathrm G}(a)=\min\{P_{\mathrm G}(a),1/a\},\qquad 1/0=+\infty .
\end{equation}
They satisfy $C_3^{\mathrm G}<0.4$ and $C_4^{\mathrm G}(a)\le11.1$ for $a\ge0$,
with $C_4^{\mathrm G}(a)\le5.96$ for $a\le a_{\mathrm G}:=125/(4\cdot130^2)$.
\end{theorem}

For i.i.d.\ summands the two moments reduce to $\E[Y_{1,z}^{\otimes3}]$
and $M_4^{\mathrm w}(Y_{1,z})$. For arbitrary summand distributions, the error is at most
$11.1\,\overline M_{4,z}^{\mathrm w}/n$ when $\overline T_z=0$. This occurs
for symmetric centered summands and also when the tensors for different summand distributions cancel.

Appendix~\ref{app:gaussian-component-proof} contains the proof of
Theorem~\ref{thm:gaussian-component} and scalar examples showing that
the $n^{-1/2}$ and $n^{-1}$ rates are sharp.

In \cite{Zhilova2020} we used Gaussian components in
moment-matched comparison  of sums on Euclidean balls; this allowed to separate the cubic term
from a remainder controlled by radial fourth moments. In \cite{ZhilovaConvex2026} we used a similar idea in the proof
of Proposition~3.2.
\begin{comment}
 Here Theorem~\ref{thm:gaussian-component} applies
to a sum with an independent Gaussian component of arbitrary positive
definite covariance $\Sigma_z$. Our bound over ellipsoids uses
$\|(\overline T_z)_{(1)}\|_{\mathrm{op}}$ for the cubic term and
the aggregated ellipsoidal moment $\overline M_{4,z}^{\mathrm w}$ for the remainder.
\end{comment}
\section{Fourth-moment threshold for ellipsoids and balls}
\label{sec:threshold-geometry}

The two aggregated ellipsoidal moments coincide at order four. The sharp
dependence on dimension varies with the moment constraint.

\subsection{Choice of ellipsoidal moment}\label{threshold:choice}

For independent summands with arbitrary covariances standardized as in
\eqref{eq:main-normalization}, the bound in Theorem~\ref{thm:main-upper}
uses $\overline M_p$ for $3\le p<4$ and $\overline M_p^{\mathrm w}$ for
$p\ge4$. At $p=4$ the error is at most
$C_4^s\sqrt{\overline M_4/n}$. For $p>4$,
\begin{equation*}
 \sqrt{\overline M_4}
 \le (\overline M_p^{\mathrm w})^{1/(p-2)}
\end{equation*}
by \eqref{m-pooled-fourth}, so the weighted moment of order $p$ controls
the fourth-moment bound.

For comparison below order four, we extend the formulas for
$\overline M_p^{\mathrm w}$ and $M_p^{\mathrm w}(Y)$ to $3\le p<4$, with
$\|y\|^{p-4}(y^THy)^2=0$ at $y=0$.
By Corollary~\ref{m:pooled-comparisons}, $\overline M_p^{\mathrm w}\le
\overline M_p$ below four and $\overline M_p\le\overline M_p^{\mathrm w}$
above four. For each fixed $p\ne4$, an upper bound with $n^{-1/2}$
dependence and the smaller moment raised to the power $1/(p-2)$ requires
a dimension factor of order $d^{|p-4|/[4(p-2)]}$, up to constants
depending only on $p$.
The moment comparisons in Section~\ref{m-section} yield this factor,
and Propositions~\ref{l-low-ap} and~\ref{t-high-obstruction} show
that it is necessary even for i.i.d.\ summands over Euclidean balls.

If the bound is expressed solely in terms of $\overline M_p$, the
smallest exponent $\alpha$ in $C_p\overline M_p^\alpha/\sqrt n$ with
$C_p$ depending only on $p$ is $1/(p-2)$ for $3\le p\le4$ and
$2/p$ for $p>4$. For the upper bound above four, applying
\eqref{m-jp-high-bound} to the uniform mixture of the summand distributions
gives $\sqrt{\overline M_4}\le\overline M_p^{2/p}$.
For $3\le p\le4$, Theorem~\ref{thm:refined-level}(iii) supplies
lower bounds over balls with arbitrarily large moments at fixed dimension.
For $p>4$, Proposition~\ref{t-high-obstruction} supplies the lower bound
on $\alpha$ as the dimension grows.

\subsection{Sharp rates under ellipsoidal moment bounds}\label{threshold:ellipsoidal}

For independent centered summands with $\Cov(Y_i)=I_d$ for each $i$,
$d\ge2$, and fixed $K>1$, the moment constraints are
$\overline M_p\le Kd^{p/4}$ when $3\le p<4$ and
$\overline M_p^{\mathrm w}\le Kd^{(p-2)/2}$ when $p\ge4$. The worst-case errors over
ellipsoids and over balls both have order
\[
 \begin{cases}
  \min\{1,d^{p/[4(p-2)]}/\sqrt n\}, & 3\le p<4,\\
  \min\{1,\sqrt{d/n}\}, & p\ge4,
 \end{cases}
\]
up to constants depending only on $K$ and $p$.
Theorem~\ref{thm:refined-level}(i)--(ii) yields the upper bounds over
ellipsoids, and part~(iii) provides matching lower bounds over balls
for i.i.d.\ summands.

Theorem~\ref{thm:refined-level} also gives the sharp rate as the prescribed
bound approaches its minimum at $K=1$.
For $3\le p<4$ and $K\ge1$, substituting $\widetilde M_p=Kd^{p/4}$
into \eqref{eq:refined-R} gives the worst-case order
\[
 \min\left\{1,\sqrt{\frac dn}
     \left[1+d\bigl(K^{4/(4-p)}-1\bigr)\right]^{1/k}\right\},
 \qquad k=\frac{4(p-2)}{4-p}.
\]
For $1\le K\le2$, the mean value theorem shows that $K^{4/(4-p)}-1$
is bounded above and below by positive multiples of $K-1$ depending only
on $p$. The change in dimension dependence occurs at $K-1$ of order
$1/d$. The factor multiplying $1/\sqrt n$ is of order $\sqrt d$ when
$K-1\le1/d$ and of order $\sqrt d\,[d(K-1)]^{1/k}$ when
$1/d\le K-1\le1$.

For $p\ge4$, the sharp order is $\min\{1,K^{1/(p-2)}\sqrt{d/n}\}$.
At $K=1$, both ranges of $p$ give the order $\min\{1,\sqrt{d/n}\}$.
At this minimum, taking $H=I_d/\sqrt d$ in the moment definition and
using equality in Jensen's inequality yields $\|Y_i\|=\sqrt d$ almost surely
for each $i$. Then $\overline M_4=d$ by Corollary~\ref{m:pooled-comparisons}.

\subsection{Comparison under a radial moment bound}\label{threshold:radial}

For isotropic i.i.d.\ summands, $d\ge2$, and fixed $K>1$, the table compares
the ellipsoidal moment bounds of Subsection~\ref{threshold:ellipsoidal}
with the radial bound $m_p(Y)\le Kd^{p/2}$. The order of the worst-case
error is obtained by dividing the displayed factor by $\sqrt n$ and
taking the minimum with $1$. The comparison constants depend only on $K$
and $p$.

\begin{center}
\renewcommand{\arraystretch}{1.25}
\begin{tabular}{@{}p{0.35\linewidth}lccc@{}}
\hline
Moment bound & Class of sets & $3\le p<4$ & $p=4$ & $p>4$ \\
\hline
\raggedright Ellipsoidal moment, bounded by \(K\) times its minimum & Balls and ellipsoids & $d^{p/[4(p-2)]}$ & $\sqrt d$ & $\sqrt d$ \\
\raggedright Radial moment bounded by \(Kd^{p/2}\) & Balls and ellipsoids & $d^{p/[2(p-2)]}$ & $d$ & $d^{p/[2(p-2)]}$ \\
Same radial bound & Convex sets & $d^{p/[2(p-2)]}$ & $d$ & $d$ \\
\hline
\end{tabular}
\end{center}

Under the radial bound, Theorem~\ref{thm:main-upper} gives an upper
bound of order $m_p(Y)^{1/(p-2)}/\sqrt n$ over ellipsoids.
Section~\ref{l-coordinate-examples} supplies matching examples over
balls under the coordinate bounds $\E|Y_j|^p\le K$ for each $j$,
which imply the radial bound. The convex-set rates are from
\cite[Section~1.5]{ZhilovaConvex2026}. Under the radial constraint, the
dimension exponent for balls and ellipsoids continues to decrease
above order four, while the exponent for convex sets remains $1$.

\section{Proof outline and organization of the rest of the paper}

\begin{comment}
Section~\ref{sec:main-results} states the general bounds, the estimates
under a moment constraint, and the matching lower bounds. Section~\ref{sec:special-cases}
treats coordinatewise exponential moments, directional fourth moments,
independent coordinates, and sums with an independent Gaussian component.
Section~\ref{sec:threshold-geometry} explains the threshold at $p=4$, its consequences for
dimension, and the examples on balls that establish sharpness.
\end{comment}
Section~\ref{m-section} compares the weighted and unweighted ellipsoidal
moments with each other and with radial moments. Its interpolation
inequalities extend the fourth-moment bound in
Theorem~\ref{thm:main-upper} to $p>4$, and its moment comparisons give
the dimension factor for using the smaller ellipsoidal moment in
Section~\ref{sec:threshold-geometry}.

Sections~\ref{gm:section} and \ref{ac:section}
establish the Gaussian boundary estimates and the resulting one-sided
smoothing inequalities. Their proofs are in Appendices~\ref{exp:sec:gaussian}
and \ref{exp:sec:smoothing-proofs}. Appendices~\ref{exp:quantified-generators}
and~\ref{sp:section} develop the replacement estimates and the Taylor and
smoothing inequalities. Appendix~\ref{v69forwardsec} contains the Gaussian
comparisons and the covariance-restricted fourth-moment estimates.
Appendix~\ref{fr:app:details} develops the truncation estimates for $3\le p<4$.
The proofs of Theorems~\ref{thm:refined-level} and~\ref{thm:main-upper}
are in Appendices~\ref{sec:refined-level-proof} and~\ref{fr:section}, respectively.

\subsection{The fourth-moment bound}\label{ni:section}

For arbitrary covariances, Appendix~\ref{ni:app:full-proof} uses downward
induction on an upper bound for the aggregated fourth moment. At each step, the
current independent summands $X_i$ are averaged with independent copies $X_i'$,
\[
 X_i\ \longmapsto\ (1-\delta)X_i+\delta X_i',\qquad 0<\delta<1/2.
\]
An independent Gaussian increment keeps the covariance of the comparison
sum fixed. Bentkus's sine--cosine interpolation
\cite[eq.~(3.4)]{Bentkus2005}, introduced in \cite{BentkusOperator2003},
interpolates with Gaussian summands. In 
\cite[Proposition~3.1]{ZhilovaConvex2026}, random swaps produce a conditional
Rademacher sum for the comparison with $(S_n+S_n')/2+Z'$, where $S_n'$ is
an independent copy of $S_n$ and $Z'$ is independent Gaussian.

Swapping a summand with its copy exchanges the two points in the Taylor
comparison. The first remainder term comes from replacing the integral of
the second directional derivative between those points by the average of
its two values. The second involves the Hessian and the centered
empirical second-moment matrix. The bounds for both terms sum over the
summands before taking the supremum over quadratic forms. With sufficiently
small steps, the fourth moment after standardizations stay within the
induction hypothesis by \eqref{ni:eq:finite-budget}.

The proof uses the variable-width smoothed indicator and takes the smaller
of its bound and the bound for Gaussian convolutions once both apply. At
the final interpolation time, the added variance is proportional to the square root
of the aggregated fourth-moment bound. Proposition~\ref{v69forward} supplies the
Gaussian comparison there and also enters the base case of the induction.
Its terminal estimate uses Corollary~\ref{v70:cor:reserve} of
Theorem~\ref{thm:gaussian-component}. Subsection~\ref{sec:independent-gaussian}
relates this step to the Gaussian component in the moment-matched auxiliary
sum by \cite{Zhilova2022Supplement}.

The accumulated and terminal errors yield \eqref{ni:eq:stopped-integral}.
The one-sided smoothing inequalities bound the average of the two
probability errors, then their maximum. This closes the induction with
$C_4^{\mathrm{ind}}<864.84$ in \eqref{eq:cal-ind-fourth}. For $p>4$,
the interpolation of aggregated ellipsoidal moments in
\eqref{m-pooled-fourth} reduces the upper bound to $p=4$.

The covariance estimates in Appendix~\ref{sp:sec:balanced-covariance}
and the i.i.d.\ induction step in Appendix~\ref{iid:sec:fourth-induction}
use Bentkus's induction on the
number of summands \cite{Bentkus2005}. The comparison summands
match the first three moments and have a Gaussian component
\cite{Zhilova2020,Zhilova2022}. Under a common covariance the argument yields
the coefficient $280$ in \eqref{eq:cal-com-fourth}. For i.i.d.\ summands,
estimating the Taylor remainders at increments $T$ and $2T$ together
reduces the coefficient to $94$ in \eqref{eq:cal-iid-fourth}.

\subsection{The bound for \texorpdfstring{$3\le p<4$}{3 <= p < 4}}\label{fr:sec:outline}

Our reduction uses the conditioning argument from \cite[Section~5.1]{ZhilovaConvex2026}. There, a cutoff on the
summand norms determines which summands are kept. Given that choice and the
values of the discarded summands, a fourth-moment bound yields a Gaussian
approximation. In the proof of her Theorem~1.2, a total variation bound then
allows the conditional covariance to be replaced by its expectation,
with the conditional mean held fixed. The Gaussian with fixed covariance
provides the smoothing for the remaining comparison.

In Appendix~\ref{fr:sec:table}, we truncate using a quadratic form that
attains the supremum in $\overline M_p$. An inequality for this quadratic
form controls the aggregated fourth moment of the summands kept after truncation,
centered at their conditional means.
The fourth-moment bounds then compare the conditional sum with a Gaussian
of the same mean and covariance. Appendix~\ref{fr:app:details} contains the
truncation and conditional comparison estimates used here.

To compare the resulting Gaussian mixture with the target, we update the
Gaussian mean and covariance jointly in a uniformly random order and expand
the ellipsoid probability in both parameters. We sum the Taylor errors
through the first index at which the relative covariance lower bound fails,
or through the last index if the bound holds throughout.
Proposition~\ref{fr:prop:gaussian-comparison} combines the Taylor errors,
the conditional fourth-moment error, and the probability that the lower
bound fails at some index. In the i.i.d.\ case the summands kept after truncation
have a common conditional distribution, which allows the sharper bound proved in
Appendix~\ref{iid:special-proof}.

\subsection{Lower bounds and special cases}

Section~\ref{l-section} constructs matching lower bounds using lattice
projections and variance mixtures. For $3\le p<4$, Appendix~\ref{sec:refined-level-proof} uses the excess
$\overline M_p^{4/(4-p)}-(d^{p/4})^{4/(4-p)}$ to control the contribution
of the discarded summands; see \eqref{level:deficit}. The conditional Gaussian approximation
uses the common probability law in the i.i.d.\ case and the individual covariance
bounds in Appendix~\ref{sp:sec:balanced-covariance} under common covariance. An atom
in a one-dimensional projection yields the matching lower bound.

Section~\ref{d-section} reduces the singular-covariance case to the
range of the covariance matrix and proves the results on coordinate
and directional moments and on independent coordinates. Appendix~\ref{app:gaussian-component-proof}
proves the bound for an independent Gaussian component and includes
examples attaining its rates.

% Source: sections/ml_moments.tex

\section{Moment comparisons and interpolation}\label{m-section}

We compare the weighted and unweighted ellipsoidal moments with each
other and with radial moments. Interpolation extends the fourth-moment
approximation bounds to higher orders, and the comparisons carry over
to aggregated ellipsoidal moments.

Let $Y$ be isotropic with finite moments of the orders stated. Write
$R=\|Y\|$, $Q_p=\E[R^{p-2}YY^T]$, and $Q=Y^THY$ for $H\in\mathcal Q_d$.
For $3\le p<4$ we use the weighted moment as in
Section~\ref{sec:threshold-geometry}, with $R^{p-4}Q^2=0$ at $R=0$.
\begin{proposition}\label{m-basic}
For $p\ge3$,
\begin{align}
 m_p/d&\le M_p^{\mathrm w}\le\lambda_{\max}(Q_p)\le m_p,
 &m_p/d^{p/4}&\le M_p\le m_p,\label{m-basic-bounds}\\
 M_p^{\mathrm w}&\ge d^{(p-2)/2},&M_p&\ge d^{p/4}.\label{m-floors}
\end{align}
The two moments agree at $p=4$ and satisfy the following comparisons.
\begin{align}
 M_p^{\mathrm w}&\le M_p\le d^{(4-p)/4}M_p^{\mathrm w},
       &&\quad 3\le p\le4,\label{m-comparison-low}\\
 M_p&\le M_p^{\mathrm w}\le d^{(p-4)/4}M_p,
       &&\quad p\ge4.\label{m-comparison-high}
\end{align}
\end{proposition}
\begin{proof}
At $H=I_d/\sqrt d$, the two expectations are $m_p/d$ and $m_p/d^{p/4}$.
Jensen's inequality implies $m_p\ge(\E R^2)^{p/2}=d^{p/2}$. For every $H\in\mathcal Q_d$,
the Cauchy--Schwarz inequality gives
\begin{equation}\label{m-quadratic-cs}
 Q^2\le R^2Y^TH^2Y .
\end{equation}
Hence $M_p^{\mathrm w}\le\sup_{H\in\mathcal Q_d}\tr(H^2Q_p)
\le\lambda_{\max}(Q_p)\le\tr Q_p=m_p$. Also, $Q\le R^2$ gives $M_p\le m_p$.
Under the probability measure $d\nu=R^p\,d\Pp/m_p$, let $T=Q/R^2$
on $R>0$ and $T=0$ otherwise. Then $0\le T\le1$ and the two normalized
moments are $\sup_{H\in\mathcal Q_d}\E_\nu[T^2]=M_p^{\mathrm w}/m_p$
and $\sup_{H\in\mathcal Q_d}\E_\nu[T^{p/2}]=M_p/m_p$.
Comparing the powers on $[0,1]$ gives the first inequalities in
\eqref{m-comparison-low} and \eqref{m-comparison-high}. Comparing the
$L_{p/2}(\nu)$ and $L_2(\nu)$ norms of $T$ by monotonicity and using the
lower radial bounds in \eqref{m-basic-bounds} yields the second inequalities.
\end{proof}

\begin{proposition}\label{m-fourth-interpolation}
For $p\ge4$,
\[
 \sqrt{M_4^{\mathrm w}}\le (M_p^{\mathrm w})^{1/(p-2)}.
\]
\end{proposition}
\begin{proof}
For $p>4$ and $H\in\mathcal Q_d$, let $W=Q^2/R^2$ on $R>0$ and $W=0$
otherwise. By \eqref{m-quadratic-cs}, $\E W\le \E[Y^TH^2Y]=1$.
For $\theta=2/(p-2)$, H\"older's inequality implies
$\E[Q^2]=\E[WR^2]\le(\E[WR^{p-2}])^\theta$.
Taking the supremum over $H\in\mathcal Q_d$ proves the result.
\end{proof}

\begin{proposition}\label{m-jp-high-interpolation}
For $p>4$,
\begin{equation}\label{m-jp-high-bound}
 \sqrt{M_4}\le d^{(p-4)/[4(p-2)]}M_p^{1/(p-2)}\le M_p^{2/p}.
\end{equation}
\end{proposition}
\begin{proof}
With $\theta=2/(p-2)$, H\"older's inequality yields
$\E Q^2\le(\E Q)^{1-\theta}(\E Q^{p/2})^\theta
\le d^{(1-\theta)/2}M_p^\theta$ since $\E Q=\tr H\le\sqrt d$.
Taking the supremum over $H\in\mathcal Q_d$ and using $M_p\ge d^{p/4}$ proves \eqref{m-jp-high-bound}.
\end{proof}

\subsection{Comparisons of aggregated ellipsoidal moments}\label{m-pooled}
\begin{corollary}\label{m:pooled-comparisons}
For centered $Y_i$ with average covariance $I_d$, the preceding
moment comparisons apply to $\overline M_p$ and $\overline M_p^{\mathrm w}$, with
$\overline Q_p=n^{-1}\sum_{i=1}^n\E[\|Y_i\|^{p-2}Y_iY_i^T]$ whenever the
moments involved are finite. In particular,
\begin{equation}\label{m-pooled-fourth}
 \sqrt{\overline M_4^{\mathrm w}}\le(\overline M_p^{\mathrm w})^{1/(p-2)},\quad p\ge4.
\end{equation}
For $3\le p<4$, equality at the minimum $\overline M_p=d^{p/4}$ holds
exactly when $\|Y_i\|=\sqrt d$ almost surely for every $i$. At this
fixed length, $\overline M_4^{\mathrm w}=d$.
\end{corollary}

\begin{proof}
For an independent uniform index $I\in\{1,\ldots,n\}$, the vector
$Y_I$ is isotropic. At each fixed $H$, the expectation for $Y_I$ is the
average of the expectations for the $Y_i$. The preceding propositions
therefore apply to $Y_I$, and Proposition~\ref{m-fourth-interpolation}
gives \eqref{m-pooled-fourth}.

For $3\le p<4$, if $\overline M_p=d^{p/4}$, then
$\overline M_p\ge d^{-p/4}\E\|Y_I\|^p\ge d^{p/4}$ forces
$\|Y_I\|=\sqrt d$ by strict convexity of $t^{p/2}$. Conversely, at
this length, \eqref{m-quadratic-cs} implies
$\E[(Y_I^THY_I)^2]\le d\,\E[Y_I^TH^2Y_I]=d$ for $H\in\mathcal Q_d$.
Taking $H=I_d/\sqrt d$ attains equality. Jensen's inequality for
$t^{p/4}$ gives $\overline M_p\le(\overline M_4^{\mathrm w})^{p/4}=d^{p/4}$.
\end{proof}

\section{Gaussian boundary estimates for ellipsoids}\label{gm:section}

We study how much standard Gaussian measure can lie near the boundary
of an ellipsoid. The Euclidean $t$-neighborhood of the boundary has
Gaussian measure at most a constant times $t$ for every $t>0$, uniformly
over the dimension, center and shape. We use ellipsoidal brackets to
estimate the measure on each side of the boundary
(Theorem~\ref{gm:prop:brackets}).
We also treat regions whose width varies from point to point. These
bounds control the Taylor remainders in our proofs and the error in
passing from smoothed expectations to ellipsoid probabilities in
Section~\ref{ac:section}.

In normal approximation, bounds on Gaussian measure near the boundary
are used to remove smoothing, as in Bentkus's i.i.d.\ Berry--Esseen
bound \cite{Bentkus2003}. For a ball $B$, Sazonov
\cite[Remark~2.1 and (2.4)]{Sazonov1972} showed that the part of its
Euclidean $t$-neighborhood outside $B$ has standard Gaussian measure
at most $Ct$, uniformly over centers and radii. Bentkus
\cite{Bentkus2005} records this bound after (1.3) and uses Ball's
bound for convex sets in his smoothing argument. For Gaussian
covariance $\Sigma\succ0$, the supplements of Zhilova
\cite[Lemma~A.2]{Zhilova2020Supplement} and
\cite[Lemma~8.1 and Remark~8.2]{Zhilova2022Supplement} establish the
corresponding bound $Ct/\sqrt{\lambda_{\min}(\Sigma)}$.
For general convex sets $C$, we used an explicit form of Nazarov's bound
on the Gaussian measure of $(C+tB_0)\setminus C$ to control the error when
passing from the convolved distributions back to the original distributions
\cite[Lemmas~2.9--2.10]{ZhilovaConvex2026}.
Here we use bands whose width varies from point to point. Inner and outer
ellipsoids allow us to transfer the Gaussian bounds for these bands to
the distribution of the sum (Theorem~\ref{gm:prop:bands}
and Proposition~\ref{gm:prop:smoothing}).

Such boundary estimates are of interest in their own right. The Gaussian
surface area of a full-dimensional ellipsoid $E$, also called its Gaussian
perimeter, is the right derivative at $t=0$ of $\gamma_d(E+tB_0)$,
where $\gamma_d$ denotes standard Gaussian measure on $\R^d$. For a ball,
this is the derivative of its Gaussian probability with respect to the radius.
Ball \cite{Ball1993} computed it for centered balls and proved the bound
$4d^{1/4}$ for convex sets. A related anti-concentration question is how
likely a polynomial of a random vector is to take values in a short interval.
Carbery and Wright~\cite[Theorem~8]{CarberyWright2001}
proved an anti-concentration inequality for polynomials under log-concave
measures. Nazarov \cite[p.~170]{Nazarov2003} showed that
the supremum of Gaussian surface area over convex sets is of order
$d^{1/4}$ and gave an asymptotic upper bound with coefficient $(2\pi)^{-1/4}$.
In learning theory, Klivans et~al.\
\cite{KlivansODonnellServedio2008} used a bound on Gaussian surface area
to show that Euclidean balls can be learned in polynomial time under
standard Gaussian sampling at any fixed accuracy and conjectured a
dimension-free surface area bound for ellipsoids.
Kane~\cite[Corollary~1.3]{Kane2011} used Gaussian surface area to derive
running-time bounds for agnostic learning of polynomial threshold
functions under Gaussian sampling.
Chernozhukov et~al.~\cite{ChernozhukovChetverikovKato2014} used
anti-concentration for suprema of Gaussian processes to construct honest,
adaptive confidence bands for nonparametric densities.

\subsection{Bounds on densities and interval probabilities for Gaussian quadratic forms}\label{gm:sec:density}
Gaussian coordinates are independent and standard throughout this
section unless stated otherwise. For $\lambda_1,\ldots,\lambda_d\ge0$
with at least one positive coefficient and $a_1,\ldots,a_d\in\R$, let
\begin{equation}\label{gm:eq:QR}
 Q=\sum\nolimits_{j=1}^d\lambda_j(Z_j-a_j)^2,\qquad
 s_2=\sum\nolimits_{j=1}^d\lambda_j^2.
\end{equation}
We write $f$ for the density of $Q$ and $F_Q$ for its distribution
function. The density $f$ is continuous on $(0,\infty)$. The interval
estimate \eqref{gm:eq:interval} bounds $F_Q(r+h)-F_Q(r)$ uniformly in $r$.

\begin{theorem}\label{gm:prop:density}
Let $\lambda_1\ge\cdots\ge\lambda_k>0$ be the positive coefficients
in \eqref{gm:eq:QR}, with $\lambda_j=0$ for $j>k$.
Write $s_{2,-1}=s_2-\lambda_1^2$, $\nu=s_2^2/\sum_{j=1}^k\lambda_j^4$,
$M=\sum_{j=1}^d\lambda_j^2a_j^2$, and $C_{\rm dens}=0.68$.
If $k\ge2$, then for all $a_1,\ldots,a_d\in\R$,
\begin{equation}\label{gm:eq:central-density}
 \|f\|_\infty\le
 \min\left\{\frac{C_{\rm dens}}{(s_2s_{2,-1})^{1/4}},
             \frac{G(\nu)}{\sqrt{s_2}},
             \frac{1}{2\sqrt{\lambda_2(\lambda_1+\lambda_3)}},
             \frac{C_{\rm dens}\sqrt{35/16}}{\sqrt{2s_2+M}}
             \left(\frac{s_2}{s_{2,-1}}\right)^{1/4}\right\},
\end{equation}
where $G(v)=\sqrt{v}\,\Gamma((v-2)/4)/(4\sqrt\pi\,\Gamma(v/4))$
for $v>2$ and $G(v)=+\infty$ otherwise.
If $\lambda_1^2\le s_2/4$, then $\|f\|_\infty\le0.44/\sqrt{s_2}$.
For each $2\le j\le k$ there is also the bound
\[
 \|f\|_\infty\le \frac{b_j}{(\lambda_1\cdots\lambda_j)^{1/j}},
 \qquad b_j=\|f_{\chi_j^2}\|_\infty .
\]
If $a_1=\cdots=a_k=0$ and $\lambda_1=\cdots=\lambda_k$, equality
holds in this last bound for $j=k$. If $k=2$ and $a_1=a_2=0$,
the third term of \eqref{gm:eq:central-density} equals $\|f\|_\infty$.

For $k\ge1$, $h\ge0$, and all $a_1,\ldots,a_d\in\R$,
\begin{equation}\label{gm:eq:interval}
 \sup_{r\in\R}\Pp\{r<Q\le r+h\}\le
 \min\left\{C_{\mathrm{int}}\sqrt{h/\sqrt{s_2}},
             \,2\Phi(\sqrt{h/\lambda_1})-1\right\},
 \qquad C_{\mathrm{int}}=\sqrt{2/\pi}.
\end{equation}
The second term is exact when $k=1$ and $a_1=0$.
If $\lambda_1^2\le s_2/2$, the coefficient $C_{\mathrm{int}}$ may be
replaced by $2^{-3/4}$.
\end{theorem}

\begin{remark}[Comparison with prior density bounds]\label{gm:rem:density-comparison}
When $a_1=\cdots=a_d=0$, our constant
$C_{\rm dens}$ improves the uniform upper constant $2/\sqrt\pi$ in
Bobkov et~al.~\cite[Theorem~1]{BobkovNaumovUlyanov2020}.
Their rank-two maximum is recovered exactly. At higher rank the third
term of \eqref{gm:eq:central-density} improves the bound obtained by
retaining the two largest weights.

For $\lambda_1^2\le s_2/m$ and integer $m\ge3$, Fourier inversion in
Bobkov et~al.~\cite[Lemma~3]{BobkovNaumovUlyanov2020} and
Chasapis et~al.~\cite[Lemma~14]{ChasapisSinghTkocz2023} gives
$G(m)/\sqrt{s_2}$ in our normalization. Here $\nu\ge m$, with equality
only for $m$ equal positive weights. Since $G$ decreases strictly and the
chi-square maximum is strictly below its Fourier bound, our estimate is
strictly smaller throughout this range. For $m=4$ the coefficient drops
from $1/2$ to $0.44$. The comparison with the two-sided gamma bounds of
Chasapis et~al.~\cite[Theorem~6, p.~1230]{ChasapisSinghTkocz2023}
concerns shape $1/2$, where the gamma variables are $Z_j^2/2$.

For any $a_1,\ldots,a_d\in\R$ with $\lambda_1^2\le s_2/3$, the
fourth term of \eqref{gm:eq:central-density} is at most
$1.12/\sqrt{2s_2+M}$, improving $2/\sqrt{s_2+M}$ in
Bobkov et~al.~\cite[Theorem~2]{BobkovNaumovUlyanov2020}.
\end{remark}

The proof is in Appendix~\ref{exp:sec:density-proofs}.

\subsection{Ellipsoidal brackets for Euclidean \texorpdfstring{$t$}{t}-neighborhoods}\label{gm:sec:brackets}

For $E\in\mathscr E$ and $t>0$, the Euclidean $t$-neighborhood of $E$ is
$E+tB_0=\{x:\operatorname{dist}(x,E)\le t\}$.
Its part outside $E$ is $(E+tB_0)\setminus E$.

\begin{theorem}[Ellipsoidal brackets]\label{gm:prop:brackets}
For $E\in\mathscr E$ and $t>0$, we define
$E\ominus tB_0=\{x:x+tB_0\subset E\}$.
For each $K_{\mathrm E}>\sqrt{1+19/(20\sqrt2)}$ there are ellipsoids $E_+,E_-$, with $E_-=\varnothing$ allowed,
such that
\[
\begin{gathered}
 E_-\subset E\ominus tB_0\subset E\subset E+tB_0\subset E_+,\\
 \max\{\gamma_d(E_+\setminus E),\gamma_d(E\setminus E_-)\}
       \le K_{\mathrm E}t.
\end{gathered}
\]
\end{theorem}

\begin{corollary}[Stability under perturbations]\label{gm:cor:perturbation}
For $S_n$ and $Z$ as in \eqref{eq:main-normalization} and any
random vector $U$ defined jointly with $S_n$,
\[
 \DE(S_n+U,Z)\le \DE(S_n,Z)+
   \inf_{t>0}\{K_{\mathrm E}t+\Pp(\|U\|>t)\}.
\]
\end{corollary}

Appendix~\ref{exp:sec:bracket-proofs} contains the proofs.

\subsection{Variable-width boundary bands}\label{gm:sec:bands}

For $H\succ0$ and $a\in\R^d$, write
\[
 q(x)=q_{H,a}(x)=(x-a)^T H(x-a),\qquad
 q_{H^2,a}(x)=\|H(x-a)\|^2,\qquad s_2=\tr H^2.
\]
The width depends on the point through $q_{H^2,a}(x)$.
Here $C_*$ and $C_{\mathrm{int}}$ are admissible constants for the
weighted-density bound of Lemma~\ref{exp:gaussian-inputs} and the
interval bound \eqref{gm:eq:interval}, respectively.
For defining data $(a,H,r)$ with $r\in\R$ and for $\varepsilon,\kappa>0$,
the normalized deviation is
\begin{equation}\label{gm:eq:adaptive}
 u(x)=\frac{q(x)-r}{\varepsilon\sqrt{\kappa\varepsilon^2s_2+q_{H^2,a}(x)}}.
\end{equation}
\begin{theorem}\label{gm:prop:bands}
For a band threshold $t\ge0$, the two one-sided bounds use
\[
 w_-(t)=\sqrt{C_*}\,t+C_{\mathrm{int}}\kappa^{1/4}\sqrt t,\qquad
 w_+(t)=\sqrt{C_*}\,t+C_{\mathrm{int}}\sqrt{\sqrt\kappa\,t+t^2/4}.
\]
Then
\begin{equation}\label{gm:eq:one-sided-bands}
 \Pp \{-t\le u(Z)\le0\}\le\varepsilon w_-(t),\qquad
 \Pp \{0\le u(Z)\le t\}\le\varepsilon w_+(t).
\end{equation}
If $D$ is the distance over ellipsoids between the distribution of $W$ and
$\mathcal N(m,bI_d)$ with $b>0$, then the two-sided band satisfies
\begin{equation}\label{gm:eq:full-band}
 \Pp \{|u(W)|\le t\}
 \le\min\left\{1,2D+\frac\varepsilon{\sqrt b}
 \left(2\sqrt{C_*}\,t+C_{\mathrm{int}}\sqrt{2\sqrt\kappa\,t+t^2/4}\right)\right\}.
\end{equation}
For either one-sided band, the corresponding bound is
$2D+(\varepsilon/\sqrt b)w_\pm(t)$.
\end{theorem}

Appendix~\ref{exp:sec:band-proofs} proves the theorem and integrates
the band probabilities to obtain the expectation bounds used in the
Taylor remainder estimates.

\section{Smoothing inequalities for ellipsoids}\label{ac:section}

A standard approach in normal approximation is to replace the indicator of
a set by a smooth function and compare its expectations using Taylor
expansion (see, for example, \cite{Bentkus2003,Bentkus2005,Raic2019}).
To pass back to ellipsoid probabilities, we use the estimates from
Section~\ref{gm:section} for the Gaussian mass near the boundary.
Proposition~\ref{gm:prop:smoothing} bounds how far the probability for
the sum can deviate from the Gaussian probability in each direction.
Lemma~\ref{ac:lem:endpoint} helps bound how much the expectation of the
smooth function changes when we average a summand with an independent copy.

\subsection{A smoothing inequality over ellipsoids}\label{ac:sec:smoothing}
For $\varepsilon,\kappa>0$ and defining data
$(a,H,r)$ with $a\in\R^d$, $H\succ0$, $r\in\R$, the ellipsoid is
$E=\{q_{H,a}\le r\}$ and its smoothed indicator is
$f_{E,\varepsilon,\kappa}=\Phi(-u)$ as in \eqref{gm:eq:adaptive}.
The smoothed indicator is unchanged by simultaneous positive rescaling of
$H$ and $r$. For a random vector $W$ and a standard Gaussian vector $Z$,
$T_{\varepsilon,\kappa}(W,Z)$ denotes the supremum of
$|\E[f_{E,\varepsilon,\kappa}(W)]-\E[f_{E,\varepsilon,\kappa}(Z)]|$
over the defining data, with $T_\varepsilon(W,Z)=T_{\varepsilon,9}(W,Z)$.
For the comparison of $W$ with standard Gaussian $Z$, we distinguish the two discrepancies
\[
 D_\pm=\sup\nolimits_{E\in\mathscr E}\{\pm[\Pp(W\in E)-\Pp(Z\in E)]\},
 \qquad \bar D=(D_++D_-)/2 .
\]

Completing the square expresses the smoothed indicator as an average of random
ellipsoid indicators, an identity also used in the Gaussian convolution
comparison. For independent standard Gaussians $Z\in\R^d$ and $Z_0\in\R$, the representation is
\begin{equation}\label{gm:eq:mixture}
\begin{split}
 f_{E,\varepsilon,9}(x)=\Pp \bigl\{
 &(x-a+\varepsilon Z/2)^{T} H(x-a+\varepsilon Z/2)\le r+\varepsilon^2 Z^{T} HZ/4
             -3\varepsilon^2\sqrt{\operatorname{tr}H^2}\,Z_0\bigr\}.
\end{split}
\end{equation}
After expansion the random term is centered Gaussian with variance
$\varepsilon^2\|H(x-a)\|^2+9\varepsilon^4s_2$, as in
\eqref{gm:eq:adaptive}. For general $\kappa$, $3$ becomes $\sqrt\kappa$.
A negative level produces the empty set. The center and level share $Z$.
Appendix~\ref{exp:sec:smoothing-proofs} treats singular $H$.
Simultaneous rescaling permits $\|H\|_{\mathrm F}=1$.

\begin{proposition}[A smoothing inequality for the one-sided errors]\label{gm:prop:smoothing}
The inequalities hold for any admissible constants $C_*$ and
$C_{\mathrm{int}}$ in the bounds of Lemma~\ref{exp:gaussian-inputs}
and \eqref{gm:eq:interval}, respectively.
For $\varepsilon,\kappa,m_+,m_->0$ and $0<\tau<1$ with
$m_-\tau<2\sqrt\kappa$, the constants $J,K$ for the inner approximation
are given in \eqref{gm:eq:JK} in Appendix~\ref{exp:sec:smoothing-proofs}.
The bounds $w_\pm$ of Theorem~\ref{gm:prop:bands} determine the tail integrals
and the outer probability bound
\[
 b_\pm(v)=\int_v^\infty w_\pm(t)\varphi_1(t)\,dt,\qquad
 c_{\rm out}=m_+\sqrt{C_*}+C_{\mathrm{int}}\kappa^{1/4}\sqrt{m_+},
\]
The two coefficients of $\varepsilon$ are
\begin{equation}\label{ind:eq:smoothing-coefficients}
 S_+=c_{\rm out}+b_+(0)+b_-(m_+),\qquad
 S_-=K+b_-(0)+b_+(m_-).
\end{equation}
The one-sided discrepancies satisfy
\begin{align*}
 D_+&\le T_{\varepsilon,\kappa}(W,Z)
           +2\overline\Phi(m_+)\bar D+S_+\varepsilon,\\
 D_-&\le\max\{(J+K)\varepsilon,\;
       T_{\varepsilon,\kappa}(W,Z)
           +2\overline\Phi(m_-)\bar D+S_-\varepsilon\}.
\end{align*}
For a Gaussian with positive definite covariance, these bounds also hold
after a change of coordinates that makes its covariance $I_d$. The indicators
are smoothed in those coordinates.
\end{proposition}
For $D_+$, the outer ellipsoid adds at most $c_{\rm out}\varepsilon$ in
Gaussian probability. The corresponding normalized level difference satisfies
$u\le-m_+$ on the original ellipsoid.
Integrating Theorem~\ref{gm:prop:bands} gives the two smoothing errors
$\varepsilon b_+(0)$ for $Z$ and
$2\overline\Phi(m_+)\bar D+\varepsilon b_-(m_+)$ for $W$.

For $D_-$, the Gaussian probability itself bounds the error when it is at
most $(J+K)\varepsilon$. Otherwise the inner ellipsoid loses at most
$K\varepsilon$ in Gaussian probability. The corresponding normalized level
difference satisfies $u\ge m_-$ outside the original ellipsoid.
The corresponding errors are $\varepsilon b_-(0)$ and
$2\overline\Phi(m_-)\bar D+\varepsilon b_+(m_-)$. In each direction
the smoothed expectations differ by at most $T_{\varepsilon,\kappa}(W,Z)$.
Appendix~\ref{exp:sec:smoothing-proofs} contains the constructions and full proof.

At $\kappa=9$ and $m_+=m_-=2$, the numerical bounds of
Lemma~\ref{exp:signed-reverse} and $\bar D\le\max(D_+,D_-)=\DE(W,Z)$
imply
\begin{equation}\label{gm:eq:smoothing}
 \DE(W,Z)\le\frac{10}{9}T_\varepsilon(W,Z)+8\varepsilon.
\end{equation}

% Source: sections/analytic_core.tex
\subsection{Estimates for smoothed ellipsoid indicators}\label{ac:sec:smooth-estimates}

Replacing a summand by its independent copy changes the sum from $x$ to
$x+z$. The next lemma bounds the error in replacing the integral of the
second directional derivative along $x+sz$, $0\le s\le1$, by the average
of its values at $x$ and $x+z$.

For $A\succeq0$ with $\|A\|_{\mathrm F}=1$, $c_E\in\R^d$ and $r\in\R$,
we write
\[
 E=\mathcal C(c_E,A,r)=\{x:q_{A,c_E}(x)\le r\},\qquad w=x-c_E.
\]
At a positive level $r$, this is an ellipsoid when $A\succ0$ and an unbounded
cylinder when $A$ is singular. For $t>0$, the variable-width smoothed indicator
is $f_t=f_{E,\sqrt t,9}=\Phi(-U_t)$ from
\eqref{gm:eq:adaptive}, with
\[
 U_t(x)=\frac{q_{A,c_E}(x)-r}{\sqrt{t(9t+\|Aw\|^2)}}.
\]
For $h>0$, the Gaussian convolution of $\Ind_E$ is
$h_{E,h}(x)=\Pp(x+\sqrt h\,Z\in E)$. Its normalized level difference is
$L_{E,h}$ in \eqref{gm:eq:heat-deviation}. Proposition~\ref{ac:prop:heat-hessian}
in Appendix~\ref{exp:quantified-generators} expresses its Hessian by Fourier
inversion.

\begin{lemma}[Error in averaging second directional derivatives at two points]\label{ac:lem:endpoint}
Let $x,z\in\R^d$ and let $f$ be of class $C^4$ on a neighborhood
of the line segment $[x,x+z]$. With $\partial_z=z^T\nabla$, the error in approximating
$\int_0^1\partial_z^2 f(x+sz)\,ds$
by the average of the second directional derivative at $x$ and $x+z$ is
\[
 R_{\mathrm{end}}(f;x,z)=\partial_z f(x+z)-\partial_z f(x)
 -\frac12\{\partial_z^2 f(x)+\partial_z^2 f(x+z)\}.
\]
Then
\begin{equation}\label{ac:trapezoid}
 R_{\mathrm{end}}(f;x,z)=-\frac12\int_0^1 s(1-s)\partial_z^4 f(x+sz)\,ds.
\end{equation}
In particular its absolute value is at most
$\frac1{12}\sup_{0\le s\le1}|\partial_z^4 f(x+sz)|$.
\end{lemma}

\begin{proof}
For $g(s)=\partial_z^2f(x+sz)$, two integrations by parts yield
$-\tfrac12\int_0^1s(1-s)g''(s)\,ds
=\int_0^1g(s)\,ds-\tfrac12(g(0)+g(1))=R_{\mathrm{end}}(f;x,z)$.
\end{proof}

For small increments we use the bound in terms of the fourth derivative.
For large increments the definition uses only the first and second
derivatives at $x$ and $x+z$.

% Source: sections/ml_lower.tex
\section{Proofs of the matching lower bounds and the fourth-moment threshold}\label{l-section}

Throughout, $Z\sim\mathcal N(0,I_d)$ and $S_n=n^{-1/2}\sum_{i=1}^nY_i$.
Except for the alternating distributions below, the $Y_i$ are independent copies
of a centered isotropic $Y$. All summand distributions are fixed as $n$ varies and have moments of
every order. Appendix~\ref{sec:refined-level-proof} treats prescribed moments.
\subsection{Lattice projections and bounded ellipsoids}

\begin{lemma}[Projection and lattice bounds]\label{l-lattice}
For any random vectors $U,V$ in $\R^d$ and any unit vector $v$,
\begin{equation}\label{l-projection-balls}
 \sup_{t\in\R}\bigl|\Pp(v^TU\le t)-\Pp(v^TV\le t)\bigr|
 \le \Delta_{\mathscr B}(U,V).
\end{equation}

If $u^TY_i\in L\mathbb Z$ almost surely for each $i$ and some unit vector $u$,
where $L>0$, the following holds for every positive integer $n$.
\begin{equation}\label{l-lattice-bound}
 \DE(S_n,Z)
 \geq\Phi(L/\sqrt n)-\tfrac12
 \geq c_{\mathrm{lat}}\min\{1,L/\sqrt n\},
 \qquad c_{\mathrm{lat}}=\Phi(1)-\tfrac12>\tfrac13.
\end{equation}
For the same summands, $\Delta_{\mathscr B}(S_n,Z)\ge(\Phi(L/\sqrt n)-1/2)/2$.
\end{lemma}

\begin{proof}
For large $\rho$, $\{x:v^Tx+\|x\|^2/(2\rho)\le t+1/(2\sqrt\rho)\}$ is a ball.
Its indicator converges pointwise to $\Ind_{\{v^Tx\le t\}}$, including at $v^Tx=t$.
Bounded convergence justifies \eqref{l-projection-balls}.

For $h=L/\sqrt n$ and $P=I_d-uu^T$, the ellipsoids
\[
 \left\{x:\frac{(u^Tx-h/2)^2}{(h/2)^2}+\frac{\|Px\|^2}{R^2}\le1-\frac1R\right\}
 \uparrow\{x\in\R^d:0<u^Tx<h\},\quad R\to\infty.
\]
The slab has probabilities $0$ and $\Phi(h)-1/2$ under $S_n$ and $Z$.
Concavity on $[0,1]$ and monotonicity prove \eqref{l-lattice-bound}, with
$c_{\mathrm{lat}}\ge e^{-1/6}/\sqrt{2\pi}>1/3$ by Jensen's inequality.
On $[0,h)$ the projected c.d.f. is constant, hence its maximal
deviation from $\Phi$ is at least $(\Phi(h)-1/2)/2$. Now \eqref{l-projection-balls} applies.
\end{proof}

\subsection{Matching lower bounds from distributions on the coordinate axes}

\begin{proposition}\label{l-high-axis}\label{l-fractional-axis}
For $L_1,\ldots,L_d>0$ with $\sum\nolimits_{j=1}^d L_j^{-2}\le1$, the probability distribution of $Y$ is given by
\begin{equation}\label{l-axis-law}
 \Pp(Y=L_je_j)=\Pp(Y=-L_je_j)=(2L_j^2)^{-1},\qquad
 \Pp(Y=0)=1-\sum\nolimits_{j=1}^d L_j^{-2}.
\end{equation}
Then $Y$ is centered and isotropic. If $L=\max_{1\le j\le d} L_j$, then for every $n\ge1$,
\begin{equation}\label{l-axis-lower}
 \DE(S_n,Z)\ge c_{\mathrm{lat}}\min\{1,L/\sqrt n\}.
\end{equation}
The moments satisfy
\begin{align}
 M_p^{\mathrm w}(Y)^{1/(p-2)}&=M_p(Y)^{1/(p-2)}=L,\quad p\ge4,\label{l-axis-moments}\\
 M_p(Y)^{1/(p-2)}&=\bigg(\sum\nolimits_{j=1}^d L_j^k\bigg)^{1/k},
 \quad k=\frac{4(p-2)}{4-p},\quad 3\le p<4.\label{l-fractional-exact}
\end{align}
\end{proposition}
\begin{proof}
By symmetry, $\E Y=0$, and \eqref{l-axis-law} yields
$\E[YY^T]=\sum_{j=1}^d e_je_j^T=I_d$. For $L_j=L$, $e_j^TY\in L\mathbb Z$,
so Lemma~\ref{l-lattice} implies \eqref{l-axis-lower}.
With $a_j=L_j^{p-2}$ and $h_j=H_{jj}$, the two objectives are
$\sum_{j=1}^d a_jh_j^2$ and $\sum_{j=1}^d a_jh_j^{p/2}$. Here $h\ge0$, $\|h\|_2\le1$,
with every nonnegative unit $h$ realized by $\operatorname{diag}(h)$.
Thus $M_p^{\mathrm w}=\max_{1\le j\le d} a_j$. For $p\ge4$, $h_j^{p/2}\le h_j^2$ implies
$M_p=\max_{1\le j\le d} a_j$ by a coordinate maximizer. For $p<4$,
$\ell_{4/p}$--$\ell_{4/(4-p)}$ duality yields $M_p=\|a\|_{4/(4-p)}$.
\end{proof}

\begin{proof}[Proof of Corollary~\ref{l-summary}]
We use Theorem~\ref{thm:refined-level}(iii) with
$\widetilde M_p^{\mathrm w}=M^{p-2}$ for $p\ge4$ or
$\widetilde M_p=M^{p-2}$ for $3\le p<4$. For $p\ge4$, $R=M$.
For $p<4$, $k\ge4$ and $M\ge2^{1/4}M_0$ imply $R^k\ge M^k-M_0^k\ge M^k/2$.
Since $(3/8)2^{-1/k}>1/4$,
\begin{equation}\label{l-fractional-lower}
 \DE(S_n,Z)\ge\tfrac14\min\{1,M/\sqrt n\}.
\end{equation}
\end{proof}

For $d=1$, part~(i) follows from \eqref{l-axis-lower}--\eqref{l-axis-moments} with $L_1=M$.
\subsection{The dimension factor in the bound based on \texorpdfstring{$M_p^{\mathrm w}$ for $3\le p<4$}{weighted M\_p for 3 <= p < 4}}

The next distribution keeps the first coordinate on $L\mathbb Z$ while increasing
the other coordinates at its rare support points. For $p<4$ this reduces
the weight $\|Y\|^{p-4}$ and shows that the dimension factor in
\eqref{m-comparison-low} is necessary.
\begin{proposition}\label{l-low-ap}
For $3\leq p<4$, $d\geq2$, and $L\geq d^{p/[4(p-2)]}$, there is a
centered isotropic probability law with finite support such that
\begin{equation}\label{l-low-ap-moments}
 \frac1{\sqrt2}L^{p-2}d^{(p-4)/4}
 \leq M_p^{\mathrm w}\leq3L^{p-2}d^{(p-4)/4},\qquad
 L^{p-2}\leq M_p\leq3L^{p-2}.
\end{equation}
For this distribution and every $n\geq1$,
\begin{equation}\label{l-low-ap-lower}
 \DE(S_n,Z)\geq\frac19\min\left\{1,
  \frac{d^{(4-p)/[4(p-2)]}(M_p^{\mathrm w})^{1/(p-2)}}{\sqrt n}\right\}.
\end{equation}
The bound also holds with numerator $M_p^{1/(p-2)}$. For the same distribution,
$e_1^TY\in L\mathbb Z$ almost surely and
$\Delta_{\mathscr B}(S_n,Z)\ge(\Phi(L/\sqrt n)-1/2)/2$.
\end{proposition}

\begin{proof}
For independent Rademacher coordinates $\varepsilon_j$, an independent Bernoulli variable selects
\begin{equation}\label{l-low-ap-law}
 Y=\begin{cases}
 (L\varepsilon_1,Ld^{-1/4}\varepsilon_2,\ldots,
                         Ld^{-1/4}\varepsilon_d),&\text{with probability }L^{-2},\\
 (0,c\varepsilon_2,\ldots,c\varepsilon_d),&\text{with probability }1-L^{-2},
 \end{cases}
\end{equation}
where $c^2=(1-d^{-1/2})/(1-L^{-2})\le1$. Sign symmetry and the choice
of $c$ ensure $\E Y=0$, $\Cov(Y)=I_d$. For symmetric $M$,
\begin{equation}\label{l-rademacher-quadratic}
 \E[(\varepsilon^{T} M\varepsilon)^2]
   =(\tr M)^2+2\sum_{\substack{1\le i,j\le d\\i\ne j}}M_{ij}^2 .
\end{equation}
With $D=\operatorname{diag}(1,d^{-1/4},\ldots,d^{-1/4})$,
$m=d-1$ and $h=1+m/\sqrt d$, the first branch has $\|Y\|^2=L^2h$.
For $M=DHD$, $(\tr M)^2\le(2-1/d)\sum_{i=1}^dH_{ii}^2$,
so \eqref{l-rademacher-quadratic} is at most $2\|H\|_{\mathrm F}^2$.
For the last $m$ coordinates of $H$, it is at most $m\|H\|_{\mathrm F}^2$
by the Cauchy--Schwarz inequality (the off-diagonal sum vanishes for $m=1$). Thus
\[
 L^{p-2}h^{(p-4)/2}\le M_p^{\mathrm w}
 \le 2L^{p-2}h^{(p-4)/2}+m^{(p-2)/2},
\]
where $H=e_1e_1^T$ yields the lower bound and $M_p\ge L^{p-2}$.
Now $\sqrt d\le h\le2\sqrt d$, $L^{p-2}\ge d^{p/4}$ and
$M_p\le d^{(4-p)/4}M_p^{\mathrm w}$ prove \eqref{l-low-ap-moments}.
Both claimed numerators are at most $3^{1/(p-2)}L\le3L$.
Since $Y_1\in L\mathbb Z$, Lemma~\ref{l-lattice} yields both distance bounds.
\end{proof}

At $L=d^{p/[4(p-2)]}$, $d^{(p-2)/2}/\sqrt2\le M_p^{\mathrm w}\le3d^{(p-2)/2}$. Hence $L/(M_p^{\mathrm w})^{1/(p-2)}\to\infty$ with $d$, even when $n=\lceil d^3\rceil$ and $d/\sqrt n\to0$. By \eqref{m-floors},
\[
 d^{(4-p)/[4(p-2)]}(M_p^{\mathrm w})^{1/(p-2)}
 \leq (M_p^{\mathrm w})^{p/[2(p-2)^2]}.
\]
For this choice of $L$, the lower-bound coefficient is of order
$(M_p^{\mathrm w})^{p/[2(p-2)^2]}$ as $d$ grows. Thus a bound $C_p (M_p^{\mathrm w})^\gamma/\sqrt n$
uniform in dimension requires $\gamma\ge p/[2(p-2)^2]$, and the preceding
inequality provides an upper bound at this exponent.

\subsection{Examples with bounded mixed absolute moments of the coordinates}
\label{l-coordinate-examples}

Atoms at $\pm Lu$, $u=d^{-1/2}(1,\ldots,1)^T$, have coordinate magnitude
$L/\sqrt d$ and projection magnitude $L$ along $u$.
\begin{proposition}\label{l-mixed}
For every $p\geq3$ and $d\geq2$ there is a centered isotropic random
vector $Y$ with finite support such that
\begin{equation}\label{l-coordinate-moments}
 \max_{1\le j\le d}\E[|Y_j|^p]\leq M_{p,\mathrm{mix}},
 \qquad M_{p,\mathrm{mix}}=1+2^{(p-2)/2},
\end{equation}
and, for every $n\geq1$,
\begin{equation}\label{l-mixed-lower}
 \DE(S_n,Z)
 \geq\frac13\min\left\{1,
                  \frac{d^{p/[2(p-2)]}}{\sqrt n}\right\}.
\end{equation}
The coordinate moment bound in \eqref{l-coordinate-moments} is equivalent
to the following bound on mixed absolute moments for $\alpha_j\ge0$ with
$\sum_{j=1}^d\alpha_j=p$.
\begin{equation}\label{l-mixed-moments}
 \E[\prod\nolimits_{j=1}^d |Y_j|^{\alpha_j}]\leq M_{p,\mathrm{mix}}.
\end{equation}
For $L=d^{p/[2(p-2)]}$, $L\le M_p^{1/(p-2)}\le2^{(4-p)/[4(p-2)]}L$ if $p<4$, and $(M_p^{\mathrm w})^{1/(p-2)}=L$ if $p\ge4$.
\end{proposition}

\begin{proof}
The coordinates of $V$ are a uniform permutation of $d/2$ pairs
$\pm\sqrt{(d-1)/d}$ for even $d$, or $(d-1)/2$ pairs $\pm1$ and a zero for odd $d$.
Then $\E V=0$, $u^TV=0$, $\|V\|^2=d-1$ and $|V_j|\le1$.
Exchangeability, the trace and $\Cov(V)u=0$ imply $\Cov(V)=P:=I_d-uu^T$.
For $L=d^{p/[2(p-2)]}$ and $w=1-L^{-2}\ge1/2$, we use
\[
 \Pp(Y=\pm Lu)=1/(2L^2)\ \text{for each sign},\qquad
 Y=V/\sqrt w\ \text{on the remaining branch},
\]
with $V$ independent of the choice. Thus $\E Y=0$,
$\Cov(Y)=uu^T+P=I_d$, and $u^TY\in L\mathbb Z$ implies
\eqref{l-mixed-lower} by Lemma~\ref{l-lattice}. Moreover
\[
 \E |Y_j|^p=L^{p-2}d^{-p/2}+w^{1-p/2}\E|V_j|^p\le1+2^{(p-2)/2}.
\]
H\"older's inequality with weights $\alpha_j/p$ proves \eqref{l-mixed-moments}, and
taking $\alpha_j=p$ establishes the converse.

For $b=\sqrt{(d-1)/w}\le\sqrt d$, $Q_p=L^{p-2}uu^T+b^{p-2}P$.
If $3\le p<4$, Jensen's inequality in an orthonormal eigenbasis $(v_j)_{j=1}^d$
of $H\in\mathcal Q_d$, with weights $(v_j^TY)^2/\|Y\|^2$, gives
$(Y^THY)^{p/2}\le\|Y\|^{p-2}Y^TH^{p/2}Y$.
For $s=4/(4-p)$, H\"older's inequality for Schatten norms and
$\tr H^2=1$ give
\[
 \E[(Y^THY)^{p/2}]\le\tr(Q_p H^{p/2})
 \le(\tr Q_p^s)^{1/s}(\tr H^2)^{p/4}=(\tr Q_p^s)^{1/s}.
\]
Taking the supremum yields the upper bound. Choosing $H=uu^T$ yields the
lower bound in
\[
 L\le M_p^{1/(p-2)}\le (L^k+(d-1)b^k)^{1/k}\le2^{1/k}L,\qquad
 k=4(p-2)/(4-p),
\]
since $(d-1)b^k\le d^{1+k/2}=L^{k/2}\le L^k$. For $p\ge4$, $H=uu^T$ attains the bound
$M_p^{\mathrm w}\le\lambda_{\max}(Q_p)=L^{p-2}$ in Proposition~\ref{m-basic}.
\end{proof}

For independent summands with $\E|Y_{ij}|^p\le K$ for each $i,j$,
convexity yields
\[
 \overline m_p\le\frac{d^{p/2-1}}{n}\sum\nolimits_{i=1}^n\sum\nolimits_{j=1}^d\E|Y_{ij}|^p
 \le Kd^{p/2}.
\]
This bounds both moments in Theorem~\ref{thm:main-upper}.
The lower bound \eqref{l-mixed-lower} attains the resulting dimension
exponent $p/[2(p-2)]$ under either coordinate or mixed moment bounds.

For a prescribed $K>1$, we choose $L$ so that $L^{p-2}=(K-1)d^{p/2}/2$.
The projection on $u$ still lies in $L\mathbb Z$, so
Lemma~\ref{l-lattice} yields the lower bound over balls.
The construction then applies in all sufficiently large dimensions,
depending only on $K,p$. Indeed, $w=1-L^{-2}$ tends to one
and $\E|Y_j|^p\le(K-1)/2+w^{1-p/2}\le K$. In the remaining dimensions,
Lemma~\ref{l-lattice} applied to independent Rademacher coordinates with
$L=1$ gives the lower bound with a constant depending only on $K,p$.

At $K=1$, Jensen's inequality gives $\E Y_{ij}^2\le1$ for each
$i,j$. Since these second moments average to one for each $j$, equality
forces $|Y_{ij}|=1$ almost surely. Hence $\overline M_4^{\mathrm w}=d$ by
Corollary~\ref{m:pooled-comparisons}, and Theorem~\ref{thm:main-upper}
gives an upper bound of order $\sqrt{d/n}$. For the lower bound in
even dimension $d$, we take all coordinates equal to a common Rademacher
sign with probability $1/d$.
Otherwise the sign vector is uniform among those with $d/2$ positive
entries. On the latter event the conditional expectation of the product
of two distinct coordinates is $-1/(d-1)$, by exchangeability and the
zero coordinate sum. Thus $Y$ is isotropic and its projection on
$d^{-1/2}(1,\ldots,1)^T$ belongs to $\{0,\pm\sqrt d\}$. The lower
bound follows for balls by Lemma~\ref{l-lattice}. For odd
$d\ge3$ we append an independent Rademacher coordinate to the
$(d-1)$-dimensional example. A single Rademacher variable covers $d=1$.

\subsection{Independent, nonidentically distributed examples}

\begin{proof}[Proof of Theorem~\ref{l-heterogeneous}]
In \eqref{l-axis-law}, $L_1=t$ alternates between $L$ and $2L$.
For $j>1$ we use $L_j=t$ if $p\ge4$, $L\ge\sqrt d$, and
$L_j=b(t)=\sqrt{(d-1)/(1-t^{-2})}\le\sqrt d$ if $p<4$, $L\ge d^{1/2+1/k}$,
where $k=4(p-2)/(4-p)$ in the latter case. Since $Y_{i1}\in L\mathbb Z$,
Lemma~\ref{l-lattice} gives
\begin{equation}\label{l-heterogeneous-lattice}
 \DE(S_n,Z)\ge c_{\mathrm{lat}}\min\{1,L/\sqrt n\}.
\end{equation}
The bounds in \eqref{l-axis-moments}--\eqref{l-fractional-exact} for each
summand imply the following bounds for the aggregated ellipsoidal moments.
\[
 \begin{aligned}
 (\overline M_p^{\mathrm w})^{1/(p-2)}&\le 2L,\quad p\ge4,\\
 \overline M_p^{1/(p-2)}&\le ((2L)^k+(d-1)b(L)^k)^{1/k}
 \le2^{1+1/k}L,\quad 3\le p<4.
 \end{aligned}
\]
Here $(d-1)b(L)^k\le d^{1+k/2}\le L^k$.
Since $c_{\mathrm{lat}}>1/3$ and $k\ge4$, \eqref{l-heterogeneous-lattice}
implies \eqref{l-heterogeneous-lower}. Choosing $H=e_1e_1^T$ gives a
lower bound of $L^{p-2}$ for the corresponding aggregated moment, which
can be arbitrarily large at fixed $d$.
\end{proof}

% Source: sections/ml_transition.tex
\subsection{The fourth-moment threshold}\label{t-section}

Proposition~\ref{l-low-ap} establishes the necessary dimension factor for $3\le p<4$ (Section~\ref{sec:threshold-geometry}). For $p>4$ we let the variance of the last $d-1$ coordinates depend on
the sign of the first. A ball with a nonzero center detects this
dependence and establishes the dimension factor in \eqref{m-jp-high-bound}.

\begin{lemma}[A ball and its Gaussian sections]\label{t:lemma-ball-section}
For an integer $m\ge8$, let $F_m,f_m$ be the c.d.f. and density of
$\chi_m^2$, extended by zero to negative arguments.
The ball $B_m$ with center $-\sqrt{m/2}\,e_1$ and squared radius
$3m/2+\sqrt{2m}$ has section $\{x':\|x'\|^2\le q_m(u)\}$ at $x_1=u$, where
\begin{equation}\label{t-qm}
 q_m(u)=m+\sqrt{2m}(1-u)-u^2.
\end{equation}
We write $\psi=F_m\circ q_m$, $a_m=q_m(f_m\circ q_m)$, $b_m(u)=u a_m(u)$,
$A_*=mf_m(m)$ and $L_*=\sup_{x\ge0}|2xf_m(x)+x^2 f'_m(x)|$.
Then $0\le a_m\le A_*$, $\sqrt m/4<A_*\le\sqrt{m/(4\pi)}$, $L_*\le m/4$ and
$\E[b_m(g)]\ge c_m A_*$ for $g\sim\mathcal N(0,1)$.
For $\sqrt{2/m}\in[(j-1)/8,j/8]$, $j=1,2,3,4$, the respective values of
$1000c_m$ are $220,172,121,69$, with the smaller value at a shared endpoint.
\end{lemma}
\begin{proof}
\eqref{t-qm} follows by completing the square. For $r=m/2\ge4$,
$xf_m(x)$ is maximal at $m$ and $A_*=r^re^{-r}/\Gamma(r)$.
Stirling's bounds imply $\sqrt m/4<A_*\le\sqrt{m/(4\pi)}$.
Differentiation with $t=x/2$ yields
\[
 L_*=\max_{t\in\{r+1\pm\sqrt{r+1}\}}
 \frac{|r+1-t|t^re^{-t}}{\Gamma(r)}\le\sqrt{r+1}\,A_*\le m/4 .
\]

For $\alpha=\sqrt{2/m}\le b\le1/2$, we write $s_b(u)=1-u-bu^2/2$ and
$P_b(u)=(1+bs_b(u))_+^{1/b^2}e^{-s_b(u)/b}$. Then $a_m/A_*=P_\alpha$ and,
where $P_b>0$,
\[
 -\log P_b(u)=\int_0^1\frac{s_b(u)^2v}{1+bs_b(u)v}\,dv .
\]
On $[0,4]$, $s_b(-u)\ge0$ decreases with $b$, hence $P_\alpha(-u)\le P_b(-u)$.
On $[1,4]$, $s_b(u)\le0$ decreases with $b$, hence $P_\alpha(u)\ge P_b(u)$.
For $0\le u<1$, $-1/4\le s_\alpha(u)\le1-u$ and $1+\alpha s_\alpha(u)v\ge7/8$ imply
\[
 P_\alpha(u)\ge1+\log P_\alpha(u)\ge1-\tfrac47[(1-u)^2+1/16].
\]
Hereafter $L_b$ denotes this polynomial on $[0,1)$ and $P_b$ on $(1,4]$.
For the partition $\mathcal P$ of $[0,4]$ into intervals $I=[l,h]$ of length $1/64$,
symmetry and $\int_l^h u\varphi_1(u)\,du=\varphi_1(l)-\varphi_1(h)$ yield
\[
 \frac{\E b_m(g)}{A_*}\ge
 \sum_{I=[l,h]\in\mathcal P}(\varphi_1(l)-\varphi_1(h))
 \left[\min_{u\in\{l,h\}}L_b(u)-\max_{u\in\{l,h\}}P_b(-u)\right]-\varphi_1(4).
\]
Here $L_b$ is monotone on each side of $1$ (one-sided values at $1$),
and $s_b(-u)$ is concave and nonnegative on $[0,4]$, so $P_b(-u)$ is
maximal at an interval end. For $b=j/8$, $j=1,2,3,4$, the lower
sums exceed $220/1000,172/1000,121/1000,69/1000$, respectively.
\end{proof}

\begin{proposition}\label{t-high-obstruction}
For $p>4$, $d\ge9$, $0<\theta\le1$ and $g\sim\mathcal N(0,1)$, let $\varepsilon$, $Z^{(d-1)}$, and $\xi$ be independent, with the
Rademacher, $\mathcal N(0,I_{d-1})$, and $\mathrm{Bernoulli}(\theta)$ distributions,
respectively. Then $Y=\xi(\varepsilon,\sqrt{1+\varepsilon/2}\,Z^{(d-1)})/\sqrt\theta$
is centered and isotropic, has moments of all orders, and satisfies
\begin{equation}\label{t-high-moment-size}
 \theta^{-(p-2)/2}d^{p/4}\leq M_p(Y)
 \leq K_p^p\theta^{-(p-2)/2}d^{p/4},
 \qquad
 K_p=\left(1+\tfrac32\|g\|_{L_p}^2\right)^{1/2}.
\end{equation}
For independent copies in \eqref{eq:main-normalization} and every $n\ge n_0(d-1,\theta)$ (specified below),
\begin{equation}\label{t-high-lower}
 \DE(S_n,Z)\geq\Delta_{\mathscr B}(S_n,Z)
 \geq\frac1{200}\sqrt{\frac d{\theta n}}
 \geq c_p\frac{d^{(p-4)/[4(p-2)]}M_p(Y)^{1/(p-2)}}{\sqrt n}.
\end{equation}
Here $c_p=(200K_p^{p/(p-2)})^{-1}$. In dimension-free bounds of the form $C_p^\ast M_p(Y)^\gamma/\sqrt n$, the smallest possible exponent is $2/p$, ruling out $\gamma=1/(p-2)$.
\end{proposition}

\begin{proof}[Proof of Proposition~\ref{t-high-obstruction}]
For $m=d-1$, we use
\begin{equation}\label{t-variance-mixture}
 V=(\varepsilon,\sqrt{1+\varepsilon/2}\,Z^{(m)}).
\end{equation}
Conditioning on $\varepsilon$ establishes $\E V=0$, $\Cov(V)=I_d$.
For unit $u=(a,b)$, $\|u^TV\|_p\le |a|+\sqrt{3/2}\|g\|_p\|b\|\le K_p$.
Thus for $H=\sum_{j=1}^d\lambda_j u_ju_j^T\in\mathcal Q_d$,
\[
 \|V^THV\|_{p/2}\le\sum_{j=1}^d\lambda_j\|u_j^TV\|_p^2
 \le K_p^2\tr H\le K_p^2\sqrt d .
\]
Together with \eqref{m-floors}, this proves \eqref{t-high-moment-size} at
$\theta=1$. For the independent Bernoulli variable $\xi$,
\begin{equation}\label{t-thinned-law}
 Y=\xi V/\sqrt\theta
\end{equation}
is centered isotropic with $M_p(Y)=\theta^{-(p-2)/2}M_p(V)$.

For independent copies, we write $W_i=\xi_i\varepsilon_i/\sqrt\theta$,
$B_i=(\xi_i-\theta)/\sqrt\theta$ and
\[
 U_n=n^{-1/2}\sum_{i=1}^n W_i,\qquad A_n=n^{-1/2}\sum_{i=1}^n B_i,\qquad
 T_n=(n\theta)^{-1}\sum_{i=1}^n\xi_i(1+\varepsilon_i/2).
\]
Conditionally on the signs and indicators, $S_n$ has first coordinate $U_n$
and remaining coordinates $\mathcal N(0,T_nI_m)$. For $B_m,\psi,a_m,b_m,A_*,L_*$
we use Lemma~\ref{t:lemma-ball-section}. The conditional probability of $B_m$ is
$F_m(q_m(U_n)/T_n)$ for $T_n>0$ and $1$ otherwise.
With $\eta\in(0,1)$ uniquely determined by
$L=L_*/[2(1-\eta)^2]=\eta^{-2}+A_*/\eta$, this probability differs
from $\psi(U_n)-(T_n-1)a_m(U_n)$ by at most $L(T_n-1)^2$.
Indeed, for $t=T_n-1$, $|t|\le\eta$, the second derivative of
$F_m(q_m(u)/(1+t))$ is $(2xf_m(x)+x^2f'_m(x))/(1+t)^2$, $x=q_m(u)/(1+t)$.
For $|t|>\eta$ the error is at most $1+A_*|t|\le Lt^2$.
Also $\E[(T_n-1)^2]=(5/4-\theta)/(n\theta)$ by
\begin{equation}\label{t-T-identity}
 T_n-1=\frac{A_n+U_n/2}{\sqrt{n\theta}} .
\end{equation}

Since $m/2\ge4$, $\psi,a_m,b_m$ have Lipschitz third derivatives
and bounded weak fourth derivatives. The first three moments of $W_i$
match those of $g$, and $\E W_i^4=1/\theta$. Taylor expansion to
third order in successive replacements by independent standard normals yields
\[
 |\E h(U_n)-\E h(g)|
 \le\frac{(1+3\theta)\|h^{(4)}\|_\infty}{24n\theta},\qquad h=\psi,b_m .
\]
Expanding $a_m$ at $U_n-W_i/\sqrt n$, independent of $(B_i,W_i)$, and
using $\E B_i=\E[B_iW_i]=0$ gives
\[
 |\E[A_na_m(U_n)]|
 \le\frac{\|a_m''\|_\infty\,\E[|B_i|W_i^2]}{2\sqrt n}
 =\frac{(1-\theta)\|a_m''\|_\infty}{2\sqrt{n\theta}} .
\]
Since $\Pp(Z\in B_m)=\E\psi(g)$, subtraction using \eqref{t-T-identity} yields
\begin{equation}\label{t-expansion}
 \DE(S_n,Z)\ge\Delta_{\mathscr B}(S_n,Z)\ge
 \frac{\E[g a_m(g)]}{2\sqrt{n\theta}}
  -\frac{B}{n\theta}-\frac{C_*}{(n\theta)^{3/2}},
\end{equation}
where
\[
 B=(5/4-\theta)L+\frac{1+3\theta}{24}\|\psi^{(4)}\|_\infty
                  +\frac{1-\theta}{2}\|a_m''\|_\infty,\qquad
 C_*=\frac{1+3\theta}{48}\|b_m^{(4)}\|_\infty .
\]
Lemma~\ref{t:lemma-ball-section} yields
\begin{equation}\label{dir:eq:signal}
 \sqrt{\frac{n\theta}{d}}\,\Delta_{\mathscr B}(S_n,Z)
 \ \ge\ \frac1{\sqrt{m+1}}
 \left(\frac{c_m A_*}{2}-\frac{B}{\sqrt{n\theta}}-\frac{C_*}{n\theta}\right).
\end{equation}
The gap $g_m=c_mA_*/2-\sqrt{m+1}/200$ is positive since
$A_*>\sqrt m/4$, $c_m\ge69/1000$ and $m\ge8$. Thus
$B/\sqrt{n\theta}+C_* /(n\theta)\le g_m$ for $n\ge n_0(m,\theta)$, where
\begin{equation}\label{eq:directional-n0}
 n_0(m,\theta)=\max\left\{1,\left\lceil\frac1\theta
   \left(\frac{B+\sqrt{B^2+4g_m C_*}}{2g_m}\right)^2\right\rceil\right\}.
\end{equation}
This proves \eqref{t-high-lower} by \eqref{t-high-moment-size}.
At $\theta=1$, $n\ge\max\{d^3,n_0(d-1,1)\}$, a uniform bound
$C_p^\ast M_p^\gamma/\sqrt n$ requires $\sqrt d/200\le C_p^\ast M_p^\gamma$.
Since $M_p\asymp_p d^{p/4}$, $\gamma\ge2/p$.
The fourth-moment bound and \eqref{m-jp-high-bound} attain $\gamma=2/p$.
\end{proof}

For the unthinned vector $V$ in \eqref{t-variance-mixture} ($\theta=1$),
the mixed third moments satisfy, for $2\le j\le d$,
\[
 \E[V_1V_j^2]=\frac12,
 \qquad
 \left\|\E[V_1VV^{T}]\right\|_{\mathrm F}=\frac{\sqrt{d-1}}2.
\]
The lower bound over balls is of order $\sqrt{d/n}$,
while all coordinate $p$th moments are bounded for fixed $p$.
The estimate in terms of $M_p^{\mathrm w}$ has the same dimension dependence, since
\eqref{m-floors} and \eqref{m-comparison-high} imply $d^{(p-2)/2}\le M_p^{\mathrm w}(V)\le K_p^p d^{(p-2)/2}$ by \eqref{t-high-moment-size}.

% Source: sections/ml_degenerate.tex

\section{Proofs for singular covariance and special cases}\label{d-section}

Restricting to the range of the covariance matrix preserves the distance over ellipsoids. The remaining proofs treat coordinatewise exponential moments, directional fourth moments, and independent coordinates in Section~\ref{sec:special-cases}, including examples attaining the rates.

\subsection{Singular covariance}

\begin{proof}[Proof of Proposition~\ref{d-support-reduction}]
For $L=\operatorname{range}\Sigma$ and the projection $P$ onto $L^\perp$,
\[
 n^{-1}\sum\nolimits_{i=1}^n\E\|P(X_i-\mu_i)\|^2=\tr(P\Sigma)=\E\|PZ_\Sigma\|^2=0 .
\]
Thus $X_i-\mu_i,Z_\Sigma\in L$ almost surely. For the bijection
$T=U\Lambda^{1/2}:\R^{r_\Sigma}\to L$, $\widetilde S_n=TS_n$, $TZ\stackrel d=Z_\Sigma$, and
$\Lambda^{-1/2}U^T\Sigma U\Lambda^{-1/2}=I_{r_\Sigma}$.
For a full-dimensional ellipsoid $E\subset\R^d$, completing the square
with $T^THT\succ0$ shows that $T^{-1}E$ is an ellipsoid in $\R^{r_\Sigma}$
or is empty. Continuity from above extends the comparison to all $E$.
Conversely, for every ellipsoid $F\subset\R^{r_\Sigma}$, the image $TF$
is an ellipsoid in $\R^d$ by singular value decomposition, and
$T^{-1}(TF)=F$. This proves
\eqref{d-distance-equality}, so Theorem~\ref{thm:main-upper} applies in dimension $r_\Sigma$.
\end{proof}

In \eqref{d-standardized}, $Y_i=U^T(\Sigma^\dagger)^{1/2}(X_i-\mu_i)$,
where $\Sigma^\dagger$ is the Moore--Penrose inverse. The ellipsoidal moments
are invariant under orthogonal changes of basis on $L$. Coordinate assumptions
refer to the chosen basis. Dilation by $\sqrt n$ establishes
\eqref{d-distance-equality} for unnormalized sums.
\begin{proof}[Proof of Corollary~\ref{d-prescribed-level}]
The common covariance in \eqref{d-standardized} is $I_{r_\Sigma}$, so
Theorem~\ref{thm:refined-level}\textup{(i), (ii)}, \eqref{d-distance-equality} and
$\mathscr B\subset\mathscr E$ imply the upper bounds.
For $Y$ from part~(iii) of that theorem at the prescribed bound in dimension $r_\Sigma$,
$TY$ has finite support and covariance $TT^T=\Sigma$.
Equation~\eqref{d-distance-equality} transfers the ellipsoid bound.
For $w=U\Lambda^{-1/2}e_1$, $w^TT=e_1^T$. The discrepancy at zero along
$w/\|w\|$ thus equals that in the first coordinate. Remark~\ref{rem:refined-balls}
and \eqref{l-projection-balls} establish the ball bound.
\end{proof}

\subsection{Proof of the bounds under coordinatewise exponential moments}\label{psi:proof}

\begin{proof}[Proof of Theorem~\ref{psi:thm}]
For $\eta=\eta_\alpha(K)$, $\beta=\alpha/2$ and $f(x)=e^{(x/K^2)^\beta}-1$,
the greatest convex minorant is $g=f$ for $\beta\ge1$. For $\beta<1$,
$f(x)/x$ is minimized at $x_*=K^2 w^{1/\beta}$, $\beta w=1-e^{-w}$, $w>0$.
Since $\beta w+\beta-1=\beta-e^{-w}>0$, $f''\ge0$ on $[x_*,\infty)$.
Thus $g(x)=xf(x_*)/x_*$ up to $x_*$ and $g=f$ thereafter.
Jensen's inequality implies $\E f(T^2)\ge g(1)$ for $\E T^2=1$, with equality for symmetric
$T\in\{0,\pm b\}$, $\Pp(|T|=b)=b^{-2}$, where $b^2=1$ for $\beta\ge1$
and $b^2=\max(1,x_*)$ otherwise. Hence $g(1)=1-\eta$ and feasibility is
$\eta\ge0$. Then $K\ge1$ by Jensen's inequality for $\beta\ge1$ and $e^{t^\alpha}-1\ge t^2$
for $1\le\alpha\le2$.

\emph{Upper bounds.}
Suppose $\E Y=0$, $\Cov(Y)=\Gamma$, $\tr\Gamma=d$, and
$d^{-1}\sum_{j=1}^d\E f(Y_j^2)\le1$. A uniform coordinate has second moment one,
so $\eta\ge0$. For a supporting line $\ell$ of $g$ at one,
$h=f-\ell\ge0$ and $d^{-1}\sum_{j=1}^d\E h(Y_j^2)\le\eta$.
With $H\in\mathcal Q_d$, $R=\|Y\|$, $Q=Y^THY$ and $V=Y^TH^2Y$,
we have $Q^2\le R^2V$ and $V\le R^2$. Convexity of $x(x-z)_+$ at $R^2/d$ implies
\[
 \E Q^2\le dz\,\tr(H^2\Gamma)+\E[R^2(R^2-dz)_+]
 \le dz\,\tr(H^2\Gamma)+d^2\eta\sup_{x>z}x^2/h(x)
\]
for $z>0$ with $h>0$ on $(z,\infty)$.
For $a=2/\alpha$, $v\ge5$, the secant bound from $\ell(1)\ge0$ and
$\ell(K^2 2^a)\le e^2-1$ implies
\[
 \ell(K^2v^a)\le(e^2-1)\frac{v^a-1}{2^a-1}
 \le(e^2-1)\frac{v^2-1}{3}\le(e^v-1)/2 .
\]
Here $t^{a/2}$ is concave and $(e^v-1)/(v^2-1)$ increases for $v\ge5$. With $\lambda=\log(e+dK^2\eta)$,
$v_0=5\lambda$ and $z=K^2v_0^a$, monotonicity of $v^{2a}/(e^v-1)$ on
$[5,\infty)$ yields $\sup_{x>z}x^2/h(x)\le2z^2/(e^{v_0}-1)$.
Now $2d\eta z\le50e^\lambda\lambda^2\le e^{5\lambda}-1$, whence
\[
 \E Q^2\le 5^{2/\alpha}r_{\alpha,d}(K)^2\{1+\tr(H^2\Gamma)\}.
\]
Applying this estimate to $Y_i/\sqrt{v_i}$ at $L_i/\sqrt{v_i}$ for $v_i>0$
and averaging over all $i$ (zero summands contribute zero) yields
\begin{equation}\label{psi:fourth-moment}
 \overline M_4^{\mathrm w}\le5^{2/\alpha}\bigl(\|M_{\alpha,n}\|_{\op}+\tr(M_{\alpha,n})/d\bigr)
 \le 2\cdot5^{2/\alpha}\|M_{\alpha,n}\|_{\op}.
\end{equation}
Theorem~\ref{thm:main-upper} implies \eqref{psi:exponential-upper}.
In (ii) the uniform mixture of the summand distributions has covariance $I_d$, so the
same estimate implies $\overline M_4^{\mathrm w}\le2\cdot5^{2/\alpha}r_{\alpha,d}(K)^2$.

By \eqref{psi:cap}, $\sup_{x\ge0}x^{p/\alpha}e^{-x}=(p/(\alpha e))^{p/\alpha}$
and $\|y\|^p\le d^{p/2-1}\sum_{j=1}^d |y_j|^p$,
\begin{equation}\label{psi:eq:cap-moment-proof}
 \overline m_p=n^{-1}\sum\nolimits_{i=1}^n\E\|Y_i\|^p
 \le 2d^{p/2}\left(\frac p{\alpha e}\right)^{p/\alpha}
          n^{-1}\sum\nolimits_{i=1}^n L_i^p=B_{p,\alpha}.
\end{equation}
Since $\overline m_p$ bounds the moment in \eqref{eq:main-upper},
Theorem~\ref{thm:main-upper} implies \eqref{psi:cap-only}. In the example
following Theorem~\ref{psi:thm}, $B_{3,2}=O(1)$. For $p\ge4$, the $L_1$ term implies
\[
 B_{p,2}^{1/(p-2)}\ge(2/e)n^{(3p/10-1)/(p-2)}\ge(2/e)n^{1/10}.
\]
At $p=4$, \eqref{psi:eq:cap-moment-proof} yields $B_{4,2}^{1/2}=O(n^{1/10})$.

\emph{Lower bound in (ii).}
With $m=2^{\lfloor\log_2d\rfloor}$, $D=mK^2\eta$ and
$u=m^{-1/2}(1,\ldots,1)^T$, the first $m$ coordinates form a block $B$,
independent of the remaining $d-m$ independent copies of $T$.

For $D\ge2$, $L=K\sqrt m[\log(1+D)]^{1/\alpha}\ge\sqrt m$.
The distribution of $B$ assigns mass $(2L^2)^{-1}$ to each of $\pm Lu$,
and otherwise $B=cT\varepsilon$ for $m>1$, $B=0$ for $m=1$. Here
$c^2=(1-1/m)/(1-L^{-2})\le1$ and $\varepsilon$, independent of $T$,
is uniform on sign vectors satisfying $u^T\varepsilon=0$. Since
$\E\varepsilon\varepsilon^T=m(I_m-uu^T)/(m-1)$ for $m>1$,
\[
 \E B=0,\quad \Cov(B)=I_m,\quad \E f(B_j^2)\le D/L^2+1-\eta\le1,
 \quad u^TB\in L\mathbb Z .
\]
As $d<2m$ and $\log(e+2D)\le2\log(1+D)$, $L\ge r_{\alpha,d}(K)/(2\sqrt2)$.

For $D<2$, $K\ge3$ would imply $\eta\ge2-e^{1/3}$ using the Rademacher distribution.
Hence $K<3$, $\lambda<2$. With $W$ an independent uniform row of the
Walsh--Hadamard matrix of order $m$, $B=TW$ has $\Cov(B)=I_m$, $B_j\stackrel d=T$
and $u^TB\in b\sqrt m\,\mathbb Z$ by row orthogonality to the all-ones row.
Here $b\sqrt m\ge r_{\alpha,d}(K)/(6\sqrt2)$. Lemma~\ref{l-lattice} yields
\eqref{psi:rate} in both cases.

\emph{(iii), (iv).} Substitution of $(\Sigma_i,v_i,L_i)=(I_d,1,K)$
in (i) yields (iii), with lower example $\mu+\Sigma^{1/2}Y$ from (ii).
At rank zero the discrepancy vanishes. At positive rank,
\eqref{d-standardized}--\eqref{d-distance-equality} transfer (i)--(iii)
and the example $U\Lambda^{1/2}Y$ in dimension $r_\Sigma$.
\end{proof}

\subsection{Proofs for directional fourth moments}\label{s-directional-proof}

\begin{proof}[Proof of Proposition~\ref{s-directional-fourth}]
For $H\in\mathcal Q_d$, let $Z_H\sim\mathcal N(0,H)$ be independent of $Y_i$.
Conditioning in either order yields
\[
 3\E[(Y_i^THY_i)^2]=\E[(Z_H^TY_i)^4]
 \le L_{4,\mathrm{dir}}\E[(Z_H^T\Sigma_i Z_H)^2]
 =L_{4,\mathrm{dir}}\bigl\{(\tr H\Sigma_i)^2+2\tr(H\Sigma_iH\Sigma_i)\bigr\}.
\]
Averaging over $i$ and taking the supremum over $H$ proves \eqref{s-directional-pooled-exact}.

For $x\in\R^n$, write $A_x=n^{-1/2}\sum_{i=1}^n x_i\Sigma_i$.
Since $\|A_x\|_{\mathrm F}^2=x^TBx$, the Cauchy--Schwarz inequality implies
\[
 \left[\frac1n\sum\nolimits_{i=1}^n(\tr H\Sigma_i)^2\right]^{1/2}
 =\sup_{\substack{x\in\R^n\\\|x\|=1}}\tr(HA_x)
 \le\sqrt{\|B\|_{\op}}.
\]
The entries of $B$ are nonnegative, so a unit eigenvector $x$ for its
largest eigenvalue can be chosen entrywise nonnegative. Then
$H=A_x/\sqrt{\|B\|_{\op}}$ belongs to $\mathcal Q_d$ and attains equality.
This proves the lower bound in \eqref{s-directional-gram}.
The nonnegative eigenvalues of $\Sigma_i^{1/2}H\Sigma_i^{1/2}$ imply
$\tr(H\Sigma_iH\Sigma_i)\le(\tr H\Sigma_i)^2$, hence $V_4\le3\|B\|_{\op}$.
The other upper bound follows from
\[
 \tr(H^2\Sigma_i^2)-\tr(H\Sigma_iH\Sigma_i)
 =\tfrac12\|H\Sigma_i-\Sigma_iH\|_{\mathrm F}^2\ge0,\qquad \tr(H^2)=1.
\]

The row sums of $B$ are $\tr\Sigma_i$, and
$n^{-1}\sum_{i=1}^n\Sigma_i^2\preceq L_\Sigma I_d$. These yield the upper
bounds in \eqref{s-directional-pooled}. For the lower bound, $H=I_d/\sqrt d$
and Jensen's inequality give
\[
 V_4\ge\frac1{nd}\sum_{i=1}^n
 \bigl\{(\tr\Sigma_i)^2+2\|\Sigma_i\|_{\mathrm F}^2\bigr\}\ge d+2.
\]
For common covariance $L_\Sigma=1$, so equality holds.
In the coordinate-axis example the average defining $V_4$ is
$3d\sum_{j=1}^d H_{jj}^2$, with maximum $3d$ attained at $H=e_1e_1^T$.
\end{proof}

\begin{proof}[Proof of Theorem~\ref{s-directional-rate-prop}]
Theorem~\ref{thm:main-upper} at $p=4$ and
\eqref{s-directional-pooled-exact}--\eqref{s-directional-pooled} imply the bounds.
\end{proof}

\begin{proof}[Proof of Theorem~\ref{s-directional-sharp}]
For $m=d-1$ and $0\le\lambda\le1$, the centered isotropic vector
$V_\lambda=(\varepsilon,\sqrt{1+\lambda\varepsilon/2}\,Z^{(m)})$ uses independent
Rademacher $\varepsilon$ and $Z^{(m)}\sim\mathcal N(0,I_m)$, with only $\varepsilon$
when $d=1$. For unit $u=(a,b)$, conditional expectation yields
\[
\begin{aligned}
 \E[(u^TV_\lambda)^4]&=a^4+6a^2\|b\|^2+3(1+\lambda^2/4)\|b\|^4
 \le\tfrac{15}4-\tfrac32a^2-\tfrac54a^4,\\
 \E e^{tu^TV_\lambda}&\le e^{3t^2\|b\|^2/4}\cosh(ta)\le e^{3t^2/4}.
\end{aligned}
\]
For independent $g\sim\mathcal N(0,1)$, $\E e^{(u^TV_\lambda)^2/4}
=\E e^{gu^TV_\lambda/\sqrt2}\le\E e^{3g^2/8}=2$.

\emph{(i)} Since $d\ge2$, a unit direction with $a=0$ attains the
fourth-moment bound at $\lambda=1$.
For independent $\xi\sim\mathrm{Bernoulli}(\theta)$, $\theta=15/(4L_{4,\mathrm{dir}})$,
$Y=\xi V_1/\sqrt\theta$ is isotropic, with maximal directional fourth
moment $15/(4\theta)=L_{4,\mathrm{dir}}$ and $\|u^TY\|_{\psi_2}\le2/\sqrt\theta$.
If $2\le d\le8$, then $e_1^TY\in L\mathbb Z$ almost surely for
$L=1/\sqrt\theta$. For $n\ge\lceil1/\theta\rceil$, we have
$L/\sqrt n\le1$. Lemma~\ref{l-lattice} therefore yields
\[
 \Delta_{\mathscr B}(S_n,Z)\ge \frac{c_{\mathrm{lat}}L}{2\sqrt n}
 \ge \frac{1}{6\sqrt{n\theta}}
 \ge \frac{1}{200}\sqrt{\frac d{n\theta}}.
\]
For $d\ge9$, Proposition~\ref{t-high-obstruction} yields the last
bound for $n\ge n_0(m,\theta)$. Substitution of $\theta=15/(4L_{4,\mathrm{dir}})$
in both cases gives
\begin{equation}\label{dir:eq:thinning}
 \Delta_{\mathscr B}(S_n,Z)\ge\frac{1}{100\sqrt{15}}\sqrt{\frac{L_{4,\mathrm{dir}} d}{n}} .
\end{equation}

\emph{(ii)} For copies of $V_\lambda$, we write $U=e_1^TS_n$ and
$D=\Delta_{\mathscr B}(S_n,Z)$. If $d\le8$, the Rademacher first coordinate
alone implies $D\ge\varphi_1(1)/(2\sqrt n)$ by the c.d.f.\ gap on
$[0,1/\sqrt n)$ and \eqref{l-projection-balls}.

For $m\ge8$, we use $a=a_m$, $b=b_m$, $c_{\min}=69/1000$ as in
Lemma~\ref{t:lemma-ball-section}, and $h(u)=\max(-4,\min(u,4))$.
By \eqref{l-projection-balls}, $|\E f(U)-\E f(g)|\le D\operatorname{TV}(f)$
for continuous $f$ of bounded variation. Unimodality of $yf_m(y)$ and the
two branches of $q_m$ imply $\operatorname{TV}(a)\le4A_*$,
$\operatorname{TV}(ha)\le24A_*$ and $\operatorname{TV}(\psi)\le2$.
For $W=U,g$, $\Pp(|W|>t)\le2e^{-t^2/2}$ implies $\E|W-h(W)|\le e^{-8}/2$.
Since $b(u)=ua(u)$, $0\le a\le A_*$ and $\E b(g)\ge c_{\min}A_*$,
\[
 \E b(U)\ge(c_{\min}-24D-e^{-8})A_*\ge A_*/15
 \quad\text{if }D\le(c_{\min}-e^{-8}-1/15)/24.
\]
Given the signs, the last $m$ coordinates have distribution $\mathcal N(0,(1+t)I_m)$,
$t=\lambda U/(2\sqrt n)$, $|t|\le1/2$. Taylor's formula gives
\[
 \left|F_m(q_m(U)/(1+t))-\psi(U)+ta(U)\right|\le2L_*t^2 .
\]
For $x=\lambda\sqrt{m/n}$, $L_*\le m/4$ yields $2L_*\E t^2\le x^2/8$.
Comparing the probabilities of $B_m$ and using $|\E\psi(U)-\E\psi(g)|\le2D$ yields
\[
 3D\ge\frac{\lambda}{2\sqrt n}\E b(U)-x^2/8\ge x/120-x^2/8
\]
in the indicated range, since $A_*>\sqrt m/4$. With
$x=\min(1/30,\sqrt{m/n})$, $D\ge x/720$ and $30x\ge\min(1,\sqrt{d/n})$.
The three cases establish the claimed coefficient in
\begin{equation}\label{dir:eq:uniform-lower}
 \frac1{24000}\le
 \min\left\{\frac{\varphi_1(1)}{2\sqrt8},\,
 \frac{c_{\min}-e^{-8}-1/15}{24},\,
 \frac1{21600}\right\}.
\end{equation}
\end{proof}

\subsection{Proofs for independent coordinates}\label{prod:proof}

\begin{proof}[Proof of Theorem~\ref{prod:upper}]
The independent $V_{ij}=\sqrt d\,Y_{ij}e_j$ have average covariance $I_d$
and sum $\sqrt{nd}\,S_n$. Maximizing over $\sum_{j=1}^d H_{jj}^2\le1$ as in
\eqref{l-axis-moments}--\eqref{l-fractional-exact} yields
\begin{equation}\label{prod:axis-moments}
\begin{aligned}
 \overline M_p(V)&=d^{p/2-1}\|b_p\|_{4/(4-p)}, &&\quad 3\le p<4,\\
 \overline M_p^{\mathrm w}(V)&=d^{p/2-1}\|b_p\|_\infty, &&\quad p\ge4.
\end{aligned}
\end{equation}
Theorem~\ref{thm:main-upper} implies \eqref{prod:eq:upper} since
$d^{(p/2-1)/(p-2)}/\sqrt{nd}=1/\sqrt n$. For $p>4$, interpolation yields
$b_{4,j}\le b_{p,j}^{2/(p-2)}$ since the uniform mixture over $i$ has second moment one.
\end{proof}

\begin{proof}[Proof of Theorem~\ref{prod:lower}]
\emph{(i)} For $L$ as stated, $e_1^TY$ has masses $(2L^2)^{-1}$ at $\pm L$
and remaining mass at zero. Independent Rademacher coordinates complete the
product distribution. Then $\Cov(Y)=I_d$, $b_p=(L^{p-2},1,\ldots,1)$ and
$\|b_p\|_r=\tilde{b}$. Both bounds follow from $e_1^TY\in L\mathbb Z$ and Lemma~\ref{l-lattice}.

\emph{(ii)} We compare two product distributions with i.i.d.\ entries. One has
Rademacher entries, the other symmetric entries of magnitudes $T,\sigma$ with
respective probabilities $q,1-q$, where
\[
 T^2=256n\sqrt d,\qquad
 \lambda=\min\!\left\{\frac1{2048},16^{-p}(K-1)d^{(4-p)/4}n^{-(p-2)/2}\right\},
 \qquad q=\frac{\lambda}{nd},\quad \sigma^2=\frac{1-qT^2}{1-q}.
\]
Both distributions have variance one and $p$th absolute moment at most $K$, since
$0<\sigma^2\le1$ and $qT^p\le K-1$. For the squared norm $W$ of the normalized
Rademacher sum, $\E W=d$, $\Var W=2d(1-1/n)$. Conditional on all magnitudes
being $\sigma$, the second squared norm has distribution $\mathcal{L}(\sigma^2W)$,
and the exceptional probability is at most $ndq=\lambda$.

We write $V=(W-d)/\sqrt d$, $D=(1-\sigma^2)W/\sqrt d$, $\eta=\E D=(1-\sigma^2)\sqrt d$.
Then $255\lambda\le\eta\le1/4$, $\E D^2\le3\eta^2$. On
$A=\{|V|\le8,D\le8\}$, $[V-D,V]\subset[-16,16]$. The Cauchy--Schwarz
inequality and Chebyshev's inequality imply
$\E[D;A^c]\le\sqrt6\,\eta/8+3\eta^2/8<\eta/2$. Thus
\[
 \int_{-16}^{16}\Pp(V-D\le t<V)\,dt\ge\E[D;A]\ge\eta/2 .
\]
For some $s=d+t\sqrt d$, $\Pp(\sigma^2W\le s)-\Pp(W\le s)\ge\eta/64$,
so $s\ge0$. The two probability laws differ on the centered ball of radius $\sqrt s$
by at least $\eta/64-\lambda>2\lambda$. The triangle inequality and
$16^{-p}\le1/2048$ establish \eqref{prod:eq:cap-lower}.
\end{proof}

\appendix
\setlength{\emergencystretch}{3em}

\section{Proofs for Section~\ref*{gm:section}}
\label{exp:sec:gaussian}

In Appendix~\ref{exp:sec:density-proofs} we establish the density bounds used
to compare Gaussian probabilities of ellipsoids in
Appendix~\ref{exp:sec:bracket-proofs} and to bound weighted expectations
near ellipsoid boundaries in Appendix~\ref{exp:sec:band-proofs}.

\subsection{Proofs for Subsection~\ref*{gm:sec:density}}\label{exp:sec:density-proofs}

For $Q$ in \eqref{gm:eq:QR}, we use $R=\sum_{j=1}^d\lambda_j^2(Z_j-a_j)^2$,
$V=(\sqrt{\lambda_j}(Z_j-a_j))_{\lambda_j>0}$, $m=\dim V$, and
$\rho_V$ for the density of $V$. Since $Q=\|V\|^2$, polar integration yields
$\E[W\Ind_{\{Q\in dr\}}]=g_W(r)\,dr$ for $W=w(V)$ equal to $1$, $R$,
or $(Z_j-a_j)^2$ with $\lambda_j>0$, where
\[
 g_W(r)=\frac{r^{m/2-1}}{2}
 \int_{\mathbb S^{m-1}} w(\sqrt r\,u)\rho_V(\sqrt r\,u)\,d\sigma(u).
\]
Here $r>0$ and $\sigma$ is surface measure (counting measure for $m=1$).
The functions $g_W$ are continuous on $(0,\infty)$, and $f=g_1>0$ there.
Thus continuous versions are $g=g_R$ and $\E[W\mid Q=r]=g_W(r)/f(r)$.
For $\lambda_j=0$, $Z_j$ is independent of $Q$.

\begin{lemma}[Negative moments of Poisson variables]\label{exp:lem:poisson-comparison}
Suppose $N_1,\ldots,N_d$ are independent with $N_j\sim\operatorname{Pois}(a_j^2/2)$.
For $J\subseteq\{1,\ldots,d\}$ and $\lambda_j\ge0$, we write
\[
 s=\sum_{j\in J}\lambda_j^2>0,\qquad
 M_J=\sum_{j\in J}\lambda_j^2a_j^2,\qquad
 s_{2,J}'=s+2\sum_{j\in J}\lambda_j^2N_j .
\]
With $x=M_J/(2s)$ and $N_x\sim\operatorname{Pois}(x)$, we have
$\E[h(s_{2,J}')]\le\E[h(s(1+2N_x))]$ for $h(y)=y^{-1/2}$
and for $h(y)=[(b+y)y]^{-1/4}$ with $b\ge0$.
For every $x\ge0$ and $F(x)=\E[(1+2N_x)^{-1/2}]$,
\begin{align}
 \sqrt{1+x}\,F(x)&\le\sqrt{35/32},\label{exp:eq:ped-poisson101}\\
 \sqrt{1+x}\,\E[((1+2N_x)(8+2N_x))^{-1/4}]
       &\le 1/\sqrt2.\label{exp:eq:poisson-pair713}
\end{align}
\end{lemma}
\begin{proof}
By concavity, $1-e^{-2t\lambda_j^2}\ge(\lambda_j^2/s)(1-e^{-2ts})$ for
$t\ge0$, $j\in J$. Hence
\[
 \E e^{-ts_{2,J}'}=\exp\!\left[-ts-\tfrac12\sum\nolimits_{j\in J}a_j^2
 (1-e^{-2t\lambda_j^2})\right]\le \E e^{-ts(1+2N_x)}.
\]
Both functions $h$ are positive mixtures of exponentials by the gamma integral.

By the Cauchy--Schwarz inequality, it suffices that $(1+x)\E a_{N_x}\le c$ for
$(a_k,c)=((2k+1)^{-1},35/32)$ and $([(2k+1)(2k+8)]^{-1/2},1/2)$.
With $a_{-1}=0$,
\[
 e^x\{c-(1+x)\E a_{N_x}\}=\sum\nolimits_{k\ge0} b_k x^k,\qquad
 b_k=(c-a_k-ka_{k-1})/k!.
\]
In the first case, $a_k+ka_{k-1}\le1/5+2/3<c$ for $k\ge2$.
The cubic $6720\sum_{k=0}^3 b_kx^k=393x^3+763x^2-1610x+630$
is positive by $x^3\ge4x/3-16/27$ and the quadratic discriminant.
In the second, $a_k\le1/[2(k+2)]$ for $k\ge4$, so $b_k\ge0$ for $k\ge5$.
Substitution verifies $b_1<0$, $b_2,b_3,b_4>0$, $b_0+4b_1>0$ and
$b_1+4b_2+16b_3>0$. Thus $\sum_{k=0}^3b_k x^k>0$ on both $[0,4]$
and $[4,\infty)$.
\end{proof}

The proof of Theorem~\ref{gm:prop:density} combines Fourier inversion
and polar integration for $a_1=\cdots=a_d=0$. Conditioning and Plancherel's
identity establish the interval bounds. A Poisson mixture extends both estimates
to arbitrary $a_j$ and identifies the dependence on $M$.

\begin{proof}[Proof of Theorem~\ref{gm:prop:density}]
\emph{Centered squares.}
By homogeneity we use $s_2=1$, $p_j=\lambda_j^2$, $p=p_1$ and
$f_0=f_{Q_0}$ for $Q_0=\sum_{j=1}^d\lambda_j Z_j^2$. For $u>0$, the function
$\log(1+ux)/x=\int_0^u(1+vx)^{-1}\,dv$ is convex. Jensen's inequality
with weights $p_j$ gives
\[
 \sum\nolimits_{j=1}^d\log(1+up_j)\ge\nu\log(1+u/\nu),\qquad
 |\phi_{Q_0}(t)|=\prod\nolimits_{j=1}^d(1+4p_jt^2)^{-1/4}
 \le(1+4t^2/\nu)^{-\nu/4}.
\]
For $\nu>2$, Fourier inversion implies $\|f_0\|_\infty\le G(\nu)=\sqrt\nu\,I_\nu/(2\pi)$,
$I_v=\int_0^\infty(1+y^2)^{-v/4}\,dy$. The majorant strictly decreases
in $\nu$ for $t\ne0$. Equality in $\nu\ge1/p_1$ requires equal positive
weights, in which case inversion for $k\ge3$ is strict since the phase
$k\arctan(2\lambda_1 t)/2-rt$ is nonconstant at every $r$.

For $U$ uniform on $\mathbb S^{j-1}$ and independent of $\chi_j^2$,
$\sum_{i=1}^j\lambda_i Z_i^2\stackrel d=V\chi_j^2$, $V=\sum_{i=1}^j\lambda_i U_i^2$.
Polar integration of $\exp(-\sum_{i=1}^j\lambda_i y_i^2/2)$ shows that
$\E V^{-j/2}=(\lambda_1\cdots\lambda_j)^{-1/2}$. For $2\le j\le k$,
convolution and H\"older's inequality imply
\[
 \|f_0\|_\infty\le b_j\E V^{-1}
 \le b_j(\E V^{-j/2})^{2/j}
 = b_j(\lambda_1\cdots\lambda_j)^{-1/j}.
\]
Equality holds for $j=k$ and equal weights. For $j=2$ and $y>0$,
the mixture density $\E[e^{-y/(2V)}/(2V)]\le Be^{-y/(2\lambda_1)}$
tends to $B=(2\sqrt{\lambda_1\lambda_2})^{-1}$ at zero, proving equality
at rank two (with $\lambda_3=0$). For $k\ge3$,
$X=\lambda_3 Z_3^2$ has decreasing density. Integrating
$\Pp(y-u\le X\le y)\le\Pp(X\le u)$ against the exponential distribution with mean
$2\lambda_1$ bounds the convolution by
$B\E e^{-X/(2\lambda_1)}=B(1+\lambda_3/\lambda_1)^{-1/2}$.

\emph{The spectral estimates.}
For $k\ge2$, we use $q=p_2/(1-p)$ and $D=(1-p)^{1/4}\|f_0\|_\infty$.
Integration by parts gives $I_{v+4}=(v-2)I_v/v$ for $v>2$, whence
$K=I_3/(2\pi)=21I_{11}/(10\pi)<0.42$ by
$I_{11}\le\sqrt{I_{10}I_{12}}=\sqrt{\pi/8}$.
The two-coordinate bound implies $D\le(pq)^{-1/4}/2<0.68$ if
$pq\ge25/84$. Otherwise $q<5/7$ by $p\ge q/(1+q)$. For $p\le1/3$,
\[
 D\le
 \begin{cases}G(4)=1/2, & p\le1/4,\\
 (3/4)^{1/4}G(3)<0.68, & 1/4<p\le1/3.\end{cases}
\]

For $1/3\le p\le9/10$, the remaining weights split into two groups
of masses $b,c\in[2(1-p)/7,5(1-p)/7]$. If no single weight lies
in this interval, the first partial sum reaching $2(1-p)/7$ lies there.
Thus $bc\ge10(1-p)^2/49$.
Grouping the factors of $|\phi_{Q_0}|$ and applying the arithmetic--geometric
mean inequality yields $|\phi_{Q_0}(t)|\le(1+4(pbc)^{1/3}t^2)^{-3/4}$.
Inversion and $p^2(1-p)\ge2/27$ imply
\begin{equation}\label{gm:eq:polar-density}
 D\le K(49/10)^{1/6}[p^2(1-p)]^{-1/12}<0.68 .
\end{equation}
For $p\ge9/10$, $q<1/3$ and the remaining squares have normalized
largest weight $q$. Their Fourier majorant implies
$|\phi_{Q_0}(t)|\le(4pt^2)^{-1/4}(1+4(1-p)t^2/3)^{-3/4}$.
Fourier inversion establishes $D\le K(3/p)^{1/4}<0.68$ by
$\int_0^\infty u^{-1/2}(1+u^2)^{-3/4}\,du=I_3$ ($u\mapsto1/u$).

Suppose $p\le1/4$. For $T=\sum_{j=1}^dp_j^2\le5/24$, the recurrence and
H\"older's inequality imply
$\|f_0\|_\infty\le G(24/5)\le
\sqrt{24/5}\,(12/7)I_8^{3/5}I_{10}^{2/5}/(2\pi)<0.44$,
using $I_8=\pi/4$ and $I_{10}=2/3$.
Otherwise $T-p_4=\sum_{j=1}^d p_j(p_j-p_4)\le\tfrac14\sum_{j=1}^4(p_j-p_4)$,
so $T\le\sum_{j=1}^4p_j/4$. Consequently
$\prod_{j=1}^4(4p_j)\ge 1-\sum_{j=1}^4(1-4p_j)\ge16T-3>1/3$.
Thus $\|f_0\|_\infty\le 2 b_4 3^{1/8}=3^{1/8}/e<0.44$.

\emph{Interval probabilities.}
Conditioning on all but $Z_1$, we obtain
$\sup_{r\in\R}\Pp(r<Q_0\le r+h)\le 2\Phi(\sqrt{h/\lambda_1})-1$,
with equality for $k=1$. For $p\le1/2$, $\nu\ge2$, so Plancherel's identity implies
$\|f_0\|_2^2\le(2\pi)^{-1}\int_\R(1+2t^2)^{-1}dt=1/(2\sqrt2)$.
The interval probability is then at most $2^{-3/4}\sqrt h$.
For $p>1/2$, we use $c=\sqrt{2/\pi}$. If $\lambda_1<1$ and
$h\le3(1-\lambda_1)$, the spectral bound implies
$h\|f_0\|_\infty\le c\sqrt h$, since
$3C_{\rm dens}^2(\sqrt2-1)<c^2$. For $h\ge3(1-\lambda_1)$, including
$\lambda_1=1$, integration of $e^{-u^2/2}\le(1+u^2/3)^{-3/2}$ yields
$2\Phi(\sqrt{h/\lambda_1})-1\le c\sqrt{h/(\lambda_1+h/3)}\le c\sqrt h$.
For $k=1$, the ratio to $\sqrt h$ tends to $c$ as $h\downarrow0$.

\emph{General $a_j$.}
For independent $N_j\sim\operatorname{Pois}(a_j^2/2)$,
$(Z_j-a_j)^2\stackrel d=\chi^2_{1+2N_j}$ by the unconditional Laplace transform
$(1+2t)^{-1/2}\exp[-a_j^2t/(1+2t)]$. Hence $Q$ has the same distribution as $Q_0$ plus
an independent nonnegative variable. Convolution and scaling extend the
preceding upper bounds to general $s_2$.
For $k\ge2$, we use $s_2'=s_2+2\sum_{j=1}^d\lambda_j^2N_j$ and
$\theta=s_{2,-1}/s_2$. Since $s_2'-\lambda_1^2\ge\theta s_2'$, the
centered spectral bound conditional on the counts and
Lemma~\ref{exp:lem:poisson-comparison} imply
\[
 \|f\|_\infty\le C_{\rm dens}\theta^{-1/4}\E[(s_2')^{-1/2}]
 \le \frac{C_{\rm dens}\theta^{-1/4}}{\sqrt{s_2}}F(M/(2s_2))
 \le \frac{C_{\rm dens}\sqrt{35/16}\,\theta^{-1/4}}{\sqrt{2s_2+M}}.
\]
\end{proof}

\begin{lemma}[Weighted density bound]\label{exp:gaussian-inputs}
For $Q$ as in \eqref{gm:eq:QR} and the corresponding densities $f$
and $g_R$, we have
\[
 f(r)g_R(r)\le C_*=\frac14+\frac{19}{80\sqrt2},\quad r>0.
\]
\end{lemma}
\begin{proof}
\emph{The first coordinate.}
For $R_1=\lambda_1^2(Z_1-a_1)^2$, $T=\sum_{j=2}^d\lambda_j(Z_j-a_j)^2$
and $S=r-T$, we use the weight
\[
 w(s)=e^{-s/(2\lambda_1)-a_1^2/2}\cosh(a_1\sqrt{s/\lambda_1})
 =\tfrac12\sum_{\epsilon\in\{-1,1\}}e^{-(\sqrt{s/\lambda_1}+\epsilon a_1)^2/2}\le1 .
\]
With $m=\E[w(S)\Ind_{\{S>0\}}]$ and $d\nu=w(S)\Ind_{\{S>0\}}\,d\Pp/m$,
we condition on the remaining coordinates to obtain
\[
 f(r)g_{R_1}(r)=\frac{m^2}{2\pi}\E_\nu S^{-1/2}\,\E_\nu S^{1/2}.
\]
For rank one, $S=r$, hence $fg_R\le1/(2\pi)$. Otherwise, the log density of the remaining coordinates under $\nu$
on $T(z)<r$ is, up to a constant,
\[
 -\|z\|^2/2+T(z)/(2\lambda_1)+\log\cosh(a_1\sqrt{(r-T(z))/\lambda_1}).
\]
This is concave since $\lambda_j\le\lambda_1$ and
$u\mapsto\log\cosh(a_1\sqrt u)$ is increasing and concave
($\tanh x\ge x\operatorname{sech}^2 x$ for $x\ge0$).
Pr\'ekopa's theorem \cite{Prekopa1973} on $T(z)+u\le r$ therefore yields
$\nu(S\ge u)=e^{-\psi(u)}$ with $\psi$ convex. Its increasing concave
generalized inverse $\tau$ satisfies $S\stackrel d=\tau(E)$ under $\nu$
for $E\sim\operatorname{Exp}(1)$. Since $\tau(0)\ge0$,
$1\le\tau(x)/\tau(y)\le x/y$ for $x\ge y>0$. With an independent copy
$E'$ and $q=1/2$, symmetry gives
\[
 \E_\nu S^q\,\E_\nu S^{-q}
 =\E\cosh\!\left(q\log\frac{\tau(E)}{\tau(E')}\right)
 \le\E\cosh\!\left(q\log\frac E{E'}\right)
 =\Gamma(1+q)\Gamma(1-q)=\pi/2 .
\]
Hence $fg_{R_1}\le1/4$.

\emph{An absolute moment bound.}
For $U=\sum_{j\in J}\lambda_j(Z_j^2-a_jZ_j-1)$,
$R_J=\sum_{j\in J}\lambda_j^2(Z_j-a_j)^2$, Gaussian integration by parts
establishes the identity $\E[Uh(Q)]=2\E[R_Jh'(Q)]$ for $h\in C_b^1(\R)$.
Approximating $\Ind_{(r,\infty)}$ and using continuity at $r>0$ and $\E U=0$, we obtain
\begin{equation}\label{exp:eq:subset-density}
 g_{R_J}(r)=\tfrac12\E[U\Ind_{\{Q>r\}}]\le\tfrac14\E|U|.
\end{equation}
Moreover,
\begin{equation}\label{exp:eq:absnormal}
 \E|U|\le(19/20)\sqrt{\E U^2}.
\end{equation}
By homogeneity we may assume $\E U^2=\sum_{j\in J}\lambda_j^2(2+a_j^2)=1$. The Gaussian moment generating function yields
$\kappa_m=2^{m-1}(m-1)!\sum_{j\in J}\lambda_j^m(1+ma_j^2/4)$ for $m\ge2$.
With $x=\kappa_4$, $\lambda_*=\max_{j\in J}\lambda_j$, we have
\[
 \kappa_3^2\le x,\qquad
 \kappa_6\le120\lambda_*^2x\le18x^{3/2}.
\]
These follow by the Cauchy--Schwarz inequality with
$64(1+3u/4)^2\le48(2+u)(1+u)$ for $u\ge0$, and by $x\ge48\lambda_*^4$,
respectively.
For $V=|U|$, $B=\E(V^2-1)^2=2+x$, the sixth moment
$15+15x+10\kappa_3^2+\kappa_6$ shows that
$\E[V^2(V^2-1)^2]\le A=10+23x+18x^{3/2}$.
The Cauchy--Schwarz inequality applied to $B=\E[(V-1)(V+1)(V^2-1)]$
and the $L_2$ triangle inequality yield
\[
 B^2\le 2(1-\E V)(\sqrt A+\sqrt B)^2,\qquad
 (\sqrt A+\sqrt B)^2\le6A/5+6B\le10B^2 .
\]
The last bound follows from $\sqrt x\le x/3+3/4$ and $4x\le x^2+4$.
This proves \eqref{exp:eq:absnormal}.

\emph{Combination.}
For $s=s_{2,-1}>0$, if $\lambda_1^2\le7s$, then
\eqref{exp:eq:subset-density}--\eqref{exp:eq:absnormal} imply
$g_R\le(19/80)\sqrt{2s_2+M}$. The last term of \eqref{gm:eq:central-density}
therefore implies $fg_R\le(19/80)C_{\rm dens}\sqrt{35/16}\,8^{1/4}<C_*$.

For $\lambda_1^2>7s$, we use $J=\{2,\ldots,d\}$ and $x=M_J/(2s)$.
Conditioning on $(N_j)_{j\in J}$, convolution permits omission of the
independent extra squares from the first coordinate. The first term of \eqref{gm:eq:central-density},
$C_{\rm dens}<1/\sqrt2$, and Lemma~\ref{exp:lem:poisson-comparison} yield
\[
 f\le\frac1{\sqrt2}\E[((\lambda_1^2+s_{2,J}')s_{2,J}')^{-1/4}]
 \le\frac{\E[((8+2N_x)(1+2N_x))^{-1/4}]}{\sqrt{2s}}
 \le\frac1{\sqrt{2(2s+M_J)}} .
\]
Since $g_{R_J}\le(19/80)\sqrt{2s+M_J}$ by
\eqref{exp:eq:subset-density}--\eqref{exp:eq:absnormal},
$fg_R=fg_{R_1}+fg_{R_J}\le 1/4+19/(80\sqrt2)$.
\end{proof}

\subsection{Proofs for Subsection~\ref*{gm:sec:brackets}}
\label{exp:sec:bracket-proofs}

For $H\succ0$ we use $q=q_{H,a}$, $Q=q(Z)$, $L=\|H\|_{\rm op}$, $H(t)=H(I_d-tH)^{-1}$ for $t<L^{-1}$,
$s_2(t)=\tr[H(t)^2]$, $H_{\pm s}=H(\pm s)$ and $q_{\pm s}=q_{H_{\pm s},a}$.
The functions $F_{\pm s}, f_{\pm s},g_{\pm s}$ denote the c.d.f., density and
$q_{H_{\pm s}^2,a}$-weighted density of $q_{\pm s}(Z)$. At
$\rho=\sqrt{r/(u^TH_{\pm s}u)}$, $u\in\mathbb S^{d-1}$,
\[
 \partial_s q_{\pm s}=\pm q_{H_{\pm s}^2,a},\qquad
 \partial_s\rho=\mp q_{H_{\pm s}^2,a}(a+\rho u)\,\partial_r\rho .
\]
Differentiating the polar integral on the compact sphere gives
$\partial_sF_{\pm s}(r)=\mp g_{\pm s}(r)$ for $r>0$.
By Lemma~\ref{exp:gaussian-inputs}, $f_{\pm s}g_{\pm s}\le C_*$ with
$C_*=1/4+19/(80\sqrt2)$.

\begin{lemma}\label{gm:lem:envelopes}
For $\gamma\ge0$ and $r\in\R $,
\begin{align}
 \inf_{s>0}F_{-s}(r+\gamma^2/(2s))
 &\le F_Q(r)+\sqrt{2C_*}\gamma,\label{gm:eq:outer-envelope}\\
 \sup_{0<s<L^{-1}}F_{+s}(r-\gamma^2/(2s))
 &\ge F_Q(r)-\sqrt{2C_*}\gamma.\label{gm:eq:inner-envelope}
\end{align}
Here $C_*$ may be any uniform upper bound on $f(r)g(r)$.
\end{lemma}
\begin{proof}
$V_-$ and $V_+$ denote the two extrema for $r,\gamma>0$.
The first probability tends to $1$ as $s\downarrow0$ or $s\to\infty$,
the second to $0$ as $s\downarrow0$ or $s\uparrow L^{-1}$, locally
uniformly in $\gamma$ (a term corresponding to $L$ diverges almost
surely as $s\uparrow L^{-1}$). Thus the optimizers stay locally in compact subintervals at
positive levels, for $V_+$ wherever it is positive. The extrema there
are locally Lipschitz. At differentiability points, stationarity in $s$
and tangency in $\gamma$ yield
\[
 g_{\pm s}=\frac{\gamma^2}{2s^2}f_{\pm s},\qquad
 V_\pm'(\gamma)=\mp\frac{\gamma}{s}f_{\pm s}
              =\mp\sqrt{2f_{\pm s}g_{\pm s}},
\]
at level $r\mp\gamma^2/(2s)$. Since $q_{-s}\le q\le q_{+s}$,
letting $s=\gamma\downarrow0$ shows that $V_\pm(0+)=F_Q(r)$.
Moreover $V_+>0$ precisely for $\gamma<\sqrt{2r/L}$, and
$V_+\le F_Q(r-\gamma^2 L/2)$ ensures continuity at the threshold.
Integration proves both bounds. For $r<0$ the extrema vanish, and at $r=0$
monotonicity yields the upper estimate by $r\downarrow0$. The case
$\gamma=0$ follows as $s\downarrow0$.
\end{proof}

\begin{proof}[Proof of Theorem~\ref{gm:prop:brackets}]
For $E=\{q\le r\}$, $H\succ0$, $r>0$, completion of the square yields
\[
 q_{-s}(x)=\inf_{y\in\R^d}\{q(y)+\|x-y\|^2/s\},\qquad
 q_{+s}(x)=\sup_{y\in\R^d}\{q(y)-\|x-y\|^2/s\}
\]
for $s>0$ and $0<s<L^{-1}$, respectively. Thus
\[
 \{q_{+s}\le r-t^2/s\}\subset E\ominus tB_0,\qquad
 E+tB_0\subset\{q_{-s}\le r+t^2/s\}.
\]
Lemma~\ref{gm:lem:envelopes} at $\gamma=\sqrt2\,t$ provides the required
brackets and probability errors $\le2\sqrt{C_*}\,t$, with $E_-=\varnothing$
when the supremum is zero.

For singular $E=a+MB_0$, $E_-=\varnothing$ and
$E_m=a+(M^2+m^{-1}I_d)^{1/2}B_0\downarrow E$.
An upper bracket for $E_m$ contains $E+tB_0$ and has probability
$\le\gamma_d(E_m)+2\sqrt{C_*}\,t\le K_{\mathrm E}t$ for large $m$,
since $\gamma_d(E)=0$ and $K_{\mathrm E}>2\sqrt{C_*}$.
\end{proof}

For $E=\{0\}$ in dimension one, $2\Phi(t)-1\sim\sqrt{2/\pi}\,t$ implies
$K_{\mathrm E}\ge\sqrt{2/\pi}$. For covariance $\Sigma\succ0$, an affine
change of variables produces brackets for $E\ominus t\Sigma^{1/2}B_0$ and
$E+t\Sigma^{1/2}B_0$. Since
$tB_0\subset(t/\sqrt{\lambda_{\min}(\Sigma)})\Sigma^{1/2}B_0$,
the one-sided probability errors for Euclidean $t$-neighborhoods are at most
$K_{\mathrm E}t/\sqrt{\lambda_{\min}(\Sigma)}$.

\begin{proof}[Proof of Corollary~\ref{gm:cor:perturbation}]
On $\{\|U\|\le t\}$,
$\{S_n\in E_-\}\subset\{S_n+U\in E\}\subset\{S_n\in E_+\}$. Comparing
both brackets with their Gaussian probabilities by Theorem~\ref{gm:prop:brackets}
proves that $\DE(S_n+U,Z)\le\DE(S_n,Z)+K_{\mathrm E}t+\Pp(\|U\|>t)$ for every $t>0$.
\end{proof}

\subsection{Proofs for Subsection~\ref*{gm:sec:bands}}
\label{exp:sec:band-proofs}

\begin{proof}[Proof of Theorem~\ref{gm:prop:bands}]
We use $R(x)=q_{H^2,a}(x)$, $h=t\sqrt\kappa\,\varepsilon^2\sqrt{s_2}$,
$\gamma=t\varepsilon/\sqrt2$, $r_-=r-h$, $r_+=r+h+\gamma^2L/2$.
The band width is at most $h+\gamma\sqrt{2R}$. By
$q_{+s}-q\ge sR$, $q-q_{-s}\ge sR/(1+sL)$ and Young's inequality,
\[
 \{q_{+s}<r_--\gamma^2/(2s)\}\subset\{u<-t\},\qquad
 \{u\le t\}\subset\{q_{-s}\le r_++\gamma^2/(2s)\}.
\]
Lemma~\ref{gm:lem:envelopes} therefore bounds the Gaussian probabilities of
$-t\le u\le0$, $0\le u\le t$, and $|u|\le t$ by
\[
 F_Q(r)-F_Q(r_-)+c,\quad F_Q(r_+)-F_Q(r)+c,\quad
 F_Q(r_+)-F_Q(r_-)+2c,\qquad c=\sqrt{2C_*}\gamma .
\]
Equation~\eqref{gm:eq:interval} and $L\le\sqrt{s_2}$ imply the stated
coefficients. For arbitrary $W$ the two ellipsoid probabilities in each
difference cost at most $2D$, by approximation from within for open
ellipsoids. To compare with $\mathcal N(m,bI_d)$, $x=m+\sqrt b\,z$ replaces
$(H,a,\varepsilon)$ in \eqref{gm:eq:adaptive} by
$(bH,(a-m)/\sqrt b,\varepsilon/\sqrt b)$ and preserves $D$.
\end{proof}

\paragraph*{Integration of the band probabilities.}
For $\rho:[0,\infty)\to[0,\infty)$ decreasing to zero with
$\rho(0)\le U$ and $\int_0^\infty\rho(t)\,dt\le I$, adding mass at zero to $-d\rho$ defines a
measure $\mu$ of mass $U$. Then $\rho(v)\le\mu([v,\infty))$ and
$\int_{[0,\infty)}t\,\mu(dt)=\int_0^\infty\rho(t)\,dt\le I$. For $\alpha,\beta>0$, Jensen's inequality for
the concave function $t\mapsto\sqrt{\alpha t+\beta t^2}$ gives
$\int_{[0,\infty)}\sqrt{\alpha t+\beta t^2}\,\mu(dt)\le\sqrt{\alpha UI+\beta I^2}$.
Integrating \eqref{gm:eq:full-band} with respect to $\mu$ yields
\begin{equation}\label{gm:eq:low-profile}
 \E[\rho(|u(W)|)]
 \le2UD+\frac\varepsilon{\sqrt b}
 \left(2\sqrt{C_*}\,I+C_{\mathrm{int}}\sqrt{2\sqrt\kappa\,UI+I^2/4}\right).
\end{equation}
Taking $\varepsilon=\sqrt{2t}$ and $\kappa=1/4$ in
\eqref{gm:eq:low-profile}, we obtain, for $t>0$,
\begin{equation}\label{gm:eq:high-profile}
 \E\!\left[\rho\left(
 \frac{|q(W)-r|}{\sqrt t\sqrt{t s_2+2q_{H^2,a}(W)}}\right)\right]
 \le2UD+\sqrt{t/b}
 \left(2\sqrt{2C_*}\,I+C_{\mathrm{int}}\sqrt{2UI+I^2/2}\right).
\end{equation}

For $\mathcal N(0,I_d)$ the comparison error $2UD$ sharpens to
$U(D_++D_-)=2U\bar D$. For $\rho(t)=(1+t)^{-2}$, the choice $U=I=1$ reduces the bounds to
$2D+5\varepsilon/\sqrt b$ in \eqref{gm:eq:low-profile} at $\kappa=9$ and
$2D+5\sqrt{t/b}$ in \eqref{gm:eq:high-profile}.
For $m=0$, $b=1$, $\kappa=9$ and $\omega_a=(1+|u(W)|)^{-2}$,
\begin{equation}\label{exp:eq:adaptive-profiles}
 \E[\omega_a^j]\le \min\{1,2\bar D+w_j^{\mathrm{ad}}\varepsilon\},\quad j\in\{1,2\},\qquad
 w_1^{\mathrm{ad}}<2.91,\quad w_2^{\mathrm{ad}}<1.41 ,
\end{equation}
with coefficients evaluated in \eqref{appa:eq:profile-coefficients}.
The normalization centered at $\E_Z[q(x+\sqrt h\,Z)]=q(x)+h\tr H$ is
\begin{equation}\label{gm:eq:heat-deviation}
 L_{E,h}(x)=\frac{|q(x)+h\tr H-r|}
                    {\sqrt{h^2s_2+2h q_{H^2,a}(x)}}.
\end{equation}
The denominator equals $\sqrt{\Var_Z[q_{H,a}(x+\sqrt h\,Z)]/2}$.
For $\rho(0)\le1$ and $\int_0^\infty\rho(t)\,dt\le I$ as above,
\eqref{gm:eq:high-profile} at $t=h$ and level $r-h\tr H$ implies
\begin{equation}\label{exp:eq:heat-profiles}
 \E[\rho(L_{E,h}(W))]
 \le \min\{1,2\bar D+\sqrt h\,C_{\mathrm{band}}(I)\},\qquad
 C_{\mathrm{band}}(I)=2\sqrt{2C_*}\,I+C_{\mathrm{int}}\sqrt{2I+I^2/2}.
\end{equation}
Here $C_{\mathrm{band}}(I)\le\sqrt2[(2\sqrt{C_*}+C_{\mathrm{int}}/2)I+C_{\mathrm{int}}]$.

\paragraph*{Evaluation of the coefficients for the two weights.}

With $C_{\mathrm{int}}=\sqrt{2/\pi}$, integration of
\eqref{gm:eq:full-band} against $2j(1+x)^{-2j-1}\,dx$ and substitution
$p=x/(1+x)$ yield
\[
 w_j^{\mathrm{ad}}=\frac{2\sqrt{C_*}}{2j-1}+C_{\mathrm{int}}I_j,\qquad
 I_j=2j\int_0^1(1-p)^{2j-2}\sqrt{6p-23p^2/4}\,dp .
\]
The substitution $23p=12(1+\sin u)$ with $\theta=\pi/2+\arcsin(11/12)$ yields
\begin{equation}\label{appa:eq:profile-coefficients}
 I_1=\frac{11}{46}+\frac{72\theta}{23\sqrt{23}},\qquad
 I_2=\frac{314I_1}{529}+\frac{55}{3174},\qquad
 w_1^{\mathrm{ad}}<2.91,\quad w_2^{\mathrm{ad}}<1.41.
\end{equation}
For the numerical bounds, $\theta=\pi-\arccos(11/12)<22/7-1/\sqrt6$
by $1-\cos u\le u^2/2$.

\section{Proofs for Section~\ref*{ac:section}}
\label{exp:sec:smoothing-proofs}

For nonzero singular $H$, the smoothed indicator is obtained by dominated
convergence with $H+\eta I_d$ as $\eta\downarrow0$. For $0\le\sigma u\le t$ ($\sigma=\pm1$)
we use level $r-\sigma\sqrt\eta$ and width $t+\delta$. Each point of the closed
band eventually lies in the perturbed band, so Fatou's lemma and
$\delta\downarrow0$ include boundary atoms. For $|u|\le t$ the original level suffices.

\begin{lemma}\label{gm:lem:boundary-moment}
For $Q$ in \eqref{gm:eq:QR} and $r>0$, let $p=\Pp(Q\le r)$.
The continuous versions of the conditional moments satisfy
\begin{equation}\label{gm:eq:boundary-moment}
 \E[(Z_j-a_j)^2\mid Q=r]\ge\pi p^2/6,
 \qquad
 \E[R\mid Q=r]\ge\pi p^2s_2/6.
\end{equation}
\end{lemma}
\begin{proof}
With $X=Z_j-a_j$ and $T=Q-\lambda_jX^2$, we write $E=\{Q\le r\}$.
For $\lambda_j>0$, $T\not\equiv0$, Pr\'ekopa's theorem on
$\{(z,s):T(z)\le s\}$ establishes log-concavity of $F_T$.
For a.e.\ $r>0$ and $\lambda_jx^2<r$, independence implies
\[
 \frac{d\mathcal{L}(X\mid Q=r)}{d\mathcal{L}(X\mid E)}(x)
 =\frac{p}{f(r)}(\log F_T)'(r-\lambda_jx^2).
\]
This is nondecreasing in $x^2$, so $\E[X^2\mid Q=r]\ge\E[X^2\mid E]$.
For $T=0$ this follows from $X^2=r/\lambda_j$ on $Q=r$. Moreover,
\[
 p\E[X^2\mid E]\ge\int_0^\infty 2y(p-\sqrt{2/\pi}\,y)_+\,dy
 =\pi p^3/6
\]
by the Gaussian density bound. Continuity extends the result to all $r>0$.
For $\lambda_j=0$ the conditional moment is $1+a_j^2$. Summing with
weights $\lambda_j^2$ establishes the bound for $R$.
\end{proof}

\begin{lemma}[An inner ellipsoid with controlled smoothing error]\label{gm:lem:inner-smoothing}
For $H\succ0$ and $E_r=\{q\le r\}$, let $F_Q$ be the distribution
function of $Q=q(Z)$. The estimate uses any uniform bound $C_*$ from
Lemma~\ref{exp:gaussian-inputs}. For $\varepsilon,\kappa,m_->0$
and $0<\tau<1$ satisfying $m_-\tau<2\sqrt\kappa$, its parameters are
\begin{equation}\label{gm:eq:JK}
 c=\left(1-\frac{m_-\tau}{2\sqrt\kappa}\right)^{-1},
 \qquad K=\frac{m_-\sqrt{cC_*}}{\sqrt{1-\tau^2}},
 \qquad J=\sqrt{6c\kappa/\pi}\sqrt{\tau^{-2}-1}.
\end{equation}
Either $F_Q(r)\le(J+K)\varepsilon$, or there is an ellipsoid contained
in $E_r$ with Gaussian probability at least $F_Q(r)-K\varepsilon$.
For the normalized deviation \eqref{gm:eq:adaptive} defined by that inner
ellipsoid, $u(x)\ge m_-$ for every $x\notin E_r$.
\end{lemma}

\begin{proof}[Proof of Lemma~\ref{gm:lem:inner-smoothing}]
With $m=m_-$, $B(s)=m^2/(4s)+\kappa s s_2$, we define
\[
 V(e)=\sup_{0<s<L^{-1}}F_{+s}(r-ce^2B(s)).
\]
By $q_{+s}\ge q$ and $s=e$, $V(e)\uparrow F_Q(r)$ as $e\downarrow0$.
The probabilities vanish locally uniformly in $e>0$ as $s\downarrow0$ or
$s\uparrow L^{-1}$. Hence $V$ is continuous, and locally Lipschitz where
positive by the compactness argument of Lemma~\ref{gm:lem:envelopes}.
At a maximizer with $x=r-ce^2B(s)>0$, we write
$(f,g)=(f_{+s}(x),g_{+s}(x))$ and $v=2s\sqrt{\kappa s_2}/m$.
Stationarity and \eqref{gm:eq:boundary-moment} give
\[
 ce^2\kappa s_2(v^{-2}-1)=g/f\ge\pi V(e)^2s_2(s)/6.
\]
Thus $v/\sqrt{1-v^2}\le Ae/V(e)$, $A=\sqrt{6c\kappa/\pi}$,
since $s_2(s)\ge s_2$. At differentiability points, $fg\le C_*$ yields
\[
 -V'(e)=2ceB(s)f\le m\sqrt{cC_*}\,(1+v^2)/\sqrt{1-v^2}.
\]
If $V(t)\ge Jt>0$, then $V(e)\ge Jt$ on $(0,t]$, whence
\[
 F_Q(r)-V(t)\le m\sqrt{cC_*}\int_0^t
       [e\sqrt{1+(Ae/(Jt))^2}]'\,de=Kt.
\]
Consequently $F_Q(r)>(J+K)\varepsilon$ excludes $V(t)=Jt$
on $(0,\varepsilon]$. By continuity, $V(\varepsilon)>J\varepsilon$.
At a maximizing $s$ for $e=\varepsilon$, we then have $v<\tau$ and
$sL\le mv/(2\sqrt\kappa)<1-1/c$. Thus $s_2(s)\le c^2s_2$ and
$q_{+s}-q\ge(s/c)q_{H_{+s}^2,a}$. For $q(y)>r$,
\[
 q_{+s}(y)-x\ge \frac{s}{c}(q_{H_{+s}^2,a}(y)+c^2\kappa e^2s_2)
     +\frac{cm^2e^2}{4s}
 \ge me\sqrt{q_{H_{+s}^2,a}(y)+\kappa e^2s_2(s)} .
\]
Thus $\{q_{+s}\le x\}\subset E_r$ satisfies both bounds.
\end{proof}

\begin{proof}[Proof of Proposition~\ref{gm:prop:smoothing}]
For $v\ge0$, $\sigma\in\{+1,-1\}$, Tonelli's theorem and
Theorem~\ref{gm:prop:bands} yield
\[
 \E[\overline\Phi(\sigma u(Y))\Ind_{\{\sigma u(Y)\ge v\}}]
 \le\int_v^\infty\Pp(0\le\sigma u(Y)\le t)\varphi_1(t)\,dt
 \le\begin{cases}
 \varepsilon b_\sigma(v),&Y=Z,\\
 \varepsilon b_\sigma(v)+2\bar D\,\overline\Phi(v),&Y=W .
 \end{cases}
\]
The difference of two nested ellipsoid probabilities costs
$D_++D_-=2\bar D$ in passing to $W$.

For $H\succ0$ and $r>0$, we use $h=m_+\sqrt\kappa\,\varepsilon^2\sqrt{s_2}$,
$\gamma=m_+\varepsilon/\sqrt2$. By \eqref{gm:eq:outer-envelope} and
\eqref{gm:eq:interval}, a minimizing ellipsoid
$E_+=\{q_{-s}\le r+h+\gamma^2/(2s)\}$ satisfies
$\gamma_d(E_+)-F_Q(r)\le c_{\rm out}\varepsilon$.
On $E_r$, $q-q_{-s}\ge s q_{H_{-s}^2,a}$ and $s_2(-s)\le s_2$ imply
\[
 r+h+\gamma^2/(2s)-q_{-s}\ge h+s q_{H_{-s}^2,a}+m_+^2\varepsilon^2/(4s)
 \ge m_+\varepsilon\sqrt{q_{H_{-s}^2,a}+\kappa\varepsilon^2s_2(-s)} .
\]
Hence $u_+\le-m_+$ on $E_r$. For the reverse bound we may assume
$F_Q(r)>(J+K)\varepsilon$. Lemma~\ref{gm:lem:inner-smoothing} supplies $E_-$
with $F_Q(r)-\gamma_d(E_-)\le K\varepsilon$ and $u_-\ge m_-$ off $E_r$.

With $f_\pm=\Phi(-u_\pm)$, the tail bounds at $m_\pm$ for $W$ and at
$0$ for $Z$ yield, in the respective cases,
\[
 \begin{aligned}
 \pm[\Pp(W\in E_r)-F_Q(r)]\le{}&
 \pm\E[f_\pm(W)-f_\pm(Z)]+2\bar D\,\overline\Phi(m_\pm)\\
 &+\varepsilon[b_\mp(m_\pm)+b_\pm(0)]+|\gamma_d(E_\pm)-F_Q(r)|.
 \end{aligned}
\]
The result follows by \eqref{ind:eq:smoothing-coefficients} and the definition of $T_{\varepsilon,\kappa}(W,Z)$. Continuity from above covers lower-dimensional ellipsoids.
\end{proof}

\begin{lemma}[Numerical one-sided smoothing bounds]\label{exp:signed-reverse}
For every $\varepsilon>0$, the one-sided errors satisfy
\begin{equation}\label{ni:eq:quant-adaptive-reverse}
 \begin{split}
 D_+&\le T_\varepsilon(W,Z)+2\overline\Phi(2)\bar D+4.19\varepsilon,\\
 D_-&\le\max\{7.40\varepsilon,\;
              T_\varepsilon(W,Z)+2\overline\Phi(2)\bar D+2.84\varepsilon\}.
 \end{split}
\end{equation}
For $\kappa=9$, $m_+=m_-=2$, and $\tau=13/20$, the constants from
Proposition~\ref{gm:prop:smoothing} satisfy
\begin{equation}\label{appa:eq:smoothing-coefficients}
 S_+<4.19,\qquad S_-<2.84,\qquad J+K<7.40,\qquad
 2\overline\Phi(2)<0.05.
\end{equation}
\end{lemma}

\begin{proof}[Proof of Lemma~\ref{exp:signed-reverse}]
Here $c=60/47$, $C_*=1/4+19/(80\sqrt2)$ and $C_{\mathrm{int}}=\sqrt{2/\pi}$.
For $I_q(v)=\int_v^\infty t^q\varphi_1(t)\,dt$, the Cauchy--Schwarz inequality gives
\[
 \begin{aligned}
 b_+(v)&\le\sqrt{C_*}\varphi_1(v)+C_{\mathrm{int}}
       \sqrt{I_{1/2}(v)\{3I_{1/2}(v)+I_{3/2}(v)/4\}},\\
 b_-(v)&=\sqrt{C_*}\varphi_1(v)+C_{\mathrm{int}}\sqrt3\,I_{1/2}(v).
 \end{aligned}
\]
The recurrence $I_{q+2}(0)=(q+1)I_q(0)$ and the Cauchy--Schwarz inequality yield, for $q=1/2,3/2$,
\[
 I_q(0)\le
 \frac{\sqrt{I_{q+27/2}(0)I_{q+29/2}(0)}}{\prod_{j=0}^6(q+2j+1)},
 \qquad I_q(2)\le\sqrt{I_{q-1/2}(2)I_{q+1/2}(2)} .
\]
For integer moments $I_0(0)=1/2$, $I_1(v)=\varphi_1(v)$ and
$I_2(v)=v\varphi_1(v)+I_0(v)$. Moreover,
$6\varphi_1(2)-14I_0(2)=\int_2^\infty(t-2)^3\varphi_1(t)\,dt\ge0$.
Substitution in \eqref{gm:eq:JK} and \eqref{ind:eq:smoothing-coefficients}
establishes \eqref{appa:eq:smoothing-coefficients}, hence
\eqref{ni:eq:quant-adaptive-reverse} by Proposition~\ref{gm:prop:smoothing}.
\end{proof}

\section{Averaging and replacement estimates for fourth moments}\label{exp:quantified-generators}
\subsection{Averaging with independent copies}\label{ni:app:averaging}
For independent centered $Y_i$ satisfying \eqref{eq:main-normalization}
and having finite fourth moments, we write
\begin{equation}\label{eq:cal-fourth-moment}
 a=\frac{\overline M_4^{\mathrm w}}{n}
   =\frac{1}{n^2}\sup_{H\in\mathcal Q_d}\sum_{i=1}^n\E[(Y_i^{T}HY_i)^2].
\end{equation}

On $\mathrm{Sym}_d$ with the Frobenius inner product, the positive semidefinite operators $\mathcal T_i$ satisfy
\begin{align*}
 T_i(H,K)&=\frac{1}{n^2}\E[(Y_i^{T}HY_i)(Y_i^{T}KY_i)]
           =\langle H,\mathcal T_i K\rangle,\\
 \mathcal T_i K&=\frac{1}{n^2}\E[(Y_i^{T}KY_i)Y_iY_i^{T}].
\end{align*}
For symmetric $H$, $|x^{T} Hx|\le x^{T}|H|x$ and
$\norm{|H|}_\HS=\norm H_\HS$. Consequently
\begin{equation}\label{ni:eq:feature}
 \sum\nolimits_{i=1}^nT_i(H,H)\le a\norm H_\HS^2.
\end{equation}
Taking the supremum over $H\in\mathcal Q_d$ shows that
$\|\sum_{i=1}^n\mathcal T_i\|_{\rm op}=a$.

For an independent copy $(Y_i')_i$, we write $\Delta_i=(Y_i'-Y_i)/\sqrt n$
and $R=\sum_{i=1}^n(n^{-1}Y_iY_i^T-C_i)$. The replacement functional for a
smooth function $f$ is
\begin{equation}\label{ni:eq:replacement-functional}
 \mathcal B(f)=\frac12\sum_{i=1}^n\E[\lvert R_{\mathrm{end}}(f;S_n,\Delta_i)\rvert]
   +\frac12\big|\E[\langle R,f^{(2)}(S_n)\rangle]\big|.
\end{equation}

The Gaussian convolution is $P_t f(x)=\E[f(x+\sqrt t\,Z')]$ for an
independent $Z'\sim\mathcal N(0,I_d)$. For $T>0$, we take $s_k=k\Delta s$, $\Delta s=T/N$, $r_k=e^{-s_k}$.
For $N$ sufficiently large, $\delta\in(0,1/2)$ solves
$\delta(1-\delta)=\theta=(1-e^{-\Delta s})/2$. With
$X_i=X_i^{[k]}$ and $(\widehat X_i)_i$ an independent copy of $(X_i)_i$,
\[
 X_i^{[0]}=Y_i/\sqrt n,\qquad X_i^{[k+1]}=(1-\delta)X_i+\delta\widehat X_i.
\]
We write $V_k=\sum_{i=1}^nX_i^{[k]}$,
$M_k(f)=\E[(P_{1-r_k}f)(V_k)]$. The aggregated fourth moment $a_k$ and
functional $\mathcal B_k$ correspond to the standardized summands
$Y_i^{[k]}=\sqrt{n/r_k}\,X_i^{[k]}$ in \eqref{eq:cal-fourth-moment} and
\eqref{ni:eq:replacement-functional}, with independent copies at step $k$.

\begin{lemma}[Averaging with independent copies]\label{ni:lem:averaging}
For $0\le k\le N$ and $a\le A$, the sum $V_k$ has covariance $r_k I_d$ and
\begin{equation}\label{ni:eq:finite-budget}
 a_k\le A\left(1+\frac{4\theta^2}{(1-2\theta)^2}\right)^k
 \le A\exp\{O(T\Delta s)\}.
\end{equation}
For $f$ with bounded continuous derivatives through order three and $k<N$,
\begin{equation}\label{ni:eq:finite-step}
 |M_{k+1}(f)-M_k(f)|
 \le \frac{\Delta s}{2}\,
 \mathcal B_k\big((P_{1-r_k}f)(\sqrt{r_k}\,\cdot)\big)
       +O((\Delta s)^{3/2}).
\end{equation}
The bounds are uniform in $k$ for fixed $T,f,d,n$ and the initial summand distributions.
\end{lemma}
\begin{proof}
At each $k$ the $X_i^{[k]}$ are independent and centered, with covariance $r_kC_i$ since
$(1-\delta)^2+\delta^2=1-2\theta$.
For $Q(x)=x^THx$ with $H\in\mathcal Q_d$, expanding the square
$Q(X_i^{[k+1]})^2$ and using centering, we obtain
\[
 \E[Q(X_i^{[k+1]})^2]
 =(1-4\theta+2\theta^2)\E[Q(X_i)^2]
   +2\theta^2r_k^2\{(\tr HC_i)^2+2\tr(HC_iHC_i)\}.
\]
Since $H,C_i\succeq0$, Jensen's inequality implies
$r_k^2\tr(HC_iHC_i)\le r_k^2(\tr HC_i)^2\le\E[Q(X_i)^2]$.
Summing over $i$ and dividing by $r_{k+1}^2=(1-2\theta)^2r_k^2$
bounds the new standardized moment by the previous one times
$1+4\theta^2/(1-2\theta)^2$. Iteration proves \eqref{ni:eq:finite-budget}.
With $H=I_d/\sqrt d$, \eqref{ni:eq:finite-budget} bounds
$\sum_{i=1}^n\E[\|X_i^{[k]}\|^4]$ uniformly in $k,N$ for fixed $d,n,T$.

For $X_i=X_i^{[k]}$, $r=r_k$ and $g=P_{1-r}f$, we have
$\Cov(V_k+\sqrt{1-r}\,Z')=I_d$ and $P_h\Ind_E=h_{E,h}$.
For $z_i=\widehat X_i-X_i$ and $g_i(t)=g(V_k+tz_i)$, the semigroup identity reads
\[
 M_{k+1}(f)=\E[g(V_k+\delta\textstyle\sum_{i=1}^n z_i+\sqrt{2r\theta}\,Z')].
\]
The bounded second derivatives of $f$ make the contribution of the copy
increment to the quadratic term $O((\Delta s)^2)$. Using the bounded third
derivatives and the uniform fourth-moment bound, we control the Taylor remainder by
$O((\Delta s)^{3/2})$. Gaussian independence and
$\delta=\theta+O((\Delta s)^2)$ therefore imply
\[
 M_{k+1}(f)-M_k(f)
 =\theta\sum\nolimits_{i=1}^n\E[g_i'(0)]+r\theta\,\E[\tr g''(V_k)]+O((\Delta s)^{3/2}).
\]

By exchangeability, we have $\E[g_i'(1)]=-\E[g_i'(0)]$ and
$\E[g_i''(1)]=\E[g_i''(0)]$. Lemma~\ref{ac:lem:endpoint} yields
$2\E[g_i'(0)]=-\E[R_{\mathrm{end}}(g;V_k,z_i)]-\E[g_i''(0)]$.
Moreover $\E[z_i z_i^T\mid(X_j)_j]=X_iX_i^T+rC_i$.
Thus the absolute change is at most $\theta$ times
\[
 \frac12\sum\nolimits_{i=1}^n\E[|R_{\mathrm{end}}(g;V_k,z_i)|]+
 \frac12\left|\E\left[\left\langle{\textstyle \sum_{i=1}^n X_iX_i^T-rI_d,
                       g^{(2)}(V_k)}\right\rangle\right]\right|
\]
plus $O((\Delta s)^{3/2})$. Rescaling $X_i$ by $r^{-1/2}$ and replacing
$g(w)$ by $g(\sqrt r\,w)$ leaves both terms invariant. Their sum in the
standardized coordinates is $\mathcal B_k(g(\sqrt r\,\cdot))$.
Since $\theta\le\Delta s/2$, this proves \eqref{ni:eq:finite-step}.
\end{proof}

\subsection{Fourth-moment estimates for the replacement terms}\label{ni:app:moments}
For $H,K\succeq0$, the Cauchy--Schwarz inequality, \eqref{ni:eq:feature}, and
$(\tr HC_i)^2\le n^{-2}\E[(Y_i^T H Y_i)^2]$ yield
\begin{align}
 \frac{1}{n^2}\sum\nolimits_{i=1}^n\E[(Y_i^{T}HY_i)(Y_i^{T}KY_i)]
     &\le a\norm H_\HS\norm K_\HS,\label{ni:eq:product}\\
 \sum\nolimits_{i=1}^n\tr(HC_i)\tr(KC_i)
     &\le a\norm H_\HS\norm K_\HS.\label{ni:eq:trace-product}
\end{align}

For $0\le m_i=m_i(Y_i)\le1$, write
\begin{equation}\label{ni:eq:marks}
 M_i=\frac1n\E[m_iY_iY_i^{T}],\quad
 r_i=\frac{m_i}{n}Y_iY_i^{T}-M_i,\quad R_m=\sum\nolimits_{i=1}^n r_i.
\end{equation}
Then $0\preceq M_i\preceq C_i$ and $\sum_{i=1}^nM_i\preceq I_d$.
The covariance operator of $r_i$ acts on $\mathrm{Sym}_d$ by
$\mathcal R_i(H)=\E[\langle r_i,H\rangle\,r_i]$.
Since the summands are independent and $m_i^2\le1$,
\eqref{ni:eq:feature} yields
\begin{equation}\label{ni:eq:mark-cov}
 \sum\nolimits_{i=1}^n\mathcal R_i\preceq aI_{\mathrm{Sym}_d},\qquad
 \E[\langle R_m,H\rangle^2]\le a\norm H_\HS^2.
\end{equation}
Rescaling weights in $[0,L]$ multiplies both right sides by $L^2$.

Jensen's inequality and \eqref{ni:eq:feature} with $H=vv^T$ imply
\begin{equation}\label{ni:eq:leverage}
 (v^{T} C_iv)^2\le\frac1{n^2}\E[(v^{T}Y_i)^4]\le a\norm v^4,
 \qquad C_i\preceq\sqrt a\,I_d.
\end{equation}

For an independent copy $(Y_i')_{i=1}^n$ of $(Y_i)_{i=1}^n$, the
summand differences are $\Delta_i=(Y_i'-Y_i)/\sqrt n$.
For $H\succeq0$, independence and centering show that
\[
 \E[(\Delta_i^{T} H\Delta_i)^2]
 =\frac{2}{n^2}\E[(Y_i^{T}HY_i)^2]+2(\tr HC_i)^2+4\tr(HC_iHC_i).
\]
Since $\tr(HC_iHC_i)\le(\tr HC_i)^2$, Jensen's inequality and
\eqref{ni:eq:feature} imply, for $\norm H_\HS\le1$,
\begin{equation}\label{ni:eq:curvature-fourth}
 \sum\nolimits_{i=1}^n\E[(\Delta_i^{T} H\Delta_i)^2]\le8a.
\end{equation}

\subsection{Pointwise bounds for the replacement error}\label{ni:app:pointwise}
\begin{proposition}[Hessian of a Gaussian-smoothed ellipsoid indicator]\label{ac:prop:heat-hessian}
The formula holds for $A\succeq0$ with $\|A\|_{\mathrm F}=1$, $c_E\in\R^d$,
$r\in\R$, $h>0$, and $E=\mathcal C(c_E,A,r)$. For $x\in\R^d$, the
displacement from the center is $w=x-c_E$. For $s=\eta+i\tau$ with
$0<|\eta|<1/2$, the formula uses
\[
 C(s)=A(I_d-2sA)^{-1},\qquad
 \Psi_s(w)=\det(I_d-2sA)^{-1/2}\exp\{s w^{T} C(s) w/h\}.
\]
The determinant factor is taken on the analytic branch equal to one at
$s=0$. Then
\begin{equation}\label{ac:heat-hessian}
 h_{E,h}^{(2)}(x)=-\frac1{\pi h}\operatorname{Re}\int_0^\infty
 e^{-sr/h}\Psi_s(w)
 \left\{2C(s)+\frac{4s}{h}C(s)ww^{T} C(s)\right\}\,d\tau.
\end{equation}
The integral converges absolutely for every such $A$, including rank one.
\end{proposition}

\begin{proof}
For $V=((w+\sqrt h\,Z)^TA(w+\sqrt h\,Z)-r)/h$, diagonalization shows that
$\E[e^{sV}]=e^{-sr/h}\Psi_s(w)$. Conditioning on all but one coordinate
with positive eigenvalue shows that $\Pp(V=0)=0$.
With $\widehat g(\tau)=\int_{\R}e^{-i\tau v}g(v)\,dv$, the transforms of
$e^{-\eta v}\Ind_{\{v\le0\}}$ ($\eta<0$) and
$e^{-\eta v}\Ind_{\{v>0\}}$ ($\eta>0$) are $-1/s$ and $1/s$.
Gaussian regularization by $e^{-\delta\tau^2/2}$ produces convolutions bounded
by one and converging for $v\ne0$. Dominated convergence against
$e^{\eta v}\,\Pp(V\in dv)$ yields
\[
 h_{E,h}(x)=\Ind_{\{\eta>0\}}
 -\frac{1}{2\pi}\int_{-\infty}^{\infty}
          e^{-sr/h}\Psi_s(w)\frac{d\tau}{s}.
\]
Locally uniformly in $w$, $\Psi_s$ and its first two derivatives are
$O(|\tau|^{-\operatorname{rank}(A)/2})$ since $sC(s)$ is bounded.
Thus $1/s$ ensures integrability even at rank one. Differentiating twice
under the integral and combining conjugate frequencies proves \eqref{ac:heat-hessian}.
\end{proof}

\paragraph*{Inverse moments.}
We consider a sum $V=\sum_{i=1}^{m_V}V_i$ of independent centered random vectors satisfying
\[
 \kappa I_d\preceq\Cov(V)\preceq I_d,
 \qquad \sum\nolimits_{i=1}^{m_V}\E[(u^{T} V_i)^4]\le a\|u\|^4.
\]
Here $\sr(B)=\|B\|_{\mathrm F}^2/\|B\|_{\mathrm{op}}^2$ for $B\ne0$.
Here $A=A^T$, $\|A\|_{\mathrm F}=1$ and $\sr(A)\ge k$, i.e.,
$\|A\|_{\mathrm{op}}^2\le1/k$.

\begin{lemma}[Inverse moments]\label{lem:direct-inverse}
Under the preceding assumptions, the choices $k=42$, $0<a\le a_0=2000^{-2}$
and $\kappa=1-2\sqrt{a_0}$ imply the following bounds for every $\gamma\ge a$, $z\in\R^d$ and $j\in\{1,2,4\}$.
\[
 \E[(9\gamma+\|AV-z\|^2)^{-j}]\le c_j^{\mathrm{inv}},\qquad
 (c_1^{\mathrm{inv}},c_2^{\mathrm{inv}},c_4^{\mathrm{inv}})=(1.06,1.18,1.75).
\]
\end{lemma}
\begin{proof}
For a centered real variable $\xi$ and an independent copy $\xi'$, symmetrization and
$\cos x\le1-x^2/2+x^4/24$ yield
$|\E[e^{i\xi}]|\le \exp\{-\E[\xi^2]/2+\E[\xi^4]/6\}$.
Indeed, $\E[(\xi-\xi')^4]=2\E[\xi^4]+6(\E[\xi^2])^2\le8\E[\xi^4]$. For the characteristic function $\chi_V(u)=\E[e^{iu^TV}]$, independence implies
$|\chi_V(u)|\le \exp\{-\kappa\|u\|^2/2+a\|u\|^4/6\}$.
By Fourier inversion of the Gaussian kernel with $Z'$ standard Gaussian independent of $V$, we obtain
$L(s):=\E[e^{-s\|AV-z\|^2}] \le\E_{Z'}[|\chi_V(\sqrt{2s}AZ')|]$.
For $Q=\|AZ'\|^2$, $0<\varepsilon<\kappa$, the exponent is at most $-(\kappa-\varepsilon)sQ$ on $Q\le3\varepsilon/(2as)$. For each Gaussian product below, the logarithm of its factor is convex in the eigenvalue of $A^2$. Summing the secant bounds on $[0,1/k]$ over the eigenvalues and using $\tr A^2=1$, we obtain
\[
 \E[e^{-(\kappa-\varepsilon)sQ}]
 \le(1+2(\kappa-\varepsilon)s/k)^{-k/2},
 \qquad
 \E[e^{kQ/4}]\le2^{k/2}.
\]
Using $|\chi_V|\le1$ and Markov's inequality on the complement, we obtain, for $s>0$,
\begin{equation}\label{eq:inverse-low-laplace}
 L(s)\le(1+2(\kappa-\varepsilon)s/k)^{-k/2}
       +2^{k/2}\exp\{-3k\varepsilon/(8as)\}.
\end{equation}

For $\varepsilon=13/2000$, $c=\kappa-\varepsilon$,
$u=\sqrt{a_0/a}\ge1$, the gamma integral splits at $T=t_0u$, $t_0=10000/3$. In
\[
 \E[(9\gamma+\|AV-z\|^2)^{-j}]
 =\frac1{\Gamma(j)}\int_0^\infty s^{j-1}e^{-9\gamma s}L(s)\,ds
\]
the first term of \eqref{eq:inverse-low-laplace} on $(0,T)$ contributes
at most $G_j=c^{-j}\prod_{\ell=1}^j(1-\ell/21)^{-1}$ by the beta
integral on $(0,\infty)$. The increasing second term is at most its
value at $T$, and the tail contributes at most $(9a)^{-j}L(T)$ by
monotonicity. The total is bounded by
\[
 G_j+\frac{2^{21}t_0^j}{j!}\,u^j e^{-\lambda u}
 +(9a_0)^{-j}u^{2j}\bigl[(1+bu)^{-21}+2^{21}e^{-\lambda u}\bigr],
\]
where $b=2ct_0/42=9925/63$ and
$\lambda=3\cdot42\varepsilon/(8a_0t_0)=2457/20$.
Since $2j\le8<\min\{\lambda,21b/(1+b)\}$, each remainder is decreasing in $u$. Substitution of $u=1$ and $e^{-\lambda}<2^{-175}$ establishes the stated bounds.
\end{proof}

For independent centered summands as in \eqref{eq:main-normalization},
$a$ denotes their aggregated fourth moment in \eqref{eq:cal-fourth-moment} and
$\mathcal B$ is the functional in \eqref{ni:eq:replacement-functional}.
We write $f_t=f_{E,\sqrt{t},9}$ for the smoothed indicator in \eqref{gm:eq:adaptive}.
The one-sided errors are those of Proposition~\ref{gm:prop:smoothing} at $W=S_n$.
Lemma~\ref{exp:gaussian-inputs}, \eqref{gm:eq:interval}, and
\eqref{ind:eq:adaptive-weight} specify $C_*,C_{\mathrm{int}},\alpha_j$.
With $(d_j,c_j)$ from \eqref{ind:eq:heat-weight} at $v_1=192,96$ for $j=1,2$, the weight bounds are
\begin{align*}
 e_{a,A}&=\min(1,2\bar D+\alpha_1\sqrt t),&
 e_{a,B}&=\min(1,2\bar D+\alpha_2\sqrt t),\\
 e_A&=\min(1,2\bar D+d_1D_++c_1\sqrt h),&
 e_B&=\min(1,2\bar D+d_2D_++c_2\sqrt h),\\
 e_{H,B}&=\min(1,2\bar D+C_{\mathrm{band}}(13)\sqrt h),&
 e_G&=\min(1,D_++\sqrt{\pi h}/2).
\end{align*}
For $f_t$, the pair $(e_{a,A},e_{a,B})$ bounds the first two moments of
$\omega(u)=\min\{1,(1+|u|)^{-2}/0.28\}$. For $h_{E,h}$, the pair
$(e_A,e_B)$ does the same for the weight in \eqref{eq:heat-endpoint-weight}.
Equation~\eqref{exp:eq:heat-profiles} determines $e_{H,B}$ for the squared
Hessian weight, and $e_G$ bounds $\E[v(S_n)^{-2}]$, where
$v(x)=(1+2\|A(x-c_E)\|^2/h)^{1/2}$ for shape matrix $A$ and center $c_E$.
With $c_{\mathrm{sat},1},c_{\mathrm{sat},0}$ from
\eqref{ind:eq:saturated-coefficients}, we define
\begin{align}
 P(A,V,W)&=\left(4\sqrt A+\sqrt{c_{\mathrm{sat},1}V+c_{\mathrm{sat},0}W}
                  +\sqrt{(1+\sqrt{41})A/2+\sqrt{41}\,V}\right)^2-20A/3,\\
 J(A,V,W)&=0.28\{7P(A,V,W)+64A+103V+139W\}+0.05V.
\end{align}
Expanding the square expresses $P$ and $J$ as nonnegative sums of linear forms and
their geometric means. Both are nondecreasing, concave, and homogeneous of degree one.
\begin{proposition}[Bounds for the replacement error]\label{ni:prop:replacement-bounds}
Suppose $0<a\le2000^{-2}$. For the variable-width smoothed indicator $f_t$ with $t\ge a$,
the three inputs are
$A=ae_{a,A}/t^2$, $V=\sqrt{ae_{a,B}}/t$ and $W=a/t$.
\begin{equation}\label{exp:adaptive-generator}
 \mathcal B(f_t)\le J(A,V,W).
\end{equation}
For the Gaussian convolution $h_{E,h}$ with $h\ge9000a$, the bound uses
$b_{\rm heat}=\min(8ae_A/h^2+2\sqrt{ae_B}/h,8a/h^2)$ for the quadratic part of
the change in the defining form, and $B_g=8ae_G/h^2+4\sqrt{ae_G}/h$ for the
corresponding term with the additional factor $1/v$. Here $\eta_1,\eta_2,\eta_3$
are the three coefficients in \eqref{ind:eq:fourier-endpoint-coefficients}.
With $U_1,U_0$ from \eqref{exp:marked-bound} and $M_H,M_{\rm tr}$ from
\eqref{ind:eq:fourier-hessian-coefficients} and the display following it,
\begin{align}
 \mathcal B(h_{E,h})\le {}&
 \eta_1 P(ae_A/h^2,\sqrt{ae_B}/h,a/h)
          +\eta_2 b_{\rm heat}+\eta_3 B_g\notag\\
 &+\frac{M_HU_1+M_{\rm tr}}{2}\frac{\sqrt{ae_{H,B}}}{h}
     +\frac{M_H U_0}{2}\frac{a}{h}.
 \label{exp:heat-generator}
\end{align}
The bounds hold uniformly over ellipsoid centers and levels. By conditioning,
they extend to mixtures of these smoothed indicators when the mixing variables
are independent of the summands.
\end{proposition}

\begin{proof}
As in \eqref{eq:cal-fourth-moment}, $a=\overline M_4^{\mathrm w}/n$. For $V=n^{-1/2}\sum_{j\in J}Y_j$ with at most two indices omitted, \eqref{ni:eq:leverage} implies $C_i\preceq\sqrt a\,I_d$, hence
\[
 (1-2\sqrt{a_0})I_d\preceq I_d-\sum_{i\in\{1,\ldots,n\}\setminus J}C_i
   =\Cov(V)\preceq I_d.
\]
Omitting summands can only decrease the sum of directional fourth moments. Independence preserves both bounds conditional on the omitted variables and their copies.

\paragraph*{Derivative bounds for $u_\gamma$ and $u_\gamma u_\gamma^T$.}
For $v(w)=(9\gamma+\|w\|^2)^{1/2}$, we define
$u_\gamma(w)=\frac w{v(w)},\; U_\gamma(w)=u_\gamma(w)u_\gamma(w)^T$.
The derivative norms below are induced by Euclidean norms on
the input directions and the Euclidean or Frobenius norm on the output, respectively.
\begin{align}
 \|u_\gamma^{(1)}(w)\|&\le v(w)^{-1},&
 \|u_\gamma^{(2)}(w)\|&\le\frac2{\sqrt3}\,v(w)^{-2},
 \label{eq:imp-n-derivatives}\\
 \|U_\gamma^{(1)}(w)\|&\le\sqrt2\,v(w)^{-1},&
 \|U_\gamma^{(2)}(w)\|&\le2\sqrt2\,v(w)^{-2}.
 \label{eq:imp-f-derivatives}
\end{align}
For unit $z$, we set $t=\|w\|^2/v(w)^2$ and $x=\langle w,z\rangle^2/\|w\|^2$, with $w=0$ handled by continuity. Direct differentiation gives
\[
 v(w)^4\|u_\gamma^{(2)}(w)[z,z]\|^2
 =\tfrac43-\tfrac{4-3t}{3}(3tx-1)^2\le\tfrac43.
\]
For $U_\gamma$, the polynomial
$v(w)^4\|U_\gamma^{(2)}(w)[z,z]\|_{\mathrm F}^2/4$ is convex quadratic
in $x$, with leading coefficient $16t^2(1-t)^2$. Its values at $x=0$ and
$x=1$ are $1+t^2$ and $(1-5t+4t^2)^2$, both at most $2$. Polarization yields the bilinear bounds.
For the first derivatives,
$v(w)^2\|U_\gamma'(w)[z]\|_{\mathrm F}^2
=4t(1-t)^2x+2t(1-x)\le2$,
and $u_\gamma'(w)$ has eigenvalues $v(w)^{-1}$ and $9\gamma v(w)^{-3}$.
\paragraph*{Variance after omitting one summand.}
Here $\|A\|_{\mathrm F}=1$, $\sr(A)\ge k$, and $r_i=r_i(Y_i)$ is centered in a real Hilbert space $\mathcal H$.
Its covariance operator is $\mathcal R_i H=\E[\langle r_i,H\rangle r_i]$
for $H\in\mathcal H$. We assume $\sum_{i=1}^n\mathcal R_i\preceq aI_{\mathcal H}$.
With the leave-one-out sum $S_{n,-i}=S_n-Y_i/\sqrt n$ and a fixed shift $b\in\R^d$, we define
$F_i=F(AS_{n,-i}-b)$ for $F\colon\R^d\to\mathcal H$, and
$\Xi=\sum_{i=1}^n\langle r_i,F_i\rangle$. The notation $F_i^{[j]}$ denotes the same
function with $Y_j$ replaced by an independent copy. The dependence among the $F_i$ is accounted for by their Hoeffding components, which yield
\begin{equation}\label{eq:imp-deletion}
 \E[\Xi^2]\le
 \sum\nolimits_{i=1}^n\E[\langle F_i,\mathcal R_iF_i\rangle]
 +\frac12\sum_{\substack{1\le i,j\le n\\i\ne j}}
 \E[\langle F_i-F_i^{[j]},
          \mathcal R_i(F_i-F_i^{[j]})\rangle].
\end{equation}
Writing $F_{i,J}$ for the Hoeffding component on
$J\subseteq\{1,\ldots,n\}\setminus\{i\}$, we see that
$\langle r_i,F_{i,J}\rangle$ is a component on $B=J\cup\{i\}$.
Orthogonality across $B$ and the Cauchy--Schwarz inequality over $i\in B$ bound
$\E[\Xi^2]$ by $\sum_{\varnothing\ne B\subseteq\{1,\ldots,n\}}|B|\sum_{i\in B}\|\langle r_i,F_{i,B\setminus\{i\}}\rangle\|_2^2$.
In \eqref{eq:imp-deletion} each squared norm occurs once in the first sum
and once for every $j\in B\setminus\{i\}$ in the second, by conditional variance.
Truncation extends the inequality to cases where its right side is finite.
Suppose $\|F\|\le1$, $\|F'\|\le c_1/v$, $\|F''\|\le c_2/v^2$.
For $\theta_1,\theta_2>0$, the two sums in \eqref{eq:imp-deletion},
including the factor $1/2$, are bounded respectively by
\[
 a\{1+\theta_1+(1+\theta_1^{-1})c_1^2c_1^{\mathrm{inv}}\},\qquad
 a\{(1+\theta_2)c_1^2c_1^{\mathrm{inv}}+
           (1+\theta_2^{-1})c_2^2c_2^{\mathrm{inv}}\}.
\]
For the first, the weighted Cauchy--Schwarz inequality compares $F_i$ to $F(AS_n-b)$.
For the second, the first difference integrates $F'$ along one increment
and the mixed difference integrates $F''$ over the two increments.
The conditional form of Jensen's inequality and Lemma~\ref{lem:direct-inverse} apply at each point.
Increments from distinct indices are independent, and
$n^{-1}\sum_{i=1}^n\E[\|AY_i\|^2]=1$,
$n^{-1}\sum_{j=1}^n\E[\|A(Y_j-Y_j')\|^2]=2$.
Minimizing in $\theta_1,\theta_2$ bounds $\E[\Xi^2]/a$ by
\begin{equation}\label{eq:imp-V}
 V(c_1,c_2)=(1+c_1\sqrt{c_1^{\mathrm{inv}}})^2+
           (c_1\sqrt{c_1^{\mathrm{inv}}}+c_2\sqrt{c_2^{\mathrm{inv}}})^2.
\end{equation}
The derivative bounds for $F=U_\gamma$ and $F=u_\gamma$ correspond, respectively, to
\begin{equation}\label{eq:imp-Vfn}
 V_f=V(\sqrt2,2\sqrt2),\qquad
 V_n=V(1,2/\sqrt3).
\end{equation}
Taking $r_i$ to be the centered matrices in \eqref{ni:eq:marks} and
$F=U_\gamma$, we obtain from \eqref{eq:imp-deletion}
\[
 \E\left[\left({\textstyle \sum_{i=1}^n \langle r_i,u_i u_i^{T}}\rangle\right)^2\right]\le V_fa,
 \qquad
 u_i=u_\gamma(AS_{n,-i}-b).
\]
For fixed $\|z\|=1$, \eqref{ni:eq:product} implies $\sum_{i=1}^n\Cov(r_i z)\preceq aI_d$. With $F=u_\gamma$, we obtain
\begin{equation}\label{eq:imp-vector-deletion}
 \E\left[\left({\textstyle\sum_{i=1}^n z^{T}r_iu_i}\right)^2\right]\le V_na.
\end{equation}

The complex matrices $B=U|B|$ in the Fourier inversion are diagonal in
a real orthonormal basis, with $U$ diagonal unitary and equal to one
on $\ker B$. The isometry $U^*:U\R^d\to\R^d$ preserves the inverse-moment,
derivative, and stable-rank bounds. Both $M\mapsto UMU^*$ and
$M\mapsto UMU^T$ preserve Frobenius norm. Complexification preserves
the covariance bound, and for complex $z$ and real $x$,
\[
 |\langle z,x\rangle|^2=x^{T}\operatorname{Re}(zz^*)x,\qquad
 \|\operatorname{Re}(zz^*)\|_{\mathrm F}\le \|z\|^2.
\]
Splitting $B$ into real and imaginary parts in \eqref{ni:eq:feature} and
\eqref{ni:eq:trace-product} yields
\begin{align*}
 \frac{1}{n^2}\sum\nolimits_{i=1}^n\E[|Y_i^{T}BY_i|^2]&\le a\|B\|_{\mathrm F}^2,\quad 
 \sum\nolimits_{i=1}^n\operatorname{tr}(B^* C_i B C_i)\le a\|B\|_{\mathrm F}^2.
\end{align*}
In the second bound, the cross traces cancel and
$\tr(K C_i K C_i)\le[\tr(|K|C_i)]^2$ for $K=\Re B,\Im B$.
For positive semidefinite $M,N$,
\begin{equation}\label{exp:bilinear-pool}
 \frac{1}{n^2}\sum\nolimits_{i=1}^n\E[(Y_i^{T}MY_i)(Y_i^{T}NY_i)]
 \le \frac a2\{\|M\|_{\mathrm F}\|N\|_{\mathrm F}+\operatorname{tr}(MN)\}.
\end{equation}
Indeed,
$\|\sum_{i=1}^n\mathcal T_i-aI_{\mathrm{Sym}_d}/2\|_{\rm op}\le a/2$
by \eqref{ni:eq:feature}. The Cauchy--Schwarz inequality proves \eqref{exp:bilinear-pool}.
The same argument applies to $H\mapsto\sum_{i=1}^n\tr(C_iH)C_i$, since this
operator also lies between $0$ and $aI_{\mathrm{Sym}_d}$ by Jensen's inequality.

For $\|B\|_{\mathrm F}=1$ and $\sr(B)\ge k$, let
\[
 w=B(S_n-c),\quad w_i=w-BY_i/\sqrt n,\quad
 u_B=u_\gamma(w),\quad u_i=u_\gamma(w_i),\quad \delta_i=u_B-u_i.
\]
For deterministic $0\preceq K_i\preceq C_i$, let
\[
 Q_Y=\frac1n\sum\nolimits_{i=1}^n\E[|\langle Y_i,\delta_i\rangle|^2],\qquad
 Q_K=\sum\nolimits_{i=1}^n\E[\delta_i^*K_i\delta_i] .
\]
Both are at most $qa$, where $\ell=k^{-1/2}$ and
\[
\begin{gathered}c_s=((3+a_0)c_4^{\mathrm{inv}})^{1/4},\quad U_*=c_s/\sqrt k+\sqrt{c_1^{\mathrm{inv}}+c_s^2/k}, \quad
q=\{\sqrt{c_1^{\mathrm{inv}}}+c_s\ell+U_*\sqrt{(\ell+1/k)/2}\}^2.\end{gathered}
\]
Conditional on $Y_i/\sqrt n=x$, we write $W=BS_{n,-i}$, $b=Bc$, and $\Lambda_i=(v(w_i)v(w))^{-2}$. Expanding fourth moments of real and imaginary parts using independence and centering, we obtain
$\E[|\langle y,W\rangle|^4]\le(3+a_0)\|B^*y\|^4$ and
$\E[(W^*K_iW)^2]\le(3+a_0)[\operatorname{tr}(K_i B B^*)]^2$.
The weighted Cauchy--Schwarz inequality and the identity
$\|b\|^2=\|W-b\|^2-\|W\|^2+2\operatorname{Re}(\langle b,W\rangle)$ yield
\[
 \|b\|^2\E[\Lambda_i]\le c_1^{\mathrm{inv}}+
    2c_s k^{-1/2}\sqrt{\|b\|^2\E[\Lambda_i]},
 \qquad \|b\|\sqrt{\E[\Lambda_i]}\le U_* .
\]
We used $\E[\Lambda_i^2]\le c_4^{\mathrm{inv}}$ and $\|B\|_{\rm op}\le k^{-1/2}$.
Thus, with $e=b/\|b\|$ when $b\ne0$,
\[
 \big\{\E[|\langle x,u_i\rangle|^2/v(w)^2]\big\}^{1/2}
 \le c_s\|Bx\|+U_*|\langle e,x\rangle| .
\]
In the same conditional expectation,
$\{\E[u_i^*K_i u_i/v(w)^2]\}^{1/2}\le c_s\sqrt{\operatorname{tr}(K_iBB^*)}+U_*\sqrt{e^*K_i e}$.
The $e$ term vanishes for $b=0$. Since
$\delta_i=[Bx+u_i(v(w_i)-v(w))]/v(w)$ and $|v(w_i)-v(w)|\le\|Bx\|$,
Minkowski's inequality bounds the $Bx$ contribution to $\sqrt{Q_Y}$ by
$\sqrt{ac_1^{\mathrm{inv}}}$. For the other contribution,
$M=B^*B$, $N=\operatorname{Re}(ee^*)$ satisfy
$\|M\|_{\mathrm F}\le\ell$, $\|N\|_{\mathrm F}\le1$, $\tr(MN)\le1/k$.
By \eqref{exp:bilinear-pool}, the two remaining bounds are
$c_s\ell\sqrt a$ and $U_*\sqrt{a(\ell+1/k)/2}$.
For $Q_K$ the covariance version applies since $K_i\preceq C_i$.
For $R_m$ in \eqref{ni:eq:marks} and $0\le\omega\le1$, we write
$e_j=\E[\omega^j]$ ($j=1,2$), and $D_\omega=\E[\omega|u_B^*R_m u_B|]$.
By \eqref{eq:imp-V} and $\max(Q_Y,Q_K)\le qa$,
\[
 D_\omega\le\sqrt{V_fae_2}
 +2\sqrt{qa(e_2+D_{\omega^2})}
 +2\sqrt{qae_2}+2qa .
\]
Indeed, $u_B^*r_iu_B-u_i^*r_iu_i
=\operatorname{Re}(2u_B^*r_i\delta_i-\delta_i^*r_i\delta_i)$.
The Cauchy--Schwarz inequality bounds the cross terms using
$n^{-1}\E[\omega^2\sum_{i=1}^n m_i|\langle Y_i,u_B\rangle|^2]\le e_2+D_{\omega^2}$
and $\sum_{i=1}^nM_i\preceq I_d$.
With $c_*=\sqrt{V_f}+2\sqrt q$, $x=\sqrt{e_2/a}$, $z=D_\omega/a$, the bound $D_{\omega^2}\le D_\omega$ implies $z\le c_*x+2q+2\sqrt q\sqrt{x^2+z}$. By $c_*^2\ge12q$ (verified below), completion of the square yields
$(\sqrt{x^2+z}-\sqrt q)^2\le x^2+c_*x+3q\le(x+c_*/2)^2$.
Substitution in the original bound gives $z\le c_{\mathrm{quad},1}x+c_{\mathrm{quad},0}$, with
\[
 c_{\mathrm{quad},1}=\sqrt{V_f}+4\sqrt q,\qquad c_{\mathrm{quad},0}=6q+\sqrt{qV_f}.
\]
For $u_B^TR_m u_B$, \eqref{eq:imp-V} applies to
$y\mapsto U U_\gamma(y)U^T$, $y=U^*w$. The Cauchy--Schwarz inequality
recovers the same estimate in terms of the Hermitian quantity $D_{\omega^2}$.
The affine bound therefore also holds for $a^{-1}\E[\omega|u_B^TR_m u_B|]$.
For a real orthogonal projection $\Pi_0$ of rank at most $r$ and complex $y$,
\[
 \sum\nolimits_{i=1}^n \E[\|\Pi_0 r_i y\|^2]
 \le\frac{1}{n^2}\sum\nolimits_{i=1}^n\E[(Y_i^{T}\Pi_0Y_i)|\langle Y_i,y\rangle|^2]
 \le(a/2)(\sqrt r+1)\|y\|^2
\]
by \eqref{exp:bilinear-pool}. Applying \eqref{eq:imp-deletion}
componentwise shows that $\E\|\sum_{i=1}^n\Pi_0r_i u_i\|^2\le(\sqrt r+1)V_na/2$.
Upon restoring $Y_i$, the Cauchy--Schwarz inequality,
$\E[\|\Pi_0R_m\Pi_0\|_{\mathrm F}^2]\le ra$, and $\E[\omega^4]\le e_2$
bound the empirical and mean contributions by
$\sqrt{qa(e_2+\sqrt{rae_2})}$ and $\sqrt{qae_2}$. Thus
\[
 \begin{gathered}
 \E[\omega\|\Pi_0R_m u_B\|]\le T_1\sqrt{ae_2}+T_0a,\\
 T_1=\sqrt{(\sqrt r+1)/2}\sqrt{V_n}+2\sqrt q,\quad T_0=\sqrt{qr}/2 .
 \end{gathered}
\]
Here we used $\sqrt{x^2+\sqrt r x}\le x+\sqrt r/2$.

For $\|B\|_{\mathrm F}\le1$, $\operatorname{rank}B\ge k$, we denote by
$b_k$ the $k$th largest eigenvalue modulus. The matrix $B_{\mathrm c}$
replaces each modulus $b$ by $\min(b,b_k)$, preserving phases.
Then $\|B_{\mathrm c}\|_{\mathrm{op}}=b_k$ and
$\|B_{\mathrm c}\|_{\mathrm F}^2\ge kb_k^2$. The projection
$\Pi_0$ onto the modified eigendirections has rank at most $r=k-1$.
With $w_{\mathrm c}=B_{\mathrm c}(S_n-c)$,
$u_0=u_\gamma(w_{\mathrm c})$, $\alpha=v(w_{\mathrm c})/v(w)$, and
$v_P=(w-w_{\mathrm c})/v(w)$, we have
$u_B=\alpha u_0+v_P$, $\Pi_0v_P=v_P$, and $\alpha^2+\|v_P\|^2\le1$ because $\operatorname{Re}[\langle w_{\mathrm c},w-w_{\mathrm c}\rangle]\ge0$. For $b=\|B_{\mathrm c}\|_{\mathrm F}$, replacing $(B_{\mathrm c},\gamma)$ by $(B_{\mathrm c}/b,\gamma/b^2)$ preserves $u_0$, normalizes the Frobenius norm to one, and ensures stable rank at least $k$ and $\gamma/b^2\ge a$.

For $\operatorname{rank}B<k$, we take $\Pi_0$ onto $\operatorname{ran} B$,
$\alpha=0$, $u_0=0$, $v_P=u_B$. In both cases, expansion of
$u_B=\alpha u_0+v_P$ produces weights
$\omega\alpha^2,\omega\|v_P\|^2,2\omega\alpha\|v_P\|$. Since
$(\alpha^2+\|v_P\|^2)^2\le1$, the Cauchy--Schwarz inequality yields
\begin{equation}\label{exp:marked-bound}
 \begin{gathered}
 \E[\omega|u_B^*R_m u_B|],\ 
 \E[\omega|u_B^{T} R_m u_B|]\le U_1\sqrt{ae_2}+U_0a,\\
 U_1=\sqrt{c_{\mathrm{quad},1}^2+r+2T_1^2},\quad U_0=c_{\mathrm{quad},0}+T_0.
 \end{gathered}
\end{equation}
Indeed $\alpha^2c_{\mathrm{quad},0}+2\alpha\|v_P\|T_0\le c_{\mathrm{quad},0}+T_0$.
Substituting Lemma~\ref{lem:direct-inverse} at $k=42$ shows that $(\sqrt{V_f}+2\sqrt q)^2-12q>38$. With $r=k-1$, \eqref{exp:marked-bound} implies the componentwise bound $10^3(U_1,U_0)<(18635,30059)$.

For $x\ge0$, $h_{\rm sat}(x)=\min(x^2,x)$.
With $G(q)=q^2/(b+q)$, $b>0$, and $\vartheta_b(z)=G(|z|^2)$,
$h_{\rm sat}(|z|^2)\le(1+b)\vartheta_b(z)$ and
$|\vartheta_b(z)-\vartheta_b(z')|\le\big||z|^2-|z'|^2\big|$.
In real coordinates for $|B|$, let
$q_x(w)=|\langle x,Uu_\gamma(w)\rangle|^2/t$, $\|L\|^2=\sum_{i=1}^n\E[|L(Y_i/\sqrt n)|^2]$.
At fixed $w$ and unit $z$, $0\le G\le q$, $0\le G'\le1$,
\eqref{eq:imp-f-derivatives} and \eqref{ni:eq:feature} imply
\[
 \|G(q_{\cdot}(w))\|\le\sqrt a/t,\qquad
 \|\partial_z(G\circ q_{\cdot})(w)\|\le\sqrt{2a}/(t v(w)).
\]
Unitary conjugation preserves Frobenius norm and real parts contract it.
For $u=u_\gamma(w)$, $v=v(w)$ and real unit $z$, the two matrices are
\[
 \begin{aligned}
 L_z&=2v^2u_\gamma^{(1)}(w)[z]\bigl(u_\gamma^{(1)}(w)[z]\bigr)^T,\\
 N_z&=v^2\bigl(u\bigl(u_\gamma^{(2)}(w)[z,z]\bigr)^T+u_\gamma^{(2)}(w)[z,z]u^T\bigr).
 \end{aligned}
\]
The chain rule and the scalar Cauchy--Schwarz inequality yield
\[
 -x^*U(N_z)_-U^*x
 \le tv^2 \partial_z^2(G\circ q_x)(w)
 \le x^*U\bigl(\tfrac54 L_z+(N_z)_+\bigr)U^*x ,
\]
where $(N_z)_+$ and $(N_z)_-$ are the positive and negative parts
of $N_z$. In fact
$tv^2\partial_z^2 q_x(w)=x^*U(L_z+N_z)U^*x$ and
$tv^2(\partial_z q_x(w))^2\le 2q_x(w)x^*UL_zU^*x$.
Also $G'+2qG''\le5/4$, since it equals
$1+b^2(3q-b)/(b+q)^3$ and is largest at $q=b$.

We use the variables $\beta=\|w\|^2/v^2$, $y=\langle w,z\rangle^2/\|w\|^2$, and
$n_0=1-\beta(2-\beta)y$, taking the case $w=0$ by continuity.
In the plane spanned by $w,z$, $\|L_z\|_{\mathrm F}=2n_0$ and
\[
 N_z=2\beta
 \begin{pmatrix}
 -c&-\sqrt{y(1-y)}\\
 -\sqrt{y(1-y)}&0
 \end{pmatrix},
 \qquad c=1-(3\beta-2)y\ge1-y ,
\]
in a basis with first direction $w/\|w\|$ and nonpositive off-diagonal entry. Hence
\[
 \|(N_z)_+\|_{\mathrm{op}}\le
 \beta\{\sqrt{(1-y)(1+3y)}-(1-y)\}\le2\beta y.
\]
Since $L_z$ is positive semidefinite of rank at most one,
\[
 \|\tfrac54 L_z+(N_z)_+\|_{\mathrm F}^2+\|(N_z)_-\|_{\mathrm F}^2
 \le P(y):=\tfrac{25}{4}n_0^2+10\beta y n_0
       +4\beta^2\{c^2+2y(1-y)\}.
\]
The quadratic $P$ has $P'(0)=\beta(-15+73\beta/2-24\beta^2)\le0$, so its maximum on $[0,1]$ occurs at an endpoint.
Here $P(0)=25/4+4\beta^2\le41/4$. At $y=1$, the bounds
$\beta(1-\beta)^2\le4/27$ and $\beta(1-\beta)\le1/4$ imply
$P(1)\le25/4+40/27+9/4<41/4$.
Squaring the two-sided estimate and applying \eqref{ni:eq:feature} bounds the norm of the second directional derivative by $\sqrt{41a}/(2tv(w)^2)$. Polarization extends the bound to mixed unit directions.

For $\widetilde w_i=|B|(S_{n,-i}-c)$, we center
$G(q_x(\widetilde w_i))$ in $x=Y_i/\sqrt n$ at fixed $\widetilde w_i$.
This contracts its $L_2$ norm. In \eqref{eq:imp-deletion}, conditional on
the omitted variables and copies, the first difference is written as an
integral of a first directional derivative, and the mixed difference as
a double integral of a mixed directional derivative. Equation~\eqref{eq:imp-V}
then bounds the variance by $V_{\mathrm{sat}}a/t^2$, where
$V_{\mathrm{sat}}=V(\sqrt2,\sqrt{41}/2)$.

Given the full sum, $G(q)\le q^2/b$ bounds the total independent-copy
expectation by $a/(bt^2)$. Restoring $Y_i$ costs at most the corresponding
terms for $D_\omega/t$, since $G$ is $1$-Lipschitz. Using
$V_{\mathrm{sat}}\ge V_f$ in the bound for $D_{\omega^2}$, we obtain,
for $\sr(B)\ge k$,
\[
 \E[\omega{\textstyle\sum_{i=1}^n h_{\rm sat}(|\langle u_B,Y_i\rangle|^2/(nt))}]\le
 \frac{1+b}{b}\frac{ae_1}{t^2}
 +(1+b)\frac{c_{\mathrm{sat},1}\sqrt{ae_2}+c_{\mathrm{sat},0}a}{t},
\]
where
\begin{equation}\label{ind:eq:saturated-coefficients}
 c_{\mathrm{sat},1}=\sqrt{V_{\mathrm{sat}}}+4\sqrt q,\qquad
 c_{\mathrm{sat},0}=6q+\sqrt{qV_{\mathrm{sat}}}.
\end{equation}
For $r=41$ the preceding formulas give $(\sqrt{V_{\rm sat}}+2\sqrt q)^2-12q>44$ and $10^3(c_{\mathrm{sat},1},c_{\mathrm{sat},0})<(12103,25376)$ componentwise.
For general $B$, we write $u_B=\alpha u_0+\beta e_P$, with
$\beta=\|v_P\|$, $e_P=v_P/\beta$ for $\beta>0$ and $e_P=0$ otherwise.
Since $\alpha^2+\beta^2\le1$,
$|\langle u_B,Y_i\rangle|^2\le |\langle u_0,Y_i\rangle|^2+|\langle e_P,Y_i\rangle|^2$.
Concavity of $\sqrt{h_{\rm sat}}$ and $h_{\rm sat}(0)=0$ imply subadditivity
of the square root. Thus for $x,y\ge0$, $\eta>0$,
$h_{\rm sat}(x+y)\le(1+\eta)h_{\rm sat}(x)+(1+\eta^{-1})h_{\rm sat}(y)$.
With $x_i=\Pi_0Y_i/\sqrt{nt}$ and
$K=\sum_{i=1}^nK_i$, $K_i=\min(\|x_i\|^2,1)x_ix_i^T$,
$\sum_{i=1}^n h_{\rm sat}(|\langle e_P,x_i\rangle|^2)\le e_P^*K e_P$.
For each fixed real unit vector $v$ in the range of $\Pi_0$,
\eqref{exp:bilinear-pool} implies
\[
 v^T\E[K]\,v\le (nt)^{-2}\sum\nolimits_{i=1}^n\E[(v^TY_i)^2(Y_i^T\Pi_0Y_i)]
 \le (1+\sqrt r)a/(2t^2).
\]
Since $\E[K]$ is real symmetric the same bound holds for complex vectors. Independence implies
$\E[\|K-\E[K]\|_{\mathrm F}^2]\le\sum_{i=1}^n\E[\|K_i\|_{\mathrm F}^2]
\le (nt)^{-2}\sum_{i=1}^n\E[(Y_i^T\Pi_0Y_i)^2]\le ra/t^2$.
With $A=ae_1/t^2$, $V=\sqrt{ae_2}/t$, and $W=a/t$, the Cauchy--Schwarz inequality establishes the estimate below for every weight $0\le\omega\le1$.
\[
 \E\big[\omega\textstyle\sum_{i=1}^n h_{\rm sat}(|\langle e_P,x_i\rangle|^2)\big]
 \le\tfrac{1+\sqrt r}{2}\,A+\sqrt r\,V .
\]
The projected term vanishes when $\Pi_0=0$. Optimizing first in $b$
and then in $\eta$ bounds $\E[\omega\sum_{i=1}^n h_{\rm sat}(|\langle u_B,Y_i\rangle|^2/(nt))]$
by
$C=(\sqrt A+\sqrt{c_{\mathrm{sat},1}V+c_{\mathrm{sat},0} W}+\sqrt{(1+\sqrt r)A/2+\sqrt r V})^2$.
The bounds \eqref{exp:adaptive-generator} and \eqref{exp:heat-generator} use $r=41$ and the same arguments $A,V,W$ in $P$ and $J$.

\paragraph*{Independent copies.}

Here $\E_{Y_i'}$ denotes expectation over an independent copy given the sample.
For fixed $x$ and a centered Hilbert-space variable $\zeta$ with $m_j=\E[\|\zeta\|^j]$, $j=2,4$,
\[
 \E[h_{\rm sat}(\|x-\zeta\|^2)]\le h_{\rm sat}(\|x\|^2)
       +6\sqrt{h_{\rm sat}(\|x\|^2)m_4}+(7/3)m_4.
\]
For $r=\|x\|\le1$, expanding the fourth power and using centering bounds $\E[\|x-\zeta\|^4]-r^4$
by $6r^2m_2+4r\sqrt{m_2(m_4-m_2^2)}+m_4$. If $m_4=0$ the inequality is immediate.
Otherwise we write $A=r^2/\sqrt{m_4}$ and $v=m_2/\sqrt{m_4}$. Completing a
square shows that $6Av+4\sqrt{A(v-v^3)}\le6A+2v(1+v)/3\le6A+4/3$.
For $r\ge1$, $h_{\rm sat}(\|x-\zeta\|^2)\le\|x-\zeta\|^2$ bounds the expectation by $r^2+m_2$. Young's inequality therefore bounds the left-hand side by $(1+\eta)h_{\rm sat}(\|x\|^2)+(9/\eta+7/3)m_4$ for $\eta>0$.
Conditional on the sample, we take $x=\langle u_B,Y_i\rangle/\sqrt{nt}$,
$\zeta=\langle u_B,Y_i'\rangle/\sqrt{nt}$. Since $n^{-2}\sum_{i=1}^n\E_{Y_i'}[|\langle u_B,Y_i'\rangle|^4]\le a$,
weighting by $\omega$ and summing yields
\[
 \E\left[\omega{\textstyle\sum_{i=1}^n h_{\rm sat}(|\langle u_B,\Delta_i\rangle|^2/t)}\right]
 \le\inf_{\eta>0}\{(1+\eta)C+(9/\eta+7/3)A\}
 =(\sqrt C+3\sqrt A)^2-20A/3\le P(A,V,W)
\]
for $r=41$ and every sample-measurable $0\le\omega\le1$.
\paragraph*{Bounds for the quadratic term in the change of the statistic.}
For fixed $B\succeq0$, $\|B\|_{\mathrm F}\le1$, we write $\zeta_i=\Delta_i^T B\Delta_i/h$. The independent $\E_{Y_i'}[h_{\rm sat}(\zeta_i)]$ have total mean at most $8a/h^2$ by \eqref{ni:eq:curvature-fourth} and total variance at most $4a/h^2$, since
\[
 0\le\E_{Y_i'}[h_{\rm sat}(\zeta_i)]\le
         (n^{-1}Y_i^{T}BY_i+\operatorname{tr}(BC_i))/h
\]
and the sum of the second moments of the bounds on the right is at most $4a/h^2$.
The Cauchy--Schwarz inequality with $\omega$ establishes the bound $b_{\rm heat}$ in \eqref{exp:heat-generator} for the quadratic term in the change of the statistic, with $e_A,e_B$
replaced by the actual moments $\E[\omega],\E[\omega^2]$.

For $B=H$ the quantities we need are $v=(1+2\|H(S_n-c)\|^2/h)^{1/2}$, $s=1/v$, and
$n_i(t)=\E_{Y_i'}[\min(t\zeta_i^2,\zeta_i)]$ for $0\le t\le1$.
Then $\E_{Y_i'}[h_{\rm sat}(\zeta_i/v)]=s n_i(s)$, and
$\sum_{i=1}^n\E[n_i(t)]\le8at/h^2$. Conditional on the sample, we may choose independent thresholds $\tau_i$ such that $n_i(t)=n_i(1)\Pp(\tau_i\le t\mid\text{sample})$, omitting zero coefficients.

For independent Rademacher signs $\varepsilon_i$, symmetrization and
Jensen's inequality for the threshold indicators yield
\[
 \big\|\big(\sup_{0\le t\le1}\textstyle\sum_{i=1}^n(n_i(t)-\E[n_i(t)])\big)_+\big\|_2
 \le 2\big\|\big(\sup_{0\le t\le1}\textstyle\sum_{i=1}^n\varepsilon_i n_i(t)\big)_+\big\|_2
 \le 2\|(\max_{1\le j\le n} T_j)_+\|_2 ,
\]
where $T_j$ is the $j$th partial sum of the $\varepsilon_i n_i(1)$ in order
of increasing $\tau_i$, with zero increments appended at the end.
Given the sample and thresholds, reflection of the increments after the
first index $j$ with $T_j>x$ shows that
$\Pp(\max_{1\le j\le n}T_j>x)\le2\Pp(T_n>x)$, $x\ge0$. By integration and symmetry,
the conditional second moment of $(\max_{1\le j\le n}T_j)_+$ is at most
$\sum_{i=1}^n n_i(1)^2$, with expectation at most $4a/h^2$.
At $t=s=1/v$, multiplication by $\omega/v$ followed by the
Cauchy--Schwarz inequality shows that
\[
 \E\big[\omega\textstyle\sum_{i=1}^n h_{\rm sat}(\zeta_i/v)\big]
 \le 8a\E[\omega/v^2]/h^2+4\sqrt{a\E[\omega^2/v^2]}/h.
\]
The superlevel sets of $v^{-2}$ are ellipsoids. Integrating their probabilities bounds $\E[v^{-2}]$ by $D_+$ plus the corresponding Gaussian expectation, which satisfies
\[
 \E\big[(1+2\|H(Z-c)\|^2/h)^{-1}\big]
 \le\int_0^\infty e^{-t}(1+4t/h)^{-1/2}\,dt
 \le\sqrt{\pi h}/2 .
\]
The Gaussian Laplace transform is largest at $c=0$, and $\|H\|_{\mathrm F}=1$
supplies the determinant bound. Thus $\E[v^{-2}]\le e_G$ and $0\le\omega\le1$
yields the stated $B_g$.
\paragraph*{Averaging the second directional derivative of $f_t$ at $x$ and $x+\Delta$.}
Translation and the scales $y=(x-c_E)/\sqrt t$, $z=\Delta/\sqrt t$,
$b_0=r/t$ reduce the calculation to $A\succeq0$, $\|A\|_{\mathrm F}=1$, and
\[
\begin{gathered}v(y)=\sqrt{9+\|Ay\|^2},\qquad U(y)=\frac{y^{T} Ay-b_0}{v(y)},\\
F(y)=\Phi(-U(y)),\qquad \rho(u)=(1+|u|)^{-2}.\end{gathered}
\]
For an increment $z$, we write $a_y=|y^{T}Az|/v(y)$ and $\eta^2=z^TAz$. The Hermite polynomials satisfy $H_0=1$, $H_1=u$, $H_{j+1}=uH_j-jH_{j-1}$. For $\eta>0$ the auxiliary quantities are
\[
 g=1/v(y),\qquad
 \ell=\frac{y^{T} A^2z}{v(y)^2\eta},\qquad
 m=\frac{z^{T} A^2z}{v(y)^2\eta^2}.
\]
The inequalities $A^2\preceq A$ and $v(y)^2=9+\|Ay\|^2$ imply
$g\le1/3$, $m\le1/9$, and $|\ell|\le1/6$.

\smallskip\noindent\emph{Bound on the fourth derivative.}
\label{sec:joint-hermite-finite-v11}

With $u=U(y)$ we shall prove
\begin{equation}\label{eq:joint-hermite-fourth-v11}
 |\partial_z^4 F(y)|
 \le\rho(U(y))\{38a_y^4+61\eta^4\}.
\end{equation}
For $\eta=0$ both sides vanish. Otherwise we use $h_j(u)=(1+|u|)^2\varphi_1(u)|H_j(u)|$, $w_0=y^TAz/(v(y)\eta)$, and $w=|w_0|$. The derivatives $D_j=\eta^{-j}\partial_z^jU(y)$ are the derivatives at zero of
\[
 (u+2w_0s+gs^2)(1+2\ell s+ms^2)^{-1/2}.
\]
The fourth-order chain rule yields
\[
 \frac{\partial_z^4F(y)}{\eta^4\varphi_1(u)}
 =H_3 D_1^4-6H_2D_1^2D_2+3H_1D_2^2+4H_1D_1D_3-D_4.
\]
We expand in $s$ through degree four and collect terms using $uH_j=H_{j+1}+jH_{j-1}$. The bounds $g\le1/3$, $m\le1/9$, and $|\ell|\le1/6$ imply
\[
 \frac{|\partial_z^4 F(y)|}{\rho(u)\eta^4}
 \le\sum\nolimits_{j=0}^4C_j^{\mathrm{Herm}}(u)w^j,
\]
where
\begin{align*}
 C_0^{\mathrm{Herm}}&=h_7/1296+h_5/54+h_3/27+h_4/9+4h_2/9+4h_1/3,\\
 C_1^{\mathrm{Herm}}&=h_6/27+4h_4/9+8h_3/3,\\
 C_2^{\mathrm{Herm}}&=2h_5/3+8h_3/3+16h_2,\\
 C_3^{\mathrm{Herm}}&=16h_4/3,\qquad C_4^{\mathrm{Herm}}=16h_3.
\end{align*}
It suffices to prove
\begin{equation}\label{eq:joint-hermite-polynomial-v11}
 \sum_{j=0}^4C_j^{\mathrm{Herm}}(u)w^j\le61+38w^4,\quad u\in\R,\ w\ge0.
\end{equation}
On $[l,r]$ the $i$th Bernstein coefficient of $\sum_{k=0}^m q_k x^k$ is
\[
 \sum_{j=0}^i\frac{\binom ij}{\binom mj}(r-l)^j
                  \sum_{k=j}^{m}q_k\binom kj l^{k-j}.
\]
The Bernstein basis is nonnegative and sums to one. By parity it suffices
to consider $u\ge0$. On $[0,16]$, interval Horner evaluation of $H_j$
on intervals of length $1/4000$ bounds $h_j$, with
$(2\pi)^{-1/2}<2/5$, $e^{-x}\le(1+x/2^{32})^{-2^{32}}$ and upper
bounds rounded up to multiples of $10^{-24}$. For each interval, the
resulting lower polynomial for $61+38w^4-\sum_{j=0}^4 C_j^{\mathrm{Herm}}(u)w^j$
has Bernstein coefficients $>0.01$ on intervals of length $1/64$ in
$[0,4]$, and positive coefficients in $w-4$ for $w\ge4$.
For $u\ge16$ and $j\le7$, $u^{j+2}e^{-u^2/2}$ decreases and the sum of the absolute coefficients of $H_j$ is at most $232$ by the Hermite recurrence. Thus
\[
 h_j(u)\le (2/5)(17/16)^2\cdot232\cdot16^9 e^{-128}<3\cdot10^{-26}.
\]
The coefficients multiplying all the $h_j$ sum to less than $50$. Using $w^j\le1+w^4$ for $0\le j\le4$ proves \eqref{eq:joint-hermite-polynomial-v11} on the tail.

\smallskip\noindent\emph{Bound in terms of the values at $y$ and $y+z$.}
For $r_0=7/25$ and $\omega(u)=\min(1,\rho(u)/r_0)$, the sharper bound is
\[
 |\partial_z^4F(y)|\le r_0\omega(U(y))\bigl(38a_y^4+61\eta^4\bigr).
\]
For $\rho(U)\le r_0$ this follows from \eqref{eq:joint-hermite-fourth-v11}.
Otherwise $|U|\le r_0^{-1/2}-1<0.9$. Replacing $h_j$ by
$g_j=\varphi_1|H_j|$ in $C_j^{\mathrm{Herm}}$ produces a quartic bound on
$|\partial_z^4F|/\eta^4$. On each subinterval $[l,r]$ of length $1/200$
in $[0,0.9]$, each monomial of $H_j$ lies between its values at $l$ and $r$, and
$\varphi_1(u)\le(2/5)\sum_{k=0}^4(-l^2/2)^k/k!$.
For each subinterval and each $p\in\{1.52,1.58,1.65,1.72\}$, the mixed powers satisfy
\[
 w^j\le (1-j/4)p^j+(j/4)p^{j-4}w^4,\quad 1\le j\le3.
\]
The best of these four bounds on each subinterval bounds the quartic by
$r_0(61+38w^4)$.
The same intervals and $g_1(u)\le\varphi_1(1)$ imply $(g_0,g_1,g_2,g_3)\le(0.4,\varphi_1(1),0.4,0.56)$.

The bound at each $x_j=y+jz$ is
\begin{equation}\label{eq:joint-hermite-defect-v11}
 |R_{\mathrm{end}}(F;y,z)|
 \le r_0\sum\nolimits_{j=0}^1
 \omega(U(x_j))\{7h_{\rm sat}(a_{x_j}^2)+8h_{\rm sat}(\eta^2)\}.
\end{equation}
Suppose $\eta\le0.74$ and $a_x\le1.09$ for $x=y,y+z$. For a point $x'$
at parameter distance $s\le1/2$ from the nearer endpoint $x$, we write
$\delta_s=0.74s/3$ and $b_s=2(1.09)s+0.74^2s^2/3$.
The definition of $v$ gives $|v(x')-v(x)|\le s\eta$. The quadratic
numerator changes by at most $2sv(x)a_x+s^2\eta^2$. Consequently
$|U(x)|\le b_s+(1+\delta_s)|U(x')|$ and $a_{x'}\le(a_x+\delta_s\eta)/(1-\delta_s)$.
Since $\omega(u)^{-1/2}=\max\{1,\sqrt{r_0}(1+|u|)\}$, these imply
\[
 \omega(U(x'))\le p_s\omega(U(x)),\qquad
 a_{x'}^4\le A_s(a_x^4+\delta_s\eta^4),\qquad
 p_s=[1+\delta_s+\sqrt{r_0}(b_s-\delta_s)]^2,\quad A_s=\frac{(1+\delta_s)^3}{(1-\delta_s)^4}.
\]
On each half of \eqref{ac:trapezoid} in Lemma~\ref{ac:lem:endpoint},
the nearer endpoint yields the following coefficients of
$r_0\omega(U(x))h_{\rm sat}(a_x^2)$ and
$r_0\omega(U(x))h_{\rm sat}(\eta^2)$, respectively,
\[
 1.09^2\,19\int_0^{1/2}s(1-s)p_s A_s\,ds<7,\qquad
 \frac12\int_0^{1/2}s(1-s)p_s(38\delta_s A_s+61)\,ds<6.
\]
Here $a_x^4\le1.09^2h_{\rm sat}(a_x^2)$ and $\eta^4=h_{\rm sat}(\eta^2)$.
Both integrands increase, and right endpoint sums over $1000$ equal subintervals certify
the displayed bounds even with $0.53$ in place of $\sqrt{r_0}$.

Otherwise, for each $x\in\{y,y+z\}$, we have $\eta\ge0.74$ or $a=a_x\ge(1.09-\eta^2/3)/(1+\eta/3)$ by the same inequalities.
For $p=Ay/v(y)$, $q=A^2y/v(y)$ and $U=U(y)$,
\[
 F^{(2)}(y)=\varphi_1(U)\left[-\frac{2A}{v}
   +4U pp^{T}+\frac{2(1-U^2)}{v}(pq^{T}+qp^{T})
   +\frac{U A^2}{v^2}+\frac{U^3-3U}{v^2}qq^{T}\right].
\]
At $x=y,y+z$ the derivatives satisfy $\nabla U=2p-Uq/v$, $|p^Tz|=a_x$, $|q^Tz|/v\le\eta/6$, $z^TA^2z\le\eta^2$, and $2a_x\eta\le a_x^2+\eta^2$. For $(|\partial_z F|+|\partial_z^2 F|/2)/(r_0\omega(U))$, the following entries bound $10^3$ times the coefficients of the indicated monomials.
\[
\begin{array}{c|rrrrr}
 &a&a^2&\eta^2&\eta&a\eta\\ \hline
 \rho(U)\ge r_0&2858&1736&553&145&477\\
 \rho(U)<r_0&2000&2500&431&209&500
\end{array}
\]
Indeed $|\partial_zU|\le2a+|U|\eta/6$. Before normalization the coefficients are at most $2g_0,2g_1,g_0/3+g_1/18+g_3/72,g_1/6,g_2/3$. The first row uses the bounds for $g_j$ and the second the bounds for $(1+|U|)^2g_j$.

For each square of side $1/1600$ in $[0,2]^2$ whose upper
corner satisfies the condition on $\eta$ or $a$, the value of
$7h_{\rm sat}(a^2)+8h_{\rm sat}(\eta^2)$ at the lower corner exceeds
both upper-corner row polynomials divided by $10^3$ by more than $0.04$.
All three expressions and the condition on $\eta$ or $a$ are monotone.
For $M=\max(a,\eta)\ge2$, the same polynomials are bounded by $5M^2$
since $a,\eta\le M^2/2$ and quadratic monomials are at most $M^2$.
Here $h_{\rm sat}(M^2)=M^2$.
\smallskip\noindent\emph{Bound for the Hessian term.}
Evaluation on the $1/4000$ grid verifies $(h_0,h_1,h_2,h_3)\le(1,5/4,3/2,2)$.
In $F^{(2)}/\rho(U)$ the coefficients of $A,A^2,pp^T,qq^T,pq^T+qp^T$
are bounded by $2/3,5/36,5,2/9,1$, respectively. The last coefficient
has absolute value $2h_2(U)/v\le1$ since $v\ge3$. Polarizing $pq^T+qp^T$
with $(p\pm q)/2$ leads to the total outer-product coefficient $5+4+2/9=83/9$.
For $B=(A\pm A^2)/2,A^2$ one has $\|B\|_{\mathrm F}\le1$ and
$v_B=(9+\|By\|^2)^{1/2}\le v(y)$, so the factor
$(v_B/v(y))^2$ in each outer product can enter the weight in \eqref{exp:marked-bound}.
For $\rho\ge r_0$, $(g_1,g_2,g_3)\le r_0\omega(5/4,3/2,2)$
componentwise. Replacing $\rho$ by $r_0\omega$ thus adds at most
$(2/3)(0.4-r_0)$ to the $g_0$ trace coefficient. After rescaling,
the Hessian contribution to \eqref{ni:eq:replacement-functional} is at most
\[
 r_0\{(29/72+83U_1/18)V+83U_0W/18\}+0.04V .
\]
Here $A=ae_1/t^2$, $V=\sqrt{ae_2}/t$, $W=a/t$, with
$e_j=\E[\omega(U_t(S_n))^j]$. Interchanging $Y_i$ and its copy cancels the factor $1/2$ in
\eqref{ni:eq:replacement-functional} against the two terms at
$x=y$ and $x=y+z$ in \eqref{eq:joint-hermite-defect-v11}. Adding the resulting
bound for the averaging error to the Hessian bound proves
\begin{equation}\label{ind:eq:adaptive-components}
 \begin{split}
 \mathcal B(f_t)\le{}&
 r_0\{7P(A,V,W)+8(8A+2V)\}\\
 &+r_0\{(29/72+83U_1/18)V+83U_0W/18\}+0.04V\le J(A,V,W),
 \end{split}
\end{equation}
by $r_0=0.28$ and \eqref{exp:marked-bound}.

To bound $e_j$ for $j=1,2$, we use the measure $\nu_j=-d(\omega^j)$ on $[0,\infty)$,
so $\nu_j([v,\infty))=\omega(v)^j$ for $v\ge0$. Its first moment is
$I_j^{\mathrm{ad}}=\int_{[0,\infty)}v\,\nu_j(dv)=2j/((2j-1)\sqrt{r_0})-1$. Integrating \eqref{gm:eq:full-band} as
in \eqref{gm:eq:low-profile}, with $C_*=1/4+19/(80\sqrt{2})$ and $C_{\mathrm{int}}=\sqrt{2/\pi}$, bounds the coefficient
of $\sqrt t$ by
\begin{equation}\label{ind:eq:adaptive-weight}
 2\sqrt{C_*}\,I_j^{\mathrm{ad}}+C_{\mathrm{int}}\frac{j}{r_0^j}\int_0^{\sqrt{r_0}}
 z^{2j-2}\sqrt{(1-z)(1+23z)}\,dz .
\end{equation}
Here $z=(1+v)^{-1}$ in the integral of $\sqrt{6v+v^2/4}$ against $\nu_j$. On each of 5000 equal intervals, $1-z$ attains its maximum at the left endpoint and $z^{2j-2},1+23z$ attain theirs at the right. The two upper sums, multiplied by $10^3$, are below $6796,4397$ for $j=1,2$, respectively. Combining the estimates for the Hessian term and the averaging error establishes \eqref{exp:adaptive-generator}.

\paragraph*{Finite differences for the Gaussian convolution.}
When Fourier inversion uses a common contour at $x$ and $x+z$, we use
the averaging error for $t\mapsto e^{tm}$ on $[0,1]$. For complex $m$ we write
$r_{\exp}(m)=m(e^m-1)-\frac{m^2}2(e^m+1),\; u=|m|$.
Then
\begin{equation}\label{eq:v9-H054}
 \frac{|r_{\exp}(m)|}{1+e^{\operatorname{Re}m}}
 \le\frac{27}{50}h_{\rm sat}(u^2).
\end{equation}

Here $G=1+e^{\Re m}$ and $x=|\Re m|$. Integration of the fourth derivative shows that
$r_{\exp}(m)=-(m^4/2)\int_0^1t(1-t)e^{tm}\,dt$, and convexity then implies
$|r_{\exp}(m)|/G\le u^4/24$. The weighted Cauchy--Schwarz inequality applied to
$e^m(m-m^2/2)-(m+m^2/2)$ also shows that
$|r_{\exp}(m)|^2/G^2\le u^2(1+u^2/4-x\tanh(x/2))$.
The first estimate proves \eqref{eq:v9-H054} for $u\le18/5$ and the
second for $u\ge\sqrt{625/26}$, since $(27/50)^2-1/4=26/625$.

In the remaining interval we write $t=|\Im m|/2$. Direct expansion yields
\[
 \frac{|r_{\exp}(m)|^2}{u^2G^2}=1+\frac{u^2}{4}
 -x\tanh(x/2)
 -\frac{(\cos t+t\sin t)^2+(x^2/4)\sin^2 t}{\cosh^2(x/2)}.
\]
It suffices to bound the subtracted terms below by $b=1-(26/625)(18/5)^2$. If $x\ge1$, then $x\tanh(x/2)\ge(e-1)/(e+1)>b$. Otherwise $\sqrt{299}/10\le t\le25/(2\sqrt{26})$, an interval in $(\pi/2,\pi)$, where $\cos t+t\sin t$ decreases. At the upper endpoint, the alternating Taylor sums for cosine and sine through degrees $14$ and $15$ imply $\cos t+t\sin t>39/50$. Hence the last fraction alone is at least $(39/50)^2/\cosh^2(1/2)>b$.

For a complex symmetric matrix $K$ we consider the function
$\Psi(x)=D\exp(x^{T} Kx/2)$. For a real increment $z$, we write
\[
 \begin{gathered}
 a_j=z^{T} K(x+jz),\quad g_j=\Psi(x+jz),\quad v_j=|a_j|,\quad j\in\{0,1\},\\
 c=a_1-a_0,\quad q=|c|,\quad m=(a_0+a_1)/2.
 \end{gathered}
\]
The values at $x$ and $x+z$ satisfy $g_1=g_0e^m$.
The corresponding error in averaging the second directional derivatives is
\[
 R_{\mathrm{end}}(\Psi;x,z)=\partial_z\Psi(x+z)-\partial_z\Psi(x)
 -\tfrac12\{\partial_z^2\Psi(x)+\partial_z^2\Psi(x+z)\}.
\]
With $a_N=139/200$, $a_C=(a_N+1/2)^2/[4(a_N-27/50)]-a_N/4+1/8$, and
$r_*=[4(a_N-1/2)]^{-1}+(16a_C)^{-1}$, we have
\begin{equation}\label{eq:v9-scalar-defect}
 |R_{\mathrm{end}}(\Psi;x,z)|\le\sum_{j=0}^1|g_j|
       \left\{a_N h_{\rm sat}(|a_j|^2)+a_C h_{\rm sat}(q)\right\}.
\end{equation}
When the inversion contours for $x$ and $x+z$ are chosen separately,
the bound for the contribution at each point is
\begin{equation}\label{eq:v9-endpoint-residual}
 v+v^2/2+q/2
 \le a_N h_{\rm sat}(v^2)+a_C h_{\rm sat}(q)+r_*,\qquad v,q\ge0.
\end{equation}

For $D\ne0$, $G=|g_0|+|g_1|$ and $u=|m|$, differentiation gives
\[
 \frac{R_{\mathrm{end}}(\Psi;x,z)}{g_0}
 =r_{\exp}(m)-\frac{mc}{2}(e^m-1)-\frac{c^2}{8}(e^m+1).
\]
From $|e^m-1|/(1+e^{\operatorname{Re}m})\le\min(1,u/2)$, we obtain
\[
 |R_{\mathrm{end}}(\Psi;x,z)|/G\le
 \frac{|r_{\exp}(m)|}{1+e^{\operatorname{Re}m}}
             +\min(uq/2,u^2q/4)+q^2/8.
\]
For $q<1$, each value $v=|a_j|$ satisfies $|u-v|\le q/2$. If $v\le1$, the bound $|r_{\exp}(m)|/(1+e^{\Re m})\le u^4/24$, together with
$u^2q/4\le u^4/16+q^2/4$ and $u^4\le27v^4/8+27q^4/16$, yields $|R_{\mathrm{end}}|/G\le a_Nv^4+a_Cq^2$.
If $v\ge1$, then $v\ge u-q/2>0$. The choice of $a_C$ makes
$a_N(u-q/2)^2+a_Cq^2-(27u^2/50+uq/2+q^2/8)$ a perfect square. Thus \eqref{eq:v9-H054} implies $|R_{\mathrm{end}}|/G\le a_Nv^2+a_Cq^2$. Averaging with weights $|g_j|/G$ proves \eqref{eq:v9-scalar-defect} for $q<1$.

For $q\ge1$, direct differentiation supplies the upper bound
$\sum_{j=0}^1|g_j|\{v_j+v_j^2/2+q/2\}$.
Completion of squares proves
\[
 v+v^2/2-a_Nh_{\rm sat}(v^2)\le
 \begin{cases}1+(16a_N)^{-1},&v\le1,\\[1pt]
 [4(a_N-1/2)]^{-1},&v\ge1.
 \end{cases}
\]
Both bounds are at most $[4(a_N-1/2)]^{-1}\le a_C-1/2$, which proves
\eqref{eq:v9-scalar-defect} for $q\ge1$. Adding
$q/2-a_C h_{\rm sat}(q)\le(16a_C)^{-1}$ proves \eqref{eq:v9-endpoint-residual}.
\smallskip\noindent\emph{Choosing the contours.}
An increment from $x$ to $x+z$ has endpoints $x_j=x+jz$ and associated scales
$v(x_j)=(1+2\|A(x_j-c)\|^2/h)^{1/2}$ for $j=0,1$.
At $x_j$ we write $w=x_j-c$, $v=v(x_j)$, $\mu=w^TAw+h\tr A$,
$L=|\mu-r|/(hv)$, $u_e=|z^TAw|/(hv)$ and $q_e=z^TAz/(hv)$. The contour is
common if $u_e+3q_e\le2$ at either $x_j$. Otherwise we choose it separately at each point.

If $u_e+3q_e\le2$ at $x_j$, then
$|\mu_1-\mu_0|\le4hv$ and $\|Az\|^2/h\le\alpha v$, $\alpha=2/3$.
The reverse triangle inequality gives
$|v(x_1)-v(x_0)|\le\sqrt{2\alpha v_{\max}}$, where
$v_{\max}=\max_{j\in\{0,1\}} v(x_j)$. For each $v=v(x_j)$, the ratio $r_v=v_{\max}/v$
satisfies $r_v-1\le\sqrt{2\alpha r_v/v}$, whence
\begin{equation}\label{eq:heat-endpoint-weight}
 \frac{v_{\max}}v\le R(v)=1+\frac{\alpha}{v}
  +\sqrt{\frac{2\alpha}{v}+(\alpha/v)^2},\qquad
 \omega=\exp\{-L/[\nu R(v)]\},\quad \nu=31.5 .
\end{equation}
Our sign convention is $\sigma(x)=1$ for $x\ge0$ and $-1$ otherwise. The common contour is $s=\eta+i\tau$ with $\eta=-\sigma(\bar\mu-r)/(\nu v_{\max})$, where $\bar\mu$ is the average of the two means. Then $|\eta|v\le1/\nu$ and $\eta(\mu-r)/h\le-L/(R(v)\nu)+4/\nu$ by $-\sigma(b)a\le-|a|+2|a-b|$. With $C(s),\Psi_s$ from Proposition~\ref{ac:prop:heat-hessian}, inversion integrates $e^{-sr/h}/s$ times the averaging error $R_{\mathrm{end}}(\Psi_s;x,z)$, bounded in \eqref{eq:v9-scalar-defect}.

On the separate contours $\eta=-\sigma(\mu-r)/(\nu v)$, and the bound at $x_j$ is $|a_j|+|a_j|^2/2+q/2$. The same contour at a single point, with $\nu_H=26$, is used for the Hessian. Absolute convergence follows from $\|C(s)\|_{\rm op}=O(|\tau|^{-1})$ on the range of $A$ and determinant decay at rate $O(|\tau|^{-\operatorname{rank}(A)/2})$ for positive rank. Differentiation removes the constant residue at zero.

We use the parameters $\theta=1/\nu$, $\kappa=4/(1+2\theta)^2$, $\rho_c=2/(1+2\theta)^3$,
$D_\kappa(\tau)=\det(I_d+\kappa\tau^2A^2)^{-1/4}$, and $W_\tau=\tau^2\|C(i\tau)w\|^2/h$.

For each $x_j$,
\[
 |e^{-sr/h}\Psi_s(w)|
 \le E_* e^{-L/(R(v)\nu)} D_\kappa(\tau)e^{-\rho_c W_\tau},
 \qquad E_* =\exp\{4/\nu+\theta^2/(1-2\theta)\}.
\]
For the centered variable $(w+\sqrt hZ)^TA(w+\sqrt hZ)/h-\mu/h$, expanding the log determinant and bounding $2\eta^2 w^TA^2(I_d-2\eta A)^{-1}w/h$ bounds the log moment generating function by $\eta^2 v^2/(1-2\theta)$. In an eigenbasis of $A$, $w_j$ denotes the coordinate of $w$ corresponding to eigenvalue $\lambda_j$. The quotient $|\Psi_{\eta+i\tau}(w)|/|\Psi_\eta(w)|$ equals the quotient of the determinant moduli times
\[
 \exp\left(-\frac{2\tau^2}{h}\sum\nolimits_{j=1}^d
   \frac{\lambda_j^2 w_j^2}{(1-2\eta\lambda_j)
          [(1-2\eta\lambda_j)^2+4\tau^2\lambda_j^2]}\right).
\]
Since $1-2\eta\lambda_j\in[1-2\theta,1+2\theta]$, these factors are bounded by $D_\kappa$ and $e^{-\rho_cW_\tau}$. Choosing the inversion contour separately at each $x_j$ produces the weight $e^{-L/\nu}$ without the factor $e^{4/\nu}$. The residual $r_*$ in \eqref{eq:v9-endpoint-residual} is needed only when $u_e+3q_e>2$. Its indicator satisfies
\[
  \Ind _{\{u_e+3q_e>2\}}\le\tfrac16h_{\rm sat}(\xi^2)+9h_{\rm sat}(\zeta/v),\qquad
  \xi=\frac{|z^{T} Aw|}{\sqrt h\sqrt{9a+\|Aw\|^2}},
  \quad \zeta=z^{T} Az/h .
\]
Indeed $\Ind_{\{u_e+3q_e>2\}}\le h_{\rm sat}(u_e^2)/3+h_{\rm sat}(3q_e)$. For $3q_e\ge1$, the second term is at least one. Otherwise the event implies $u_e>1$, and $4<(u_e+3q_e)^2\le4\{u_e^2/3+(3q_e)^2\}$ by the Cauchy--Schwarz inequality. The claim follows from $u_e\le\xi/\sqrt2$ and $h_{\rm sat}(3q_e)\le9h_{\rm sat}(q_e)$.
On a contour chosen for $x_j$ alone, we use $k_*=\kappa\rho_c/2$.
The inequalities $\det(I_d+\kappa\tau^2 A^2)\ge1+\kappa\tau^2$,
$W_\tau\ge\tau^2\|Aw\|^2/[h(1+4\tau^2)]$, and $e^x\ge1+x$ yield
$D_\kappa e^{-\rho_cW_\tau}\le(1+k_*\tau^2v^2)^{-1/4}$ by reciprocal
fourth powers. After $s_0=\tau v$, omitting $e^{-L/\nu}$, the frequency
integral is bounded by
\[
 \int_0^{1/8}\frac{ds_0}{\sqrt{\nu^{-2}+s_0^2}}
 +\int_{1/8}^{\infty}\frac{ds_0}{s_0(1+k_*s_0^2)^{1/4}}
 =I_{\mathrm{end}},
\]
where
\[
 I_{\mathrm{end}}=\operatorname{arsinh}(\nu/8)+\operatorname{arctanh}(v_*)
                           +\arctan(v_*),\qquad
 v_*=(1+k_*/64)^{-1/4}.
\]

\smallskip\noindent\emph{Resolvent bounds at low and high frequencies.}
For $h\ge9000a$ we use $\epsilon=9a/h\le\epsilon_0=10^{-3}$ and $T=423/4000$. Below $T$ the expansion is $C(s)=\sum_{j=0}^\infty(2s)^jA^{j+1}$, with weights bounded by powers of $2\sqrt{T^2+\theta^2}$. Above $T$ the expansion is $C(s)=\sum_{j=0}^\infty(2\eta)^j C(i\tau)^{j+1}$. The corresponding constants are
\begin{align*}
 c_*&=\frac{\rho_c}{1+4T^2},&
 W_{\mathrm{lo}}&=(1-2\sqrt{T^2+\theta^2})^{-1},&
 W_{\mathrm{hi}}&=(1-2\theta)^{-1},\\
 K&=2\sqrt{1+(\theta/T)^2},&
 c_{\rm conv}&=1099/1000 .
\end{align*}
At low frequencies the relevant quantities are $B_j^{\mathrm{lo}}=A^{j+1}$ and $z_0=\|Aw\|^2/h$.
Since $\|B_j^{\mathrm{lo}}w\|\le\|Aw\|$, the squared normalization factor $9a+\|B_j^{\mathrm{lo}}w\|^2$ is
at most $h(\epsilon+z_0)$, the exponential factor is at most
$e^{-c_*\tau^2z_0}$, and $|s|\le\tau+\theta/\sqrt{1+2z_0}$.

At high frequencies the normalized matrices are $B_j^{\mathrm{hi}}=C(i\tau)^{j+1}/\|C(i\tau)\|_{\mathrm F}$.
Then $\|B_j^{\mathrm{hi}}\|_{\mathrm F}\le1$ and
$\|B_j^{\mathrm{hi}}w\|\le\|C(i\tau)w\|/\|C(i\tau)\|_{\mathrm F}$.
With $q_\tau=\tau\|C(i\tau)\|_{\mathrm F}$, the product of $\|C(i\tau)\|_{\mathrm F}\sqrt{(9a+\|B_j^{\mathrm{hi}}w\|^2)/h}$ and $2|s|$ is at most
$K\sqrt{\epsilon q_\tau^2+W_\tau}$. For real increments the common real
eigenbasis implies $|z^TB_j^{\mathrm{hi}}z|\le z^T|B_j^{\mathrm{hi}}|z$.

Replacing $h_{\rm sat}(x^2)$ on $[\sqrt3/2,3\sqrt3/4]$ by the
common tangent $\ell(x)=3\sqrt3\,x/2-27/16$ produces a convex minorant.
On that interval $x^4/\ell(x)$ increases to $x=1$ and $x^2/\ell(x)$
decreases thereafter, so the maximal ratio is $1/\ell(1)<c_{\rm conv}$.
Jensen's inequality and rescaling yield, for $p_j,x_j\ge0$ and
$0<W=\sum_{j\in J}p_j<\infty$ on finite or countable $J$,
\[
 h_{\rm sat}\bigl((k_0\textstyle\sum_{j\in J}p_j x_j)^2\bigr)
 \le c_{\rm conv}\max(k_0^2W,k_0^4W^3)\textstyle\sum_{j\in J}p_j h_{\rm sat}(x_j^2).
\]
Likewise, the function equal to $x^2$ up to $1/2$ and $x-1/4$ thereafter defines a convex minorant of $h_{\rm sat}$ with ratio at least $3/4$. Jensen's inequality and rescaling lead to the factor $(4/3)\max(k_0,k_0^2W)$, bounded by $(4/3)(k_0+k_0^2W)$.

For $\epsilon\le1$, the integrals on $[0,T]$ of $|s|(1+z_0)e^{-c_*\tau^2z_0}$ and $|s|^3(1+z_0)^2 e^{-c_*\tau^2z_0}$ are bounded respectively by
\begin{align*}
 I_1&=T^2/2+(2c_*)^{-1}+\theta T+
                      \frac{\theta\sqrt\pi}{2\sqrt{2c_*}},\\
 I_3&=\frac1{2c_*^2}+\frac{T^2}{c_*e}+\frac{T^4}4
       +\theta T^3+\frac{3\theta T^2}{2\sqrt{c_*e}}
       +\frac{3\theta\sqrt\pi}{4\sqrt2\,c_*^{3/2}}\\[-3pt]
 &\quad+3\theta^2\left(\frac{T^2}2+\frac1{4c_*}\right)
             +\theta^3\left(T+\frac{\sqrt{2\pi}}{8\sqrt{c_*}}\right).
\end{align*}
For $I_1$, $(1+z)/\sqrt{1+2z}\le1+\sqrt{z/2}$ at $z=z_0$.
For $I_3$, expansion of $(\tau+\theta/\sqrt{1+2z})^3$ uses
$ze^{-c_*\tau^2z}\le(ec_*\tau^2)^{-1}$, Gaussian integration on
$[0,\infty)$, and the bounds
\[
 \frac{(1+z)^2}{\sqrt{1+2z}}\le1+\sqrt{2z}+z^{3/2}/\sqrt2,\quad
 \frac{(1+z)^2}{1+2z}\le1+z/2,\quad
 \frac{(1+z)^2}{(1+2z)^{3/2}}\le1+\sqrt{2z}/4 .
\]
The low-frequency linear and quadratic coefficients are therefore
\[
 L_N=W_{\mathrm{lo}}c_{\rm conv}(4W_{\mathrm{lo}} I_1+16W_{\mathrm{lo}}^3 I_3),\qquad
 L_C=(4/3)W_{\mathrm{lo}}\{2T+4W_{\mathrm{lo}}(T^2/2+\theta T)\}.
\]
The low-frequency matrices $A^{j+1}$ are fixed. For each $j$ the saturated increment can therefore be taken outside the frequency integral, which is bounded uniformly in $z_0$ before expectation.

For high frequencies the integrals of
$D_\kappa$, $q_\tau^2 D_\kappa$, $q_\tau^4 D_\kappa$ against
$d\tau/\tau$ on $[T,\infty)$ are bounded by
\[
 I_0=\operatorname{arctanh}(v_T)+\arctan(v_T),\quad
 v_T=(1+\kappa T^2)^{-1/4},\qquad I_2=2/\kappa,\quad I_4=8/\kappa^2 .
\]
The bound $\det(I_d+\kappa\tau^2A^2)\ge1+\kappa\tau^2$ establishes the bound for $I_0$. With $Q_\tau=\sum_{j=1}^d\kappa\tau^2\lambda_j^2/(1+\kappa\tau^2\lambda_j^2)$, the bounds $I_2,I_4$ follow by integration using $\kappa q_\tau^2\le Q_\tau\le-4\log D_\kappa$ and $-dD_\kappa/d\log\tau=Q_\tau D_\kappa/2$. The convex minorant and $\int_T^\infty D_\kappa q_\tau\,d\tau/\tau\le\sqrt{I_0I_2}$ determine the quadratic coefficient
\[
 H_C=(4/3)W_{\mathrm{hi}}\{K\sqrt{I_0I_2}+W_{\mathrm{hi}} K^2I_2\}.
\]
For the linear term, with integration measure $d\tau/\tau$, we use the coefficients
$A_*=c_{\rm conv} W_{\mathrm{hi}}K^2$, $B_*=c_{\rm conv} W_{\mathrm{hi}}^3 K^4$.
The factor
$\max(A_* V,B_* V^2)e^{-\rho_c W_\tau}$, with $V=\epsilon q_\tau^2+W_\tau$,
is at most
\[
 B_*\{(1+\zeta_0^{-1})\epsilon_0^2q_\tau^4+
                4(1+\zeta_0)/(\rho_c^2 e^2)\},\qquad \zeta_0=\epsilon_0.
\]
Young's inequality bounds the term proportional to $V^2$. For the term proportional to $V$, the bound $W_\tau e^{-\rho_c W_\tau}\le1/(\rho_c e)$ and completion of the square
in $\epsilon_0q_\tau^2$ reduce the claim to
\[
 \frac{(\rho_c A_*/B_*)^2}{4(1+\zeta_0^{-1})}
     +\frac{\rho_c A_*}{e B_*}\le 4(1+\zeta_0)e^{-2}.
\]
The left side is below $0.13$ and the right side exceeds $0.54$. Thus the integrated coefficient of the linear term at high frequencies is at most
\[
 H_N=W_{\mathrm{hi}}B_*\{(1+\zeta_0^{-1})\epsilon_0^2 I_4+
                 4(1+\zeta_0)I_0/(\rho_c^2e^2)\}.
\]

We integrate \eqref{eq:v9-scalar-defect} on the common contour and \eqref{eq:v9-endpoint-residual} on the separate contours. With the weight
$\omega$ evaluated at $x_j$ as in \eqref{eq:heat-endpoint-weight}, the upper bounds for the
coefficients of the linear term and of the two quadratic terms $\zeta$
and $\zeta/v$ are, respectively,
\begin{equation}\label{ind:eq:fourier-endpoint-coefficients}
 \frac{E_*}{\pi}
 \begin{pmatrix}a_N(L_N+H_N)+r_*I_{\mathrm{end}}/6\\a_C(L_C+H_C)\\9r_*I_{\mathrm{end}}\end{pmatrix}
 <10^{-3}\begin{pmatrix}8252\\6802\\23246\end{pmatrix}
 \quad\text{componentwise}.
\end{equation}
At $\nu=31.5$, $T=423/4000$, the bounds use outward enclosures
of width $10^{-12}$, using bisection for roots, Taylor's series with a geometric
tail for exponentials, the alternating series on $|x|\le1/2$ after
range reduction for arctangents, and $2\operatorname{arctanh}((x-1)/(x+1))$
for logarithms. Exchangeability cancels the factor $1/2$ in
\eqref{ni:eq:replacement-functional} against the two terms at $x_0$ and $x_1$.
For the weight $\omega$ in \eqref{eq:heat-endpoint-weight} and $s\ge1$,
\[
 \Pp(v\le s)\le D_++\sqrt{e/2}\,\sqrt h\sqrt{s^2-1}.
\]
The event is an ellipsoid or a limit of ellipsoids. Its Gaussian probability is bounded by Markov's inequality with $t=1/[h(s^2-1)]$ for $s>1$, using $\E[\exp(-t\|A(Z-c)\|^2)]\le\det(I_d+2tA^2)^{-1/2}\le(1+2t)^{-1/2}$.
For $j=1,2$,
$0\le\partial_{\log R}e^{-jL/(\nu R)}\le1/e$ and
$(\log R)'(s)=-\sqrt\alpha/[s\sqrt{2s+\alpha}]$. Integration shows that, for $v_1>1$,
\[
 \omega^j\le e^{-jL/(\nu R(v_1))}
    +\frac1e\int_1^{v_1}
    \frac{\sqrt\alpha\,\Ind_{\{v\le s\}}}{s\sqrt{2s+\alpha}}\,ds .
\]
The first term is bounded by \eqref{exp:eq:heat-profiles} with
$I=\nu R(v_1)/j$ and the constants in \eqref{ind:eq:adaptive-weight}. Applying the preceding probability
bound and $\sqrt{s^2-1}\le s$ to the integral yields
$\E[\omega^j]\le 2\bar D+d_jD_++c_j\sqrt h$, where
\begin{equation}\label{ind:eq:heat-weight}
 d_j=\frac1e\log\frac{R(1)}{R(v_1)},\qquad
 c_j=2\sqrt{2C_*}\,I+C_{\mathrm{int}}\sqrt{2I+I^2/2}
  +\sqrt{\frac{\alpha}{2e}}\big(\sqrt{2v_1+\alpha}-\sqrt{2+\alpha}\big).
\end{equation}
For $(j,v_1)=(1,192),(2,96)$, evaluation shows that $10^3(d_1,d_2)<(375,363)$ and $(c_1,c_2)<(89.4,47.9)$ componentwise.

\smallskip\noindent\emph{Hessian of the Gaussian convolution.}
For the outer-product and trace terms we use a contour chosen separately at each point, with $\nu=\nu_H=26$, $T=T_H=59/500$ and $E_H=\exp\{\theta^2/(1-2\theta)\}$.

In \eqref{ac:heat-hessian}, polarization with
$(B_j^{\mathrm{lo}}\pm B_k^{\mathrm{lo}})/2$ or
$(B_j^{\mathrm{hi}}\pm B_k^{\mathrm{hi}})/2$ bounds the total weight by
$2W_{\mathrm{lo}}^2$ or $2W_{\mathrm{hi}}^2$, respectively.
The common real eigenbasis permits \eqref{exp:marked-bound} also above $T$.
Retaining $\epsilon_0$ below $T$ gives
\[
 I_{1,H}=\epsilon_0 T^2/2+(2c_*)^{-1}
         +\theta\epsilon_0 T+\theta\sqrt\pi/(2\sqrt{2c_*}).
\]
At high frequencies we use
$(\epsilon q_\tau^2+W_\tau)e^{-\rho_cW_\tau}
\le\epsilon_0 q_\tau^2+1/(\rho_c e)$ and $|s|/\tau\le K/2$.
The sum of the low- and high-frequency bounds for the outer-product term is the coefficient
\begin{equation}\label{ind:eq:fourier-hessian-coefficients}
 M_H=\frac{8E_H}{\pi}\left\{
 W_{\mathrm{lo}}^2 I_{1,H}+(K/2)W_{\mathrm{hi}}^2(\epsilon_0 I_2+I_0/(\rho_c e))\right\}.
\end{equation}
For a fixed matrix the contribution from the trace term of the Hessian is bounded by $\sqrt{a\E[\omega_H^2]}$, where $\omega_H=e^{-L_{E,h}(S_n)/\nu_H}$. Its coefficients are at most $2W_{\mathrm{lo}}$ below $T$ and $4W_{\mathrm{hi}}$ above $T$ after splitting real and imaginary parts. Integrating $q_\tau$, we obtain
\[
 M_{\rm tr}=(E_H/\pi)\{2W_{\mathrm{lo}}T+4W_{\mathrm{hi}}\sqrt{I_0I_2}\} .
\]
Substitution verifies $10^3(M_H,M_{\rm tr})<(4001,2026)$ componentwise. At $I=\nu_H/2$, \eqref{exp:eq:heat-profiles} bounds the coefficient of $\sqrt h$ for $\E[\omega_H^2]$ by $32.52$.

The outer-product contribution is at most $M_H(U_1\sqrt{ae_{H,B}}+U_0a)/h$, and the trace contribution is at most $M_{\rm tr}\sqrt{ae_{H,B}}/h$. Adding half their sum to the three contributions from the averaging error in \eqref{ni:eq:replacement-functional} proves \eqref{exp:heat-generator}.
\end{proof}

\subsection{Evaluation of the accumulated error and the smoothing coefficients}\label{ni:app:integral}
We take $q=1+10^{-4}$, $v_0=1/2300$, and $k=92$. The nonnegative coefficients
$b_{\rm end},b_0,\ldots,b_4,s_0,s_1,s_T$ satisfy
\[
 b_{\rm end}\le6.2,\quad
 (b_0,\ldots,b_4)\le(19.01,36.32,32,10.03,1.66),\quad
 (s_0,s_1,s_T)\le(17.5,16.5,1.25)
\]
componentwise. For $t>0$, we set
\begin{equation}\label{ind:eq:base}
 \begin{aligned}
 F(t)&=b_{\rm end}+\sum\nolimits_{j=0}^4\frac{b_j t^{-1-j/2}}{1+j/2},\\
 K_{\rm base}&=\max\{130,\ 36s_0,\ 36s_1+s_T F(36^2v_0)\}.
 \end{aligned}
\end{equation}
For $0<y\le v_0$, $b\ge0$, $J_b(y)$ is the right side of
\eqref{exp:adaptive-generator} at $(a,D_+,\bar D)=(y^2,868y,805y)$
and $t=(ky)^2(1+b)$. At $b\ge9000y^2$, $H_b(y)$ is the right side of
\eqref{exp:heat-generator} at the same parameters and $h=b$. We set
\[
 B_y(b)=
 \begin{cases}
 J_b(y),&0\le b<9000y^2,\\
 \min\{J_b(y),H_b(y)\},&b\ge9000y^2,
 \end{cases}\qquad
 \Lambda=\{1/2,5/8,3/4,7/8,1,5/4,2\}.
\]
The numerical quantity used in smoothing is
\begin{equation}\label{ni:eq:scalar-smoothing-bound}
 H_{\rm sm}=\sup_{0<y\le v_0}\min_{\lambda\in\Lambda}
 \left\{F(\lambda)+\frac{1}{2y}\int_0^{\lambda y}
                     B_y(b)\frac{db}{1+b}\right\}.
\end{equation}
For $\kappa=9$, $m_+=1.96$, $m_-=1.94$, and $\tau=121/200$,
$J,K$ and $S_\pm$ are given by \eqref{gm:eq:JK} and
\eqref{ind:eq:smoothing-coefficients}. We write
\begin{equation}\label{ind:eq:one-sided-inputs}
 A=H_{\rm sm}+k S_+,\qquad B=H_{\rm sm}+kS_-,\qquad
 L=k(J+K),\qquad \lambda_\pm=2\overline\Phi(m_\pm).
\end{equation}
\begin{equation}\label{ind:eq:average}
 K_{\rm av}=\max\left\{\frac{A+L}{2-\lambda_+},
                    \frac{A+B}{2-\lambda_+-\lambda_-}\right\}.
\end{equation}

\begin{lemma}[Numerical bounds for the induction]\label{ni:lem:integral-constants}
With the quantities above, $K_{\rm base}<803.38$ and
\[
 H_{\rm sm}<443.72,\qquad A<824.84,\qquad B<690.45,\qquad L<721.29 .
\]
At $M=798.55$, $\lambda_+M<39.93$ and $\lambda_-M<41.84$.
In particular, $K_{\rm av}\le M$, $\sqrt q M<805$, and
$\sqrt q\max\{A+\lambda_+M,L,B+\lambda_-M\}<864.84$.
\end{lemma}

\begin{proof}
\emph{The integral in \eqref{ni:eq:scalar-smoothing-bound}.}
The coefficient bounds above and \eqref{ind:eq:base} imply
$K_{\rm base}<803.38$. We use $C=868$ and $M=805$. Substitution $z=b/y^2$ turns
the integral term of \eqref{ni:eq:scalar-smoothing-bound} into
$\frac12\int_0^{\lambda/y}yB_y(y^2z)\,dz/(1+y^2z)$.
By homogeneity the first two convolution inputs to $P$, after multiplying by $y$, are
\[
 \frac{\min(1/y,2M+d_1 C+c_1\sqrt z)}{z^2},\qquad
 \frac{\sqrt{\min(1,y(2M+d_2 C+c_2\sqrt z))}}z .
\]
For $2^{-40}\le y\le1/2300$, each dyadic $y$-interval has
four equal parts, truncated at $1/2300$. The $z$-partition uses $[0,1/16]$ and
$512$ equal parts of each subsequent dyadic interval, adding $9000$ as an
endpoint. On each rectangle the expansion of $P$ has nonnegative linear
terms and geometric means. Increasing numerator arguments take their upper
endpoints, increasing denominator arguments their lower endpoints. For each
$\lambda$, the upper sum ends at $\lambda/y_{\rm left}$ with a truncated
last interval. After adding $F(\lambda)$ and minimizing over $\lambda$,
bisection of intervals with bound $\ge443.72$ terminates within $146$
$y$-intervals, using Appendix~\ref{ni:app:pointwise}.
For $0<y\le Y=2^{-40}$ we instead take $\lambda=1$ and split at $b=z_0y^2$,
with $z_0=90000$. On $0\le b\le z_0y^2$ we use $f_0=\sqrt{1+z_0Y^2}$.
Integrating the three arguments of $J$ against $db/[2y(1+b)]$ on this range, we obtain
\[
 x=\frac{z_0(2M+\alpha_1 kf_0)}{2k^4},\qquad
 v=\frac{z_0\sqrt{(2M+\alpha_2 kf_0)Y}}{2k^2},\qquad
 w=\frac{z_0Y}{2k^2}.
\]
By concavity and homogeneity, we obtain $J(x,v,w)<105$ as a bound for the
integrated error on the first interval. On $z_0y^2\le b\le y$, the following
three functions bound the integrals for the Gaussian convolution.
\begin{align*}
 X(c,d)&=\tfrac12(c/z_0+2d/\sqrt{z_0}),&
 W&=\tfrac12Y\log(1/(z_0Y)),\\
 V(c,d)&=\tfrac12\{\sqrt{cY}\log(1/(z_0Y))+4\sqrt d\,Y^{1/4}\}.
\end{align*}
Against $db/(2y)$ the respective integrands for $X,W,V$ are
$y^2(cy+d\sqrt b)/b^2$, $y^2/b$, and $y\sqrt{cy+d\sqrt b}/b$.
Extending the integral for $X$ to infinity gives its upper bound. For $V$ we use
$\sqrt{cy+d\sqrt b}\le\sqrt{cy}+\sqrt d\,b^{1/4}$.
Since $w^\alpha\log(1/(z_0w))$ increases on $(0,Y]$ for
$\alpha=1/2,1$, the integrated inputs to $P$ in \eqref{exp:heat-generator}
are at most $x=X(2M+d_1 C,c_1)$, $v=V(2M+d_2 C,c_2)$ and $W$.
The integrated values of $b_{\rm heat}$ and $B_g$ are at most $8x+2v$
and $8X(C,\sqrt\pi/2)+4V(C,\sqrt\pi/2)$, respectively. The
Hessian terms use $V(2M,C_{\mathrm{band}}(13))$ and $W$. Substitution
in \eqref{exp:heat-generator} bounds the contribution by less than $118$ on this interval.
Since $F(1)<70$, the total for $y\le Y$ is less than $293$.

\emph{One-sided smoothing coefficients.}
To evaluate \eqref{ind:eq:one-sided-inputs}, we bound the tail integrals
for $S_\pm$ up to $11$ on intervals of length $10^{-4}$, using the
normal density at the left endpoint and $w_\pm$ at the right.
Beyond $11$, the bound follows from $w_+(t)+w_-(t)+2\le5t$ and
$\int_{11}^\infty t\varphi_1(t)\,dt=\varphi_1(11)$. With $H_{\rm sm}<443.72$, these sums in \eqref{ind:eq:one-sided-inputs}
imply $A<824.84$, $B<690.45$ and $L<721.29$.
At $M=798.55$ the same tail sums establish $\lambda_+M<39.93$ and
$\lambda_-M<41.84$. Thus $A+\lambda_+ M<864.77$ and
$\max\{L,B+\lambda_-M\}<732.29$. Their average is below $M$, which
by \eqref{ind:eq:average} implies $K_{\rm av}\le M$. The remaining bounds
follow on multiplying by $\sqrt q$.
\end{proof}

\subsection{Smoothing with a compactly supported derivative}\label{ni:app:cutoff}

\begin{remark}\label{ni:rem:cutoff}
For each fixed $d$ and $0<y\le1/2300$, the smoothing distribution used to
define the variable-width smoothed indicator can have a smooth density of
compact support.
The resulting fourth-moment bound still has coefficient at most $864.84$.
\end{remark}

\begin{proof}[Proof of Remark~\ref{ni:rem:cutoff}]
For fixed $d,y$, we use a smooth $0\le\chi\le1$ equal to one on $[0,1]$
and zero on $[2,\infty)$. We assign to $(Z,Z_0)$ on the right of
\eqref{gm:eq:mixture} the radial density proportional to
$\varphi_{d+1}(x)\chi(\|x\|^2/R^2)$.
If $k_R,\Phi_R$ denote its first marginal density and c.d.f., rotational
invariance identifies $\Phi_R(-u)$ as the left-hand side. The convolution and terminal
Gaussian comparison bounds then apply.

By the product rule and Gaussian tail decay the joint densities converge
in every Schwartz seminorm. By marginalization, we therefore obtain, for all $m\ge0$,
\[
 \max_{0\le j\le3}\sup_{u\in\R}(1+|u|)^m
       |k_R^{(j)}(u)-\varphi_1^{(j)}(u)|\longrightarrow0,\quad R\to\infty.
\]
The coefficients in Appendix~\ref{ni:app:pointwise} are linear in these
derivatives, with polynomial factors in $u$ of degree at most four.
Since $\omega(u)\ge(1+|u|)^{-2}$, convergence is uniform after division
by $\omega$. The weighted arithmetic--geometric mean inequality bounds the unit-scale
fourth-derivative perturbation by
$o(1)\omega(U)(a_y^4+\eta^4)$, with the analogous bounds at orders one
and two.

For $R$ sufficiently large, the remainder and Hessian bounds increase
by a factor at most $1+10^{-8}$ and
$\|\Phi_R-\Phi\|_\infty<10^{-8}y$. The one-sided smoothing errors
increase by at most $2\cdot10^{-8}y$ from the latter perturbation.
The total increase in $A,B$ in \eqref{ind:eq:one-sided-inputs} is
less than $10^{-5}$ each, so $M=798.55$ still bounds
the two ratios in \eqref{ind:eq:average}, and
$\sqrt q\max\{A+\lambda_+ M,L,B+\lambda_- M\}<864.84$.
\end{proof}

\section{Taylor bounds and smoothing estimates for ellipsoid indicators}
\label{sp:section}
For Gaussian convolutions of ellipsoid indicators, we bound Taylor
remainders in the spatial argument and their derivatives with respect to
the covariance. We also bound the ellipsoid distance in terms of the distance
after Gaussian convolution and estimate the Taylor remainder for the
variable-width indicator.
For any $T$ with finite fourth moment, we use
$M_4^{\mathrm w}(T)=\sup_{H\in\mathcal Q_d}\E[(T^THT)^2]=M_4(T)$, extending the same definition to nonisotropic increments. Then $M_4^{\mathrm w}(tT)=t^4 M_4^{\mathrm w}(T)$, and evaluating the moment at $H=I_d/\sqrt d$ gives the lower bound
\begin{equation}\label{sp:eq:A-lower}
 M_4^{\mathrm w}(T)\ge \frac{\E[\norm T^4]}{d}.
\end{equation}
For isotropic $T$, Jensen's inequality implies $\E[\norm T^4]/d\ge d$.
For independent centered $X_i$ with $\Cov(X_i)=I_d$, the coefficients for a common supremum and for separate suprema are
\begin{equation}\label{sp:eq:separate-pooled}
 \begin{aligned}
 a_{\rm pool}&=\frac1{n^2}\sup_{H\in\mathcal Q_d}
                   \sum_{i=1}^n\E[(X_i^THX_i)^2],\\
 a_{\rm sep}&=\frac1{n^2}\sum_{i=1}^n
                   \sup_{H\in\mathcal Q_d}\E[(X_i^THX_i)^2].
 \end{aligned}
\end{equation}
Thus $a_{\rm pool}=\overline M_4^{\mathrm w}(X_1,\ldots,X_n)/n$. By \eqref{sp:eq:A-lower},
$d/n\le a_{\rm pool}\le a_{\rm sep}$, with equality in the upper bound for
i.i.d.\ summands. We write $S_n=n^{-1/2}\sum_{i=1}^n X_i$ and $Z\sim\mathcal N(0,I_d)$.

\subsection{Fourier estimates and fourth-moment Taylor bounds}

For a smooth $F$, the third-order Taylor remainder is
\[
 R_3F(x,t)=F(x+t)-F(x)-\partial_tF(x)
                  -\tfrac12\partial_t^2F(x)-\tfrac16\partial_t^3F(x).
\]

\begin{lemma}[Fourier integrals for Gaussian quadratic forms]\label{sp:lem:fourier-integrals}
For $A\succeq0$, $x\in\R^d$ and $s>0$, we write
\[
 C_s=A(I_d-2isA)^{-1},\quad
 w(s)=\det(I_d+4s^2A^2)^{-1/4},\quad
 f(s)=s^2\norm{C_s}_{\mathrm F}^2,\quad
 u(s)=s\norm{C_sx}.
\]
The determinant bounds are
\begin{equation}\label{sp:eq:frequency-integrals}
 \int_0^\infty w(s) f(s)^k\frac{ds}{s}\le\frac{\Gamma(k)}2,\quad k\ge1,
 \qquad
 \int_0^\infty w(s) f(s)^{3/4}\frac{ds}{s}\le\frac\pi4,
 \qquad
 \int_0^\infty w(s) f(s)^{1/2}\frac{ds}{s}<\frac43.
\end{equation}
For $A\ne0$, the first integral equals $1/2$ at $k=1$. For $c>0$,
\begin{equation}\label{fr:eq:real-Ik}
 \int_0^\infty w(s) u(s)^je^{-cu(s)^2}\frac{ds}{s}\le c_jc^{-j/2},
 \qquad (c_1,c_2,c_3,c_4)=\frac1{1000}(1509,1074,1106,1396).
\end{equation}
For $0<\theta\le1$ and $c>0$, we also have
\begin{equation}\label{fr:eq:joint-theta-integrals}
 \int_0^\infty w(s)^\theta f(s)^{3/4}\frac{ds}{s}\le J_\theta,
 \qquad
 \int_0^\infty w(s)^\theta u(s)^3e^{-cu(s)^2}\frac{ds}{s}
       \le c_{\rm int}(\theta)c^{-3/2},
\end{equation}
\begin{equation}\label{fr:eq:joint-theta-mixed}
 \int_0^\infty w(s)^\theta f(s)^{3/4}u(s)^3e^{-cu(s)^2}\frac{ds}{s}
 \le J_\theta\left(\frac3{2e}\right)^{3/2}c^{-3/2},
\end{equation}
where
\[
 J_\theta=\frac{2\sqrt2}{3\theta},\qquad
 c_{\rm int}(\theta)=\frac{\sqrt\pi}{4}
 +\frac2\theta\left(\frac32+\frac\theta4\right)^{3/2}e^{-3/2-\theta/4}.
\]
\end{lemma}
\begin{proof}
The integrals vanish for $A=0$. For $A\ne0$, the eigenvalue formulas for $A$ imply
$dw/d\log s=-2fw$ and $1-w^4\le4f\le-4\log w$. The determinant decreases
from $1$ to $0$. The substitution $y=-\log w$ yields the bound with $\Gamma(k)$
and equality at $k=1$. The next two bounds follow on substituting $z=w$ and using
\[
 \frac{\sqrt2}{8}\mathrm B(1/4,3/4)=\frac\pi4,
 \qquad \int_0^1\frac{dz}{\sqrt{1-z^4}}<\frac43.
\]
For the last integral, $z=\sin t$ and the Cauchy--Schwarz inequality bound its square by
$(\pi/2)\int_0^{\pi/2}(1+\sin^2t)^{-1}\,dt=\pi^2/(4\sqrt2)$.
The substitution $z=w^\theta$ and $4f\ge1-w^\theta$ yield the bound with $J_\theta$.
The bound \eqref{fr:eq:joint-theta-mixed} follows by maximizing $u^3e^{-cu^2}$.

For the other integrals, the case $Ax=0$ is immediate. Otherwise $u>0$ and
$\alpha=d\log u/d\log s$ is a weighted average of
$(1+4s^2\lambda_i^2)^{-1}$ in an eigenbasis of $A$. Thus $\alpha\ge0$ and
$\alpha+4f\ge1$. For $g(t)=t^je^{-t^2}$ and $b=(j/2+\theta/4)^{1/2}$, define
\[
 V(t)=
 \begin{cases}
 \displaystyle\int_t^b g(v)\frac{dv}{v}+2g(b)/\theta,&0\le t\le b,\\
 2g(t)/\theta,&t\ge b.
 \end{cases}
\]
The identity $tg'(t)=(j-2t^2)g(t)$ implies $V\ge2g/\theta$ and $tV'\le-g$.
Hence $-d(w^\theta V(\sqrt c\,u))/d\log s\ge w^\theta g(\sqrt c\,u)$.
Integration bounds the integral of $w^\theta u^je^{-cu^2}$ by $c^{-j/2}V(0)$.
For $j=3$ the full integral $\int_0^\infty t^2e^{-t^2}\,dt=\sqrt\pi/4$
yields $c_{\rm int}(\theta)$. For $\theta=1$ and $1\le j\le4$, the degree-$12$
Taylor upper bound for $e^{-t^2}$ gives
\[
 V(0)\le b^j \sum_{\ell=0}^{12}\frac{(-b^2)^\ell}{\ell!}
                 \left(\frac1{j+2\ell}+2\right)<c_j,
 \qquad b^2=\frac j2+\frac14.
\]
Squaring the middle expression and $c_j$ reduces the strict comparison
to rational arithmetic since $b^2=(2j+1)/4$.
\end{proof}

\begin{lemma}\label{fr:lem:scalar-exponential}
The constants are $a_{\exp}=301/250$ and $b_{\exp}=671/1000$. For $\operatorname{Re}z\le0$,
\[
 |e^z-1|\le\min\{|z|,a_{\exp}|z|^{1/2}\},\qquad
 |e^z-1-z|\le b_{\exp}|z|^{3/2}.
\]
\end{lemma}
\begin{proof}
Integration of $ze^{tz}$ on $[0,1]$ proves $|e^z-1|\le|z|$.
With $w=-z$, both quotients $(1-e^{-w})/w^{1/2}$ and
$(e^{-w}-1+w)/w^{3/2}$ vanish continuously at zero and uniformly at infinity
in the closed right half-plane. The maximum modulus principle on half-disks
and conjugation reduce their squared moduli to $w=ix$, $x>0$.
\[
 \frac{2-2\cos x}x,\qquad
 \frac{x^2+2-2\cos x-2x\sin x}{x^3}.
\]
The first ratio is at most $4/3$ for $x\ge3$. For $x\ge5$, the triangle
inequality bounds the second by $(x+2)^2/x^3\le49/125$.
On $(0,3)$ the derivative of the first ratio has the sign of $x-\tan(x/2)$.
As $\tan t/t$ increases strictly from $1$ to infinity on $(0,\pi/2)$,
there is a unique maximum on $(0,3)$.
The numerator of the second ratio is $N=x^2+2-2\cos x-2x\sin x$. The derivative of this ratio
has the sign of $g=xN'-3N$, where $N'=2x(1-\cos x)$ and
\[
 g'=4x\sin(x/2)\{x\cos(x/2)-\sin(x/2)\}.
\]
Monotonicity of $\tan t/t$ implies that the expression in braces changes sign once from $+$ to
$-$ on $(0,\pi)$, with negative sign through $5$. Hence $g(0)=0$ and $g$
first increases, then decreases. For $N_1(x)=2-2\cos x$, $N_2=N$,
we use $(l_1,l_2)=10^{-5}(233112,293347)$ and $r_j=l_j+10^{-5}$.
Each ratio has derivative signs $+,-$ at $l_j,r_j$ and increasing numerator there.
Its maximum is therefore bounded by $N_1(r_1)/l_1<a_{\exp}^2$ or
$N_2(r_2)/l_2^3<b_{\exp}^2$, respectively.
The degree-$26$ Taylor estimates for sine and cosine verify the signs
and inequalities with errors at $l_j$ and $r_j$ of at most $4^{27}/27!<2\cdot10^{-12}$.
\end{proof}

\begin{lemma}[Exponential remainder through degree three]\label{sp:lem:exponential-r3}
For $a,b\in\mathbb C$ with $\Re b\le0$, we write
$R(a,b)=e^{a+b}-1-a-b-a^2/2-ab-a^3/6$. Then
\begin{align*}
 R(a,b)={}&(e^b-1-b)+a(e^b-1-b)+\tfrac12a^2(e^b-1)
          +\tfrac16a^3(e^b-1)\\
 &+\frac{a^4}{6}\int_0^1(1-v)^3e^{va+b}\,dv.
\end{align*}
For $\operatorname{Re}b\le0$,
\[
 |e^b-1|\le\min\{|b|,2\}\le\sqrt{2|b|},\qquad
 |e^b-1-b|\le\min\{|b|^2/2,2|b|\}\le |b|^{3/2}.
\]
\end{lemma}
\begin{proof}
Taylor's formula for $e^a$ through degree three, multiplied by $e^b$,
proves the identity. The inequalities follow by integrating $be^{tb}$
and $(1-t)b^2e^{tb}$ on $[0,1]$ and using $|e^{tb}|\le1$.
\end{proof}

\begin{lemma}[Uniform Taylor remainder bound under fourth moments]\label{sp:lem:gaussian-r3}
For an ellipsoid $E$, a point $x\in\R^d$, and $Q\succeq\kappa I_d$ with
$\kappa>0$, we write $F_Q(y)=\Pp(y+Z_Q\in E)$, where
$Z_Q\sim\mathcal N(0,Q)$ is independent of the other random variables.
For arbitrary random increments $T_1,\ldots,T_N$, the aggregated moment is
$a_{\rm pool}=\sup_{H\in\mathcal Q_d}\sum_{i=1}^N\E[(T_i^THT_i)^2]$. Then
\begin{equation}\label{sp:eq:global-r3}
 \sum\nolimits_{i=1}^N\E[|R_3F_Q(x,T_i)|]\le\frac35\kappa^{-2}a_{\rm pool}.
\end{equation}

\end{lemma}
\begin{proof}
Whitening multiplies this moment by at most $\kappa^{-2}$. Thus it suffices to consider $Q=I_d$ and $E=\{y:y^TAy\le r\}$ after translation. With $a=2isx^TC_sT$, $b=isT^TC_sT$, and $\Re b\le0$, the
Fourier remainder is $R(a,b)$ from Lemma~\ref{sp:lem:exponential-r3}.
Completing the square in the Gaussian characteristic function yields the estimate
$e^{-2u^2}|e^{va+b}|\le e^{-2(1-v^2)u^2}$.
For the exponents $a_i,b_i$ at $T_i$,
$\sum_{i=1}^N \E|a_i|^4\le16u^4a_{\rm pool}$ and $\sum_{i=1}^N \E|b_i|^2\le fa_{\rm pool}$.
H\"older's inequality in the sum of expectations and Fourier inversion bound the left side of \eqref{sp:eq:global-r3} by $a_{\rm pool}/\pi$ times the integral against $w\,ds/s$ of
\[
 e^{-2u^2}\left(\frac f2+2u f^{3/4}+2u^2f^{1/2}
                +\frac{4\sqrt2}{3}u^3f^{1/4}\right)
 +\frac83u^4\int_0^1(1-v)^3e^{-2(1-v^2)u^2}\,dv.
\]
For $k=1,2,3$, Lemma~\ref{sp:lem:fourier-integrals} implies
\[
 \int_0^\infty w e^{-2u^2}u^k f^{1-k/4}\frac{ds}{s}
 \le d_k:=\{1.4(k/8)^2\}^{k/4}(1/2)^{1-k/4}.
\]
Since $\int_0^1(1-v)^3/(1-v^2)^2\,dv=1-\log2$, the same lemma bounds the last integral term by $(2/3)1.4(1-\log2)$. The coefficient of $a_{\rm pool}$ is at most
\[
 \pi^{-1}\{1/4+2d_1+2d_2+(4\sqrt2/3)d_3+(2/3)1.4(1-\log2)\}<3/5.
\]
The majorants justify inversion and Fubini. For a lower-dimensional ellipsoid,
$F_Q$ vanishes identically because $Q\succ0$.
\end{proof}

\subsection{Third-moment Taylor bounds and covariance derivatives}
A covariance derivative $\partial_Q^k$ acts on symmetric matrix
directions with the spatial argument fixed.
For the Gaussian convolution $F_Q$ in Lemma~\ref{sp:lem:gaussian-r3},
the second-order Taylor remainder is
\[
 R_2F_Q(x,t)=F_Q(x+t)-F_Q(x)-t^T\nabla F_Q(x)
                                  -\tfrac12\partial_t^2 F_Q(x).
\]
\begin{lemma}\label{fr:lem:joint-complex-remainder}
For $T_1,\ldots,T_n$ with finite third moments, we write
\[
 \gamma=\sup_{H\in\mathcal Q_d}
              \sum\nolimits_{i=1}^{n}\E[(T_i^{T}HT_i)^{3/2}].
\]
The $U_i$ are real symmetric random matrices, possibly dependent on $T_i$,
with $\|U_i\|_{\mathrm F}\le\eta$ almost surely. If $Q\succeq\kappa I_d$, then,
uniformly in $x$ and the ellipsoid,
\begin{align}
 \sum\nolimits_{i=1}^{n}\E[|R_2F_Q(x,T_i)|]
       &\le c_{\mathrm{Tay}}\kappa^{-3/2}\gamma,\label{fr:eq:joint-real-R2}\\
 \sum\nolimits_{i=1}^{n}\E[|\partial_QR_2F_Q(x,T_i)[U_i]|]
       &\le c_{\mathrm{Tay},1}\eta\kappa^{-5/2}\gamma,\label{fr:eq:joint-cov-R2-one}\\
 \frac12\sum\nolimits_{i=1}^{n}\E[|\partial_Q^2R_2F_Q(x,T_i)[U_i,U_i]|]
       &\le c_{\mathrm{Tay},2}\eta^2\kappa^{-7/2}\gamma.
       \label{fr:eq:joint-cov-R2-two}
\end{align}
The constants defined in \eqref{eq:frac-real-taylor-coefficient} and
\eqref{fr:eq:derivative-coefficients} are bounded by $877/1000$, $22$ and $107$,
respectively. The pairs may be dependent.
\end{lemma}

\begin{proof}
For $Q=I_d$, a translation puts the ellipsoid in the form $E=\{y:y^T\Lambda y\le r^2\}$ with $\Lambda\succ0$.
For $s>0$ we write
\[
 C=(\Lambda^{-1}-2isI_d)^{-1},\quad A=sCx,\quad u=\|A\|,
 \quad f=s^2\|C\|_{\mathrm F}^2,\quad
 w(s)=\det(I_d+4s^2\Lambda^2)^{-1/4}.
\]
The eigenvalue bounds imply $\|sC\|_{\mathrm{op}}\le1/2$ and $f\le-\log w(s)$.
For a fixed real symmetric direction $U$, we write $Q_z=I_d+zU$ with
$z$ complex near zero. The complex Gaussian density extends $F_{Q_z}$
analytically to $\operatorname{Re}Q_z\succ0$. The corresponding quantities are
\[
 C_z=(\Lambda^{-1}-2isQ_z)^{-1},\quad A_z=sC_zx,
 \quad u_z^2=s^2x^{T}C_z^*\operatorname{Re}(Q_z)C_zx.
\]
The Fourier transform of the quadratic form extends from real $Q_z\succ0$ to
\[
 \det(I_d-2isQ_z\Lambda)^{-1/2}\exp(isx^TC_zx).
\]
Translation by $T$ multiplies this expression by $e^{a+b}$,
where $a=2isx^TC_zT$ and $b=isT^TC_zT$.
For $|z|\|U\|_{\mathrm F}\le\varepsilon<1$, resolvent identities yield
\begin{align}
 u_z^2&\ge a_\varepsilon u^2,
 &a_\varepsilon&=\frac{1-\varepsilon}{(1+\varepsilon)^2},\notag\\
 |T^{T}A_z|
 &\le |T^{T}A|+c_\varepsilon u\|sCT\|,
 &c_\varepsilon&=\frac{2\varepsilon}{1-\varepsilon},
 \label{fr:eq:joint-common-gauges}\\
 |sT^{T}C_zT|
 &\le(1-\varepsilon)^{-1}T^{T}|sC|T.\notag
\end{align}
Indeed $C_z-C=2isC_z zUC$ and $\|sC_zT\|\le(1-\varepsilon)^{-1}\|sCT\|$. Factoring $C_z$ through the complex square root of $C$ proves the last bound because the remaining inverse has norm at most $(1-\varepsilon)^{-1}$. All estimates are pointwise in $(U,T)$.

For $w_z(s)=|\det(I_d-2isQ_z\Lambda)|^{-1/2}$ the ratio $w_z/w$ equals $|\det(I_d+L)|^{-1/2}$, where $L=-2iszUC$, $\|L\|_{\mathrm F}\le\varepsilon$, $|\tr L|\le2\varepsilon\sqrt f$. For $0<\theta<1$, the logarithmic expansion gives
\begin{equation}\label{fr:eq:joint-complex-determinant}
 w_z(s)\le A_{\varepsilon,\theta}w(s)^\theta,
 \qquad
 A_{\varepsilon,\theta}
 =\exp\left\{\frac{\varepsilon^2}{4(1-\varepsilon)}
                  +\frac{\varepsilon^2}{4(1-\theta)}\right\}.
\end{equation}
Indeed, the logarithmic remainder is at most
$\varepsilon^2/[4(1-\varepsilon)]$, and
$\varepsilon\sqrt f\le(1-\theta)f+
\varepsilon^2/[4(1-\theta)]$.

Inverting the matrix yields
$\operatorname{Im}C_z=2sC_z^*\operatorname{Re}(Q_z)C_z\succeq0$.
Thus $\operatorname{Re}b\le0$. Completing the square in
$\operatorname{Im}C_z$ proves
\begin{equation}\label{fr:eq:joint-complex-compatibility}
 e^{-2u_z^2}|e^{va+b}|
       \le e^{-2(1-v^2)u_z^2},\qquad 0\le v\le1.
\end{equation}
Lemma~\ref{sp:lem:fourier-integrals} supplies the bounds
\eqref{fr:eq:joint-theta-integrals} and \eqref{fr:eq:joint-theta-mixed}
for the determinant and shift factors.

Subtracting the second-order Taylor polynomial in $T$ from $e^{a+b}$
leaves
\begin{align*}
 e^{a+b}-(1+a+b+a^2/2)
 ={}&(e^b-1-b)+a(e^b-1)+\tfrac12a^2(e^b-1)\\
 &+\tfrac12a^3\int_0^1(1-v)^2e^{va+b}\,dv.
\end{align*}
The scalar inequalities of Lemma~\ref{fr:lem:scalar-exponential}
and Young's inequality bound the resulting Fourier integrand by
$w_z(s)$ times
\begin{align*}
 &b_0|sT^{T}C_zT|^{3/2}
   +a_0e^{-2u_z^2}|A_z^{T}T|^3 
   +4\int_0^1(1-v)^2e^{-2(1-v^2)u_z^2}
                       |A_z^{T}T|^3\,dv.
\end{align*}
With $A'=|A_z^T T|$ and $B'=|sT^T C_zT|$, the mixed terms before damping
are bounded by $2A'B'+2a_{\exp}(A')^2\sqrt{B'}$. Thus Young's
inequality yields $b_0=b_{\exp}+(4+2a_{\exp})/3$ and $a_0=(2+4a_{\exp})/3$.
The last bound in \eqref{fr:eq:joint-common-gauges} uses the same matrix
$|sC|$ for every $i$. Consequently the definition of $\gamma$ implies
$\sum_{i=1}^n \E|sT_i^TC_zT_i|^{3/2}\le(1-\varepsilon)^{-3/2}\gamma f^{3/4}$.
For the terms involving $|A_z^TT_i|^3$, the resolvent bound separates into two terms by
$(a+b)^3\le(1+t)^2a^3+(1+1/t)^2b^3,\quad a,b,t>0$
and
$\|s^2C^*C\|_{\mathrm F}^{3/2}\le2^{-3/2}f^{3/4}$. Optimizing $t$ after
\eqref{fr:eq:joint-theta-integrals}--\eqref{fr:eq:joint-theta-mixed} yields
\[
 H_{\varepsilon,\theta}
 =\left\{c_{\rm int}(\theta)^{1/3}
 +\left[c_\varepsilon^3 2^{-3/2}J_\theta
                      (3/(2e))^{3/2}\right]^{1/3}\right\}^3.
\]
Finally,
$\int_0^1(1-v)^2(1-v^2)^{-3/2}\,dv=2-\pi/2$.
Fourier inversion therefore proves
\begin{equation}\label{fr:eq:joint-complex-R2-envelope}
 \sum\nolimits_{i=1}^{n}\E[|R_2F_{I_d+zU_i}(x,T_i)|]
       \le C_{\varepsilon,\theta}\gamma
 \quad\text{if }|z|\|U_i\|_{\mathrm F}\le\varepsilon,
\end{equation}
where
\begin{align*}
 C_{\varepsilon,\theta}
 =\frac{A_{\varepsilon,\theta}}\pi
 \bigg\{&b_0(1-\varepsilon)^{-3/2}J_\theta
 +(2a_\varepsilon)^{-3/2}
       [a_0+4(2-\pi/2)]H_{\varepsilon,\theta}\bigg\}.
\end{align*}
Integrability justifies inversion for the finite complex Gaussian
measure. The bound at negative frequencies follows by conjugating the covariance.

At $Q_z=I_d$, the fixed matrices $\operatorname{Re}(A\overline A^T)$
and $|sC|$ in the moment bound yield
\[
 \sum\nolimits_{i=1}^{n}\E[|2iA^TT_i|^3]\le8u^3\gamma,
 \qquad \sum\nolimits_{i=1}^{n}\E[|isT_i^TCT_i|^{3/2}]\le f^{3/4}\gamma.
\]
H\"older's inequality on the sum of expectations of the mixed products
then bounds the remainder by $\gamma$ times the integral against
$w(s)\,ds/(\pi s)$ of
\[
 e^{-2u^2}\{b_{\exp}f^{3/4}+2u f^{1/2}+2a_{\exp}u^2 f^{1/4}\}
 +4u^3\int_0^1(1-v)^2e^{-2(1-v^2)u^2}\,dv .
\]

By Lemma~\ref{sp:lem:fourier-integrals}, the Cauchy--Schwarz inequality for the two mixed
terms and \eqref{fr:eq:real-Ik} for the last term yield the coefficient at $Q=I_d$,
\begin{equation}\label{eq:frac-real-taylor-coefficient}
 c_{\mathrm{Tay}}=\frac1\pi\left\{
  b_{\exp}\frac\pi4+2\sqrt{c_2/8}
  +2a_{\exp}\sqrt{c_4/12}+\sqrt2 c_3(2-\pi/2)\right\}<\frac{877}{1000} .
\end{equation}
For $\eta>0$, Cauchy's formula on $|z|=\varepsilon/\eta$ bounds the
first derivative and half the second derivative by
\eqref{fr:eq:joint-complex-R2-envelope} divided by the radius and its square,
respectively. The choices $(\varepsilon,\theta)=(0.15,0.92),(1/4,7/8)$ yield
\begin{equation}\label{fr:eq:derivative-coefficients}
 c_{\mathrm{Tay},1}=C_{0.15,0.92}/0.15<22,\qquad
 c_{\mathrm{Tay},2}=16C_{1/4,7/8}<107 .
\end{equation}
Both derivatives vanish if $\eta=0$. For general $Q$, whitening transforms $T_i$
to $Q^{-1/2}T_i$ and $U_i$ to $Q^{-1/2}U_iQ^{-1/2}$. Their moment
and direction bounds increase by at most $\kappa^{-3/2}$ and
$\kappa^{-1}$, respectively.
\end{proof}

\begin{lemma}\label{fr:lem:cubic-contraction}
For a real symmetric cubic tensor $M$ and $Q\succeq\kappa I_d$,
\[
 |\langle F_Q^{(3)}(x),M\rangle|
 \le c_{\mathrm{cub}}\kappa^{-3/2}\|M_{(1)}\|_{\mathrm{op}},
\]
where $c_{\mathrm{cub}}<2.4$ is given by \eqref{eq:frac-cubic-coefficient}.
\end{lemma}
\begin{proof}
Whitening reduces to $Q=I_d$. The real map
$u\mapsto M(u,\cdot,\cdot)$ and its complexification have the same
operator norm $\|M_{(1)}\|_{\mathrm{op}}$. Thus
$|M(a,a,a)|\le\|M_{(1)}\|_{\mathrm{op}}\|a\|^3$ and
$|M(a,C)|\le\|M_{(1)}\|_{\mathrm{op}}\|a\|\|C\|_{\mathrm F}$ for complex $a,C$,
where $M(a,C)=\sum_{j,k,l=1}^d M_{jkl}a_jC_{kl}$ uses the bilinear
contraction specified in Notation.
In the preceding Fourier representation at $Q=I_d$, the third derivative
of $e^{ta+t^2b}$ at zero is $a^3+6ab$. Contracting its coefficient
tensor with $M$ bounds the resulting derivative by
\[
 \frac{\|M_{(1)}\|_{\mathrm{op}}}\pi\int_0^\infty
 w(s)e^{-2u^2}(8u^3+12u\sqrt f)\,\frac{ds}{s}.
\]
By \eqref{fr:eq:real-Ik} and the Cauchy--Schwarz inequality, the coefficient is bounded by
\begin{equation}\label{eq:frac-cubic-coefficient}
 c_{\mathrm{cub}}=\frac{8c_3/2^{3/2}+12\sqrt{c_2/8}}{\pi}
 <2.4 .
\end{equation}
Whitening multiplies $\|M_{(1)}\|_{\mathrm{op}}$ by at most $\kappa^{-3/2}$.
\end{proof}

\subsection{Taylor bounds in terms of the normalized level gap}\label{sp:sec:heat}

\begin{lemma}\label{i73:late-profile}\label{sp:lem:heat-localization}
For $E=\{y:(y-c)^TA(y-c)\le r\}$ with $A\succeq0$, $\|A\|_{\mathrm F}=1$,
and $h>0$, we write $R(x,t)=R_3h_{E,h}(x,t)$ and
\[
 L=L_{E,h}(x)=\frac{|(x-c)^TA(x-c)+h\tr A-r|}
                       {\sqrt{h^2+2h\|A(x-c)\|^2}} .
\]
There is a decreasing function $g$ on $(0,\infty)$ such that, with
$g(0)=+\infty$ and $\rho_U=\min\{U,g\}$, the integrals have the bounds
below, where $(u_1,u_2,u_3)=(156,257,414)/1000$.
\[
\begin{array}{c|ccc}
 U&u_1&u_2&u_3\\ \hline
 \text{upper bound for }\int_0^\infty\rho_U(t)\,dt&6.11&8&11.12 .
\end{array}
\]
With $c_d=59d/1000$ and $u_{\mathrm{dif}}=89/125$, every increment
$T$ with finite fourth moment satisfies, for every $x$,
\begin{align*}
 \E[|R(x,T)|]&\le h^{-2}M_4^{\mathrm w}(T)\min\{u_3,c_d,g(L)\},\\
 \E[|R(x,T)-R(x,2T)/8|]&\le h^{-2}M_4^{\mathrm w}(T)\min\{u_{\mathrm{dif}},c_d,3g(L)\}.
\end{align*}
For increments $T_1,\ldots,T_N$, put $w_{\rm heat}=\rho_{u_3}$ and
$a_{\rm pool}=\sup_{H\in\mathcal Q_d}\sum_{i=1}^N \E[(T_i^TH T_i)^2]$,
\begin{equation}\label{sp:eq:heat-local-r3}
 \sum\nolimits_{i=1}^N \E[|R(x,T_i)|]\le a_{\rm pool} h^{-2}w_{\rm heat}(L).
\end{equation}
The function $w_{\rm heat}$ satisfies
\begin{equation}\label{sp:eq:heat-profile-height-mass}
 \sup_{t\ge0} w_{\rm heat}(t)\le u_3,\qquad \int_0^\infty w_{\rm heat}(t)\,dt<11.12.
\end{equation}
For $b>0$ and $D=\DE(W,\mathcal N(m,bI_d))$, we use $U=u_3$, $I=11.12$,
and the constants $C_*=1/4+19/(80\sqrt2)$ from Lemma~\ref{exp:gaussian-inputs}
and $C_{\rm int}=\sqrt{2/\pi}$ from \eqref{gm:eq:interval}. Then
$C_{\rm heat}=2\sqrt{2C_*}\,I+C_{\rm int}\sqrt{2UI+I^2/2}<27.31$.
Applying the Gaussian band estimate \eqref{gm:eq:high-profile} to
$w_{\rm heat}$ proves
\begin{equation}\label{sp:eq:heat-capped-average}
 \E[w_{\rm heat}(L_{E,h}(W))]\le 2UD+C_{\rm heat}\sqrt{h/b}.
\end{equation}
\end{lemma}
\begin{proof}
For $A\succ0$ and $r>0$, the coordinates $w=A^{1/2}(x-c)$ reduce the problem to a ball of squared radius $r'=r$, smoothing covariance $\Lambda=hA$, and increment $\Lambda^{1/2}Y$ with $Y=h^{-1/2}T$. Thus $B=M_4^{\mathrm w}(Y)=h^{-2}M_4^{\mathrm w}(T)$ and
\[
 v^2=\tr\Lambda^2+2w^T\Lambda w,\qquad L=|\|w\|^2+\tr\Lambda-r'|/v .
\]
For $R_s=(I_d-2is\Lambda)^{-1}$, Lemma~\ref{sp:lem:fourier-integrals} at $(A,x)=(\Lambda,\Lambda^{-1/2}w)$ yields the quantities
$u=s\|\Lambda^{1/2}R_sw\|$, $f=s^2\|\Lambda R_s\|_{\mathrm F}^2$ and $D_s=|\det(I_d-2is\Lambda)|^{-1/2}$. As in Lemma~\ref{sp:lem:gaussian-r3}, the exponents $a=2isw^TR_s\Lambda^{1/2}Y$ and $b=isY^T\Lambda R_sY$ satisfy $\E|a|^4\le16Bu^4$ and $\E|b|^2\le Bf$.

\emph{Uniform bounds.}
In $R(a,b)-R(2a,4b)/8$ from Lemma~\ref{sp:lem:gaussian-r3}, the nonintegral terms sum to $F_0(b)+aF_1(b)+a^2F_2(b)/2+a^3(e^b-e^{4b})/6$, where
\[
 F_0=e^b-e^{4b}/8-7/8-b/2,\quad F_1=e^b-e^{4b}/4-3/4,\quad
 F_2=e^b-e^{4b}/2-1/2 .
\]
For $\Re b\le0$ these functions satisfy $|F_i(b)|\le c_i|b|^{2-i/2}$
with $(c_0,c_1,c_2)=(520,1061,1285)/1000$.
On the imaginary axis conjugation reduces the bound to $b=ix$, $x>0$. For $y=x^2$, $|F_0(ix)|^2/x^4=\sum_{n=2}^\infty a_n y^{n-2}$ with
\[
 a_n=\frac{(-1)^n\big[(7-2n)16^n-8\cdot9^n+64n-56\big]}{32(2n)!}.
\]
For $n\ge7$ the absolute value of the bracket lies between $(2n-7)16^n$ and $(2n+1)16^n$. Thus for $y\le9/4$ the tail alternates with successive ratio at most $108/[(2n+1)(2n+2)]$. The sum through $n=7$ is therefore an upper bound. On
$[0,1],[1,2],[2,9/4]$ the degree-five Bernstein coefficients of
$c_0^2-\sum_{n=2}^7 a_n y^{n-2}$ all exceed $1/1000$, by the formula
in Appendix~\ref{exp:quantified-generators}.
For $3/2\le x\le5/2$, $(1-\cos4x)/8\le1/4<1-\cos x$.
Monotonicity of $\sin t/t$ bounds $(1-\cos x)/x^2$ by its value at
$3/2$ and $|\sin x/x-1/2|$ by the larger of its values at $3/2$ and $5/2$, which is below
$0.27$. Thus $|\Re F_0(ix)|/x^2<0.42$ and
$|\Im F_0(ix)|/x^2\le0.27/x+1/(8x^2)<0.24$, which proves
$|F_0(ix)|/x^2<c_0$. For $x\ge5/2$, $(2+x/2)/x^2\le c_0$ suffices.

For $F_1,F_2$, the bound $|F_i(ix)|\le2$ covers $x\ge\pi/2$. For $0<x\le\pi/2$ we write $u=1-\cos x$. Their squared moduli are $u^2(9-10u+3u^2)$ and $2u(1+4u-6u^2+2u^3)$. Since $x=2\arcsin\sqrt{u/2}$ and $\arcsin z\ge z+z^3/6+3z^5/40$, it suffices that $P_1(\sqrt u),P_2(u)\ge0$, where $A=2\sqrt2\,c_1^2$ and
\begin{align*}
 P_1(t)&=A(1+t^2/4+37t^4/480)-t(9-10t^2+3t^4),\\
 P_2(t)&=c_2^2(1+t/6+2t^2/45)-(1+4t-6t^2+2t^3).
\end{align*}
On $[0,1]$, $P_i''\ge0$ and $P_i(t_i)>|P_i'(t_i)|$ at $t_1=0.56$, $t_2=377/1000$. The tangent lines imply $P_i>0$. The maximum principle on half-annuli extends the bounds to $\Re b\le0$, since the moduli of $F_i(b)/(-b)^{2-i/2}$ tend to $1/2,0,1$ at zero and to zero at infinity. Lemma~\ref{fr:lem:scalar-exponential} specifies $a_{\exp},b_{\exp}$ and proves $|e^b-e^{4b}|\le a_{\exp}\sqrt{3|b|}$.

By H\"older's inequality and the completed-square estimate in
Lemma~\ref{sp:lem:gaussian-r3}, both remainder bounds have the form
$(B/\pi)\int_0^\infty D_sG(u,f)\,ds/s$, where
\[
 G(u,f)=e^{-2u^2}\sum\nolimits_{k=0}^3a_k u^kf^{1-k/4}
 +m H(u),\qquad H(u)=\tfrac83u^4\int_0^1(1-t)^3e^{-2(1-t^2)u^2}\,dt .
\]
For one increment and for the difference, respectively,
\[
 (a_0,a_1,a_2,a_3,m)
 = (1/2,2b_{\exp},2,4a_{\exp}/3,1),\quad
 (c_0,2c_1,2c_2,1391/500,3).
\]
For the difference, $m=1+2^4/8$. Diagonalization yields the relations $dD_s/d\log s=-2fD_s$, $d\log u/d\log s\ge(1-4f)_+$ for $u>0$. A decreasing $V\ge0$ suffices if
\[
 V\ge 2G(u,1/4),\qquad 2fV-(1-4f)uV'\ge G(u,f),\quad 0\le f\le1/4.
\]
Indeed, $G/f$ decreases in $f$, so $D_sG\,ds/s\le-d[D_sV(u)]$, also at downward jumps. The integral is at most $V(0)$. At $u=0$, $\int_0^\infty D_sf\,ds/s=1/2$ directly establishes the bound.

For $u\ge6$ we use $V=m(3/1000+4u^{-4})$. In $H$, $1-t^2\ge1-t$ and extension of the resulting integral in $1-t$ to $[0,\infty)$ imply $H\le u^{-4}$. Since $\sum_{k=0}^3 a_k\le6m$, $f^q\le1+f$ for $0\le q\le1$, and $u^3e^{-2u^2},u^7e^{-2u^2}$ decrease, $G\le mf/500+2mu^{-4}$, which verifies both inequalities for $V$.
The recurrence starts at $v_*=V(6)$. On $[l,r]=[i,i+1]/400$, $i=2399,\ldots,80$, it uses $y_j=j/500$ and
\[
 S(y)=e^{-2l^2}\sum\nolimits_{k=0}^3 a_kr^k(y^4/4)^{1-k/4}
 +16mr^4 e^{-2l^2}\sum\nolimits_{k=0}^\infty
 \frac{(2l^2)^k}{k!(2k+1)(2k+2)(2k+3)(2k+4)} .
\]
The series expansion of $e^{2l^2t^2}$ in $H$ shows that $S(y)\ge G(u,y^4/4)$ on $[l,r]$. The value $v_{\rm right}$ at $r$ and the slope magnitude $M$ are
\[
 v_{\rm right}=\max\{v_*,2S(1)/y_{499}^4\},\qquad
 M=\max_{0\le j<499}\frac{(S(y_{j+1})-v_{\rm right}y_j^4/2)_+}{l(1-y_{j+1}^4)} .
\]
For $y\ge y_{499}$, $v_{\rm right}y^4/2\ge S(y)$ and $v_{\rm right}\ge2G(u,1/4)$. For $y\in[y_j,y_{j+1}]$, $j<499$, $l(1-y^4)M+v_{\rm right}y^4/2\ge S(y)$. Thus $V(u)=v_{\rm right}+(r-u)M$ works, and the next interval uses $v_*=V(l)$.

On the remaining interval $0\le u\le1/5$, we use
$V=v_*+2m(5^{-4}-u^4)$. Using $H(u)\le(2/3)u^4$ and substituting
$f=u^4z^4$ reduces the remaining inequality to nonnegativity of
\[
 (2v_*-32m/625-a_0)z^4-a_1 z^3-a_2 z^2-a_3 z+22m/3 .
\]
For $z\le2$, the Bernstein coefficients of this quartic are positive on
$[0,1],[1,2]$ in the first case and on $[0,2]$ in the second. For $z\ge2$,
$a_1/2+a_2/4+a_3/8$ is smaller than the leading coefficient.
Both checks use the lower bounds $v_*>1.27,2.21$, respectively,
from the recurrence.

In the recurrence, the $k=240$ term times $2l^2/(241-2l^2)$ bounds the remaining tail. At $x=2l^2$ we use $e^{-x}\le(\sum_{k=0}^{300}x^k/k!)^{-1}$, rounding $1/\sqrt2$ upward to a multiple of $10^{-15}$. Upward rounding of the coefficients of $S$, $v_{\rm right}$ and $(r-l)M$ to multiples of $10^{-18}$ certifies $V(0)<1.28,2.23$, respectively, hence $V(0)/\pi<u_3,u_{\mathrm{dif}}$ in the respective cases.
For the dimension bound, differentiating the Gaussian kernel yields
$\sup_{x\in\R^d}|\partial_y^4 h_{E,1}(x)|\le\|y\|^4\E|H_4(Z_1)|/2$,
$H_4(z)=z^4-6z^2+3$. The Taylor weights integrate to $1/24$ for direction $y$ and, for the difference in direction $2y$, to
$\int_0^1[(1-t)^3-(1-2t)_+^3]\,dt/48=1/(24\cdot16)$.
With $r_\pm=\sqrt{3\pm\sqrt6}$, $H_3(x)=x^3-3x$, the identity
$(\varphi_1 H_3)'=-\varphi_1 H_4$ and $\E H_4(Z_1)=0$ imply
$\E|H_4(Z_1)|/48=\sqrt6\{r_-\varphi_1(r_-)+r_+\varphi_1(r_+)\}/12<59/1000$.
Both bounds now follow from $\E\|Y\|^4\le dB$.

\emph{Decay as the normalized level gap increases.}
For $L>0$ we take $\eta=c_0\operatorname{sgn}(\|w\|^2+\tr\Lambda-r')/v$,
$c_0=0.24$, $J=(I_d+2\eta\Lambda)^{-1}$, $j=(1-2c_0)^{-1}$, $j_-=(1+2c_0)^{-1}$.
Completing the Gaussian square on $s+i\eta$ identifies the parameters $\Lambda'=\Lambda J$, $w'=Jw$. The determinant inequality $-\log(1+x)+x\le x^2/[2(1-|x|)]$ bounds the prefactor by $\exp(-c_0L+c_0^2/(1-2c_0))$. Taylor subtraction cancels the pole at zero, and the vertical integrals vanish by $O(|s|^{-1-d/2})$ decay.

In $u,f,D_s$ the parameters are now $(\Lambda',w')$. The linear and quadratic exponents for $J^{1/2}Y$ at $(\Lambda',w')$ acquire the respective terms $-2\eta w^TJ\Lambda^{1/2}Y$ and $-\eta Y^T\Lambda JY$. The resulting $L_4,L_2$ norms are bounded by $B^{1/4}(p+c_{\rm lin}u)$ and $B^{1/2}(q'+j\sqrt f)$, where
\[
 p=\frac{\sqrt2c_0}{\sqrt{1-4c_0^2}},\quad c_{\rm lin}=2\sqrt j,\quad
 q'=|\eta|\|\Lambda'\|_{\mathrm F}\le q=c_0j .
\]
The first bound follows by maximizing
$\sqrt2c_0\sqrt{1-z^2}/(1-2c_0z)$ with $z=\|\Lambda\|_{\mathrm F}/v$.

For $0<\delta<1$ we use $\mathcal A=\{2|w^TJ\Lambda^{1/2}Y|+Y^T\Lambda JY\le\delta Lv\}$. On $\mathcal A$ the real exponentials from the tilt are at most $e^{c_0\delta L}$. On $\Re b>0$ the bounds of Lemma~\ref{fr:lem:scalar-exponential} gain a factor $e^{\Re b}$ by the maximum principle applied to the quotient times $e^{-b}$. We may drop $\Ind_{\mathcal A}$ in the remaining nonnegative factors. We write $d\mu=D_s\,ds/\sqrt{s^2+\eta^2}$,
$\mathcal J(k)=\int_0^\infty(1+k^2\sinh^2 t)^{-1/4}\,dt$,
$Q_2=\mathcal J(2c_0j_-^{3/2})$, $Q_1=\mathcal J(\sqrt2c_0j_-^{3/2})$,
and $\log_+ x=\max(0,\log x)$. Write $I_k=c_k$ for $1\le k\le4$ as in
\eqref{fr:eq:real-Ik}. Then
\begin{align*}
 \int_0^\infty(q'+j\sqrt f)^2\,d\mu&\le b_2:=q^2\mathcal J(2q)+8qj/3+j^2/2,\\
 \int_0^\infty(p+c_{\rm lin}u)^4e^{-tu^2}\,d\mu&\le A(t):=
 p^4[Q_2+\tfrac12\log_+(2/t)]
 +\sum\nolimits_{k=1}^4\binom4k p^{4-k}c_{\rm lin}^k I_kt^{-k/2}.
\end{align*}
For the positive powers of $f,u$, Lemma~\ref{sp:lem:fourier-integrals}
applies at $(A,x)=(\Lambda',(\Lambda')^{-1/2}w')$ by
\eqref{sp:eq:frequency-integrals} and \eqref{fr:eq:real-Ik}, since
$d\mu\le D_s\,ds/s$. For the constant in the first integral,
the substitution $s=|\eta|\sinh t$ yields $(q')^2\mathcal J(2q')\le q^2\mathcal J(2q)$. In the second, with $A'=\tr[(\Lambda')^2]$, $W'=(w')^T\Lambda'w'$,
\[
 D_s e^{-tu^2}\le[1+4s^2(A'+tW')]^{-1/4},\qquad
 A'+tW'\ge j_-^3\min(1,t/2)v^2 .
\]
Integration by parts shows that $d\mathcal J/d\log k=-\int_0^\infty(1+k^2\sinh^2 t)^{-1/4}\operatorname{sech}^2t\,dt\in[-1,0]$.

With $K=e^{c_0^2/(1-2c_0)}/\pi$, H\"older's inequality bounds the five terms on $\mathcal A$ by $Be^{-c_0(1-\delta)L}G_*$, where
\begin{align*}
 G_*/K={}&b_2/2+b_{\exp} A(8)^{1/4}b_2^{3/4}
   +\sqrt{A(4)b_2}/2+(a_{\exp}/6)A(8/3)^{3/4}b_2^{1/4}\\
 &+\tfrac16\int_0^1(1-t)^3 A(2(1-t^2))\,dt .
\end{align*}
For an event $\mathcal B$ and $1\le k\le3$, H\"older's inequality implies
\[
 \E[\Ind_{\mathcal B}|\partial_T^k h_{E,h}(x)|]
 \le C_k e^{-c_0L}B^{k/4}\Pp(\mathcal B)^{1-k/4}.
\] To bound $C_k/K$, we expand $X,X^2+2Y_0,X^3+6XY_0$ at $X=p+c_{\rm lin}u$, $Y_0=q+j\sqrt f$ and bound the integrals of $1,u^l,\sqrt f,u\sqrt f$ by $Q_1,I_l2^{-l/2},4/3,\sqrt{I_2/8}$, respectively ($l\ge1$), using the preceding estimates and the Cauchy--Schwarz inequality.

Under $e^{-t}=x^2$, the integrand for $\mathcal J(k)$ becomes $2\sqrt2[k^2(1-x^4)^2+4x^4]^{-1/4}$. Since the integrand decreases, we use a left upper sum on $32768$ equal intervals of $[0,1]$, rounding $k$ down and each value up.
In the integral defining $G_*$ the integrals of $(1-t)^3[2(1-t^2)]^{-l/2}$,
$l=1,2,3,4$, respectively equal
$(5\pi/4-11/3)/\sqrt2$, $2\log2-5/4$,
$\sqrt2(5/4-3\pi/8)$, $(1-\log2)/4$ by substituting
$y^2=(1-t)/(1+t)$. The logarithmic term contributes
$\int_0^1 -(1-t)^3\log(1-t^2)\,dt/2=67/48-2\log2$.
Substitution of these integrals and the three upper sums bounds $(G_*,C_1,C_2,C_3)$ componentwise by
\[
 (g_0,g_1,g_2,g_3)=(5111,1630,5708,16037)/1000.
\]

For $\mathcal A^c$ we write $P=\Pp(\mathcal A^c)$, $z=\sqrt{P/B}$, $t=\|\Lambda J\|_{\mathrm F}/v$, $\omega=2w^TJ\Lambda Jw/v^2$. Since $J=I_d-2\eta\Lambda J$, the triangle inequality for $(\Lambda J,\sqrt2\Lambda^{1/2}Jw)$ implies $\sqrt{t^2+\omega}\le1+2c_0t$. H\"older's inequality on $\mathcal A^c$ and maximization over this ellipse imply
\[
 \delta Lz\le t+\sqrt{2\omega z}\le
 (2c_0+\sqrt{1+2(1-4c_0^2)z})/(1-4c_0^2).
\]
Thus $P\le Bz_{\rm cut}(d_\delta)^2$, with $d_\delta=\delta L$ and
\[
 z_{\rm cut}(y)=\frac{1+2c_0y+\sqrt{1+4c_0y+y^2}}{(1-4c_0^2)y^2},\quad y>0.
\]
The smoothed indicator takes values in $[0,1]$, so the remainder on $\mathcal A^c$ contributes at most $P+\sum_{k=1}^3 C_k e^{-c_0L}B^{k/4}P^{1-k/4}/k!$. Adding the bound on $\mathcal A$ yields $\E|R(x,T)|\le B g(L)$ with
\[
 \begin{aligned}
 g(L)=\min_{\delta\in\{0.10,0.12,\ldots,0.84\}}
 \Big[&g_0e^{-c_0(1-\delta)L}+z_{\rm cut}(d_\delta)^2\\
 &+e^{-c_0 L}\big(g_1 z_{\rm cut}(d_\delta)^{3/2}
       +(g_2/2)z_{\rm cut}(d_\delta)+\tfrac{g_3}{6}\sqrt{z_{\rm cut}(d_\delta)}\big)\Big].
 \end{aligned}
\]
The decrease of $z_{\rm cut}(d_\delta)$ implies that of $g$.
For the difference, $M_4^{\mathrm w}(2Y)=16B$ accounts for the factor $3$.

On $[0,300]$ the upper sums for $\rho_U$ use left endpoints $i/200$, $0\le i<60000$, and $\rho_U(0)=U$. All rounding is outward to multiples of $10^{-18}$. For $e^{-x}$, halving with downward rounding produces $y\le1/8$. The reciprocal of the downward-rounded Taylor sum $\sum_{k=0}^{14}y^k/k!$, followed by upward-rounded squaring, bounds $e^{-x}$.

For the tail beyond $T=300$, the choice $\delta=0.82$ yields
$z_{\rm cut}(d_\delta)\le j/d_\delta+j/d_\delta^2+1/(2d_\delta^3)$. Indeed,
$\sqrt{(d_\delta+2c_0)^2+1-4c_0^2}\le d_\delta+2c_0+(1-4c_0^2)/(2d_\delta)$.
With $(a_1',a_2',a_3')=(j/\delta,j/\delta^2,1/(2\delta^3))$, the
integral of $z_{\rm cut}(d_\delta)^2$ over $[T,\infty)$ is at most
$\sum_{i,l=1}^3 a_i'a_l'/[(i+l-1)T^{i+l-1}]$.
The first exponential contributes at most
$g_0 e^{-c_0(1-\delta)T}/[c_0(1-\delta)]$. For the last exponential, the bracket at $d_\delta=\delta T$ times $e^{-c_0T}/c_0$ bounds the integral.
Adding these tail bounds to the three finite sums produces upper bounds, respectively,
less than $5.58,7.96,11.12$.
For an independent uniform choice among the $N$ standardized increments, $M_4^{\mathrm w}(Y)=a_{\rm pool}/(Nh^2)$, which proves \eqref{sp:eq:heat-local-r3} after multiplication by $N$. Empty and zero-radius balls have zero convolution and derivatives. For singular $A$, simultaneous normalization of $A+\epsilon I_d$ and the level preserves convergence of the normalized gap. Dominated convergence for the convolution and its first three derivatives, Fatou's lemma and continuity of $\rho_U$ complete the proof.
\end{proof}

\subsection{Ellipsoid distance before and after Gaussian convolution}\label{sp:sec:heat-reverse}

\begin{lemma}[Bound for the unsmoothed distance]\label{sp:lem:heat-reverse}
For any $W$ in $\R^d$ and independent standard Gaussians $Z$ and $Z'$ independent of $W$, the two distances at $h>0$ are $D=\DE(W,Z)$ and $T_h=\DE(W+\sqrt h\,Z',\sqrt{1+h}\,Z)$. Then
\begin{equation}\label{sp:eq:heat-reverse}
 D\le\max\{s_0\sqrt h,\;s_T T_h+s_1\sqrt h\},
 \qquad s_0<17.5,\quad s_T=1.25,\quad s_1<16.5.
\end{equation}
The constants are given by \eqref{eq:cov-smoothing-coefficients}.
\end{lemma}

\begin{proof}
For $q(x)=(x-c)^TH(x-c)$, $H\succ0$, we use $T=q(x+\sqrt h\,Z')$ and $g(x)=\Pp\{T\le r+h\tr H\}$. Then $\E T=q(x)+h\tr H$ and $\Var(T)=4h\|H(x-c)\|^2+2h^2\tr H^2$, at most the squared denominator of $u$ in \eqref{gm:eq:adaptive} at $\varepsilon=2\sqrt h$, $\kappa=1$. Cantelli's inequality then implies $g(x)\le c_{\rm Can}(u)$ for $u\ge0$ and $1-g(x)\le c_{\rm Can}(-u)$ for $u\le0$, where $c_{\rm Can}(t)=(1+t^2)^{-1}$.

For the enlarged ellipsoid in the proof of Proposition~\ref{gm:prop:smoothing},
we have $-u\ge m$ on the original ellipsoid. For the contracted ellipsoid,
$u\ge m$ on the complement of the original ellipsoid. Integration against $\nu(dt)=-dc_{\rm Can}(t)=2t(1+t^2)^{-2}\,dt$ costs at most $2c_{\rm Can}(m)\bar D$ in each direction. The shift $h\tr H$ changes only the level, so the smoothed discrepancy is at most $T_h$. For $B_\pm(v)=\int_v^\infty w_\pm(t)\,\nu(dt)$, we obtain
\[
 D\le\max\{(J+K)\varepsilon,\ T_h+2c_{\rm Can}(m)D+S\varepsilon\},
 \quad S=\max\{c_{\rm out}+B_+(0)+B_-(m),K+B_-(0)+B_+(m)\},
\]
where $J,K,c_{\rm out}$ are those of the proposition at $m_+=m_-=m$.

With $m=3$, $\tau=3/10$ and the band constants from
\eqref{sp:eq:heat-capped-average}, $c=20/11$ in \eqref{gm:eq:JK}, $2c_{\rm Can}(3)=1/5$ and $J+K<8.75$.
The moments of $\nu$ of orders $1$ and $1/2$ are $\pi/2$ and $\pi/(2\sqrt2)$,
and $\int_3^\infty t\,\nu(dt)=\arctan(1/3)+3/10$.
Since $w_+(t)\le w_-(t)+C_{\rm int}t/2$ and
$\sqrt t\le t/\sqrt3$ for $t\ge3$, these moments imply $S<6.6$.
Solving for $D$ and substituting $\varepsilon=2\sqrt h$ yields
\eqref{sp:eq:heat-reverse} with
\begin{equation}\label{eq:cov-smoothing-coefficients}
 s_0=2(J+K),\qquad s_T=\{1-2c_{\rm Can}(3)\}^{-1},\qquad
 s_1=2s_TS .
\end{equation}
The decreasing approximation in Section~\ref{sec:intro} extends the bound to
lower-dimensional ellipsoids.
\end{proof}

\begin{lemma}[Domination of Gaussian-smoothed distributions]
\label{sp:lem:gaussian-base-domination}
For centered $T$ with finite second moment, $W$ independent of $T$, $q>0$, and an independent standard Gaussian $Z$,
\[
 \mathcal{L}(W+\sqrt q\,Z)
 \le
 \exp\!\left(\frac{\tr\Cov(T)}{2q}\right)
 \mathcal{L}(W+T+\sqrt q\,Z)
\]
as positive measures.
\end{lemma}
\begin{proof}
For the $\mathcal N(0,qI_d)$ density $\phi$, Jensen's inequality and
$\E[T]=0$ imply
$\E[\phi(x-T)]/\phi(x)=\E[\exp\{(x^TT-\|T\|^2/2)/q\}]
\ge\exp\{-\tr\Cov(T)/(2q)\}$. Convolution with the distribution of $W$ proves the claim.
\end{proof}

\subsection{Taylor bounds at small smoothing widths}\label{iid:sec:early-remainder}

\begin{lemma}[Taylor bounds at small smoothing widths]\label{iid:lem:early-remainder}
In \eqref{gm:eq:adaptive} we take $\tr H^2=1$, $g=H(z-c)$, $v=(9\varepsilon^2+\|g\|^2)^{1/2}$, $u=((z-c)^TH(z-c)-r)/(\varepsilon v)$, $F=\Phi(-u)$ and $R=R_3F$. For $W$ at ellipsoid distance $D$ from $\mathcal N(m,bI_d)$, \eqref{gm:eq:full-band} implies $\Pp(|u(W)|\le w)\le2D+\varepsilon\mathfrak b(w)/\sqrt b$, where $\mathfrak b(w)=2\sqrt{a_b}\,w+b_b\sqrt{6w+w^2/4}$ and $(a_b,b_b)=(113,224)/250$. For $b,\varepsilon>0$ and $T=Y/\sqrt n$ independent of $W$ with
$\E[\|Y\|^4]<\infty$,
\begin{equation}\label{i73:early-profile}
\begin{aligned}
 \E[|R(W,T)|]&\le\frac{M_4^{\mathrm w}(Y)}{n^2\varepsilon^4}
              (2.68D+12.05\varepsilon/\sqrt b),\\
 \E[|R(W,T)-\tfrac18R(W,2T)|]&\le\frac{M_4^{\mathrm w}(Y)}{n^2\varepsilon^4}
              (4.28D+22.95\varepsilon/\sqrt b).
\end{aligned}
\end{equation}

More precisely, there are decreasing nonnegative functions $P_o,P_p$ on
$[0,\infty)$ such that each parenthesis in \eqref{i73:early-profile}
can be replaced by
\[
 2P(0)D+\frac{\varepsilon}{\sqrt b}\int_0^\infty P(w)\,d\mathfrak b(w)
\]
with $P=P_o,P_p$, respectively. For these functions,
$2P_o(0)\le2.68$, $2P_p(0)\le4.28$,
$\int_0^\infty P_o(w)\,d\mathfrak b(w)\le12.05$, and $\int_0^\infty P_p(w)\,d\mathfrak b(w)\le22.95$.
\end{lemma}
\begin{proof}
For the single remainder we use $(\ell,d_1,d_2)=(T,19/8,211/100)$, $\omega(t)=(1-t)^3/6$. For the difference we use $(2T,58/25,64/25)$, $\omega(t)=[(1-t)^3-(1-2t)_+^3]/6$. Then $\int_0^1\omega(t)\partial_\ell^4F(z+t\ell)\,dt$ equals $R(z,\ell)$ or $R(z,\ell)-8R(z,\ell/2)$, respectively.

With $w=|u(z)|$ and $e=g/\|g\|$ (any unit vector if $g=0$), we write $X_1=|e^T\ell|/\varepsilon$, $X_2=(\ell^TH\ell)^{1/2}/\varepsilon$ and $k=\max\{|g^T\ell|/(d_1\varepsilon v),X_2/d_2\}$. At $z+t\ell$ the coefficients are $A=g^T\ell/(\varepsilon v)$, $B_{\rm quad}=\ell^TH\ell/(\varepsilon v)$, $C=g^TH\ell/v^2$ and $E_0=\|H\ell\|^2/v^2$, so
\[
 F(z+(t+\delta)\ell)=
 \overline\Phi((u+2A\delta+B_{\rm quad}\delta^2)/\sqrt{1+2C\delta+E_0\delta^2}).
\]
Since a variance derivative equals half the second mean derivative, the terms of $\partial_\ell^jF$ are $\lambda\varphi_1(u)H_m(u)A^iB_{\rm quad}^q C^sE_0^l$, where $i+2q+s+2l=j$, $m=i+q+2s+2l-1$ and $|\lambda|=j!2^{i-l}/(i!q!s!l!)$.
We define $E_m(x)=\sup_{y\ge x}\varphi_1(y)|H_m(y)|$ and
$G(a,b)=[a^ab^b/(a+b)^{a+b}]^{1/2}$, with $0^0=1$.
Here $h_t=2d_1t+d_2^2t^2/3$, $\sigma_t=1+d_2t/3$.

On $k\le1$, the numerator of $u$ changes by at most $\varepsilon v(z) h_t$
and $v(z+t\ell)\le v(z)\sigma_t$. Thus $|u(z+t\ell)|\ge(w-h_t)_+/\sigma_t$.
Writing $y=\|g(z+t\ell)\|/(3\varepsilon)$ and $x=d_2t/3$, we have
\[
 |A|\le\frac{yX_1+x(X_1+X_2)}{\sqrt{1+y^2}},\quad
 B_{\rm quad}=\frac{X_2^2}{3\sqrt{1+y^2}},\quad
 |C|\le\frac{yX_2}{3(1+y^2)},\quad E_0\le\frac{X_2^2}{9(1+y^2)}.
\]
These follow from $g(z+t\ell)=g(z)+tH\ell$, $H^2\preceq H$ and $X_2\le d_2$.
For each monomial of $\partial_\ell^4 F$ and $0\le p\le i$, we use $a=i-p+s$,
$N=i+q+2s+2l$, $\theta=(i-p/2)/4$, which determine the pair of polynomial coefficients
\[
 |\lambda|3^{-q-s-2l}\binom{i}{p}2^p G(a,N-a)
             (\theta,1-\theta)x^p .
\]
Summing these pairs at index $m$ defines $(C_{1m}(x),C_{2m}(x))$. Indeed $G(a,N-a)=\sup_{y\ge0}y^a/(1+y^2)^{N/2}$, and after binomial expansion the weighted arithmetic--geometric mean inequality implies $X_1^jX_2^{4-j}\le[jX_1^4+(4-j)X_2^4]/4$. The integral remainder is therefore bounded by $\sum_{j=1}^2 X_j^4 S_j(w)$, where
\[
 S_j(w)=\sum\nolimits_{m=0}^7 \int_0^1 \omega(t)C_{jm}(d_2t/3)E_m((w-h_t)_+/\sigma_t)\,dt.
\]

For $k>1$, the absolute derivative weights at $z$ are $\lambda_j/j!$, $(\lambda_1,\lambda_2,\lambda_3)=(1,1,1)$ or $(3,1,0)$, respectively. Multiplication by $(X_1/d_1)^{v_0}+(X_2/d_2)^{v_0}\ge1$, $v_0=4-j$, makes every monomial quartic. The same inequality at $t=0$ yields the coefficients
\[
 (e_{1m},e_{2m})=
 \sum_{j=1}^3\sum_{\substack{i,q,s,l\ge0\\i+2q+s+2l=j\\ i+q+2s+2l-1=m}}
 \frac{\lambda_j|\lambda|}{j!\,3^{q+s+2l}}G(i+s,q+s+2l)
 \frac{d_1^{-v_0}(i+v_0,4-i-v_0)+d_2^{-v_0}(i,4-i)}4 .
\]

For the function-value contribution we use $K_t(w)=1$ if $w\le h_t$ and
$K_t(w)=\overline\Phi((w-h_t)/\sigma_t)$ otherwise.
The displacement bounds at $z+\ell$ and $z+\ell/2$ hold with $t=k$ and $k/2$ for all $k$. For $w>h_k$, $u$ keeps its sign, so $|F(z+\ell)-F(z)|\le K_k(w)$, trivially also for $w\le h_k$. For $8F(z+\ell/2)-F(z+\ell)-7F(z)$ the bound is
\[
 M_t=\min\{8K_t,\ 8K_{t/2}+K_t,\
            \max(8K_{t/2},K_t+7\overline\Phi(w))\}.
\]
The three bounds use the range of the three values, the triangle inequality, and the positive and negative parts separately (with $1-F$ for $u(z)<0$). For one increment the bound is $M_t=K_t$.
Then $V(w)=4\int_1^\infty t^{-5}M_t(w)\,dt\ge M_k(w)/k^4$ for $k\ge1$
by monotonicity. Since $k^4\le\sum_{j=1}^2 (X_j/d_j)^4$, the large-increment
bound is $\sum_{j=1}^2 X_j^4 L_j(w)$, where
$L_j(w)=\sum_{m=0}^7  e_{jm} E_m(w)+d_j^{-4}V(w)$.

For the single remainder, $P_o=\sum_{j=1}^2\max(S_j,L_j)$. For the difference,
\[
 P_p=\min\{3P_o,2\textstyle\sum_{j=1}^2\max(S_j,L_j)\},
\]
where the sum uses the parameters for the difference. Fourth-order scaling
and the triangle inequality bound the expected remainders at $z$ by
$M_4^{\mathrm w}(Y)P(w)/(n^2\varepsilon^4)$ for $P=P_o,P_p$, respectively. Both
profiles are decreasing, so
$\E[P(|u(W)|)]\le2P(0)D+(\varepsilon/\sqrt b)\int_0^\infty P(w)\,d\mathfrak b(w)$.

At $w=0$, $V=1,8$ and $\int_0^1t^k\omega(t)\,dt=k!/(k+4)!,(1-2^{-k-1})k!/(k+4)!$ in the respective cases. For $f_m=\varphi_1H_m$,
\[
 f_m''+xf_m'+(m+1)f_m=0,\qquad [(f_m')^2+(m+1)f_m^2]'=-2x(f_m')^2 .
\]
Thus $E_m(0)$ is attained at the first nonnegative zero of $H_{m+1}$ (zero for even $m$, the first extremum for odd $m$ since $f_m(0)=0$ there). Bisection of Sturm isolating intervals to width $10^{-8}$ for $0\le m\le7$ and substitution in $S_j(0),L_j(0)$ show that $2P_o(0)<2.67$, $2P_p(0)<4.26$.

On $[0,1024]$, monotonicity justifies using an upper sum at $w_j=(j/128)^2$, $0\le j<4096$, with weights $\mathfrak b(w_{j+1})-\mathfrak b(w_j)$. On $768$ equal subintervals of $[0,1]$, $S_j$ uses right endpoints with exact $\omega(t)\,dt$ weights, and $V$ after $s=1/t$ uses left endpoints with $4s^3\,ds$ weights and value $1$ or $8$ at zero. Since $(\varphi_1H_m)'=-\varphi_1H_{m+1}$, $E_m(x)$ uses only $x$ and the roots of $H_{m+1}$ above $x$. The upper sums use Sturm intervals of width $3\cdot10^{-11}$,
$\varphi_1(0)\le10^{-12}\lceil10^{12}/\sqrt{2\pi}\rceil$,
$\overline\Phi(x)\le e^{-x^2/2}/2$ for $x\ge0$, and $e^{-y}\le(1+y/2^{20})^{-2^{20}}$.
For the outer tail we use $W_0=1024$, $q_2=d_2^2/3$ and
$M=d_1^{-4}+d_2^{-4}$ with the cutoffs for one increment. For $w\ge W_0$ we split $V$ at $t_0=\sqrt{w/(4q_2)}$. Up to $t_0$ one has $h_t\le w/2$,
$\sigma_t\le\sqrt w/2$. Beyond it the integral is at most $t_0^{-4}$.
In the derivative terms for one increment the argument of $E_m$ is at least
$(w-7)/2$. For $m\le7$, $E_m(x)\le10^5e^{-x^2/4}$ since the absolute
coefficient sum of $H_m$ is at most $232$ and
$\sup_{x\ge0,\ k\in\{0,\ldots,7\}}x^ke^{-x^2/4}\le350$.
At derivative order $j$ the absolute coefficient sum is
$j![t^j]\exp(3t+3t^2/2)$, where $[t^j]$ extracts the coefficient of $t^j$. Substitution for $1\le j\le4$ in the
monomial formulas bounds the sum of the $C_{jm}(d_2/3)$ and $e_{jm}$
for one increment by $3^4\cdot270+36<10^5$.
Thus
$P_o(w)\le 10^{10}e^{-(w-7)^2/16}
 +M(e^{-w/2}/2+16q_2^2/w^2)$.
For $w\ge W_0$, $\mathfrak b'(w)\le K_0:=2\sqrt{a_b}+b_b(1/2+6/W_0)$ and $(w-7)^2/16\ge w$. The tail for $P_o$ is at most $K_0(10^{10}e^{-W_0}+Me^{-W_0/2}+16Mq_2^2/W_0)$, and $P_p\le3P_o$. Including the tails yields $\int_0^\infty P_o(w)\,d\mathfrak b(w)\le12.02$, $\int_0^\infty P_p(w)\,d\mathfrak b(w)\le22.84$, proving \eqref{i73:early-profile}.
\end{proof}

\section{Gaussian comparison and fourth-moment bounds for sums}\label{v69forwardsec}

We compare sums with an independent Gaussian component and use the comparison
at the final interpolation time. We then prove bounds under individual covariance
restrictions and an induction step for identically distributed summands.

The aggregated fourth moment of $v_1,\ldots,v_N$ is 
$ \sup_{H\in\mathcal Q_d}\sum\nolimits_{i=1}^N \E[(v_i^THv_i)^2].$
\begin{lemma}[Fourier moment bounds after omitting one summand]\label{gauss:lem:fourier-moments}
For $H\succeq0$, $s>0$ and $c\in\R^d$, we use
\[
 M=sH(I_d-2isH)^{-1},\quad D=|\det(I_d-2isH)|^{-1/2},\quad
 L=\|M\|_{\mathrm F}^2,\quad d\omega=D\,ds/s .
\]
All frequency integrals are over $0<s<\infty$, and $|M|=(M^*M)^{1/2}$.
Then $\int_0^\infty L^k\,d\omega\le\Gamma(k)/2$ for $k\ge1$. For fixed
$x\in\R^d$, $v=\|M(x-c)\|$, and $\rho>0$, we have
\begin{equation}\label{v69radial}
 \int_0^\infty v^k e^{-\rho v^2}\,d\omega\le I_k\rho^{-k/2},
 \qquad k=2,4,
\end{equation}
where $I_2=537/500$ and $I_4=698/500$.

Suppose $W,\eta_1,\ldots,\eta_N$ are jointly distributed random vectors,
$W_i=W-\eta_i$, and $(u_i)$ is independent of $(W,(\eta_i)_i)$.
We write $A_b,A_u$ for the aggregated fourth moments of
$(\eta_i),(u_i)$, respectively. For a further family of centered vectors
with aggregated fourth moment $A$ and covariances $C_i$, the quantities are
\[
 \begin{gathered}
 z_i=M(W_i-c),\quad v_i=\|z_i\|,\quad p_u=2iz_i^Tu_i,\\
 Q_u=u_i^T|M|u_i,\qquad p_C=2(z_i^*C_i z_i)^{1/2},\qquad
 Q_C=\tr(|M|C_i).
 \end{gathered}
\]
With $c_4=I_4^{1/4}$ and $e_{\rm del}=(A_b/2)^{1/4}$, the norms in
the product of $d\omega$, counting measure on $\{1,\ldots,N\}$, and probability satisfy
\begin{align}
 \|p_u e^{-\rho v_i^2/4}\|_4&\le2A_u^{1/4}(c_4/\sqrt\rho+e_{\rm del}),
 &\|Q_u\|_2&\le\sqrt{A_u/2},\notag\\
 \|p_C e^{-\rho v_i^2/4}\|_4&\le2A^{1/4}(c_4/\sqrt\rho+e_{\rm del}),
 &\|Q_C\|_2&\le\sqrt{A/2}.\label{v69fresh}
\end{align}
\end{lemma}
\begin{proof}
The frequency bounds follow from Lemma~\ref{sp:lem:fourier-integrals}.
For $z=M(W-c)$ and the $1$-Lipschitz map $g(z)=ze^{-\rho\|z\|^2/4}$,
independence and $\|\Re(gg^*)\|_{\mathrm F}\le\|g\|^2$ imply
\[
 \sum_{i=1}^N \E[|g(z)^Tu_i|^4\mid z]\le A_u\|g(z)\|^4,\qquad
 \sum_{i=1}^N \E[|(g(z)-g(z_i))^Tu_i|^4]\le A_u A_b L^2 .
\]
Minkowski's inequality and \eqref{v69radial} yield the $p_u$ bound. For $Q_u$,
$\sum_{i=1}^N \E Q_u^2\le A_u L$ and $\int_0^\infty L\,d\omega\le1/2$.
The conditional form of Jensen's inequality, with independent copies of covariance $C_i$ in
place of $u_i$, establishes the $p_C,Q_C$ bounds.
\end{proof}

\subsection{Proof of Theorem~\ref*{thm:gaussian-component} and sharpness of the rates}
\label{app:gaussian-component-proof}

\begin{proof}
By affine invariance, we use $Z_*=\Sigma_z^{-1/2}Z$,
$U_i=Y_{i,z}/\sqrt n$, and $\Sigma_U=\sum_{i=1}^n \Cov(U_i)$, with target $Z_{I_d+\Sigma_U}$.
We write
\[
 T=\sum\nolimits_{i=1}^n\E[U_i^{\otimes3}]={\overline T_z}/{\sqrt n},\qquad
 A=\sup_{H\in\mathcal Q_d}\sum\nolimits_{i=1}^n\E[(U_i^THU_i)^2]={\overline M_{4,z}^{\mathrm w}}/n .
\]
In the compound Poisson comparison of Bentkus
et~al.~\cite{BentkusGotzeZaitsev1998}, we use the jump measure
$\mu=\sum_{i=1}^n \mathcal{L}(U_i)$ and the Gaussian convolution $F=h_{E,1}$.

With $\nu_i=\mathcal{L}(U_i)-\delta_0$ and
$\exp_*(\nu)=\sum_{m=0}^\infty\nu^{*m}/m!$ ($\nu^{*0}=\delta_0$), the $i$th
interpolating probability law and its derivative in total variation are
\begin{align*}
 P_{i,r}&=(\delta_0+r\nu_i)*\exp_*((1-r)\nu_i),\\
 P_{i,r}'&=-r\nu_i^{*2}*\exp_*((1-r)\nu_i),\qquad 0\le r\le1 .
\end{align*}
In the derivative of $\mathop{*}_{i=1}^{n}P_{i,r}$, the factor $\nu_i^{*2}$ acts
at $W_i=W-\eta_i$, where $W$ is the full sum and $(\eta_i)$ are its
Bernoulli components of aggregated moment $rA$. Centering and independence
of $U_i,U_i'$ imply, for $R_3=R_3F$,
\[
 \int_{\R^d}F(x+y)\,\nu_i^{*2}(dy)
 =\E[R_3(x,U_i+U_i')-R_3(x,U_i)-R_3(x,U_i')].
\]
For $Q_H(u)=u^THu$ and $B_i=H^{1/2}\Cov(U_i)H^{1/2}$, the
cross terms in $\E Q_H(U_i+U_i')^2$ total
$2(\tr B_i)^2+4\tr(B_i^2)\le6\E Q_H(U_i)^2$. Thus the aggregated
moments are bounded by $8A,A,A$.

For increments $(v_i)$ independent of the components of $W$, with aggregated
moment $A_v$, Fourier inversion yields the bound
$\sum_{i=1}^n \E|R_3(W_i,v_i)|\le(A_v/\pi)\sum_{j=1}^5 T_j(w)$, where $w=(rA)^{1/4}$.
The five terms of Lemma~\ref{sp:lem:exponential-r3}, bounded by \eqref{v69fresh}
with $A_u=A_v$ and $e_{\rm del}=2^{-1/4}w$, yield the bounds
\begin{equation}\label{gauss:eq:fourier-terms}
\begin{aligned}
 T_1(w)&=1/4,& T_2(w)&=2(J_1+w/2),\\
 T_3(w)&=2(J_2^{1/2}+w/\sqrt2)^2,&
 T_4(w)&=(4\sqrt2/3)(J_3^{1/3}+w/2^{1/3})^3,\\
 T_5(w)&=(8/3)((I_4/8)^{1/4}+w/8^{1/4})^4 .
\end{aligned}
\end{equation}
For $1\le l\le3$, H\"older's inequality with $\rho=8/l$ yields
$J_l=(I_4/(8/l)^2)^{l/4}2^{-(4-l)/4}$. For $T_5$,
$\int_0^1(1-l)^3/[2(1-l^2)]^2\,dl\le1/8$ and
$\left(\int_0^\infty L^2\,d\omega\right)\int_0^1(1-l)^3\,dl\le1/8$.
Integrating the derivative bound with $w=(rA)^{1/4}$ bounds the compound
Poisson error by $(10A/\pi)\sum_{k=0}^4 c_k A^{k/4}/(2+k/4)$, where
$c_k=[w^k]\sum_{j=1}^5 T_j(w)$ and $10=8+1+1$.

For the comparison with $\mathcal N(0,\Sigma_U)$, $W_l$ has independent compound
Poisson and Gaussian components with jump measure $l\mu$ and covariance
$(1-l)\Sigma_U$, respectively. The copies $U_i'$ are independent of $W_l$, so
\[
 \frac{d}{dl}\E[F(W_l)]=\sum\nolimits_{i=1}^n \E[F(W_l+U_i')-F(W_l)]
       -\tfrac12\E[\langle F^{(2)}(W_l),\Sigma_U\rangle].
\]
Bounded derivatives and finite $\mu$ justify integration also for singular $\Sigma_U$.
Centering and covariance matching leave the cubic term
$\tfrac16\E[\langle F^{(3)}(W_l),T\rangle]$ and the remainder.
Zhilova~\cite[proof of Theorem~2.1]{Zhilova2022Supplement} uses this cubic term
for an auxiliary i.i.d.\ sum with radial fourth moments. Here
Lemma~\ref{fr:lem:cubic-contraction} bounds it by $C_3^{\mathrm G}\|T_{(1)}\|_{\mathrm{op}}$,
and $(w,A_v)=(0,A)$ bounds the sum of the remainders by $c_0A/\pi$. Hence
\begin{equation}\label{eq:gauss-coefficient-proof}
\begin{gathered}
 \DE\!\left(Z_*+{\textstyle \sum_{i=1}^n U_i,Z_{I_d+\Sigma_U}}\right)
 \le C_3^{\mathrm G}\|T_{(1)}\|_{\mathrm{op}}+A P_{\mathrm G}(A),\\
 P_{\mathrm G}(a)=\frac{c_0}{\pi}+\frac{10}{\pi}
        \sum\nolimits_{k=0}^4\frac{c_k a^{k/4}}{2+k/4},
 \qquad c_k=[w^k]\sum\nolimits_{j=1}^5 T_j(w).
\end{gathered}
\end{equation}
The cap $A C_4^{\mathrm G}(A)=\min\{A P_{\mathrm G}(A),1\}$ follows from $\DE\le1$.
At $A=0$ the error is zero. The numerical bounds follow from monotonicity,
$8P_{\mathrm G}(a_{\mathrm G})<47.66$, and $P_{\mathrm G}(1/11.1)<11.1$.
\end{proof}

\emph{Sharpness of the rates in $n$.}
For i.i.d.\ bounded centered $V_i$ of variance one, we write
$P_n=\mathcal{L}(Z+n^{-1/2}\sum_{i=1}^n  V_i)$ with independent standard
Gaussian $Z$, and $\varphi_2$ for the density of $\mathcal N(0,2)$.
Then $A=\E[V_1^4]/n$ and $\|T_{(1)}\|_{\mathrm{op}}=|\mu_3|/\sqrt n$, $\mu_3=\E[V_1^3]$.
For $V_i=\sqrt2$ with probability $1/3$ and $-1/\sqrt2$ otherwise,
$\mu_3=1/\sqrt2$ and
\[
 (P_n-\mathcal N(0,2))([0,1])=
 -\frac{\mu_3}{6\sqrt n}[\varphi_2''(1)-\varphi_2''(0)]+O(n^{-1}),
\]
where $\varphi_2''(1)-\varphi_2''(0)=\varphi_2(0)/2-\varphi_2(1)/4>0$.
For Rademacher $V_i$, $\mu_3=0$ and
$(P_n-\mathcal N(0,2))([-1,1])=-5\varphi_2(1)/(48n)+O(n^{-2})$.

On $|t|\le n^{1/8}$, Taylor expansion of the log characteristic function
yields, in the two cases,
\[
 \widehat P_n(t)=e^{-t^2}\!
 \begin{cases}
 1+\mu_3(it)^3/(6\sqrt n)+O((t^4+t^6)/n),\\
 1-t^4/(12n)+O((t^6+t^8)/n^2).
 \end{cases}
\]
Together with $|\widehat P_n(t)|\le e^{-t^2/2}$ for $|t|>n^{1/8}$, Fourier
inversion and integration over the two intervals establish the asserted expansions.

For a sum with total covariance $L I_d$, the aggregated fourth moment also
bounds the third-moment term in Theorem~\ref{thm:gaussian-component}.
\begin{corollary}[An independent Gaussian component]\label{v70:cor:reserve}
For independent centered $Y_i$ with finite fourth moments and
$\sum_{i=1}^n \Cov(Y_i)=L I_d$, $L\ge0$, we write
$A=\sup_{H\in\mathcal Q_d}\sum_{i=1}^n \E[(Y_i^THY_i)^2]$. If $A\le a_{\mathrm G}$ and $Z$ is an independent standard Gaussian, then
\begin{equation}\label{v70:eq:reserve}
 \DE\!\left(Z+{\textstyle \sum_{i=1}^n Y_i},\,\mathcal N(0,(1+L)I_d)\right)
 \le C_3^{\mathrm G}\sqrt{LA}+C_4^{\mathrm G}(A)A
 \le0.4\sqrt{LA}+5.96A.
\end{equation}
Here $C_3^{\mathrm G}<0.4$ and
$P_{\mathrm G}(A)\le P_{\mathrm G}(a_{\mathrm G})<47.66/8$.
\end{corollary}
\begin{proof}
For $\Sigma_Y=\sum_{i=1}^n \Cov(Y_i)$, $\|u\|=\|H\|_{\mathrm F}=1$, and $H=H^T$,
the Cauchy--Schwarz inequality implies
\[
 \Big|{\textstyle\sum_{i=1}^n \E[(u^TY_i)(Y_i^THY_i)]}\Big|
 \le (u^T\Sigma_Y u)^{1/2}\Big({\textstyle\sum_{i=1}^n \E[(Y_i^T|H|Y_i)^2]}\Big)^{1/2}
 \le\sqrt{\|\Sigma_Y\|_{\mathrm{op}}A}.
\]
For $T=\sum_{i=1}^n\E[Y_i^{\otimes3}]$ and $\Sigma_Y=L I_d$, this implies
$\|T_{(1)}\|_{\mathrm{op}}\le\sqrt{LA}$ by \eqref{eq:cubic-norm}.
Theorem~\ref{thm:gaussian-component} at $X_i=\sqrt n\,Y_i$, $\Sigma_z=I_d$
proves \eqref{v70:eq:reserve}, since $P_{\mathrm G}(A)\le P_{\mathrm G}(a_{\mathrm G})<47.66/8$.
\end{proof}

\subsection{Gaussian comparison at the end of the interpolation}
At time $t=1/5$ in the interpolation below, the independent Gaussian component
allows us to apply Corollary~\ref{v70:cor:reserve}.

For independent centered vectors $X_i$ whose covariances $C_i$ satisfy $\sum_{i=1}^n  C_i=I_d$, we write $S=\sum_{i=1}^n  X_i$ and
\[
 a=\sup_{H\succeq0,\ \|H\|_{\HS}=1}\sum\nolimits_{i=1}^n \E[(X_i^T H X_i)^2],\qquad
 D_h=\DE(S+\sqrt h\,Z,Z_{(1+h)I_d}),
\]
where $h>0$ and $Z$ is standard Gaussian independent of the summands.
\begin{proposition}\label{v69forward}
If $\sqrt a\le 1/130$, then for every $h>0$,
\[
 D_h\le b_{\rm end}\sqrt a+\frac ah\sum\nolimits_{j=0}^4
 \frac{b_j}{1+j/2}\left({a^{1/4}}/{\sqrt h}\right)^j .
\]
Equation~\eqref{gauss:eq:forward-coefficients} specifies the coefficients $b_j$.
Upper bounds in order are $19.01,36.32,32,10.03,1.66$.
Equation~\eqref{gauss:eq:forward-terminal} implies $b_{\rm end}<6.2$.
\end{proposition}
For $a>0$, setting $h=t\sqrt a$ gives $D_h\le\sqrt a\,F(t)$,
where $F$ is defined in \eqref{ind:eq:base}.
\begin{proof}
For $0\le t\le1/5$, we set
\[
 m_t=(1-t)^{-1},\qquad q_t=m_t^{-3},\qquad
 S_t^{\rm thin}=\sum\nolimits_{i=1}^n  B_i(t)m_tX_i,
\]
At fixed $t$, the $B_i(t)$ are independent Bernoulli variables of parameter $q_t$, independent of
$(X_i)_i,Z$. The identities $q_tm_t^2=1-t$ and $q_tm_t^3=1$ preserve
covariance and third moments after adding $\sqrt{h+t}\,Z$.
For full-dimensional $E$ and independent copies $X_i'$ we write
$F_t=h_{E,h+t}$, $W_{i,t}=S_t^{\rm thin}-B_i(t)m_tX_i$,
$u_{i,t}=m_tX_i'$, and
\[
 K[F](x,u)=\partial_uF(x+u)-3(F(x+u)-F(x))+2\partial_uF(x)
              +\tfrac12\partial_u^2F(x).
\]
The heat equation and differentiation in $q_t$ and $m_t$ imply
\begin{align}
 \frac d{dt}\E[F_t(S_t^{\rm thin})]
 &=\frac{q_t}{2}\sum\nolimits_{i=1}^n \E\big[
   \langle C_i,F_t^{(2)}(W_{i,t}+u_{i,t})-F_t^{(2)}(W_{i,t})\rangle\big]
       +m_t^{-2}\sum\nolimits_{i=1}^n \E[K[F_t](W_{i,t},u_{i,t})].
 \label{v69forwardidentity}
\end{align}
The identities are $q_t'=-3m_t^{-2}$, $q_t m_t'/m_t=m_t^{-2}$, and
$m_t^{-2}\E[u_{i,t}u_{i,t}^T]=C_i$. The Gaussian variance $\ge h$ and
finite fourth moments justify differentiation.

Scaling by $(h+t)^{-1/2}$ normalizes the smoothing covariance to $I_d$ and results in aggregated
moments $A=a/(h+t)^2$, $A_u=m^4A$, $A_b=mA$ for $(X_i)$, $(u_i)$ and
$(B_imX_i)$, with the subscript $t$ suppressed. We use the notation of
Lemma~\ref{gauss:lem:fourier-moments} in these coordinates. For
$Q(x)=(x-c)^TH(x-c)$ and $\Psi(x)=\E e^{isQ(x+Z)}$,
\[
 |\Psi(W_i)|=De^{-2v_i^2},\qquad
 \Psi(W_i+u)=\Psi(W_i)e^{p_u+d_u},\qquad d_u=i u^TMu.
\]
Here $\Re d_u=-2\|Mu\|^2$, $|d_u|\le Q_u$, and $\|M\|_{\op}\le1/2$.

\emph{Difference of Hessians at the two evaluation points.}
For a centered independent $v$ of covariance $C_i$, we write $c_{uv}=2iv^TMu$.
Subtracting the linear term in $u=u_i$ leaves, after division by $\Psi(W_i)$,
\[
 (p_v^2+2d_v)(e^{p_u+d_u}-1-p_u)
 +2p_v c_{uv}(e^{p_u+d_u}-1)+c_{uv}^2 e^{p_u+d_u}.
\]
Here $\E_v|p_v|^2=p_C^2$, $\E_v|d_v|\le Q_C$ and $\E_v|c_{uv}|^2\le4Q_uQ_C$.
On $\|Mu\|^2\le\beta=3/10$, completing the square shows
$|\Psi(W_i)e^{lp_u+d_u}|\le De^{2\beta-v_i^2}$ for $0\le l\le1$.
Taylor expansion in $p_u$ and $|e^{d_u}-1|\le\min(2,Q_u)\le\sqrt{2Q_u}$ bound
the absolute integrand, averaged over $v$, by $De^{2\beta-v_i^2}$ times
\[
 (p_C^2+2Q_C)(Q_u+|p_u|\sqrt{2Q_u}+|p_u|^2/2)
 +4p_C\sqrt{Q_u Q_C}(|p_u|+\sqrt{2Q_u})+4Q_uQ_C .
\]
The middle term uses $\min(2,|p_u|+Q_u)\le|p_u|+\sqrt{2Q_u}$.
On $\|Mu\|^2>\beta$, $Q_u>2\beta>e^{-2\beta}$ bounds the terms at $W_i$
by the same expression. The Hessian at $W_i+u$ is bounded by
$D\sqrt A(1+2\sqrt L)$ using $\|C_i\|_{\op}\le\sqrt A$, $Q_C\le\sqrt{AL}$,
and $4r^2e^{-2r^2}\le1$. Since $\sum_{i=1}^n \Pp(\|Mu_i\|^2>\beta)\le A_u L^2/\beta^2$
and $\int_0^\infty(L^2+2L^{5/2})\,d\omega<2$, its integral is at most $2A_u\sqrt A/\beta^2$.

We use $w=A^{1/4}$, $e_*=(5/8)^{1/4}w$, $p=2(c_4+e_*)$, $c_*=2^{-1/4}$ and
\[
 P(w)=(p^2+2c_*^2)(c_*^2+\sqrt2\,pc_*+p^2/2)+4pc_*^2(p+\sqrt2\,c_*)+4c_*^4.
\]
By H\"older's inequality and \eqref{v69fresh}, the polynomial contributes at most
$e^{2\beta}\sqrt{A_uA}\,P(w)$. Since $q\sqrt{A_uA}\le A$ and
$qA_u\sqrt A\le(5/4)A^{3/2}$, the Hessian term is bounded by
$A(e^{3/5}P(w)+(250/9)w^2)/(2\pi)$.

\emph{Bound after cancellation through degree three.}
With $p'=p_u$ and $d'=d_u$, expansion in $p'$ yields the identity
\begin{align*}
 \frac{K[\Psi](W_i,u)}{\Psi(W_i)}
 ={}&(2d'-3)e^{d'}+3+d'+2p'[(d'-1)e^{d'}+1]
       -\tfrac12(p')^2(e^{d'}-1)\\
 &+2d'(p')^2\int_0^1(1-l)e^{lp'+d'}dl
   +\tfrac12(p')^4\int_0^1 l(1-l)^2 e^{lp'+d'}dl .
\end{align*}
Taylor's formula implies $|(2d'-3)e^{d'}+3+d'|\le7|d'|^2/2$ and
$|(d'-1)e^{d'}+1|\le\min(|d'|^2/2,|d'|+2)\le0.9|d'|^{3/2}$.
In both integrals $|\Psi(W_i)e^{lp'+d'}|\le De^{-2(1-l^2)v_i^2}$.
The integrated bound is $A_uK_0(w)$, where
\begin{align*}
 K_0(w)={}&\tfrac74+\tfrac{18}{5}2^{-3/4}(c_4/\sqrt8+e_*)
       +\sqrt2(c_4/2+e_*)^2 +4\sqrt2\{(c_4^2/4)\log2+c_4e_*(\pi/2-1)+e_*^2/2\}\\
 &+8\sum\nolimits_{j=0}^4 \binom{4}{j}(c_4/\sqrt2)^{4-j}e_*^j V_{4-j},
 \qquad (V_0,\ldots,V_4)=(1/12,4/35,1/6,4/15,\log2-1/2).
\end{align*}
H\"older's inequality and \eqref{v69fresh} imply these bounds with
$\rho=4(1-l^2)$ in the fourth term and $\rho=2(1-l^2)$ in the fifth.
For $V_k$, the integral $\int_0^1 l(1-l)^2(1-l^2)^{-k/2}\,dl$ is exact
at $k=0,4$ and bounded using $(1+l)^{-k/2}\le1$ otherwise.

The absolute bounds remove Abel damping with measure $ds/(\pi s)$.
As $m^{-2}A_u\le25A/16$, the derivative has absolute value at most
$A\sum_{j=0}^4 b_j w^j$, where
\begin{equation}\label{gauss:eq:forward-coefficients}
 b_j=[w^j]\left\{\frac{e^{3/5}P(w)+(250/9)w^2}{2\pi}
              +\frac{25K_0(w)}{16\pi}\right\},
 \qquad 0\le j\le4 .
\end{equation}
Expansion verifies the bounds on $b_j$. Integrating each
$a^{1+j/4}(h+t)^{-2-j/2}$ up to $\infty$ produces the sum in the proposition.

\emph{Error at the final interpolation time.}
At $t=1/5$, scaling produces smoothing covariance $I_d$,
summand covariance sum $L_*I_d$ with $L_*=(4/5)/(h+1/5)\le4$,
and aggregated moment $A_*\le125a/4\le a_{\mathrm G}$.
Corollary~\ref{v70:cor:reserve} and $\sqrt a\le1/130$ bound the error
by $b_{\rm end}\sqrt a$, with
\begin{equation}\label{gauss:eq:forward-terminal}
 b_{\rm end}= C_3^{\mathrm G}\sqrt{125}
 +\frac{125P_{\mathrm G}(a_{\mathrm G})}{4\cdot130}<6.2 .
\end{equation}
Combining the two bounds proves the claim, with lower-dimensional
ellipsoids covered by continuity from above.
\end{proof}

\subsection{Normal approximation under bounds on the individual covariances}
\label{sp:sec:balanced-covariance}

\begin{lemma}[Scalar consequence of the Berry--Esseen inequality]\label{m:scalar-interval}
Let $Y_1,\ldots,Y_n$ be independent centered real variables with average
variance one and finite $p$th moments, $p\ge3$. For $S_n=n^{-1/2}\sum_{i=1}^nY_i$
and $Z\sim\mathcal N(0,1)$,
\[
 \DE(S_n,Z)\le
 C_{p,1}^s\,\overline m_p^{1/(p-2)}/\sqrt n,\qquad
 C_{p,1}^s=2b_s,\quad
 b_{\mathrm{iid}}=4690/10^4,\quad b_{\mathrm{com}}=b_{\mathrm{ind}}=5583/10^4 .
\]
\end{lemma}
\begin{proof}
Shevtsova \cite{Shevtsova2013} bounds the Kolmogorov distance by
$b_s\overline m_3/\sqrt n$.
For a distribution function $F$, the probability of $[a,b]$ equals
$F(b)-F(a-)$, so the interval distance is at most twice this bound.
The uniform mixture of the summand distributions has second moment one.
H\"older's inequality implies $\overline m_3\le\overline m_p^{1/(p-2)}$.
\end{proof}

We use Lindeberg replacement \cite{Lindeberg1922} and Bentkus's smoothing and induction on shorter sums \cite{Bentkus2003,Bentkus2005}. A uniform replacement order controls the partial covariances. Lemma~\ref{sp:lem:gaussian-base-domination} provides a common probability distribution at which to evaluate the remainders for all possible next indices.
\begin{lemma}[Expected remainder with a covariance lower bound]
\label{sp:lem:balanced-heat-profile}
For $h>0$, $Q\succeq bI_d$, $b>0$, and
$\varepsilon=\DE(W,\mathcal N(m,Q))$, we have
\[
 \E[w_{\rm heat}(L_{E,h}(W))]\le 2U\varepsilon+C_{\rm heat}\sqrt{h/b},
\]
where $U=u_3$ and $C_{\rm heat}<27.31$ are as in \eqref{sp:eq:heat-capped-average}.
\end{lemma}
\begin{proof}
For $x=m+Q^{1/2}z$, the transformed parameters are
\[
 A'=Q^{1/2}AQ^{1/2},\quad c'=Q^{-1/2}(c-m),\quad h'=h/b,\quad
 r'=r-h\tr A+h'\tr A'.
\]
The numerator of $L$ is unchanged. The denominator increases since
$\|A'\|_{\mathrm F}\ge b\|A\|_{\mathrm F}$ and
$\|A'(z-c')\|^2=\|Q^{1/2}A(x-c)\|^2\ge b\|A(x-c)\|^2$.
After normalizing $(A',r')$ by $\|A'\|_{\mathrm F}$, the result follows
from monotonicity of $w_{\rm heat}$ and \eqref{sp:eq:heat-capped-average}.
\end{proof}

\begin{theorem}[Fourth-moment bound with restrictions on individual covariances]
\label{sp:thm:balanced-fourth}
For independent centered $X_{n1},\ldots,X_{nn}$ with finite fourth moments, we write $C_i=\Cov(X_{ni})$. If
\[
 \begin{gathered}
 \sum_{i=1}^n C_i=I_d,\qquad
 \sup_{H\in\mathcal Q_d}\sum\nolimits_{i=1}^n \E[(X_{ni}^THX_{ni})^2]\le a,\\
 \sum\nolimits_{i=1}^n \|C_i\|_{\mathrm F}^2\le Ba,\qquad
 \max_{1\le i\le n}\tr C_i\le Ba,\qquad B\ge1,
 \end{gathered}
\]
then
\begin{equation}\label{sp:eq:balanced-fourth-bound}
 \DE\left({\textstyle\sum_{i=1}^n X_{ni},Z}\right)
 \le K_{\mathrm{cov}}^{(1)}(B)\sqrt a,
 \qquad K_{\mathrm{cov}}^{(1)}(B)\le375\sqrt B .
\end{equation}
The coefficient is defined in \eqref{eq:cov-trial-formula}.
\end{theorem}

\begin{corollary}[Sharper bound for nearly equal summand covariances]
\label{sp:cor:balanced-near-homogeneous}
For independent centered $X_{ni}$ whose covariances $C_i$ sum to $I_d$, if
\[
 \sup_{H\in\mathcal Q_d}\sum\nolimits_{i=1}^n \E[(X_{ni}^THX_{ni})^2]\le a,
 \qquad \max_{1\le i\le n}\tr C_i\le\frac{21}{20}a,
 \qquad
 \alpha:=\sum\nolimits_{i=1}^n \left\|C_i-\frac{I_d}{n}\right\|_{\mathrm F}^2
       \le10^{-5}a,
\]
then
\[
 \DE\left(\sum\nolimits_{i=1}^n X_{ni},Z\right)\le K_{\mathrm{cov}}^{(2)}\sqrt a,
 \qquad K_{\mathrm{cov}}^{(2)}\le310 .
\]
If $\max_{1\le i\le n}\tr C_i\le(1+10^{-6})a$ and $\alpha\le10^{-14}a$, one may take
$C_4^{\mathrm{com}}\le280$.
The coefficients are defined in \eqref{eq:cov-trial-formula}
and \eqref{eq:common-fourth-coefficient}, respectively.
\end{corollary}
\begin{proof}[Proof of Theorem~\ref{sp:thm:balanced-fourth} and Corollary~\ref{sp:cor:balanced-near-homogeneous}]
We induct on $n$ in each row with $\max_{1\le i\le n}\tr C_i\le t_*a$ and
$\alpha=\sum_{i=1}^n \|C_i\|_{\mathrm F}^2-d/n\le\xi a$.
\begin{equation}\label{eq:cov-trial-parameters}
\begin{array}{c|cccccc}
 j&t_*&\xi&L&\lambda&\delta&\theta\\\hline
 1&B&B&14\sqrt B&1/25&1/5&1\\
 2&21/20&10^{-5}&11&1/20&1/100&3/20\\
 3&1+10^{-6}&10^{-14}&10&1/18&10^{-4}&10^{-4}
\end{array}
\end{equation}
We use $h_0=L^2a$, $r=1-\lambda$, $c_0=(1-\delta)/2$, $b=1-(1+\delta)/48$,
$j_0=\lceil\theta nh_0\rceil$ and $J=\lfloor n/48\rfloor$.
Lemma~\ref{m:scalar-interval} treats $d=1$. For $d\ge2$, choosing
$H=I_d/\sqrt d$ gives $na\ge d$. The induction bound $C_4\sqrt a$ is uniform
in admissible $a$. For $C_4\ge C_{4,\min}:=\max\{(8/a_{\mathrm G})^{1/2},\sqrt{500\theta}\,L\}$,
a violation $D=\DE(\sum_{i=1}^n X_{ni},Z)>C_4\sqrt a$ implies $a<C_4^{-2}$ and
$n>2C_4^2$. Then $1\le j_0<n/500+1\le J$ since $n(1/48-1/500)>2$.

With independent copies $X_{ni}'$, and independent
$B_i\sim\mathrm{Bernoulli}(1/8)$, $Z_i\sim\mathcal N(0,C_i/2)$, we use
$U_i=2B_iX_{ni}'$ and $V_i=U_i+Z_i$. The first three moments of
$V_i$ and $X_{ni}$ agree. The vectors $\sqrt2 U_i$ have total covariance
$I_d$ and aggregated fourth moment at most $8a\le a_{\mathrm G}$, so
Corollary~\ref{v70:cor:reserve} at $L=1$ gives
\begin{equation}\label{sp:eq:balanced-aux-input}
 \DE\left({\textstyle\sum_{i=1}^n  V_i,Z}\right)
 \le C_3^{\mathrm G}\sqrt{8a}+8P_{\mathrm G}(a_{\mathrm G})a
 \le0.40\sqrt{8a}+47.66a.
\end{equation}
The Gaussian component and the random scalar multiplier follow, respectively,
\cite[Theorems~2.1--2.2]{Zhilova2020} and
\cite[proof of Theorem~2.1]{Zhilova2022Supplement}.

For $H\succeq0$ and $g_H(C)=(\tr HC)^2+2\tr(HCHC)$, independence yields
\[
 \E[(V_i^THV_i)^2]
 =2\E[(X_{ni}^THX_{ni})^2]+\frac34g_H(C_i).
\]
Since $g_H(C_i)\le3(\tr HC_i)^2\le3\E[(X_{ni}^THX_{ni})^2]$,
\begin{equation}\label{sp:eq:balanced-matching-budget}
 \sup_{H\in\mathcal Q_d}\sum\nolimits_{i=1}^n \{
 \E[(X_{ni}^THX_{ni})^2]+\E[(V_i^THV_i)^2]\}
 \le B_{\rm mom}a,\qquad B_{\rm mom}=21/4.
\end{equation}
In rows 2 and 3, $D_i=C_i-I_d/n$ and $\sum_{i=1}^n D_i=0$ imply
\[
 \sum\nolimits_{i=1}^n  g_H(C_i)=g_H(I_d)/n+\sum\nolimits_{i=1}^n  g_H(D_i)\le(d+2)/n+3\alpha .
\]
Since $(d+2)/n\le2a$, we use $B_{\rm mom}=9/2+(9/4)\xi$ there.

\paragraph{Averaging over random replacement orders.}
For an independent uniform permutation, $Q_j$ is the set of its first
$j$ indices and $C(Q)=\sum_{i\in Q}C_i$. Sampling without replacement yields the variance
\begin{equation}\label{sp:eq:balanced-permutation-variance}
 \E[\|C(Q_m)-(m/n)I_d\|_{\mathrm F}^2]
       =\frac{m(n-m)}{n(n-1)}\alpha .
\end{equation}
Given $Q_{j+1},\ldots,Q_n$, $Q_j$ is uniform in the $j$-subsets of $Q_{j+1}$.
Thus $M_j=C(Q_j)/j-I_d/n$ is a reverse martingale. Doob's maximal
inequality for its squared Frobenius norm and
\eqref{sp:eq:balanced-permutation-variance} imply, for
$\mathcal G=\{\max_{j_0\le j\le n}\|M_j\|_{\mathrm F}\le\delta/n\}$,
\begin{equation}\label{sp:eq:balanced-good-probability}
 p_*:=\Pp(\mathcal G)\ge1-(n/\delta)^2\E[\|M_{j_0}\|_{\mathrm F}^2]
 \ge \underline p:=1-\frac{\xi}{\delta^2\theta L^2}.
\end{equation}
On $\mathcal G$, $(1-\delta)(j/n)I_d\preceq C(Q_j)\preceq(1+\delta)(j/n)I_d$
for $j\ge j_0$. In particular,
\begin{equation}\label{sp:eq:balanced-path-covariances}
 C(Q_j)\preceq C(Q_J)\preceq(1-b)I_d,\quad 0\le j\le J.
\end{equation}

For a fixed $E$, the smoothed probabilities before the first and after
the last replacement are independent of the replacement order.
Let $e_j$ be the absolute mean change given $\mathcal G$. With
\[
 q_j=h_0+c_0(j/n)\Ind_{\{j\ge j_0\}},\qquad
 \Sigma_{\rm rem}(Q)=h_0I_d+C(Q)/2-q_jI_d .
\]
we have $Q_j\in\mathcal A_j$ on $\mathcal G$ for $j<J$, where
$\mathcal A_j=\{Q:|Q|=j,\ C(Q)\preceq(1-b)I_d,\ \Sigma_{\rm rem}(Q)\succeq0\}$.
The base and remainder after smoothing by $rq_jI_d$ are
\[
 \begin{aligned}
 Y_Q&=\sum_{k\in Q}U_k+\sum_{k\in\{1,\ldots,n\}\setminus Q}X_{nk}
       +Z_{\Sigma_{\rm rem}(Q)+\lambda q_j I_d},\\
 g_i(x)&=\E[|R_3h_{E,rq_j}(x,X_{ni})|]+\E[|R_3h_{E,rq_j}(x,V_i)|] .
 \end{aligned}
\]
Independence of the omitted sum and moment matching yield the bound
$\E[g_i(Y_Q-X_{ni})]\le c_{\rm dom}\E[g_i(Y_Q)]$
by Lemma~\ref{sp:lem:gaussian-base-domination}, with
\begin{equation}\label{sp:eq:balanced-density-factor}
 c_{\rm dom}=\exp\{t_*a/(2\lambda h_0)\}=\exp\{t_* /(2\lambda L^2)\}.
\end{equation}
We bound $\Ind_{\mathcal G}$ by $\Ind_{\{Q_j\in\mathcal A_j\}}$ and average
$i$ uniformly on $Q_j^c$. By \eqref{sp:eq:heat-local-r3} and
\eqref{sp:eq:balanced-matching-budget}, with $\E_Q$ the uniform subset average,
\begin{equation}\label{sp:eq:balanced-stage-early}
 e_j\le\frac{c_{\rm dom} B_{\rm mom}a}{p_*(n-j)(rq_j)^2}
 \E_Q\big[\Ind_{\{Q\in\mathcal A_j\}}\E[w_{\rm heat}(L_{E,rq_j}(Y_Q))]\big].
\end{equation}

For $R=Q^c$ and $A=C(R)\succeq bI_d$, whitening bounds the aggregated ellipsoidal moment of order four
by $a'=a/b^2$ and the maximum trace by $t_*a/b$.
In row~1 the squared covariance norms sum to at most $Ba'$. For rows 2 and 3,
\[
 \sum\nolimits_{i\in R}\|A^{-1/2}C_i A^{-1/2}-I_d/|R|\|_{\mathrm F}^2
 \le b^{-2}\sum\nolimits_{i\in R}\|C_i-A/|R|\|_{\mathrm F}^2
 \le b^{-2}\alpha
\]
by least squares. Induction establishes the discrepancy bound $C_4\sqrt a/b<D/b$ for $j>0$,
and $D$ for $j=0$. Conditioning on the independent shift,
Lemma~\ref{sp:lem:balanced-heat-profile} then implies
\[
 \E[w_{\rm heat}(L_{E,rq_j}(Y_Q))]\le2UD/b+C_{\rm heat}\sqrt{rq_j/b}.
\]

\paragraph{Summing the replacement errors.}
For $s=2,3/2$, integral comparison yields
\[
 \frac{h_0^{s-1}}n\sum\nolimits_{j=0}^{\infty}q_j^{-s}
 \le H_s:=\theta+\frac{(1+c_0\theta)^{1-s}}{c_0(s-1)}+L^{-2}.
\]
The two grid corrections total at most $2/(nh_0)\le L^{-2}$.
Using $n-j\ge47n/48$ in \eqref{sp:eq:balanced-stage-early} gives
\begin{equation}\label{sp:eq:balanced-early-total}
 \sum_{j=0}^{J-1}e_j\le uD+v\sqrt a,\qquad
 u=P\frac{2UH_2}{br^2L^2},\quad
 v=P\frac{C_{\rm heat} H_{3/2}}{L\sqrt{br^3}},\quad
 P=\frac{48c_{\rm dom} B_{\rm mom}}{47\underline p}.
\end{equation}
For $j\ge J$, $w_{\rm heat}\le U$. The same insertion of $X_{ni}$ with
$\{\Sigma_{\rm rem}(Q)\succeq0\}$ yields the factor $1/(n-j)$.
Since $\Cov(V_i)=C_i$, insertion of $V_i$ also costs $c_{\rm dom}$.
With $Q'=Q\cup\{i\}$ we enlarge $\mathcal G$ by the condition
$h_0I_d+C(Q')/2-rq_j I_d\succeq\lambda q_j I_d$.
Averaging $i$ uniformly given $Q'$ produces the factor $1/(j+1)$.
The smaller factor is at most $2/n$.

Because $j_0\le J$ and $J\ge n/48-1$, $nh_0>c_0$ implies $q_J\ge q:=c_0/48$.
Using $q_j=q_J+c_0(j-J)/n$, integral comparison yields
\begin{equation}\label{sp:eq:balanced-late-total}
 \sum_{j=J}^{n-1}e_j\le w(C_4)a,\qquad
 w(x)=\frac{Uc_{\rm dom} B_{\rm mom}}{\underline p\,r^2}
 \left(\frac{2}{x^2q^2}+\frac{2}{c_0q}\right),\quad x>0.
\end{equation}
Substitution at $B=1$ in row~1 and in rows 2 and 3 verifies $s_Tu<1$.
In row~1, $\underline p,c_{\rm dom}$ are constant in $B$. At $C_4=375\sqrt B$,
$Bu,\sqrt B\,v,w(C_4)$ are bounded by their values at $B=1$ because
$H_s,C_4^{-2}$ decrease in $B$.
Convolving \eqref{sp:eq:balanced-aux-input} and adding the replacement estimates yields
\[
 T_{h_0}\le uD+(\sqrt8 C_3^{\mathrm G}+v)\sqrt a+
 [8P_{\mathrm G}(a_{\mathrm G})+w(C_4)]a .
\]
By \eqref{sp:eq:heat-reverse}, \eqref{eq:cov-smoothing-coefficients}
and $\sqrt a<1/C_4$, $D/\sqrt a\le F_{\mathrm{cov}}(C_4)$. With the parameters
from row $j$ of \eqref{eq:cov-trial-parameters},
\begin{subequations}
\begin{equation}\label{eq:cov-trial-formula}
 \begin{aligned}
 F_{\mathrm{cov}}(x)&=\max\left\{s_0 L,\,
 \frac{s_1 L+s_T\bigl[\sqrt8 C_3^{\mathrm G}+v+
 (8P_{\mathrm G}(a_{\mathrm G})+w(x))/x\bigr]}{1-s_Tu}\right\},\\
 \min\{x\ge C_{4,\min}:F_{\mathrm{cov}}(x)\le x\}
 &=\begin{cases}
 K_{\mathrm{cov}}^{(1)}(B),&j=1,\\
 K_{\mathrm{cov}}^{(2)},&j=2.
 \end{cases}
 \end{aligned}
\end{equation}
With the parameters from row~3 of \eqref{eq:cov-trial-parameters},
\begin{equation}\label{eq:common-fourth-coefficient}
 C_4^{\mathrm{com}}=\min\{x\ge C_{4,\min}:F_{\mathrm{cov}}(x)\le x\}.
\end{equation}
\end{subequations}
The minimum exists in each row since $F_{\mathrm{cov}}$ is continuous and nonincreasing
with finite limit at infinity. For every $C_4$ at least this minimum,
$C_4<D/\sqrt a\le F_{\mathrm{cov}}(C_4)\le C_4$ closes the induction.
Substitution yields
\begin{equation}\label{eq:cal-com-fourth}
 \begin{aligned}
 F_{\mathrm{cov}}(375\sqrt B)&\le369\sqrt B,&&\quad j=1,\\
 F_{\mathrm{cov}}(310)&\le305,&&\quad j=2,\\
 F_{\mathrm{cov}}(280)&\le279.96,&&\quad j=3.
 \end{aligned}
\end{equation}
\end{proof}

\begin{corollary}[Bound with a separate supremum for each summand]\label{sp:thm:separate}
For independent centered $X_i$ of common covariance $I_d$ and finite
fourth moments, let $a_{\rm sep}$ be as in \eqref{sp:eq:separate-pooled}.
Then $S_n=n^{-1/2}\sum_{i=1}^n X_i$ satisfies
\begin{equation}\label{sp:eq:main}
 \DE(S_n,Z)\le C_4^{\mathrm{com}}\sqrt{a_{\rm sep}}.
\end{equation}
For i.i.d.\ summands the moments coincide and equal $M_4^{\mathrm w}(X_1)/n$, so
\begin{equation}\label{sp:eq:iid}
 \DE(S_n,Z)\le C_4^{\mathrm{com}}\sqrt{M_4^{\mathrm w}(X_1)/n}.
\end{equation}
\end{corollary}

\begin{proof}
Since $C_i=I_d/n$ and $d/n\le a_{\rm pool}\le a_{\rm sep}$,
the last case of Corollary~\ref{sp:cor:balanced-near-homogeneous} applies.
For independent copies $a_{\rm sep}=M_4^{\mathrm w}(X_1)/n$.
\end{proof}

\subsection{A fourth-moment induction step for identically distributed summands}\label{iid:sec:fourth-induction}

For a trial coefficient $C_4\ge90$, we specify two sets of parameters.
Here $c_6,u_1,u_2,u_3$ are from Lemma~\ref{i73:late-profile}.
\begin{equation}\label{iid:eq:fourth-inputs}
\begin{array}{c|rrrrrrr}
 d&c&U_G&U&I&s&x&10^3(M-1)\\\hline
 2\le d\le6&2&c_6&u_1&6.11&11.02&218&16\\
 d\ge7&9/7&u_3&u_2&8&11.56&299&12
\end{array}
\end{equation}
For each row $r$, we use $p_0=1/8$, $q_0=7/8$, $v=1/2$,
$c_{\rm Gauss}=2c/7$, $J=3+c_{\rm Gauss}$ and $J_2=2+9c/7$.
With $P_o,P_p$ and $\mathfrak b$ from Lemma~\ref{iid:lem:early-remainder}, we set
\begin{equation}\label{iid:eq:fourth-early}
\begin{aligned}
 A_e&=2[P_p(0)+c_{\rm Gauss}P_o(0)],&
 B_e&=\int_0^\infty(P_p+c_{\rm Gauss}P_o)\,d\mathfrak b,\\
 \chi&=\{1-(x+1)/C_4^2\}^{-1/2},&
 L&=(x+1)(A_e C_4/s^4+B_e/s^3).
\end{aligned}
\end{equation}
The band constants $C_*,C_{\rm int}$ in \eqref{sp:eq:heat-capped-average} yield
$P=2\sqrt{2C_*}\,I+C_{\rm int}\sqrt{2UI+I^2/2}$. We write
\[
 \eta=\sqrt{2C_4^2/(2C_4^2-1)},\qquad y_{C_4}=299/(C_4^2-1/2),\qquad
 R_{C_4}=1+(y_{C_4}/2)\log(4/y_{C_4}),
\]
$c_{\rm bin}=1+10^{-3}$ and
$E_0(C_4)=3p_0^x(A_e C_4+B_es)/(2s^4)+2C_4p_0^{2C_4^2-1}$.
For $c_{\rm cub}$ from \eqref{eq:frac-cubic-coefficient}, the replacement coefficient is
\begin{equation}\label{iid:eq:fourth-replacement}
\begin{aligned}
 E_r(C_4)={}&\chi L+\eta\left(R_{C_4}\frac{2UMJ C_4}{v^2x}
                            +\frac{2MJP}{v^{3/2}\sqrt x}\right)
 +\frac{UMJ\eta^4}{2v^2C_4^3}\\
 &+c_{\rm bin}\left(\frac{c_{\mathrm{cub}}}{6v^{3/2}}+\frac{U_GJ_2}{v^2C_4}\right)
 +E_0(C_4).
\end{aligned}
\end{equation}
For the smoothing parameters of Lemma~\ref{exp:signed-reverse},
$\ell_{\rm in}$ denotes the sum of the two constants $J,K$ in
\eqref{gm:eq:JK}, $S=\max(S_+,S_-)$ in \eqref{ind:eq:smoothing-coefficients}, and
$\lambda=2\overline\Phi(2)$. With $s_r$ from row $r$,
\begin{equation}\label{iid:eq:fourth-map}
\begin{aligned}
 H_4^{\mathrm{iid}}(C_4)&=\max_{r\in\{1,2\}}\max\left\{
     \ell_{\rm in}s_r,\frac{E_r(C_4)+Ss_r}{1-\lambda}\right\},\\
 C_4^{\mathrm{iid}}&=\inf\{C_4\ge90:H_4^{\mathrm{iid}}(C_4)\le C_4\}.
\end{aligned}
\end{equation}

\begin{lemma}[A fourth-moment induction step]\label{iid:lem:induction-step}
Suppose $Y_1,\ldots,Y_n$ are independent copies of a centered vector $Y$
in $\R^d$, $d\ge2$, with $\Cov(Y)=I_d$ and $B=M_4^{\mathrm w}(Y)<\infty$.
For $S_j=j^{-1/2}\sum_{i=1}^j Y_i$ and $Z\sim\mathcal N(0,I_d)$,
write $D_j=\DE(S_j,Z)$. If $C_4\ge90$, $n>C_4^2B$ and
$D_j\le C_4\sqrt{B/j}$ for $1\le j<n$, then
\[
 D_n\le H_4^{\mathrm{iid}}(C_4)\sqrt{B/n}.
\]
The trial $C_4=94$ satisfies
\begin{equation}\label{eq:cal-iid-fourth}
 H_4^{\mathrm{iid}}(94)<94,\qquad C_4^{\mathrm{iid}}\le94.
\end{equation}
\end{lemma}
\begin{proof}
By induction \cite{Bentkus2003}, an unreplaced sum with variance
$b_kI_d$, $b_k=(n-k-1)/n>0$, has discrepancy at most $C_4\beta/\sqrt{b_k}$
after conditioning on any independent shift, where $\beta=\sqrt{B/n}<1/C_4$
and $B\ge d$.

For $\sigma^2=v/q_0$, we use
$\mathcal{L}(V)=p_0\mathcal{L}(2Y)+q_0\mathcal N(0,\sigma^2I_d)$.
The identities $4p_0+q_0\sigma^2=8p_0=1$ ensure three-moment matching
\cite[proof of Theorem~2.1]{Zhilova2022Supplement}.
For $f_{E,\varepsilon,9}$ at $\varepsilon=s\beta$, we replace $Y_i$
by copies of $V$, then these copies by standard Gaussians. In the first, with $T=Y/\sqrt n$,
the remainder is $\E[R(T)-R(2T)/8]-q_0\E R(Z_{(\sigma^2/n)I_d})$.
Diagonalizing $H\in\mathcal Q_d$ gives
$\E[(Z^THZ)^2]=(\tr H)^2+2\tr H^2\le d+2$, with equality at $H=I_d/\sqrt d$.
Since $B\ge d$ and $1+2/d\le c$ by \eqref{iid:eq:fourth-inputs},
$M_4^{\mathrm w}(Z)\le cB$. The Gaussian contribution is therefore bounded by
$c_{\rm Gauss}B/n^2$, and the comparisons have fourth-moment factors $J,J_2$.

For $N_k\sim\operatorname{Bin}(k,q_0)$, $k\ge1$, the following holds for $0<r\le2$:
\[
 \E\!\left[\left(\frac{kq_0}{1\vee N_k}\right)^r\right]
 \le L_{\rm bin}(kq_0),\qquad L_{\rm bin}(z)=1+3/z+85/z^2 .
\]
Indeed, for the rising factorial $(x)_l$,
$\E[(N_k+1)_l^{-1}]\le[(k+1)_lq_0^l]^{-1}$ by shifting the binomial sum.
For integers $m\ge0$,
\[
 (1\vee m)^{-2}\le(m+1)_2^{-1}+3(m+1)_3^{-1}+85(m+1)_4^{-1}.
\]
For $m\ge1$ the difference is $(m-1)(74m+24)/[m^2(m+1)_4]$.
Taking expectations proves the bound for $r=2$, and H\"older's inequality
extends it to $r<2$.

For normalized gap $u$, Lemma~\ref{i73:late-profile} bounds the first
comparison's profile by
\[
 B[\min\{U_P,3g(u)\}+c_{\rm Gauss}\min\{U_G,g(u)\}]
 \le JB\min\{U,g(u)\},
\]
where $U_P=c_6,u_{\mathrm{dif}}$ in the respective rows and
$(U_P+c_{\rm Gauss}U_G)/J<U$. The integral of $\min\{U,g\}$ is at most $I$.

Write $k_0=\lceil xB\rceil+1\le(x+1)B\le n-2$. For $k<k_0$ we have
$b_k\ge\chi^{-2}$. Lemma~\ref{iid:lem:early-remainder} bounds each change by
$B(A_e C_4\beta+B_e\varepsilon)/(n^2\varepsilon^4\sqrt{b_k})$, giving
$\beta\chi L$ in total.
For $k_0\le k\le n-2$, we condition on the first $k$ mixture indicators,
the selected non-Gaussian values and the random ellipsoid in
\eqref{gm:eq:mixture}. The available Gaussian variance is
$t_k=\sigma^2N_k/n$. On $N_k>0$, Lemma~\ref{i73:late-profile} and
\eqref{gm:eq:high-profile} bound the change by
\begin{equation}\label{iid:eq:fourth-late}
 \frac{JB}{n^2\sqrt{b_k}}\left(2U C_4\beta t_k^{-2}+Pt_k^{-3/2}\right).
\end{equation}
Since $k\ge2x\ge436$, $L_{\rm bin}(kq_0)\le L_{\rm bin}(436q_0)<M$. Thus
$\E[t_k^{-r};N_k>0]\le M(vk/n)^{-r}$ for $r=3/2,2$.
With $N=n-1$ and $y=xB/N$, log-convexity implies the integral comparison
\[
 \sum_{k=k_0}^{n-2}\frac{k^{-r}}{\sqrt{b_k}}
 \le\sqrt n\int_{xB}^N\frac{du}{u^r\sqrt{N-u}}
 \le\begin{cases}
 2\eta/\sqrt{xB},&r=3/2,\\
 \eta R_{C_4}/(xB),&r=2.
 \end{cases}
\]
Indeed, the substitution $z=\sqrt{1-u/N}$ produces the factor
$\sqrt{1-y}+y\operatorname{artanh}\sqrt{1-y}\le R_{C_4}$ in the second bound,
using $y\le y_{C_4}<0.04$.
This accounts for the second term of $\beta E_r(C_4)$. At $k=N$, the average
on $\{N_k>0\}$ is bounded by $UMJB/(v^2N^2)\le UMJ\eta^4\beta^4/(2v^2)$.

In the Gaussian comparison at step $j+1$, the available variance is
$R_j/n$, where $R_j=j+\sigma^2 N'_j$ and
$N'_j\sim\operatorname{Bin}(N-j,q_0)$. Adding an independent
$\operatorname{Bin}(j,q_0)$ count to $N'_j$ produces $B_N\sim\operatorname{Bin}(N,q_0)$
and $R_j\ge\sigma^2(1\vee B_N)$ on $R_j>0$. Hence for $r=3/2,2$,
\[
 \E[(R_j/n)^{-r};R_j>0]\le v^{-r}(1+1/N)^2 L_{\rm bin}(Nq_0)
 <c_{\rm bin}v^{-r}
\]
by $N\ge 2C_4^2-1\ge16199$.
The Cauchy--Schwarz inequality implies $\|(\E[Y^{\otimes3}])_{(1)}\|_{\mathrm{op}}\le\sqrt B$.
The cubic and remainder estimates of Lemmas~\ref{fr:lem:cubic-contraction}
and~\ref{i73:late-profile}, with \eqref{eq:frac-cubic-coefficient}, yield
$c_{\rm bin}\{(c_{\mathrm{cub}}/6)v^{-3/2}\beta+U_GJ_2v^{-2}\beta^2\}$.

For $k_0\le k\le n-2$ on $N_k=0$, the small-width estimate and
$b_k^{-1}\le k+2$ bound the contribution by
\[
 \frac{\beta(A_e C_4+B_es)}{Bs^4}\sum_{k=k_0}^{\infty}p_0^k\sqrt{k+2}
 \le\frac{3\beta p_0^{k_0/2}(A_e C_4+B_es)}{Bs^4}.
\]
The last step of the first comparison and the first of the second each
cost at most $p_0^N$ on the zero-variance event.
From $B\ge2$, $k_0\ge2x$ and monotonicity of $\sqrt n\,p_0^{n-1}$ for
$n\ge2C_4^2$, the zero-variance contribution is at most $\beta E_0(C_4)$.

Using $\beta<1/C_4$, we obtain $T_\varepsilon(S_n,Z)/\beta\le E_r(C_4)$
in \eqref{iid:eq:fourth-replacement}. Proposition~\ref{gm:prop:smoothing}
then implies $D_n/\beta\le H_4^{\mathrm{iid}}(C_4)$.
At $C_4=94$, the bounds $A_e\le4.28+2.68c_{\rm Gauss}$ and
$B_e\le22.95+12.05c_{\rm Gauss}$ imply $(E_1,E_2)<(37.23,39.31)$
componentwise. With $s_r\le11.56$ and Lemma~\ref{exp:signed-reverse},
$\max\{7.40\cdot11.56,(39.31+4.19\cdot11.56)/0.95\}<94$,
which proves \eqref{eq:cal-iid-fourth}.
\end{proof}

\section{Truncation and Gaussian comparison for \texorpdfstring{$3\le p<4$}{3 <= p < 4}}\label{fr:app:details}

Let $Y_1,\ldots,Y_n$ be independent centered vectors with average covariance
$I_d$ and finite $p$th moments, $3\le p<4$. We write $X_i=Y_i/\sqrt n$,
$S_n=\sum_{i=1}^nX_i$, $C_i=\operatorname{Cov}(X_i)$, and $q=p/2$. Then
\begin{equation}\label{fr:eq:moment-scale}
 j=\sup_{H\in\mathcal Q_d}\sum_{i=1}^n\E[(X_i^THX_i)^q]
   =n^{1-p/2}\overline M_p=\beta_p^{p-2},
 \qquad \beta_p=\frac{\overline M_p^{1/(p-2)}}{\sqrt n}.
\end{equation}
For an ellipsoid $E$ and $Z_Q\sim\mathcal N(0,Q)$, let
$F_Q(x)=\Pp(x+Z_Q\in E)$.
The proof bounds the conditional moments after truncation and compares the
resulting Gaussian mixture with the target.

\subsection{The quadratic form used for truncation}

\begin{lemma}\label{fr:optimizer}
We use $\mathrm{Sym}_d^+=\{B\in\mathrm{Sym}_d:B\succeq0\}$.
Here $1<q<2$ and $\mu$ is a finite measure on $\mathrm{Sym}_d^+$ with
$\int_{\mathrm{Sym}_d^+}\|B\|_{\mathrm F}^q\,\mu(dB)<\infty$.
We set $g=\max_{H\in\mathcal Q_d}\int_{\mathrm{Sym}_d^+}\langle H,B\rangle^q\,\mu(dB)$.
If $g>0$, a maximizer $H_*$ is positive definite on
$V_{\mathrm{supp}}=\operatorname{range}(\int_{\mathrm{Sym}_d^+} B\,\mu(dB))$ and may be taken zero on
$V_{\mathrm{supp}}^\perp$. With $t(B)=\langle H_*,B\rangle$,
\[
 \begin{aligned}
 \int_{\mathrm{Sym}_d^+} t^{q-1}B\,\mu(dB)&=gH_*,\\
 \int_{\mathrm{Sym}_d^+} t^{q-2}\langle K,B\rangle^2\,\mu(dB)&\le g\|K\|_{\mathrm F}^2,
 \quad K\in\mathrm{Sym}_d.
 \end{aligned}
\]
The integrand is zero at $B=0$. If $g=0$, then $B=0$ almost
everywhere and both relations are trivial.
\end{lemma}
\begin{proof}
For $g=0$, evaluating at $H=I_d/\sqrt d$ shows that $B=0$ almost everywhere.
Otherwise, $\int_{\mathrm{Sym}_d^+} v^TBv\,\mu(dB)=0$ for each basis vector of $V_{\mathrm{supp}}^\perp$,
so $B$ annihilates $V_{\mathrm{supp}}^\perp$ almost everywhere.
Compression to $V_{\mathrm{supp}}$ preserves $\tr(KB)$ and contracts $\|K\|_{\mathrm F}$.
Compactness and homogeneity ensure the existence of a unit maximizer $H_*$ on this subspace.
If $H_*v=0$ for a unit $v\in V_{\mathrm{supp}}$, then
$(H_*+svv^T)/\sqrt{1+s^2}$ gives
\[
 g\bigl((1+s^2)^{q/2}-1\bigr)\ge s^q\int_{\mathrm{Sym}_d^+}(v^TBv)^q\,\mu(dB),
\]
The integral is positive since $v\in V_{\mathrm{supp}}$, contradicting
$q<2$ as $s\downarrow0$. Thus $H_*$ is positive definite on $V_{\mathrm{supp}}$. Stationarity on the unit sphere, paired with $H_*$,
yields $\int_{\mathrm{Sym}_d^+} t^{q-1}B\,\mu(dB)=gH_*$.

On this subspace the self-adjoint operator
$\mathcal T(K)=\int_{\mathrm{Sym}_d^+} t^{q-2}\tr(KB)B\,\mu(dB)$
is well defined since $t\ge\lambda_{\min}(H_*)\tr B$.
Replacing $K$ by $|K|$ preserves the Frobenius norm and increases
$\langle K,\mathcal T(K)\rangle$. Hence a top eigenvector $K$ can be taken
positive semidefinite. Since $\mathcal T(H_*)=gH_*$ and $\tr(KH_*)>0$,
the top eigenvalue is $g$. Compression establishes the bound.
\end{proof}

For $\mu=\sum_{i=1}^n\mathcal{L}(X_iX_i^T)$, the first matrix moment is
$I_d$. Lemma~\ref{fr:optimizer} with $g=j$ provides $Q_i=X_i^TH_*X_i$ such that
\begin{equation}\label{fr:weighted}
 \sum_{i=1}^n\E\!\left[Q_i^{q-2}(X_i^THX_i)^2\right]\le j\|H\|_{\mathrm F}^2,
\end{equation}
for symmetric $H$, with zero integrand at $X_i=0$. Moreover,
\begin{equation}\label{fr:euler}
 \sum_{i=1}^{n}\E[Q_i^q]=j,\qquad
 \frac1n\sum_{i=1}^{n}\E[Q_i^{q-1}Y_iY_i^T]=jH_*.
\end{equation}
For a singular second-moment matrix, the argument applies on its range.

\subsection{Truncation and conditional moment bounds}
For $L_{\mathrm{cut}}>1$ and $0<c<1$, write $r=L_{\mathrm{cut}}\beta_p$,
$u_i=Q_i/r^2$, $p_i=\E[1-\pi(u_i)]$, and $s_i=1-p_i$.
Given the summands, the decisions on $J=\{i:p_i\le c\}$ are independent,
each with probability $\pi(u_i)$ of keeping $X_i$. Outside $J$, all summands
are discarded.
The deterministic and randomized truncation rules use, respectively,
\begin{align*}
 \pi(u)&=\Ind _{\{u\le1\}},\\
 \pi(u)&=
 \begin{cases}1,&0\le u\le1,\\
 (\sqrt u-\lambda)/(u-\lambda),&u>1,
 \end{cases}\qquad 0<\lambda<1 .
\end{align*}

For $i\in J$, $\xi_i\sim\mathrm{Bernoulli}(s_i)$ indicates whether $X_i$
is kept. The conditional mean and covariance of $X_i$ given $\xi_i=1$
are $\mu_i,B_i$.
We take $T_i=\mu_i$ when $\xi_i=1$ and $T_i=X_i$ otherwise. Independently of
$(\xi_i,T_i)$, $V_i$ has the distribution of $X_i-\mu_i$ given $\xi_i=1$. Thus
$X_i\overset{d}{=}T_i+\xi_i V_i$. For $i\notin J$ we use $T_i=X_i$
and $\xi_i=B_i=V_i=0$. The triples are independent across indices. We write
\[
 D_i=\Cov(T_i),\quad \Sigma_T=\sum_{i=1}^{n}D_i,\quad
 R_i=(\xi_i-s_i)B_i,\quad T=\sum_{i=1}^{n}T_i,\quad K=\sum_{i=1}^{n}\xi_i B_i.
\]
By conditional centering and the total covariance identity,
\begin{equation}\label{fr:decomposition}
 \E[T_i]=0,\qquad C_i=s_i B_i+D_i,\qquad
 K=I_d-\Sigma_T+\sum_{i=1}^{n}R_i.
\end{equation}
Given the indicators and the discarded values, $S_n$ has the same distribution as
$T+\sum_{\substack{1\le i\le n\\\xi_i=1}}V_i$, with covariance $K$. For $A=\E K=I_d-\Sigma_T$,
$a,v$ bound the operator norm and trace of the covariance operator of $K-A$.
The remaining bounds are
$\|R_i\|_{\mathrm F}\le b$, $\|\Sigma_T\|_{\mathrm F}\le h$, and
$\sup_{H\in\mathcal Q_d}\sum_{i=1}^n\E\|H^{1/2}T_i\|^3\le\gamma$. We write $a_*=jr^{4-p}$.

\begin{lemma}\label{fr:budgets}
The bounds below hold whenever $\pi$ satisfies
\[
 \pi(u)u^{2-q}\le1,\qquad
 1-\pi(u)\le \kappa_p u^{q-1},\qquad
 1-\pi(u)\le\psi_p u^q,\quad u\ge0.
\]
The deterministic rule satisfies these conditions with $\kappa_p=\psi_p=1$.
For the randomized rule, the constants are
\[
 \kappa_p=\max_{y\ge1}\frac{(y-1)y^{3-p}}{y^2-\lambda},
 \qquad \psi_p=\max_{y\ge1}\frac{(y-1)y^{1-p}}{y^2-\lambda}.
\]
For either rule we may take
\begin{gather}
 a=c a_*,\qquad b=\sqrt{a_*/(1-c)},\qquad
 b_-=\sqrt{a_*},\qquad v=\psi_p L_{\mathrm{cut}}^{4-2p},\label{fr:budget-list}\\
 h=L_{\mathrm{cut}}^{2-p}\max\left\{\frac{\kappa_p}{1-c},
                 \left(\frac{\psi_p}{c}\right)^{(p-2)/p}\right\},
 \qquad \gamma=\beta_p h^{(p-3)/(p-2)} .\label{fr:budget-h}
\end{gather}
In addition,
\begin{equation}\label{fr:budget-signed-variance}
 -R_i\preceq b_-I_d,\qquad
 \sum_{i=1}^{n}\E[R_i^2]\preceq bcI_d,\qquad
 \tr\sum_{i=1}^{n}\E[R_i^2]\le v .
\end{equation}
\end{lemma}

\begin{proof}
For randomized truncation, the substitution $y=\sqrt u>1$ gives
$1-\pi=y(y-1)/(y^2-\lambda)$ and $\pi y\le1$.
The deterministic bounds follow from $\pi(u)=\Ind_{\{u\le1\}}$.

By $\pi(u)u^{2-q}\le1$ and \eqref{fr:weighted},
\[
 \sum_{i=1}^n\E[\pi(u_i)(X_i^THX_i)^2]\le a_*\|H\|_{\mathrm F}^2 .
\]
For $i\in J$, $s_iB_i\preceq M_i:=\E[\pi(u_i)X_iX_i^T]$.
The Cauchy--Schwarz inequality with $H=M_i/\|M_i\|_{\mathrm F}$ when $M_i\ne0$
implies $\|M_i\|_{\mathrm F}^2\le s_i a_*$.
Consequently $\|B_i\|_{\mathrm F}\le b$ and $s_i\|B_i\|_{\rm op}\le b_-$.
The latter implies $-R_i\preceq b_-I_d$. For symmetric $H$, independence
and the conditional Cauchy--Schwarz inequality yield
\[
 \sum_{i=1}^n \E[(\tr(HR_i))^2]
 =\sum_{i\in J}s_ip_i(\tr(HB_i))^2
 \le\sum_{i\in J}p_i\E[\pi(u_i)(X_i^T|H|X_i)^2]
 \le ca_*\|H\|_{\mathrm F}^2 .
\]
The trace of this covariance operator is
$\sum_{i\in J}s_ip_i\|B_i\|_{\mathrm F}^2\le a_*\psi_p j/r^p=v$,
since $\sum_{i=1}^n p_i\le\psi_p j/r^p$. Also
$\sum_{i=1}^n \E[R_i^2]\preceq bc\sum_{i\in J}s_iB_i\preceq bcI_d$.

For $i\in J$, $s_i\mu_i=-\E[(1-\pi(u_i))X_i]$, so the Cauchy--Schwarz inequality
and $D_i=\E[(1-\pi(u_i))X_iX_i^T]+s_i\mu_i\mu_i^T$ imply
$D_i\preceq s_i^{-1}\E[(1-\pi(u_i))X_iX_i^T]$.
With $w_i=(1-\pi(u_i))/s_i$ on $J$ and $w_i=1$ on $J^c$,
Hölder's inequality with $q'=q/(q-1)$ yields, for $H\in\mathcal Q_d$,
\[
 \tr(H\Sigma_T)\le j^{1/q}\Bigl(\sum_{i=1}^n\E[w_i^{q'}]\Bigr)^{1/q'},
 \qquad
 \sum_{i=1}^n\E[w_i^{q'}]\le\frac{j}{r^p}
 \max\Bigl\{\Bigl(\frac{\kappa_p}{1-c}\Bigr)^{q'},\frac{\psi_p}{c}\Bigr\}.
\]
The last bound uses $1-\pi(u_i)\le\kappa_p u_i^{q-1}$ on $J$ and
$c<p_i\le\psi_p \E[u_i^q]$ outside $J$. Taking the supremum over $H\in\mathcal Q_d$, we obtain
$\|\Sigma_T\|_{\mathrm F}\le h$. Since $T_i$ is the conditional mean of
$X_i$ given the indicator and discarded value, Jensen's inequality and interpolation yield
\[
 \sum_{i=1}^n\E\|H^{1/2}T_i\|^3
 \le\bigl(\tr(H\Sigma_T)\bigr)^{(p-3)/(p-2)} j^{1/(p-2)}
 \le\gamma ,
\]
with the zeroth power equal to one at $p=3$.
\end{proof}

\begin{lemma}\label{fr:lem:conditional-centered-fourth}
For the two truncation rules above, given the indicators $(\xi_i)$, the sum of the centered fourth moments
for indices $i\in J$ with $\xi_i=1$, measured in the seminorm $\|H^{1/2}\cdot\|$,
is at most $a_* /[(1-c)(1-\delta)]$,
uniformly over $H\in\mathcal Q_d$,
where $0<\delta<2/3$ may be any number satisfying
\begin{equation}\label{fr:eq:penal-delta}
 4\delta^3(1+\alpha_0)\ge(4-6\delta)^2,\qquad
 \alpha_0=
 \begin{cases}
 (1-c)/c,&\text{deterministic truncation},\\
 \lambda(1-c)^3/c,&\text{randomized truncation}.
 \end{cases}
\end{equation}
For $\alpha_0=0$ one may take
$(1-\delta)^{-1}=1+2/\sqrt3$.
\end{lemma}
\begin{proof}
For a Hilbert-valued $W$ with finite fourth moment, we write $U=W-\mu$,
$\mu=\E W$, $s=\E\|U\|^2$, $t=\|\mu\|^2$ and $F=\E\|U\|^4$.
The cubic term satisfies
\[
 4|\E[\langle\mu,U\rangle(\|U\|^2-s)]|
 \le\delta(F-s^2)+(4/\delta)\E\langle\mu,U\rangle^2 .
\]
Expanding $\E\|W\|^4$ and using $\E\langle\mu,U\rangle^2\le st$ yields
\[
 \E\|W\|^4+\alpha_0 t^2-(1-\delta)F
 \ge \delta s^2+(6-4/\delta)st+(1+\alpha_0)t^2\ge0
\]
by \eqref{fr:eq:penal-delta}.

We use $T_{\rm raw}(H)=\sum_{i\in J}\E[(X_i^THX_i)X_iX_i^T\mid\xi_i=1]$
and $T_\mu(H)=\sum_{i\in J}(\mu_i^TH\mu_i)\mu_i\mu_i^T$.
For $\pi_i=\pi(u_i)$ on $J$ and $\pi_i=0$ elsewhere, we write
\[
 W_i=\E[(Q_i^{q-1}-r^{p-4}\pi_iQ_i)X_iX_i^T]\succeq0,\qquad W=\sum\nolimits_{i=1}^nW_i .
\]
For any rule satisfying $\pi(u)u^{2-q}\le1$, \eqref{fr:euler} and
$s_i\ge1-c$ on $J$ yield
$(1-c)T_{\rm raw}(H_*)\preceq a_*H_*-r^{4-p}W$.
For $i\in J$, the Cauchy--Schwarz inequality implies
$\mu_i\mu_i^T\preceq(p_i/s_i^2)\E[(1-\pi_i)X_iX_i^T]$.
Under deterministic truncation,
$\mu_i^TH_*\mu_i\le r^2$ and $(1-c)\alpha_0p_i/s_i^2\le1$.
Under randomized truncation, $\pi(u)\sqrt u\le1$ implies
$\mu_i^TH_*\mu_i\le r^2/s_i^2$, and $(1-c)\alpha_0p_i/s_i^4\le\lambda$.
In the two cases, respectively,
$u^{q-1}-u\pi(u)\ge1-\pi(u)$ and
$u^{q-1}-u\pi(u)\ge\lambda(1-\pi(u))$ where $\pi(u)<1$.
It follows that $(1-c)\alpha_0T_\mu(H_*)\preceq r^{4-p}W$.

Thus $(1-c)(T_{\rm raw}+\alpha_0T_\mu)(H_*)\preceq a_*H_*$.
The operator has a positive semidefinite top eigenvector by the argument
in Lemma~\ref{fr:optimizer}. Taking its inner product with this inequality yields
$\|T_{\rm raw}+\alpha_0T_\mu\|_{\rm op}\le a_* /(1-c)$.
Given the indicators, the centering inequality applies to each
$H^{1/2}X_i$ with $\xi_i=1$. Summing and bounding by the sum over $J$
completes the proof.
\end{proof}

\subsection{Bounds for tensor moments of the increments}\label{fr:sec:joint-tensors}

For a symmetric matrix $R_i$, $R_i^{\otimes2}$ is its tensor square with
the Hilbert norm and $R_i^2$ its matrix square.

Throughout this calculation $(T_i,R_i)$, $1\le i\le n$, are independent centered pairs, with
$R_i=\zeta_iB_i$ for deterministic positive semidefinite $B_i$.
We write
\[
 D_i=\E[T_iT_i^{T}],\quad \Sigma_T=\sum_{i=1}^{n}D_i,\quad
 h=\|\Sigma_T\|_{\mathrm F},\quad
 \gamma=\sup_{\substack{H\succeq0\\\|H\|_{\mathrm F}=1}}
        \sum_{i=1}^{n}\E[(T_i^{T}HT_i)^{3/2}].
\]
On the Hilbert space of symmetric matrices we define
\[
 {\cal C}_R(H)=\sum\nolimits_{i=1}^{n}\E[\langle R_i,H\rangle\,R_i],
 \qquad\|{\cal C}_R\|_{\mathrm{op}}\le a,\qquad
 \operatorname{tr}{\cal C}_R=v.
\]
We assume $\|R_i\|_{\mathrm F}\le b$ almost surely. For sums over a subset,
$h,v,\gamma$ refer to that subset. The bounds $a,b$ carry over from the
full sum.

For random elements $U_i,V_i$ of real Hilbert spaces, the operator
$\mathcal C_U(u)=\sum_{i=1}^{n}\E[\langle U_i,u\rangle U_i]$ satisfies
\begin{equation}\label{fr:eq:joint-cross-moment}
 \left\|\sum\nolimits_{i=1}^{n}\E[U_i\otimes V_i]\right\|_{\mathrm{HS}}^2
 \le \|\mathcal C_U\|_{\mathrm{op}}\sum\nolimits_{i=1}^{n}\E[\|V_i\|^2].
\end{equation}
For each basis vector $e_j$ in an orthonormal basis of the space of the $V_i$,
the Cauchy--Schwarz inequality yields
$\|\sum_{i=1}^n\E[U_i\langle V_i,e_j\rangle]\|^2
\le\|\mathcal C_U\|_{\rm op}\sum_{i=1}^n\E[\langle V_i,e_j\rangle^2]$.
Summation over $j$ proves \eqref{fr:eq:joint-cross-moment}.

\begin{lemma}[Bound for the symmetrized third-order tensor]\label{fr:lem:joint-cubic}
\[
 \left\|\left[\operatorname{sym}\left(\sum\nolimits_{i=1}^{n}
       \E[T_i\otimes R_i]\right)\right]_{(1)}\right\|_{\mathrm{op}}\le\sqrt{ah}.
\]
Since $R_i$ is symmetric, the symmetrization averages the three placements
of the vector $T_i$.
\end{lemma}
\begin{proof}
For $\|H\|_{\mathrm F}=1$, the Cauchy--Schwarz inequality implies
\[
 \left|\sum\nolimits_{i=1}^n\E[(u^TT_i)\operatorname{tr}(HR_i)]\right|
 \le\sqrt{a\,u^T\Sigma_Tu}\le\sqrt{ah}\|u\|.
\]
The other placements contract $H$ against $N_u=\sum_{i=1}^n\E[T_i(R_i u)^T]$
and its transpose. Since $Buu^TB\preceq(u^TBu)B$ for $B\succeq0$,
\[
 V_u:=\sum\nolimits_{i=1}^n\E[R_i uu^T R_i]\preceq\mathcal C_R(uu^T),
 \qquad \|V_u\|_{\mathrm F}\le a\|u\|^2 .
\]
With an independent copy $(T'_j,R'_j)_j$, the Cauchy--Schwarz inequality gives
\[
 \|N_u\|_{\mathrm F}^2\le
 \left(\sum\nolimits_{i,j=1}^n\E[(T_i^TT'_j)^2]\right)^{1/2}
 \left(\sum\nolimits_{i,j=1}^n\E[(u^TR_iR'_ju)^2]\right)^{1/2}
 =h\|V_u\|_{\mathrm F}\le ah\|u\|^2 .
\]
The average of the three contractions has the same bound.
\end{proof}

\begin{lemma}[Bounds for tensor products of the covariances]\label{fr:lem:joint-cov-tensor}
\begin{equation}\label{fr:eq:joint-cov-tensor}
 \left\|\sum\nolimits_{i=1}^{n}D_i\otimes D_i\right\|_{\mathrm{HS}}
       \le\sqrt{2h}\gamma,\qquad
 \sum\nolimits_{i=1}^{n}\|D_i\|_{\mathrm F}^3\le\gamma h^{3/2}.
\end{equation}
\end{lemma}
\begin{proof}
For $h=0$ all $D_i=0$. Otherwise we write $\mathcal I_+=\{i:D_i\ne0\}$.
Jensen's inequality implies $g=\max_{H\in\mathcal Q_d}\sum_{i\in\mathcal I_+}\langle H,D_i\rangle^{3/2}\le\gamma$.
Lemma~\ref{fr:optimizer} at $q=3/2$ provides a maximizer $H$ positive definite
on $\operatorname{range}\Sigma_T$ and $t_i=\langle H,D_i\rangle>0$ on $\mathcal I_+$, with
\begin{equation}\label{fr:eq:joint-cov-kkt}
 \sum_{i\in\mathcal I_+}\sqrt{t_i}D_i=gH,\qquad
 \sum_{i\in\mathcal I_+}\frac{(\operatorname{tr}KD_i)^2}{\sqrt{t_i}}
                         \le g\|K\|_{\mathrm F}^2 .
\end{equation}
For $A_{ij}=\tr(D_iD_j)$, symmetry and the arithmetic--geometric mean inequality give
\[
 \left\|\sum_{i=1}^n D_i\otimes D_i\right\|_{\mathrm{HS}}^2
 =\sum_{i,j\in\mathcal I_+}A_{ij}^2
 \le\sum_{i,j\in\mathcal I_+}\sqrt{t_i/t_j}\,A_{ij}^2
 \le g\sum_{i\in\mathcal I_+}\sqrt{t_i}\|D_i\|_{\mathrm F}^2 ,
\]
where the second inequality uses \eqref{fr:eq:joint-cov-kkt} with $K=D_i$.
Since $D_i\preceq\Sigma_T$, the last sum times $g$ is at most
$g^2\tr(H\Sigma_T)\le\gamma^2h$. Also
$\sum_{i=1}^n\|D_i\|_{\mathrm F}^3\le
\sum_{i=1}^n\tr(\Sigma_TD_i)^{3/2}\le h^{3/2}g$ by the definition of $g$.
\end{proof}

\begin{lemma}[Further bounds for tensor moments of the increments]\label{fr:lem:joint-tensor-budgets}
We write $\Delta\Sigma_i=R_i-D_i$ and $\eta=b+\gamma^{2/3}$.
Then $\|\Delta\Sigma_i\|_{\mathrm F}\le\eta$ almost surely, and
\begin{equation}\label{fr:eq:joint-tensor-budgets}
\begin{aligned}
 \left\|\left[\operatorname{sym}\left(\sum\nolimits_{i=1}^{n}
           \E[\Delta\Sigma_i\otimes T_i]\right)\right]_{(1)}\right\|_{\mathrm{op}}
     &\le\sqrt{ah},\\
 \left\|\sum\nolimits_{i=1}^{n}\E[\Delta\Sigma_i\otimes T_i^{\otimes2}]
                                      \right\|_{\mathrm{HS}}
     &\le bh+\sqrt{2h}\gamma,\\
 \left\|\sum\nolimits_{i=1}^{n}\E[(\Delta\Sigma_i)^{\otimes2}]\right\|_{\mathrm{HS}}
     &\le\sqrt{av}+\sqrt{2h}\gamma,\\
 \left\|\sum\nolimits_{i=1}^{n}\E[(\Delta\Sigma_i)^{\otimes2}\otimes T_i]
                                      \right\|_{\mathrm{HS}}
     &\le b\sqrt{hv}+2bh^{3/2},\\
 \left\|\sum\nolimits_{i=1}^{n}\E[(\Delta\Sigma_i)^{\otimes2}\otimes T_i^{\otimes2}]
                                      \right\|_{\mathrm{HS}}
     &\le\eta^2h,\\
 \sum\nolimits_{i=1}^{n}\E[\|\Delta\Sigma_i\|_{\mathrm F}^3]
     &\le4bv+4\gamma h^{3/2}.
\end{aligned}
\end{equation}
\end{lemma}
\begin{proof}
Jensen's inequality with $H=D_i/\|D_i\|_{\mathrm F}$ for $D_i\ne0$ yields
$\|D_i\|_{\mathrm F}\le\gamma^{2/3}$, so $\|\Delta\Sigma_i\|_{\mathrm F}\le\eta$.
Centering removes $D_i\otimes T_i$ from the cubic tensor, and
Lemma~\ref{fr:lem:joint-cubic} applies.

For $\|L_i\|_{\rm HS}\le l$ almost surely, expansion with independent copies yields
\[
 \Big\|\sum\nolimits_{i=1}^n\E[T_i^{\otimes2}\otimes L_i]\Big\|_{\rm HS}^2
 \le l^2\sum\nolimits_{i,j=1}^n\E[(T_i^TT'_j)^2]=l^2h^2 .
\]
Thus $L_i=R_i$ or $L_i=(\Delta\Sigma_i)^{\otimes2}$ contributes $bh$ or
$\eta^2h$, respectively. Also $\sum_{i=1}^n\E[(\Delta\Sigma_i)^{\otimes2}]
=\mathcal C_R+\sum_{i=1}^nD_i^{\otimes2}$ and
$\|\mathcal C_R\|_{\rm HS}^2\le av$.
Together with \eqref{fr:eq:joint-cov-tensor}, these establish the two
fourth-order bounds and the bound of order six.

In the fifth-order tensor the $D_i^{\otimes2}$ term vanishes by centering.
The $R_i^{\otimes2}$ term and each mixed term are bounded by
$b\sqrt{hv}$ and $bh^{3/2}$, respectively, by
\eqref{fr:eq:joint-cross-moment} with $U_i=T_i$, using
$\sum_{i=1}^n\E\|R_i\|_{\mathrm F}^4\le b^2v$ and
$\sum_{i=1}^n\|D_i\|_{\mathrm F}^2\le h^2$.
Finally,
\[
 \sum\nolimits_{i=1}^n\E\|\Delta\Sigma_i\|_{\mathrm F}^3
 \le 4\sum\nolimits_{i=1}^n\E\|R_i\|_{\mathrm F}^3 +4\sum\nolimits_{i=1}^n\|D_i\|_{\mathrm F}^3
 \le 4bv+4\gamma h^{3/2},
\]
by \eqref{fr:eq:joint-cov-tensor}.
\end{proof}

\subsection{Taylor expansion in the mean and covariance}

\begin{lemma}[Taylor bound for a set of remaining indices]\label{fr:lem:local-comparison}
Suppose the centered independent pairs $(T_i,R_i)$ satisfy the moment
bounds of Lemma~\ref{fr:lem:joint-tensor-budgets}. Write
$\Delta\Sigma_i=R_i-D_i$ and assume that
$\|\Delta\Sigma_i\|_{\mathrm F}\le\eta$ almost surely for each $i$.
One may take $\eta=b+\gamma^{2/3}$.
For every subset $U$, $x\in\R^d$ and $Q\succeq\kappa I_d$ with
$\kappa>\eta$,
\[
 \left|\sum\nolimits_{i\in U}\E[F_{Q+\Delta\Sigma_i}(x+T_i)-F_Q(x)]\right|
 \le P_\kappa(\gamma_U,h_U,v_U),
\]
where the subset moments are those of
Subsection~\ref{fr:sec:joint-tensors}. The function $P_\kappa$ is
\begin{align}
 &\kappa^{-3/2}
       \left(c_{\mathrm{Tay}}+\frac{c_{\mathrm{Tay},1}\eta}{\kappa}
                    +\frac{c_{\mathrm{Tay},2}\eta^2}{\kappa^2}\right)\gamma_U
       +\tfrac12 c_{\mathrm{cub}}\kappa^{-3/2}\sqrt{ah_U}\notag\\
 &+\tfrac12\sqrt{24}\kappa^{-2}
       \left\{\frac{bh_U+\sqrt{2h_U}\gamma_U}{4}
                    +\frac{\sqrt{av_U}+\sqrt{2h_U}\gamma_U}{8}\right\}
                                                        \notag\\
 &+\frac{\sqrt{120}}{16}\kappa^{-5/2}
                  \{b\sqrt{h_Uv_U}+2bh_U^{3/2}\}
   +\frac{\sqrt{720}}{32}\kappa^{-3}\eta^2h_U\notag\\
 &+\frac{\sqrt{720}}{96}(\kappa-\eta)^{-3}
                      \{4bv_U+4\gamma_Uh_U^{3/2}\}.
 \label{fr:eq:joint-local-generator}
\end{align}
In the fourth-order term one may replace both occurrences of
$\sqrt{2h_U}\,\gamma_U$ by any upper bound on
$\|\sum_{i\in U}D_i\otimes D_i\|_{\mathrm{HS}}$. In the last term
one may replace $\gamma_U h_U^{3/2}$ by any upper bound on
$\sum_{i\in U}\|D_i\|_{\mathrm F}^3$.
\end{lemma}
\begin{proof}
By Price's identity \cite{Price1958,Voigtlaender2021},
$\partial_QF_Q(x)[\Delta]=\frac12\langle F_Q^{(2)}(x),\Delta\rangle$.
Since $Q+t\Delta\succeq(\kappa-\eta)I_d$ for $0\le t\le1$, Taylor
expansion to order two in covariance and then in the shift yields
\begin{align}
 F_{Q+\Delta}(x+T)-F_Q(x)
 &=\sum_{\substack{0\le\ell,m\le2\\\ell+m>0}}
 \frac{\langle F_Q^{(2\ell+m)},\,\Delta^{\otimes\ell}\otimes T^{\otimes m}\rangle}
 {2^\ell\ell!\,m!}\notag\\
 &\quad +R_2F_Q(x,T)+\partial_Q R_2F_Q(x,T)[\Delta]\notag\\
 &\quad +\tfrac12\partial_Q^2 R_2F_Q(x,T)[\Delta,\Delta]
 +\mathcal R_{\rm cov,3}(x+T,\Delta).
 \label{fr:eq:joint-exact-expansion}
\end{align}
Derivatives in the polynomial are evaluated at $(x,Q)$. Since $\E T_i=0$
and $\E\Delta\Sigma_i=-\E T_i^{\otimes2}$, the terms of orders one and two cancel.

For $m\ge1$, the degree-$m$ Hermite contraction has mean zero and
$L_2$ norm at most $\sqrt{m!}\,\kappa^{-m/2}\|\operatorname{sym}(L)\|_{\mathrm F}$
by orthogonality and $Q\succeq\kappa I_d$. Integrating against
$g-1/2$ with $0\le g\le1$ therefore leads to
\[
 |\langle(g*\gamma_Q)^{(m)},L\rangle|
 \le\tfrac12\sqrt{m!}\,\kappa^{-m/2}\|\operatorname{sym}(L)\|_{\mathrm F},
 \qquad \gamma_Q=\mathcal N(0,Q).
\]
For $m=3$, the derivative tensor is symmetric, so Lemma~\ref{fr:lem:cubic-contraction}
applied to $\operatorname{sym}(L)$ bounds the contraction by
$c_{\mathrm{cub}}\kappa^{-3/2}\|(\operatorname{sym}(L))_{(1)}\|_{\mathrm{op}}$.
For the covariance remainder,
the inequality with $m=6$ and Taylor's formula give
\[
 \sum\nolimits_{i\in U}\E|\mathcal R_{\rm cov,3}(x+T_i,\Delta\Sigma_i)|
 \le\frac{\sqrt{720}}{96}(\kappa-\eta)^{-3}
               \sum\nolimits_{i\in U}\E\|\Delta\Sigma_i\|_{\mathrm F}^3 .
\]
Lemma~\ref{fr:lem:joint-complex-remainder} bounds the three shift
remainders. Applying Lemma~\ref{fr:lem:joint-tensor-budgets} to the
polynomial and covariance remainder proves \eqref{fr:eq:joint-local-generator},
with the stated refinements by keeping the two covariance sums in
\eqref{fr:eq:joint-cov-tensor}.
\end{proof}

\subsection{Averaging over a random order}

In a uniform permutation independent of the summands and the indicators
$(\xi_i)$, the $m$ remaining indices form a uniform $m$-subset $U_m$. Given the exposed
indices and increments, the next index is uniform on $U_m$. For
$Q\succeq\kappa I_d$, $\kappa>\eta$, the absolute conditional expected change
is therefore at most $P_\kappa(\gamma_{U_m},h_{U_m},v_{U_m})/m$.

\begin{lemma}\label{fr:lem:permutation}
For nonnegative $i,j,l$ with $0<r=i/4+j/2+l\le1$,
\[
 \sum\nolimits_{m=1}^n\frac1m\E[\gamma_{U_m}^i h_{U_m}^j v_{U_m}^l]
      \le \gamma^i h^j v^l/r .
\]
\end{lemma}

\begin{proof}
For $U=U_m$ we write $\mu_U=\sum_{i\in U}\mathcal{L}(T_iT_i^T)$.
If $\gamma>0$, Lemma~\ref{fr:optimizer} provides a maximizer $\widehat H$
for the full measure at $q=3/2$. With $t=\langle\widehat H,B\rangle$,
H\"older's inequality and the lemma yield
\[
 \begin{aligned}
 \gamma_U^4
 &\le\sup_{H\in\mathcal Q_d}
 \left(\int_{\mathrm{Sym}_d^+} t^{-1/2}\langle H,B\rangle^2\,\mu_U(dB)\right)^3
       \int_{\mathrm{Sym}_d^+} t^{3/2}\,\mu_U(dB)\\
 &\le\gamma^3\int_{\mathrm{Sym}_d^+} t^{3/2}\,\mu_U(dB).
 \end{aligned}
\]
The integrand is zero at $B=0$. Taking expectations, we obtain
$\E\gamma_U^4\le(m/n)\gamma^4$, also valid for $\gamma=0$.
Since $\tr(D_iD_j)\ge0$ and $\Pp(i,j\in U)\le m/n$,
$\E h_U^2\le(m/n)h^2$, and additivity gives $\E v_U\le(m/n)v$.
H\"older's inequality with weights $i/4,j/2,l,1-r$ yields
$\E[\gamma_U^i h_U^j v_U^l]\le(m/n)^r\gamma^ih^jv^l$.
Now $\sum_{m=1}^n m^{r-1}\le n^r/r$.
\end{proof}

For fixed $a,b,\eta$, we denote by $\mathcal M$ the set of exponent triples $(i,j,l)$
of the monomials $c_{ijl}\gamma_U^ih_U^jv_U^l$ in
\eqref{fr:eq:joint-local-generator}. Each triple satisfies $0<i/4+j/2+l\le1$.
Lemma~\ref{fr:lem:permutation} therefore establishes the cumulative error bound
\begin{equation}\label{fr:eq:joint-integrated-generator}
 b_{\rm gen}=\sum_{(i,j,l)\in\mathcal M}\frac{c_{ijl}\,\gamma^ih^jv^l}{i/4+j/2+l}.
\end{equation}

\subsection{Fourth moments after standardizing by the expected conditional covariance}
\label{fr:sec:residual-whitening}
For $A=I_d-\Sigma_T$, we write $J^c=\{1,\ldots,n\}\setminus J$ and
$D_I=\sum_{i\in I}D_i$, $W_I=\sum_{i\in I}W_i$, $j_I=\sum_{i\in I}\E Q_i^q$
for any index set $I$, with $W_i$ from Lemma~\ref{fr:lem:conditional-centered-fourth}.
The truncation rules satisfy $u^{q-1}-u\pi(u)\ge\lambda(1-\pi(u))$
on $u>1$, with $\lambda=1$ for deterministic truncation.
Lemma~\ref{fr:budgets} thus implies
\[
 D_J\preceq\frac{r^{2-p}}{\lambda(1-c)}W_J,\qquad
 \tr(D_JH_*)\le\frac{\kappa_p r^{2-p}}{1-c}j_J .
\]
It follows that $D_JH_*D_J\preceq\tr(D_JH_*)D_J
\preceq\kappa_p j_J r^{4-2p}W_J/[\lambda(1-c)^2]$.
For $J^c$, $D_i=C_i$ and $|J^c|\le\psi_p j_{J^c}/(cr^p)$.
Applying the Cauchy--Schwarz inequality and then H\"older's inequality
yields, for $z\in\R^d$,
\[
 \begin{aligned}
 \|H_*^{1/2}D_{J^c}z\|^2
 &\le(z^TW_{J^c}z)\sum_{i\in J^c}\E Q_i^{2-q}\\
 &\le(z^TW_{J^c}z)\,j_{J^c}r^{4-2p}(\psi_p/c)^{2(p-2)/p}.
 \end{aligned}
\]
Consequently, with $M=\max\{\kappa_p/[\lambda(1-c)^2],(\psi_p/c)^{2(p-2)/p}\}$,
the Cauchy--Schwarz inequality over the two index sets implies
\begin{equation}\label{fr:eq:shape-charge}
 \Sigma_T H_*\Sigma_T\preceq j r^{4-2p}M W .
\end{equation}

For $0\le\omega<1$ and $0<\delta<2/3$ with
$4\delta^3(1+\omega\alpha_0)\ge(4-6\delta)^2$, we write
$f=L_{\rm cut}^{4-2p}M$ and $f_\omega=f/(1-\omega)$.
If $h<1$, then $A\succ0$. For $f_\omega<1$, Young's inequality for
$I_d=A+\Sigma_T$, with $s=f_\omega/(1-f_\omega)$, gives
\[
 H_*\preceq(1+s)AH_*A+(1+s^{-1})\Sigma_TH_*\Sigma_T .
\]
With \eqref{fr:eq:shape-charge} and $a_*jr^{4-2p}M=f r^{4-p}$, this yields
$a_*H_*\preceq a_*AH_*A/(1-f_\omega)+(1-\omega)r^{4-p}W$.
For $f_\omega=0$ the bound follows by sending $s$ to zero, since
$\Sigma_T H_*\Sigma_T=0$ by \eqref{fr:eq:shape-charge}.
The raw bound $(1-c)T_{\rm raw}(H_*)\preceq a_*H_*-r^{4-p}W$
from the proof of Lemma~\ref{fr:lem:conditional-centered-fourth} now yields the
following inequality for $\omega=0$. For $\omega>0$ we also use
$(1-c)\alpha_0 T_\mu(H_*)\preceq r^{4-p}W$ for the rules of that lemma.
\begin{equation}\label{fr:eq:shape-pair}
 (1-c)(T_{\rm raw}+\omega\alpha_0T_\mu)(H_*)
 \preceq \frac{a_*}{1-f_\omega}AH_*A .
\end{equation}
Conjugation by $A^{-1/2}$ produces the corresponding operator inequality
for the standardized variables at $A^{1/2}H_*A^{1/2}$.
The positive semidefinite eigenvector argument of Lemma~\ref{fr:optimizer}
bounds its norm by $a_*/[(1-c)(1-f_\omega)]$. The centering inequality
with $\omega\alpha_0$ bounds the sum of conditional, centered fourth moments in the
seminorms $\|H^{1/2}\cdot\|$, $H\in\mathcal Q_d$, by
\begin{equation}\label{fr:eq:shape-conditional-fourth}
 \frac{a_*}{(1-c)(1-\delta)(1-f_\omega)} .
\end{equation}
The sum over $\xi_i=1$ obeys the same bound by nonnegativity.

\subsection{Gaussian comparison under a covariance lower bound}
\label{fr:sec:explicit-completion}
We use the pairs $(\xi_i,T_i)$ from \eqref{fr:decomposition}, which are
independent across $i$.
Let $h$ bound $\|I_d-A\|_{\mathrm F}$ and let $a,b,v,\gamma$ bound the
moments specified in Subsection~\ref{fr:sec:joint-tensors}.
Suppose $\|R_i-D_i\|_{\mathrm F}\le\eta$ almost surely for each $i$,
where $0\le\eta<k<1-h$. Write $u=1-h-k$ and $\theta=u/(1-h)$.
In an independent uniform ordering, let $\mathcal I_j$ contain the
first $j$ indices and set $M_j=\sum_{i\in\mathcal I_j}R_i$.
We write $\mathcal I_j^c=\{1,\ldots,n\}\setminus\mathcal I_j$.
The event $\mathcal G_j$ requires $A+M_m\succeq(1-\theta)A$
for $1\le m\le j$, with $\mathcal G_0$ the whole sample space and
$\mathcal G=\mathcal G_n$. For an ellipsoid $E$, write
\[
 F_j=F_{Q_j}(x_j),\qquad
 x_j=\sum\nolimits_{i\in\mathcal I_j}T_i,\qquad
 Q_j=I_d-\sum\nolimits_{i\in\mathcal I_j}D_i+M_j.
\]

\begin{proposition}[Conditional Gaussian comparison after truncation]\label{fr:prop:gaussian-comparison}
Suppose that, given which summands are kept and the values of those
discarded, the ellipsoid distance from $S_n$ to $\mathcal N(T,K)$ is at
most $e$ on $\mathcal G$. Then
\[
 \DE(S_n,Z)\le \E[e;\,\mathcal G]+b_{\rm gen}+b_{\rm cov}.
\]
At $\kappa=k$, \eqref{fr:eq:joint-integrated-generator} supplies
$b_{\rm gen}$. More generally, let $\mathcal F_j$ be the $\sigma$-field
generated by the first $j$ indices and their increments. If on $\mathcal G_j$
we have $|\E[F_{j+1}-F_j\mid\mathcal F_j]|\le g_j$ uniformly over ellipsoids,
we may use $b_{\rm gen}=\sum_{j=0}^{n-1}\E[g_j;\,\mathcal G_j]$.
The trivial bound $b_{\rm cov}=1$ always applies. Under the corresponding
hypotheses, \eqref{fr:eq:new-maximal} provides two further bounds. The exponential bound also requires
$1-s_i\le c$, $\|B_i\|_{\rm op}\le b$, and $s_i\|B_i\|_{\rm op}\le b_-$
at each index with $s_i>0$ and $B_i\ne0$.

In particular, suppose \eqref{fr:eq:shape-conditional-fourth} holds and a
fourth-moment bound for the sum after conditional standardization on $\mathcal G$ yields
$e=C_4^{\mathrm{ret}}\sqrt{a_{\rm ret}}$, where
\[
 a_{\rm ret}=\frac{a_*}{(1-\theta)^2(1-c)(1-\delta)(1-f_\omega)}.
\]
Then
\begin{equation}\label{fr:eq:joint-mixture-bound}
 \DE(S_n,Z)\le C_4^{\mathrm{ret}}\sqrt{a_{\rm ret}}+b_{\rm gen}+b_{\rm cov}.
\end{equation}
If the conditional bound holds with $(1-W_+)^{-1}$ in place of
$(1-\theta)^{-1}$, where $W_+=\max\{0,\lambda_{\max}(-A^{-1/2}M_nA^{-1/2})\}$,
the exponential bound permits the factor $\min\{(1-\theta)^{-1},m_z\}$
in \eqref{fr:eq:joint-mixture-bound} for $0<z<\theta$ and $x(z)\ge2$,
with $m_z,x$ from \eqref{fr:eq:row-mz}.
\end{proposition}

\begin{proof}
In a fixed order, write $\Xi_i=-A^{-1/2}R_iA^{-1/2}$,
$M_m^\Xi=\sum_{i=1}^m\Xi_i$ and
\[
 \mathcal G^c=\{\max_{1\le m\le n}\lambda_{\max}(M_m^\Xi)>\theta\}.
\]
Since $A\succeq(1-h)I_d$, failure at index $m$ implies $\|M_m\|_{\mathrm F}>u$.
The martingale $N_m=\|M_m\|_{\mathrm F}^2-\sum_{i=1}^m\E\|R_i\|_{\mathrm F}^2$
has
\[
 \E N_n^2
 =\sum_{i=1}^n\Var(\|R_i\|_{\mathrm F}^2)
   +4\sum_{1\le i<j\le n}\E\langle R_i,R_j\rangle^2
 \le b^2v+2\tr(\mathcal C_R^2)\le(b^2+2a)v .
\]
Failure implies $N_m>u^2-v$, so Doob's maximal inequality for $N_m^2$
establishes the Frobenius bound when $u^2>v$.

For the exponential bound, we write $B_i^{\rm rel}=A^{-1/2}B_iA^{-1/2}$.
Indices with $s_i=0$ or $B_i=0$ contribute zero to $s_iB_i$, $R_i$
and $\E\Xi_i^2$. The remaining indices belong to $J$, where $1-s_i\le c$.
Since $\sum_{i=1}^n s_i B_i^{\rm rel}=I_d$ and
$(B_i^{\rm rel})^2\preceq b B_i^{\rm rel}/(1-h)$ on these indices, we obtain
\[
 \begin{gathered}
 \Xi_i\preceq b_{\rm rel}I_d,\quad b_{\rm rel}=\frac{b_-}{1-h},\\
 V=\sum_{i=1}^n s_i(1-s_i)(B_i^{\rm rel})^2\preceq\sigma^2 I_d,\quad
 \sigma^2=\frac{bc}{1-h},\qquad
 \tr V\le v_{\rm rel}=\frac{v}{(1-h)^2}.
 \end{gathered}
\]
The trace bound uses $\|A^{-1/2}R_iA^{-1/2}\|_{\mathrm F}\le
\|R_i\|_{\mathrm F}/(1-h)$. Taylor's formula gives
$e^{tx}\le1+tx+g x^2$ for $x\le b_{\rm rel}$,
$0<t<3/b_{\rm rel}$ and $g=t^2/[2(1-tb_{\rm rel}/3)]$.
Consequently $\log\E e^{t\Xi_i}\preceq g\E\Xi_i^2$,
and the trace bound \cite[Lemma~3.4]{Tropp2012} implies
$\E\tr e^{tM_n^\Xi}\le\tr e^{gV}$.
The nonnegative submartingale
$\tr(e^{t M_m^\Xi}-I_d-tM_m^\Xi)$ has terminal expectation at most
$(v_{\rm rel}/\sigma^2)(e^{g\sigma^2}-1)$ by the secant bound on $[0,\sigma^2]$.
At $\lambda_{\max}(M_m^\Xi)>w$, it exceeds $e^{tw}-1-tw$.
With $t=w/(\sigma^2+b_{\rm rel}w/3)$, $x_w=tw/2=g\sigma^2$,
Doob's maximal inequality and $e^{x_w}\ge1+2x_w$ imply
\[
 \Pp\!\left(\max\nolimits_{1\le m\le n}\lambda_{\max}(M_m^\Xi)>w\right)
 \le (v_{\rm rel}/\sigma^2)e^{-x_w},\qquad x_w\ge2 .
\]
The bounds hold also after averaging over the independent permutation.
At $w=\theta$, $x=x_\theta=u^2/[2((1-h)bc+b_-u/3)]$, so
\begin{equation}\label{fr:eq:new-maximal}
 \begin{gathered}
 b_{\rm cov}^{\rm HS}=\frac{(b^2+2a)v}{(u^2-v)^2},\quad u^2>v,\qquad
 b_{\rm cov}^{\exp}=\frac{v}{(1-h)bc}\,e^{-x},\quad x\ge2.
 \end{gathered}
\end{equation}

The probability after the last increment included in the comparison is
\[
 F^*=F_0+\sum\nolimits_{j=0}^{n-1}\Ind_{\mathcal G_j}(F_{j+1}-F_j),\qquad F_0=F_{I_d}(0).
\]
On $\mathcal G_j$, $Q_j=A+M_j+\sum_{i\in\mathcal I_j^c}D_i\succeq kI_d$,
so $Q_{j+1}\succeq(k-\eta)I_d$. The events are nested, hence $F^*$ is one of
the probabilities $F_j$ even on $\mathcal G^c$. Since $\mathcal G_j\in\mathcal F_j$,
the absolute conditional expectation of the $j$th term is bounded by
$P_k(\gamma_{U_m},h_{U_m},v_{U_m})/m$, $m=n-j$,
using the uniform choice from $U_m$ and Lemma~\ref{fr:lem:local-comparison}.
After summation, \eqref{fr:eq:joint-integrated-generator} implies
$|\E F^*-F_0|\le b_{\rm gen}$. The bound also holds with
$b_{\rm gen}=\sum_{j=0}^{n-1}\E[g_j;\,\mathcal G_j]$ under the alternative hypothesis.
On $\mathcal G$ we have $F^*=F_n=F_K(T)$. The independent order preserves
the conditional distribution of $S_n$, so its conditional probability of $E$ differs from $F^*$
by at most $e$ on $\mathcal G$ and one otherwise. Averaging proves the
comparison inequality.

On $\mathcal G$, $\|K^{-1/2}A^{1/2}\|_{\rm op}^2\le (1-\theta)^{-1}$,
so \eqref{fr:eq:shape-conditional-fourth} bounds the fourth moment after standardization
by $a_{\rm ret}$ in \eqref{fr:eq:joint-mixture-bound}. Under the stronger
hypothesis the factor is $(1-W_+)^{-1}$, with $W_+\le\theta$ on $\mathcal G$.
For $0<z<\theta$, we use
\begin{equation}\label{fr:eq:row-mz}
 x(t)=\frac{t^2}{2(\sigma^2+b_{\rm rel}t/3)},\quad
 m_z=\frac{1}{1-z}
   +\frac{v_{\rm rel}}{\sigma^2}\,
      \frac{e^{-x(z)}}{(1-\theta)^2 x'(z)} .
\end{equation}
If $x(z)\ge2$, tail integration using $x(t)\ge x(z)+x'(z)(t-z)$ yields
\[
 \E[(1-W_+)^{-1};\,\mathcal G]
 \le \frac1{1-z}+\int_z^\theta\frac{\Pp(W_+>t)}{(1-t)^2}\,dt
 \le m_z.
\]
Together with $W_+\le\theta$, this establishes the stated factor.
\end{proof}

\subsection{Gaussian comparison with a fixed covariance}
\begin{lemma}\label{level:lemma-smoothed}
We consider independent centered vectors $T_1,\ldots,T_n$ with
covariances $D_i$ and finite third moments, together with an independent
$Z_C\sim\mathcal N(0,C)$, where $C\succeq\kappa I_d$ and $\kappa>0$. We write
\[
 \gamma=\sup_{H\in\mathcal Q_d}\sum\nolimits_{i=1}^n\E[(T_i^THT_i)^{3/2}],
 \qquad \tau=\max_{1\le i\le n}\tr D_i.
\]
For each $0<\eta<\kappa$, the remainder coefficient $c_{\mathrm{Tay}}$ from
\eqref{eq:frac-real-taylor-coefficient} controls the distance by
\begin{equation}
 \DE\left(Z_C+{\textstyle\sum_{i=1}^nT_i,Z_{C+\sum_{i=1}^nD_i}}\right)
 \le c_{\mathrm{Tay}}(1+\sqrt{8/\pi})\, e^{\tau/(2\eta)}
            (\kappa-\eta)^{-3/2}\gamma .
 \label{level:residual-jensen}
\end{equation}
\end{lemma}
\begin{proof}
For $E\in\EE$, we use $f(x)=\Pp(x+Z_{C-\eta I_d}\in E)$ and
$S(s)=\sum_{i=1}^n V_i(s)$, where the independent $V_i(s)$ have distributions
$s\mathcal{L}(T_i)+(1-s)\mathcal N(0,D_i)$ for $0\le s\le1$.
With independent $N_\eta\sim\mathcal N(0,\eta I_d)$, we write
\[
 P(s)=\E f(S(s)+N_\eta),\quad U_i=S(s)-V_i(s)+N_\eta,\quad
 g_i(x)=\E\bigl[|R_2f(x,T_i)|+|R_2f(x,Z_{D_i})|\bigr].
\]
Differentiation and matching first and second moments imply
$|P'(s)|\le\sum_{i=1}^n\E[g_i(U_i)]$. By
Lemma~\ref{sp:lem:gaussian-base-domination} with $q=\eta$,
\[
 |P'(s)|\le e^{\tau/(2\eta)}\sum_{i=1}^n\E[g_i(S(s)+N_\eta)]
 \le e^{\tau/(2\eta)}\sup_{x\in\R^d}\sum_{i=1}^n g_i(x).
\]
Jensen's inequality, first for the spectral weights of
$D_i^{1/2}HD_i^{1/2}$ and then for $T_i^THT_i$, yields
\[
 \E[(Z_{D_i}^THZ_{D_i})^{3/2}]
 \le \sqrt{8/\pi}\{\tr(HD_i)\}^{3/2}
 \le \sqrt{8/\pi}\,\E[(T_i^TH T_i)^{3/2}].
\]
Equation~\eqref{fr:eq:joint-real-R2} with $C-\eta I_d\succeq(\kappa-\eta)I_d$
bounds the supremum by
$c_{\mathrm{Tay}}(1+\sqrt{8/\pi})(\kappa-\eta)^{-3/2}\gamma$.
Integration over $s\in[0,1]$ and the supremum over $E\in\EE$ prove
\eqref{level:residual-jensen}.
\end{proof}

\section{Proof of Theorem~\ref*{thm:refined-level}}\label{sec:refined-level-proof}\label{level:lower-construction}

For $3\le p<4$, radial truncation as in \cite[Section~5.2]{ZhilovaConvex2026}
supplies the comparison used for $R/\sqrt n$. For $p\ge4$, the estimate follows from the
fourth-moment bound. The lower bounds use the distributions on the coordinate axes defined in \eqref{l-axis-law}.

\begin{proof}
For the upper bounds in parts~(i) and~(ii), it suffices to consider
$\widetilde M_p=\overline M_p$ and
$\widetilde M_p^{\mathrm w}=\overline M_p^{\mathrm w}$, respectively,
since $R_{p,d}(M)$ is increasing in $M$ in both cases.

For i.i.d.\ isotropic summands, we write $B_4=M_4^{\mathrm w}(Y_1)<\infty$.
Each admissible $C_4$ in \eqref{iid:eq:fourth-map} yields
$\DE(S_n,Z)\le C_4\sqrt{B_4/n}$ by induction, using $\DE\le1$ for
$n\le C_4^2B_4$ and Lemma~\ref{iid:lem:induction-step} otherwise.
Taking the infimum over the admissible $C_4$ in \eqref{iid:eq:fourth-map}, we obtain $C_4^{\mathrm{iid}}\le94$.
For common covariance, $C_i=I_d/n$ and $\overline M_4^{\mathrm w}\ge d$, so
Corollary~\ref{sp:cor:balanced-near-homogeneous} implies
$C_4^{\mathrm{com}}\le280$.
For the conditional sums we use \eqref{eq:cal-iid-fourth} and
Theorem~\ref{sp:thm:balanced-fourth} with $B=1$,
\begin{equation}\label{level:ret-inputs}
 K_{\mathrm{ret}}^{\mathrm{iid}}=C_4^{\mathrm{iid}}\le94,\qquad
 K_{\mathrm{ret}}^{\mathrm{com}}=K_{\mathrm{cov}}^{(1)}(1)\le375 .
\end{equation}

\emph{(i) The excess above the minimum.}
We use $\overline\nu=n^{-1}\sum_{i=1}^{n}\mathcal{L}(Y_i)$, $Q_H(x)=x^THx$,
$H\in\mathcal Q_d$, $U=\|x\|^2/d$, $q=p/2$, $s_q=2/(2-q)$,
$k=(p-2)s_q$, $J=\overline M_p$ and $J_0=d^{p/4}$.
Isotropy implies $\int_{\R^d} U\,d\overline\nu=1$. At $H=I_d/\sqrt d$, Jensen's inequality yields
\[
 1\le\int_{\R^d} U^q\,d\overline\nu=1+\delta\le J/J_0,
 \qquad M\ge M_0,\qquad R\ge\sqrt d .
\]
For $B=13/8$, $D=2$, we define $w=\min(1,B/U)$, $w(0)=1$, $v=1-w$
and $M_{p,z}=\sup_{H\in\mathcal Q_d}\int_{\R^d} zQ_H^q\,d\overline\nu$ for $z=v,w$.
For $u>0$,
\[
 (1-B/u)_+u^q\le D r_q(u),\qquad r_q(u)=u^q-1-q(u-1).
\]
Indeed $r_q(u)/u^q$ increases in $q$ for $u>B$ by $u\log u\ge u-1$.
At $q=3/2$ the required cubic $x^3-3x^2+13x/8+1$, $x=\sqrt u$,
has negative discriminant and a negative root. Hence
$\int_{\R^d} vU^q\,d\overline\nu\le D\int_{\R^d} r_q(U)\,d\overline\nu=D\delta$, and $Q_H\le dU$ implies
\begin{equation}\label{level:rawtail}
 M_{p,v}\le Dd^{p/2}\delta\le Dd^{p/2}(J/J_0-1).
\end{equation}
Also $M_{p,w}/J_0\ge\int_{\R^d} wU^q\,d\overline\nu\ge1-(D-1)\delta$.
For maximizers $H_w,H_v$ (by compactness) and $a',b'\ge0$ with
$a'^2+b'^2=1$, the admissible matrix $(a'^2H_w^2+b'^2H_v^2)^{1/2}$
dominates $a'H_w$ and $b'H_v$. Thus
\[
 J\ge\max_{\substack{a',b'\ge0\\ a'^2+b'^2=1}}(a'^qM_{p,w}+b'^qM_{p,v})
   =(M_{p,w}^{s_q}+M_{p,v}^{s_q})^{1/s_q}.
\]
Bernoulli's inequality gives
$J_0^{s_q}-M_{p,w}^{s_q}\le s_q(D-1)\delta J_0^{s_q}
\le(D-1)(J^{s_q}-J_0^{s_q})$. By \eqref{eq:refined-R},
\begin{equation}\label{level:deficit}
 M_{p,v}^{s_q}\le D(J^{s_q}-J_0^{s_q})
 =D(M^k-M_0^k)=D(R^k-d^{k/2}).
\end{equation}
If $M_{p,v}=0$, the choice $H=I_d/\sqrt d$ shows that $U(Y_i)\le B$ a.s.
Then $Q_H^2\le Bd\,Q_{H^2}$ and isotropy imply $\overline M_4^{\mathrm w}\le Bd$.
Since $C_i=I_d/n$ and $R\ge\sqrt d$, \eqref{level:ret-inputs} implies
$\DE(S_n,Z)\le K_{\mathrm{ret}}^s\sqrt B\,R/\sqrt n$.

\emph{Truncation by the maximizing quadratic form.}
For $M_{p,v}>0$, Lemma~\ref{fr:optimizer} applied to $xx^T$ under
$v\,d\overline\nu$ provides a maximizer $H_*$ such that, for every symmetric $H$,
\begin{align}
 \int_{\R^d} v Q_{H_*}^{q-1}xx^T\,d\overline\nu&=M_{p,v}H_*,\notag\\
 \int_{\R^d} v Q_{H_*}^{q-2}Q_H^2\,d\overline\nu&\le M_{p,v}\|H\|_{\mathrm F}^2.
 \label{level:weighted}
\end{align}
With $r=2R$, the events $G_i$ that $Y_i$ is kept are generated independently
given the summands, with probabilities
\[
 w(Y_i)+v(Y_i)\rho(Q_{H_*}(Y_i)/r^2),\qquad
 \rho(u)=\min(1,u^{q-2}),\quad\rho(0)=1 .
\]
For $F_i=G_i^c$, $a_i=\Pp(G_i)$, \eqref{level:weighted} gives
\[
 \begin{gathered}
 L_F:=n^{-1}\sum\nolimits_{i=1}^{n}\E[Y_iY_i^T\Ind_{F_i}]\preceq\ell H_*,
 \qquad \ell=\kappa_qM_{p,v}/r^{p-2},\\
 \kappa_q=\max_{u>0}(1-\rho(u))u^{1-q}=(2-q)(q-1)^{(q-1)/(2-q)}.
 \end{gathered}
\]
Using $v\le U/(4B)$, $1-\rho(u)\le(1-u^{-1/2})_+\le4u/27$ and
$\E Q_{H_*}(Y_i)=\tr H_*\le\sqrt d$, we obtain
\[
 \Pp(F_i)\le\pi_*:=\min\{1/(4B),4\sqrt d/(27r^2)\},\qquad a_i\ge a:=1-\pi_*.
\]
The inequalities $wQ_H^2\le Bd\,Q_{H^2}$ and
$\rho(Q_{H_*}/r^2)Q_{H_*}^{2-q}\le r^{4-p}$, together with isotropy
and \eqref{level:weighted}, imply
\begin{equation}\label{level:retained-fourth}
 \sup_{H\in\mathcal Q_d} n^{-1}\sum\nolimits_{i=1}^{n}\E[Q_H(Y_i)^2\Ind_{G_i}]
 \le D_4:=Bd+M_{p,v}r^{4-p}.
\end{equation}

\emph{Conditional Gaussian approximation.}
With $m_i=\E[Y_i\mid G_i]$, $B_i=\Cov(Y_i\mid G_i)$, we define
\[
 W_i=Y_i\Ind_{F_i}+m_i\Ind_{G_i},\qquad
 K=n^{-1}\sum\nolimits_{i=1}^{n}\Ind_{G_i}B_i,\qquad C=\E K .
\]
Given which summands are kept and the values of those discarded,
the summands are independent and $S_n$ has mean $n^{-1/2}\sum_{i=1}^{n} W_i$
and covariance $K$. Total covariance gives $\E W_i=0$,
$I_d-C=n^{-1}\sum_{i=1}^{n}\Cov(W_i)$. Isotropy and the Cauchy--Schwarz inequality yield
\[
 B_i\preceq I_d/a_i,\qquad
 a_i^2 m_im_i^T\preceq(1-a_i)\E[Y_iY_i^T\Ind_{F_i}],
\]
since $a_i m_i=-\E[Y_i\Ind_{F_i}]$. Consequently
\[
 I_d-C\preceq L_F/a,\qquad h:=\|I_d-C\|_{\mathrm F}\le\ell/a,\qquad
 C\succeq cI_d,\quad c=1-\ell/a .
\]
For $e=\|K-C\|_{\mathrm F}$, independence yields
$\E e^2=n^{-2}\sum_{i=1}^{n} a_i(1-a_i)\|B_i\|_{\mathrm F}^2\le\pi_*d/(an)$.

Under this conditioning the square root of the aggregated fourth moment of
$\Ind_{G_i}(Y_i-m_i)$, $1\le i\le n$, is at most
\begin{equation}\label{level:conditional-fourth}
 U_4=\sqrt{D_4/a}+2\sqrt{\pi_*\ell/a^3}.
\end{equation}
Indeed
$\E[(Q_H(Y_i-m_i)-Q_H(Y_i))^2\mid G_i]\le4m_i^TH^2m_i/a$,
by expansion and isotropy. The $L_2$ triangle inequality,
$n^{-1}\sum_{i=1}^{n} m_i m_i^T\preceq\pi_*L_F/a^2$ and
\eqref{level:retained-fourth} prove the claim.

For $e<c$, $K\succeq(c-e)I_d$. After whitening, the aggregated fourth moment
for the normalized sum is at most $a'=U_4^2/[n(c-e)^2]$.
The conditional covariances $\widehat C_i=n^{-1}\Ind_{G_i}K^{-1/2}B_iK^{-1/2}$
sum to $I_d$ and satisfy $\widehat C_i\preceq I_d/[na(c-e)]$.
Thus $\max_{1\le i\le n}\tr\widehat C_i$ and $\sum_{i=1}^{n}\tr(\widehat C_i^2)$
are at most $d/[na(c-e)]\le a'$, using $U_4^2\ge Bd/a$.
Theorem~\ref{sp:thm:balanced-fourth} applies with $B=1$.
For i.i.d.\ summands, the $m$ summands kept are conditionally i.i.d.\
with whitened covariance $I_d/m$, so the i.i.d.\ bound applies.

With $b=K_{\mathrm{ret}}^s U_4/\sqrt n$,
the centered conditional discrepancy from $\mathcal N(0,K)$ is at most
$b/(c-e)\le(b+e)/c$ if $b+e<c$, and at most $1$ otherwise.
Here $c>1/100$ by \eqref{level:deficit}, $\ell\le2^{1/4}/8$ and
$a\ge1-1/(4B)$, since $(1-\rho(u))u^{1-q}$ decreases in $q$ for $u>1$.
For probability measures $\mu,\nu$ on $\R^d$, we use the total variation
distance $d_{\mathrm{TV}}(\mu,\nu)=\sup_{B\text{ Borel}}|\mu(B)-\nu(B)|$.
For $e<c/2$, the Gaussian entropy formula, $x-1-\log x\le2(x-1)^2$
on $[1/2,3/2]$, and Pinsker's inequality imply
$d_{\mathrm{TV}}(\mathcal N(0,K),\mathcal N(0,C))\le2e/c$.
For $e\ge c/2$ the same bound follows from $d_{\mathrm{TV}}\le1$.
Averaging the two bounds leads to, for independent $Z_C\sim\mathcal N(0,C)$,
\begin{equation}\label{level:conditional-comparison}
 \DE(S_n,Z_C+n^{-1/2}\textstyle\sum_{i=1}^{n} W_i)
 \le\frac{K_{\mathrm{ret}}^s U_4+3\sqrt{\pi_*d/a}}{c\sqrt n}.
\end{equation}

\emph{Comparison of the remaining sum.}
As in \cite[Lemma~5.1 and Section~5.2]{ZhilovaConvex2026},
$Z_C$ smooths $\sum_{i=1}^{n}W_i/\sqrt n$. Jensen's inequality on $F_i$ (the bound is trivial if $\Pp(F_i)=0$) and
$a_im_i=-\E[Y_i\Ind_{F_i}]$ imply
\[
 \begin{aligned}
 a_i Q_H(m_i)^q&\le(\pi_*/a)^{p-1}\E[Q_H(Y_i)^q\Ind_{F_i}],\\
 t_W:=\sup_{H\in\mathcal Q_d} n^{-1}\sum\nolimits_{i=1}^{n}\E Q_H(W_i)^q
 &\le[1+(\pi_*/a)^{p-1}]M_{p,v}.
 \end{aligned}
\]
For $T_i=W_i/\sqrt n$ and $D_i=\Cov(T_i)$, $C+\sum_{i=1}^{n} D_i=I_d$ and
$D_i\preceq I_d/n$. In Lemma~\ref{level:lemma-smoothed},
$\tau\le d/n$. Interpolating the second and $p$th moments of
$\|H^{1/2}W_i\|$ under the uniform mixture over $i$ yields
$\sqrt n\,\gamma\le h^{(p-3)/(p-2)}t_W^{1/(p-2)}$ (with zeroth power one).
For $\eta=\sqrt{d/n}\le R/\sqrt n<\eta_0:=1/100$, \eqref{level:conditional-comparison}
and \eqref{level:residual-jensen} therefore imply
\[
 \sqrt n\,\DE(S_n,Z)\le
 \frac{K_{\mathrm{ret}}^s U_4+3\sqrt{\pi_*d/a}}{c}
 +\frac{L_0h^{(p-3)/(p-2)}t_W^{1/(p-2)}}{(c-\eta)^{3/2}},
 \qquad L_0=c_{\mathrm{Tay}}(1+\sqrt{8/\pi})e^{\eta_0/2}.
\]

\emph{Constants.}
For $t=(4-p)/4$, $W=(\sqrt d/R)^k$ and $T=M_{p,v}/R^{p-2}$,
\eqref{level:deficit} implies $T\le[D(1-W)]^t\le T_0:=D^{1/4}$.
Since $d/R^2=W^{2/k}\le W^t$, \eqref{level:retained-fourth} yields
\[
 D_4/R^2\le BW^t+[16D(1-W)]^t
 \le D_{4,0}:=\max\{B+1,(B^{4/3}+(16D)^{1/3})^{3/4}\}.
\]
The last inequality follows by convexity in $t\in[0,1/4]$ and H\"older's inequality
at $t=1/4$ for $0<W<1$, and by continuity at $W=1$.
By $r=2R$, $R\ge\sqrt d\ge\sqrt2$, and $\kappa_q\le\kappa_{3/2}=1/4$,
\begin{equation}\label{level:uniform-inputs}
\begin{aligned}
 \ell&\le\ell_0:=\kappa_{3/2}T_0/2,& \pi_*&\le\pi_0:=1/(27\sqrt2),\\
 a&\ge a_0:=1-\pi_0,& c&\ge c_0:=1-\ell_0/a_0,\\
 U_4/R&\le A_0:=\sqrt{D_{4,0}/a_0}+\sqrt{2\pi_0\ell_0/a_0^3}.&&
\end{aligned}
\end{equation}
It follows that $\DE(S_n,Z)\le G_{\mathrm{lev}}(K_{\mathrm{ret}}^s)R/\sqrt n$, where
\begin{equation}\label{level:scalar-bound}
 G_{\mathrm{lev}}(K)
 =\max\left\{\frac1{\eta_0},\ \sqrt B\,K,\
       \frac{K A_0+3\sqrt{\pi_0/a_0}}{c_0}
       +\frac{L_0 T_0[1+(\pi_0/a_0)^2]}{(c_0-\eta_0)^{3/2}}\right\}.
\end{equation}
The first two terms cover $R/\sqrt n\ge\eta_0$ and $M_{p,v}=0$.
In the remaining case $h\le\ell/a<1$, $\pi_*/a<1$, $p-1\ge2$ and
$T^{1/(p-2)}\le T_0$, which accounts for the third term.
Monotonicity and substitution of \eqref{level:uniform-inputs} yield
\begin{equation}\label{level:coefficient-values}
 G_{\mathrm{lev}}(94)<222,\qquad G_{\mathrm{lev}}(375)<871.
\end{equation}

\emph{(ii) Fourth and higher moments.}
For $p\ge4$, Proposition~\ref{m-fourth-interpolation} and \eqref{m-floors}
applied to $\overline\nu$ imply $\sqrt d\le\sqrt{\overline M_4^{\mathrm w}}\le M=R$.
The fourth-moment bound establishes \eqref{eq:refined-upper} with $C_4^s$.
At $J=J_0$ in part~(i), strict convexity forces $\|Y_i\|^2=d$ a.s.
Thus $Q_H^2\le dQ_{H^2}$ implies $\overline M_4^{\mathrm w}\le d=R^2$.

\emph{(iii) The lower bounds.}
In \eqref{l-axis-law}, $L_j=M=R$ works for $p\ge4$ by \eqref{l-axis-moments}.
For $p<4$ we use $L_1=L\ge\sqrt d$ and $L_j=b=\sqrt{(d-1)/(1-L^{-2})}$ for $j>1$.
By \eqref{l-fractional-exact}, $(L^k+(d-1)b^k)^{1/k}$ varies continuously
from $M_0$ to infinity. At prescribed $M$, $b\le\sqrt d$ implies
$L^k=M^k-(d-1)b^k\ge R^k$.

With $L=L_1$, $q=L^{-2}\le1/2$ and $m=nq$, Fourier inversion on the
lattice and $(1-x)^{2q}\le1-2qx$ yield
\[
 p_0:=\Pp\{(S_n)_1=0\}
 =\frac2\pi\int_0^{\pi/2}(1-2q\sin^2\theta)^n\,d\theta
 \ge I(m):=\frac2\pi\int_0^{\pi/2}\cos^{4m}\theta\,d\theta .
\]
Evaluating the cosine power integral, we obtain
\begin{equation}\label{level:atom-coefficient}
 c_{\mathrm{atom}}=I(1)=3/8 .
\end{equation}
The function $I$ decreases. To bound $\sqrt m\,I(m)$, convexity of $\tan$ implies $-2\log\cos x\le x\tan x$, so $x^{-2}\log\cos x$ decreases.
After $u=\sqrt m\,\theta$, both $\cos^{4m}(u/\sqrt m)$ and the integration
interval increase with $m$. Thus
\begin{equation}\label{level:atom-bound}
 p_0\ge c_{\mathrm{atom}}\min\{1,L/\sqrt n\},
\end{equation}
with equality for $q=1/2$, $n=2$. Disks increasing to $\{x_1=0\}$ have
zero Gaussian probability, so $\DE(S_n,Z)\ge p_0$.
Symmetry and \eqref{l-projection-balls} yield
$\Delta_{\mathscr B}(S_n,Z)\ge|\Pp((S_n)_1\le0)-1/2|=p_0/2$.
Since $L\ge R$, this proves \eqref{eq:refined-lower}.
\end{proof}

\section{Proof of Theorem~\ref*{thm:main-upper}}\label{fr:section}

The fourth-moment bounds provide the inputs to the proofs for
$3\le p<4$. We use the smoothing inequalities of Section~\ref{ac:section},
the replacement and Taylor estimates of Appendices~\ref{exp:quantified-generators}
and~\ref{sp:section}, the fourth-moment comparisons of Appendix~\ref{v69forwardsec},
and the conditional Gaussian comparison of Appendix~\ref{fr:app:details}.

\subsection{The fourth-moment bound for arbitrary covariances}\label{ni:app:full-proof}

Here $a=\overline M_4^{\mathrm w}/n$. The coefficients of
Proposition~\ref{v69forward} and Lemma~\ref{sp:lem:heat-reverse} satisfy
Lemma~\ref{ni:lem:integral-constants}. With $q=1+10^{-4}$, $v_0=1/2300$
and \eqref{ind:eq:base}, \eqref{ind:eq:one-sided-inputs}, \eqref{ind:eq:average}, we obtain
\begin{equation}\label{eq:cal-ind-fourth}
 C_4^{\mathrm{ind}}=\max\!\left\{K_{\rm base},\,
 \sqrt q\,\max\{A+\lambda_+K_{\rm av},L,B+\lambda_-K_{\rm av}\}\right\}
 <864.84 .
\end{equation}

For $a\le u$, $v=\sqrt u$, we prove $D:=\max(D_+,D_-)\le C_4^{\mathrm{ind}}v$
and $\bar D\le805v$. For $v\ge1/K_{\rm base}$, $D\le1\le K_{\rm base}v$.
For $v_0\le v<1/K_{\rm base}\le1/130$, Proposition~\ref{v69forward} and
Lemma~\ref{sp:lem:heat-reverse} at $h=(36v)^2$ imply
\[
 D/v\le\max\{36s_0,36s_1+s_TF(36^2v)\}\le K_{\rm base}<805
\]
by monotonicity of $F$. This proves both bounds for $v\ge v_0$.

For $0<u<v_0^2$, suppose both bounds hold at $u_*=\min(qu,v_0^2)>u$.
With $y=\sqrt{u_*}$, \eqref{ni:eq:finite-budget} ensures $a_j\le u_*$
uniformly on the mesh for all sufficiently large $N$. Thus
$D_+\le868y$, $\bar D\le805y$ for every standardized sum.

For $\varepsilon=92y$, $f=f_{E,\varepsilon,9}\in C_b^3$ by
\eqref{gm:eq:adaptive}, since derivatives of $u(x)$ up to order three are
$O_{E,\varepsilon}(1+|u(x)|)$, and $\Phi'$ has Gaussian decay. With $r=e^{-s}$ and $b=(1-r)/r$,
conditioning on the Gaussian shift in $(P_{1-r}f)(\sqrt r\,\cdot)$
produces a mixture of variable-width smoothed indicators with $t=\varepsilon^2(1+b)$.
By \eqref{gm:eq:mixture} it is also a mixture of Gaussian convolutions
with variance $bI_d$ for $b>0$. Proposition~\ref{ni:prop:replacement-bounds}
therefore bounds the functional in \eqref{ni:eq:finite-step} by $B_y(b)$.
For $T=\log(1+\lambda y)$, $\lambda\in\Lambda$, summation and
$ds=db/(1+b)$ yield
\[
 \limsup_{N\to\infty}|M_N(f)-M_0(f)|
 \le\tfrac12\int_0^{\lambda y} B_y(b)\,\frac{db}{1+b},
\]
since the summed remainder is $O(\sqrt{\Delta s})$.
At $T$, the comparison sum is $\sqrt r(V_N/\sqrt r+\sqrt{\lambda y}\,Z')$.
By \eqref{gm:eq:mixture} and Proposition~\ref{v69forward} with $h=\lambda y$
and $a_N\le y^2$, $|M_N(f)-\E f(Z)|\le yF(\lambda)$.
Taking the minimum over $\lambda\in\Lambda$ and the supremum over $E\in\EE$ yields, by
\eqref{ni:eq:scalar-smoothing-bound},
\begin{equation}\label{ni:eq:stopped-integral}
 T_\varepsilon(S_n,Z)\le yH_{\rm sm}.
\end{equation}
For $P_\pm=D_\pm/y$, $\bar P=\bar D/y$, Proposition~\ref{gm:prop:smoothing} implies
\[
 P_+\le A+\lambda_+\bar P,\qquad
 P_-\le\max\{L,B+\lambda_-\bar P\}.
\]
Their sum implies $\bar P\le K_{\rm av}$ by \eqref{ind:eq:average}.
Since $y\le\sqrt q\,v$ and $\sqrt q K_{\rm av}<805$,
\eqref{eq:cal-ind-fourth} proves both bounds at $u$. Induction on
$[q^{-j-1}v_0^2,q^{-j}v_0^2]$, $j\ge0$, now permits $u=a$.

\subsection{The fourth-moment bound for a common covariance}\label{proof:common-fourth}

For $C_i=I_d/n$, $\sum_{i=1}^{n}\|C_i-I_d/n\|_{\mathrm F}^2=0$ and
$\max_{1\le i\le n}\tr C_i=d/n\le a_{\rm pool}=\overline M_4^{\mathrm w}/n$ by
\eqref{sp:eq:separate-pooled}. Corollary~\ref{sp:cor:balanced-near-homogeneous}
and \eqref{eq:cal-com-fourth} imply
\begin{equation}\label{sp:eq:pooled-main}
 \DE(S_n,Z)\le C_4^{\mathrm{com}}\sqrt{a_{\rm pool}},
 \qquad C_4^{\mathrm{com}}\le280 .
\end{equation}

\subsection{Identically distributed summands}\label{iid:special-proof}

The $Y_i$ have the same distribution as $Y$. By Lemma~\ref{m:scalar-interval} we may assume $d\ge2$.

\emph{The case $p=4$.}
For $B=M_4^{\mathrm w}(Y)$ and any admissible $C_4$ in \eqref{iid:eq:fourth-map},
$D_n=\DE(n^{-1/2}\sum_{i=1}^nY_i,Z)\le1\le C_4\sqrt{B/n}$ when $n\le C_4^2B$.
For $n>C_4^2B$, induction and Lemma~\ref{iid:lem:induction-step} imply
$D_n\le H_4^{\mathrm{iid}}(C_4)\sqrt{B/n}\le C_4\sqrt{B/n}$. Hence
$D_n\le C_4^{\mathrm{iid}}\sqrt{B/n}$ with $C_4^{\mathrm{iid}}\le94$.
Proposition~\ref{m-fourth-interpolation} covers $p\ge4$.

\paragraph*{The range $3\le p<4$.}
We use $X_i=Y_i/\sqrt n$, $\beta_p=M_p(Y)^{1/(p-2)}/\sqrt n$,
$L=147/125$, and an admissible i.i.d.\ fourth-moment coefficient $C_4^{\mathrm{ret}}$.
For a trial $K\ge1$ only $\beta_p\le1/K$ requires proof.
In \eqref{fr:decomposition}, $\Pp(\xi_i=1\mid X_i)=\pi(u)$, where
\[
 u=X_i^TH_*X_i/(L\beta_p)^2,\qquad \pi(u)=\min(1,u^{-\alpha}),\quad
 \pi(0)=1,\qquad \alpha=(4-p)/2,\quad m=1-\alpha .
\]
With $q=\Pp(\xi_i=0)$, $s=1-q$, the conditional distribution of $X_i$ given $\xi_i=1$
has mean $\mu$ and covariance $B$. Then $D_i=\Sigma_T/n$ and $nsB=I_d-\Sigma_T$.
For $u\ge1$, the maxima of $(1-u^{-\alpha})u^{-m}$ and
$(1-u^{-\alpha})u^{-1-m}$ are respectively
\[
 \kappa=\alpha m^{m/\alpha},\qquad \psi=\tfrac\alpha2((1+m)/2)^{(1+m)/\alpha}.
\]
Jensen's inequality at $I_d/\sqrt d$ ensures $n\beta_p^2\ge d^{p/[2(p-2)]}$,
hence $n\beta_p^2\ge g:=2^{p/[2(p-2)]}$ and $\sqrt d/(n\beta_p^2)\le w:=2^{-1/(p-2)}$.
By \eqref{fr:euler} and the Cauchy--Schwarz inequality applied to $s\mu=-\E[X_i(1-\xi_i)]$,
\[
 q\le\frac{\psi L^{-p}}{n\beta_p^2},\quad
 n\E[(1-\xi_i)X_iX_i^T]\preceq tH_*,\quad
 \|\mu\|^2\le\frac{qt}{ns^2},\quad \Sigma_T\preceq\frac{tH_*}{s},
 \qquad t=\kappa L^{2-p}.
\]

For $Y_{\mathrm{ret}}\sim\mathcal{L}(X_i\mid\xi_i=1)$ and $H\in\mathcal Q_d$,
we write $A=Y_{\mathrm{ret}}^THY_{\mathrm{ret}}$, $V=Y_{\mathrm{ret}}^TH\mu$, $z=\mu^TH\mu$.
By \eqref{fr:weighted} and $ns\E[Y_{\mathrm{ret}}Y_{\mathrm{ret}}^T]\preceq I_d$,
\[
 ns\E A^2\le L^{4-p}\beta_p^2,\qquad
 ns\E V^2\le\|\mu\|^2,\qquad nsz\E A\le\sqrt d\,\|\mu\|^2 .
\]
Expansion of $(A-2V+z)^2$, $\E V=z$ and the Cauchy--Schwarz inequality yield
\[
 ns\E[(A-2V+z)^2]\le\beta_p^2 W_p,\qquad
 W_p=L^{4-p}+4\sqrt{L^{4-p}qt/g}/s+(qt/s^2)(2w+4/g).
\]
With $c=27/(256\cdot2^{3/2}L^3)$, $s_0=1-c$, $h=1/(4Ls_0)$ and
$W=W_p|_{p=3,q=c,s=s_0}$, we have $q\le c$, $t/s\le h$, $W_p\le W$.
Indeed, after $q$ is replaced by $\psi L^{-p}/g$ and $s$ by its complement,
each term decreases with $p$, since
\[
 (\log\psi)'=\alpha^{-2}\log(1-\alpha/2)\le-1,\qquad
 (\log\kappa)'=(2\alpha^2)^{-1}\log(1-\alpha)\le-1,
\]
and $-(\log g)'=(\log w)'\le\log 2$.

Here $M=\sum_{i=1}^{n}\xi_i\sim\operatorname{Bin}(n,s)$. Given the indicators and
discarded values, the $M$ summands with $\xi_i=1$ are independent copies of $Y_{\mathrm{ret}}$.
For $M>0$, $MB\succeq M(1-h)I_d/(ns)$, so whitening bounds the conditional
error by $C_4^{\mathrm{ret}}\beta_p\sqrt{Wns/M}/(1-h)$. At $M=0$ the error is zero.
For $j\ge1$, $1/j\le1/(j+1)+3/[(j+1)(j+2)]$. Shifting the binomial sum, we obtain
$\E[1/(M+1)_l]\le1/[(n+1)_ls^l]$ for the rising factorial and $l=1,2$.
The Cauchy--Schwarz inequality then bounds the mean error by
$C_4^{\mathrm{ret}}\beta_p\sqrt{W(1+3\nu/s_0)}/(1-h)$, with $\nu=\beta_p^2/2\ge1/n$.

For the conditional Gaussian mixture the parameters in Lemma~\ref{fr:lem:local-comparison} are
\[
 b=\frac{\beta_p^2}{\sqrt2\,s_0},\quad a=v=\frac{27\beta_p^2}{512L^3s_0},
 \quad \gamma=\beta_p,\quad \eta=b+h\nu,\quad\kappa_{\min}=96/125 .
\]
Indeed, $\|B\|_{\mathrm F}\le\sqrt d/(ns)$,
$nsq\|B\|_{\mathrm F}^2\le dq/(ns)$, $w^2\le1/2$ and $\psi L^{-p}\le27/(256L^3)$.
Lemma~\ref{fr:budgets} bounds $\gamma$ by interpolation, and $D_i=\Sigma_T/n$ gives $\eta$.
For $r=|U|/n$, the bounds on $a,v,h,\gamma$ for $U$ are $r$ times their
full-sum values, and
\[
 \left\|{\textstyle\sum\nolimits_{i\in U}D_i\otimes D_i}\right\|_{\rm HS}\le rh^2/n,\qquad
 {\textstyle\sum\nolimits_{i\in U}\|D_i}\|_{\rm F}^3\le rh^3/n^2 .
\]
Thus \eqref{fr:eq:joint-local-generator} on $U$ is at most $rP(\beta_p)$,
where $P(\beta_p)$ is its full-sum bound at $\kappa_{\min}$ with
$\sqrt{2h}\gamma,\gamma h^{3/2}$ replaced by $h^2\nu,h^3\nu^2$.
Averaging over $U$ bounds the error by $P(\beta_p)/n$ per step.
For $u=1-h-\kappa_{\min}>0$ and $v<u^2$, \eqref{fr:eq:new-maximal} bounds
$\Pp(\mathcal G^c)$ by $(b^2+2a)v/(u^2-v)^2$.
With $z=1/K$ and $a,b,v,\nu,\eta$ evaluated at $\beta_p=z$,
Proposition~\ref{fr:prop:gaussian-comparison} gives
\begin{equation}\label{iid:eq:fractional-map}
\begin{aligned}
 H_{<4}^{\mathrm{iid}}(K;C_4^{\mathrm{ret}})
 &=\frac{C_4^{\mathrm{ret}}\sqrt{W(1+3\nu/s_0)}}{1-h}
    +\frac1z\left(P(z)+\frac{(b^2+2a)v}{(u^2-v)^2}\right),\\
 C_p^{\mathrm{iid}}
 &=\inf\{K\ge1:\eta<\kappa_{\min},\ v<u^2,\ H_{<4}^{\mathrm{iid}}(K;C_4^{\mathrm{iid}})\le K\}.
\end{aligned}
\end{equation}
The conditions at $z$ hold throughout $(0,z]$, where each error divided by
$\beta_p$ is nondecreasing by \eqref{fr:eq:joint-local-generator}.
At $K=143$, $C_4^{\mathrm{ret}}=94$, substitution verifies $\eta<\kappa_{\min}$ and $v<u^2$. The
three contributions to $H_{<4}^{\mathrm{iid}}$ are less than
$140.76$, $1.46$, $0.02$, respectively. Hence
\begin{equation}\label{trace:cal-iid-frac}
 H_{<4}^{\mathrm{iid}}(143;94)<143.
\end{equation}
Since $H_{<4}^{\mathrm{iid}}(143;C_4^{\mathrm{ret}})$ is nondecreasing in $C_4^{\mathrm{ret}}$ and $C_4^{\mathrm{iid}}\le94$
by \eqref{eq:cal-iid-fourth}, $K=143$ is admissible in \eqref{iid:eq:fractional-map}.
Thus $C_p^{\mathrm{iid}}\le143$ for $3\le p<4$.
Continuity from above, as in Section~\ref{sec:intro}, extends the bound to
lower-dimensional ellipsoids.

\subsection{Independent summands with \texorpdfstring{$3\le p<4$}{3 <= p < 4}}\label{fr:sec:table}

For independent centered $Y_i$ with finite $p$th moments and average covariance
$I_d$, we use Appendix~\ref{fr:app:details} with $X_i=Y_i/\sqrt n$,
$S_n=\sum_{i=1}^{n}X_i$, and $q=p/2$. With $\beta_p$ from
\eqref{fr:eq:moment-scale}, we use $r=L_{\rm cut}\beta_p$ and
$j=n^{1-p/2}\overline M_p=\beta_p^{p-2}$.
For each $p$, we use the largest listed $p_0\le p$.
The randomized and deterministic truncation parameters are, respectively,
\begin{equation}\label{fr:eq:row-soft}
\begin{array}{r|rrrrr}
4-p_0&L_{\rm cut}&c&\lambda&k&100z\\\hline
1&1.81&0.12&0.39&0.42&5.7\\
7/8&1.78&0.14&0.37&0.46&5.7\\
3/4&1.77&0.12&0.30&0.50&5\\
5/8&1.74&0.11&0.26&0.55&4.5\\
1/2&1.75&0.09&0.21&0.60&4\\
3/8&1.84&0.06&0.14&0.65&3
\end{array}
\end{equation}
\begin{equation}\label{fr:eq:row-hard}
\begin{array}{r|rrrr}
4-p_0 & L_{\rm cut} & c & 100(1-k)&1000\delta\\\hline
1/4&16&1.36\cdot10^{-3}&18.3&180\\
1/8&40&8\cdot10^{-5}&10&80\\
1/10&39&8\cdot10^{-5}&9.9&80\\
1/20&70&9\cdot10^{-6}&8.1&40\\
1/100&500&2\cdot10^{-8}&3&5.5\\
1/200&800&7\cdot10^{-9}&2&4\\
1/1000&4000&9\cdot10^{-11}&0.7&0.9\\
1/10000&200000&4\cdot10^{-14}&0.02&0.07
\end{array}
\end{equation}

In \eqref{fr:eq:row-soft}, $\omega=0$, $(1-\delta)^{-1}=1+2/\sqrt3$
and $f_\omega=L_{\rm cut}^{4-2p_0}M$, with $M$ from \eqref{fr:eq:shape-charge}.
In \eqref{fr:eq:row-hard}, $\omega=1/2$, $\kappa_0=\psi_0=1$ and
$f_\omega=h^2/(1-\omega)$.

\paragraph*{Randomized truncation.}
With $q_0=p_0/2$, $\pi=1$ on $[0,1]$ and
$\pi(u)=(u^{q_0-1}-\lambda)/(u-\lambda)$ for $u>1$. Since $q\ge q_0$,
\[
 \pi(u)u^{2-q}\le1,\qquad
 u^{q-1}-u\pi(u)\ge\lambda(1-\pi(u)),\quad u>1.
\]
The first inequality gives the raw fourth-moment bound in the proof of
Lemma~\ref{fr:lem:conditional-centered-fourth}, and the second yields the bound on $D_J$ used in
\eqref{fr:eq:shape-charge}. With $\omega=0$, these suffice for
\eqref{fr:eq:shape-conditional-fourth}.
For $b=q_0-1,q_0$, the maxima of $(1-\pi(u))u^{-b}$ on $u\ge1$
serve as uniform bounds $\kappa_0,\psi_0$, respectively. With $m$ the least
positive integer for which $A=m(2-q_0)$ and $B=mb$ are integers,
the substitution $w=u^{-1/m}$ yields $\phi(w)=(1-w^A)w^B/(1-\lambda w^m)$.
Its logarithmic derivative in $\log w$ decreases from $B$ to $-\infty$, since
for $t=-\log w>0$, $x/(2\sinh(tx/2))$ decreases in $x$, $A\le m$ and $\lambda<1$.
It has the sign of
\[
 G(w)=B-(A+B)w^A+(m-B)\lambda w^m+(A+B-m)\lambda w^{A+m}.
\]
For successive grid points $l,r=l+10^{-4}$ satisfying $G(l)\ge0>G(r)$,
\begin{equation}\label{fr:eq:row-brackets}
 \max_{0\le w\le1}\frac{(1-w^A)w^B}{1-\lambda w^m}
 \le \frac{(1-l^A)r^B}{1-\lambda r^m}.
\end{equation}
Except at $p_0=3$, \eqref{fr:eq:row-brackets} ensures $\psi_0<c$.
Then $L_{\rm cut}>1$ and $\psi_0/c<1$ bound $h,v,f_\omega$ throughout
each row by their values at $p_0$ in
\eqref{fr:budget-list}, \eqref{fr:budget-h} and \eqref{fr:eq:shape-charge}.

At $p_0=3$, $d_0=0.94$, $D_0=3.8$ and $3\le p\le25/8$, we claim
\[
 u^{2-q}\le d_0u^q+D_0(c-1+\pi(u)).
\]
For $u\le1$, the left side minus $d_0u^q$ is bounded by
$\max_{0\le x\le1}(x^7-d_0x^{25})=(18/25)(7/(25d_0))^{7/18}<D_0c$,
using $x=u^{1/16}$. For $u\ge1$ it suffices to take $q=3/2$.
With $w=u^{-1/2}$, clearing denominators reduces the claim to $P(w)\ge0$, where
\[
 P(w)=d_0-(1+d_0\lambda)w^2-D_0(1-c)w^3+(\lambda+D_0)w^4-D_0c\lambda w^5 .
\]
For $(a,b)=(0,0.83),(0.83,1)$, the expansion has positive coefficients
in $(1+y)^5[P((a+by)/(1+y))-1/250]$. Taking $y\ge0$ and then $y\to\infty$
proves $P\ge1/250$ on both intervals.

For $i\notin J$, $\E[c-1+\pi(u_i)]=c-p_i<0$, so
$\E[u_i^{2-q}]\le d_0\E[u_i^q]$. Hence $d_0$ replaces the second entry of
$M$ in \eqref{fr:eq:shape-charge}. With $g_i=(1-\pi(u_i))/s_i$ on $J$
and $g_i=1$ otherwise, \eqref{fr:weighted} implies
\[
 (\tr H\Sigma_T)^2\le j\sum_{i=1}^{n}\E[g_i^2Q_i^{2-q}],\qquad
 h\le L_{\rm cut}^{2-p_0}\max\{\kappa_0/(1-c),\sqrt{d_0}\}.
\]
Here $H\in\mathcal Q_d$ and $g_i^2u_i^{2-q}\le[\kappa_0/(1-c)]^2u_i^q$ on $J$.

\paragraph*{Deterministic truncation.}
In \eqref{fr:budget-h}, $L_{\rm cut}>1$ and $c^2L_{\rm cut}^{p_0^2}>1$
make both entries after multiplication by $L_{\rm cut}^{2-p}$ decreasing in $p$.
Hence $h\le h(p_0)<1$ and $f\le h(p_0)^2$. In both tables
$\gamma/\beta_p\le h(p_0)^{(p_0-3)/(p_0-2)}$.

\paragraph*{Bounds for a trial coefficient.}
At trial $t>0$, \eqref{fr:budget-list}--\eqref{fr:budget-h} use $p=p_0$,
$\beta_p=1/t$, $a_*=L_{\rm cut}^{4-p_0}/t^2$ and the preceding moment bounds.
With $\eta=b+\gamma^{2/3}$, $u=1-h-k$, $\theta=u/(1-h)$ and conditional
fourth-moment coefficient $C_4^{\mathrm{ret}}$, we obtain
\begin{equation}\label{fr:eq:row-evaluation}
 \mathcal F_{p_0}(t;C_4^{\mathrm{ret}})=
 C_4^{\mathrm{ret}} m\sqrt{\frac{L_{\rm cut}^{4-p_0}}{(1-c)(1-\delta)(1-f_\omega)}}
       +t\bigl(b_{\rm gen}+b_{\rm cov}\bigr).
\end{equation}
Here $m=m_z$ from \eqref{fr:eq:row-mz} for randomized truncation and
$m=(1-h)/k$ otherwise. Equation~\eqref{fr:eq:joint-integrated-generator}
determines $b_{\rm gen}$ at $\kappa=k$ with \eqref{fr:eq:joint-local-generator}.
In \eqref{fr:eq:new-maximal}, $b_{\rm cov}=b_{\rm cov}^{\exp}$ for
$p_0\le3.75$ and $b_{\rm cov}=b_{\rm cov}^{\rm HS}$ otherwise.

The conditions on $t$ are $f_\omega<1$, $0\le\eta<k<1-h$ and
$4\delta^3(1+\omega\alpha_0)\ge(4-6\delta)^2$ with \eqref{fr:eq:penal-delta}.
The respective covariance bounds require $x(\theta)\ge2$ and $u^2>v$.
For $m_z$ we also require $0<z<\theta$ and $x(z)\ge2$. Thus
\begin{equation}\label{fr:eq:row-admissible}
 K_{\rm tr}(p_0;C_4^{\mathrm{ret}})=
 \inf\bigl\{t>0:\text{the preceding conditions hold and }
                  \mathcal F_{p_0}(t;C_4^{\mathrm{ret}})\le t\bigr\}.
\end{equation}
For $3\le p<4$, the fourth-moment inputs to \eqref{fr:eq:row-admissible}
are $C_4^{\mathrm{ind}}<864.84$ by \eqref{eq:cal-ind-fourth} and
$K_{\mathrm{cov}}^{(1)}(1)\le375$ by \eqref{sp:eq:balanced-fourth-bound}.
In the common-covariance case the conditional covariances may differ.
The resulting coefficients are
\begin{equation}\label{fr:eq:row-coefficients}
 \begin{aligned}
 C_p^{\mathrm{ind}}&=K_{\rm tr}(p_0;C_4^{\mathrm{ind}}),\\
 C_p^{\mathrm{com}}&=\min\bigl\{K_{\rm tr}(p_0;K_{\mathrm{cov}}^{(1)}(1)),
                \max\{C_{p,\mathrm{lev}}^{\mathrm{com}},C_{p,1}^{\mathrm{com}}\}\bigr\}.
 \end{aligned}
\end{equation}
For $d\ge2$, we use Theorem~\ref{thm:refined-level}(i) with
$\widetilde M_p=\overline M_p$. Equation~\eqref{eq:refined-R} gives
$R\le M=\sqrt n\,\beta_p$, so the common-covariance error is at most
$C_{p,\mathrm{lev}}^{\mathrm{com}}\beta_p$. Lemma~\ref{m:scalar-interval}
covers $d=1$ and supplies the second entry of the minimum, at most $871$.

On $\mathcal G$, $K\succeq A/m'$ with $m'=(1-W_+)^{-1}$ for randomized
truncation and $m'=(1-h)/k$ otherwise. By \eqref{fr:eq:shape-conditional-fourth}
and $\|K^{-1/2}A^{1/2}\|_{\rm op}^2\le m'$, the aggregated fourth moment after
standardization by $K^{-1/2}$ is at most
\[
 a_{\rm ret}=\frac{(m')^2L_{\rm cut}^{4-p_0}\beta_p^2}
 {(1-c)(1-\delta)(1-f_\omega)}.
\]
Subsection~\ref{ni:app:full-proof} therefore applies with coefficient $C_4^{\mathrm{ind}}$.
For common covariance, $s_iB_i\preceq I_d/n$ implies, with
$\widehat C_i=K^{-1/2}(\xi_iB_i)K^{-1/2}$,
\[
 \begin{gathered}
 \sum\nolimits_{i=1}^{n}\widehat C_i=I_d,\qquad \widehat C_i\preceq\frac{m'I_d}{n(1-h)(1-c)},\\
 \max\left\{\max\nolimits_{1\le i\le n}\tr\widehat C_i,{\textstyle\sum_{i=1}^{n}\|\widehat C_i\|_{\rm F}^2}\right\}
 \le\frac{m'd}{n(1-h)(1-c)}\le a_{\rm ret}.
 \end{gathered}
\]
The last inequality uses $m'\ge1$, $d/n\le\beta_p^2$ by Jensen's inequality at $H=I_d/\sqrt d$,
and $(1-h)L_{\rm cut}^{4-p_0}\ge(1-\delta)(1-f_\omega)$ in both tables.
Theorem~\ref{sp:thm:balanced-fourth} thus applies with $B=1$ and coefficient $K_{\mathrm{cov}}^{(1)}(1)$.
Proposition~\ref{fr:prop:gaussian-comparison} implies $\E[m';\,\mathcal G]\le m$.

For fixed row parameters, the bounds for $a/\beta_p^2,b/\beta_p,b_-/\beta_p,
v,h,\gamma/\beta_p$ are constant. In \eqref{fr:eq:joint-integrated-generator},
$b_{\rm gen}/\beta_p$ increases termwise since $\eta^2/\beta_p$ and
$(k-\eta)^{-3}$ increase. In \eqref{fr:eq:new-maximal},
$b_{\rm cov}^{\rm HS}/\beta_p$ is proportional to $\beta_p$, and
$b_{\rm cov}^{\exp}/\beta_p$ to $\beta_p^{-2}e^{-d_*/\beta_p}$ with
$d_*/\beta_p=x(\theta)\ge2$. Both are nondecreasing for $\beta_p\le1/t$,
as is $m_z$ by \eqref{fr:eq:row-mz} since $(v_{\rm rel}/\sigma^2)/x'(z)$ is constant.
Consequently \eqref{fr:eq:joint-mixture-bound} implies
$\DE(S_n,Z)/\beta_p\le\mathcal F_{p_0}(t;C_4^{\mathrm{ret}})\le t$ there.
For $\beta_p>1/t$, $\DE\le1<t\beta_p$. The infimum over admissible $t$ in \eqref{fr:eq:row-admissible} yields
\eqref{fr:eq:row-coefficients}.

For $C_4^{\mathrm{ret}}=375,864.84$, respectively, monotonicity in $C_4^{\mathrm{ret}}$ and the bounds
$(877/1000,22,107,2.4)$ on
$(c_{\mathrm{Tay}},c_{\mathrm{Tay},1},c_{\mathrm{Tay},2},c_{\mathrm{cub}})$ lead to
\begin{equation}\label{fr:eq:regime-coefficients}
\begin{array}{r|rr@{\hspace{1.8em}}r|rr}
4-p_0&\text{common}&\text{arbitrary}&4-p_0&\text{common}&\text{arbitrary}\\\hline
1&871&2350&1/8&517&1158\\
7/8&871&2191&1/10&485&1103\\
3/4&871&2008&1/20&435&994\\
5/8&860&1855&1/100&391&897\\
1/2&790&1724&1/200&384&883\\
3/8&730&1607&1/1000&378&870\\
1/4&636&1419&1/10000&376&866
\end{array}
\end{equation}
The displayed entries serve as $t$ except in the first three common-covariance
rows, where $t=1130,1040,940$ before taking the minimum in
\eqref{fr:eq:row-coefficients}. In all fourteen rows and both settings,
\begin{equation}\label{eq:frac-cal-ind}
 \mathcal F_{p_0}(t;C_4^{\mathrm{ret}})<t-1/50 .
\end{equation}
Substitution in \eqref{fr:eq:row-evaluation} verifies this inequality,
the conditions in \eqref{fr:eq:row-admissible}, and the covariance inequality above.
For rational enclosures one uses bisection for powers and
$e^{-x}\le(\sum_{j=0}^{120}x^j/j!)^{-1}$ for $x\ge0$.
Thus the common-covariance coefficient is at most $871$.
For arbitrary covariances it is at most $2350$ for $3\le p<25/8$ and
$2191$ for $25/8\le p<4$.

\paragraph*{Limit as \texorpdfstring{$p$}{p} increases to 4.}
For $v_0=4-p\in(0,0.01]$, deterministic truncation uses
\[
 \begin{gathered}
 L_{\rm cut}=v_0^{-4/3},\quad c=v_0^3,\quad\omega=1/2,\quad \delta=2v_0,\\
 k=1-h-v_0,\quad \beta_{p,0}=1/C_4^{\mathrm{ret}},\quad C_4^{\mathrm{ret}}\ge94 .
 \end{gathered}
\]
In \eqref{fr:budget-list}--\eqref{fr:budget-h},
$\kappa_p=\psi_p=1$, $\beta_p=\beta_{p,0}$ and $a_*=L_{\rm cut}^{4-p}\beta_{p,0}^2$ yield
\[
 \begin{gathered}
 h\le v_0^{7/6-4v_0/3}\le v_0,\quad v\le v_0^5,\quad L_{\rm cut}^{4-p}\le1.07,\\
 \eta=b+\gamma^{2/3}\le1.04/C_4^{\mathrm{ret}}+(C_4^{\mathrm{ret}})^{-2/3}<0.06<0.98\le k.
 \end{gathered}
\]
The centering condition is $16(1+v_0^3)\ge(4-12v_0)^2$.
With $\kappa=k$, $u=v_0$, $f_\omega=2h^2$ and $b_{\rm cov}=b_{\rm cov}^{\rm HS}$
in \eqref{fr:eq:joint-integrated-generator} and \eqref{fr:eq:new-maximal},
\eqref{fr:eq:joint-mixture-bound} supplies the coefficient
\begin{equation}\label{fr:eq:near-four-coeff}
 \widehat C_p(C_4^{\mathrm{ret}})=C_4^{\mathrm{ret}}\,\frac{1-h}{k}
 \sqrt{\frac{L_{\rm cut}^{4-p}}{(1-c)(1-\delta)(1-f_\omega)}}
 +\frac{b_{\rm gen}+b_{\rm cov}^{\rm HS}}{\beta_{p,0}} .
\end{equation}
The preceding monotonicity implies $\DE(S_n,Z)\le\widehat C_p(C_4^{\mathrm{ret}})\beta_p$ for $\beta_p\le1/C_4^{\mathrm{ret}}$,
and $\widehat C_p(C_4^{\mathrm{ret}})\ge C_4^{\mathrm{ret}}$ covers $\beta_p>1/C_4^{\mathrm{ret}}$. Since
$h,v,c,\gamma\to0$, $v/v_0^4\le v_0$ and $L_{\rm cut}^{4-p},k\to1$,
\eqref{fr:eq:joint-integrated-generator} and \eqref{fr:eq:new-maximal} imply
$\widehat C_p(C_4^{\mathrm{ret}})\to C_4^{\mathrm{ret}}$ as $p\uparrow4$.

Equation~\eqref{eq:cal-ind-fourth} permits $C_4^{\mathrm{ret}}=864.84$ for arbitrary covariances.
For i.i.d.\ summands the conditional distributions given $\xi_i=1$ coincide,
so \eqref{eq:cal-iid-fourth} permits $C_4^{\mathrm{ret}}=94$. For common covariance and
$v_0\le2.5\cdot10^{-15}$, $p_0=p$ and $m'=(1-h)/k$ satisfy the
covariance inequality above, since $h\le v_0$, $\delta=2v_0$ and $L_{\rm cut}^{4-p}\ge1$.
Hence $\max_{1\le i\le n}\tr\widehat C_i\le a_{\rm ret}$ and
$\widehat C_i\preceq I_d/[kn(1-c)]$. Numbering the $N\le n$ nonzero
conditional covariances first, we obtain
\[
 \sum\nolimits_{i=1}^N\|\widehat C_i-I_d/N\|_{\rm F}^2
 =\sum\nolimits_{i=1}^{N}\|\widehat C_i\|_{\rm F}^2-d/N
 \le (d/n)\{[k(1-c)]^{-1}-1\}\le10^{-14}a_{\rm ret},
\]
since $d/n\le a_{\rm ret}$ and $[k(1-c)]^{-1}-1\le4v_0$.
Corollary~\ref{sp:cor:balanced-near-homogeneous} and \eqref{eq:cal-com-fourth}
then permit $C_4^{\mathrm{ret}}=280$.

\subsection{Extension to \texorpdfstring{$p>4$}{p > 4}}

For $p>4$, $\sqrt{\overline M_4^{\mathrm w}/n}\le(\overline M_p^{\mathrm w})^{1/(p-2)}/\sqrt n$
by Corollary~\ref{m:pooled-comparisons}. The fourth-moment bounds therefore
give Theorem~\ref{thm:main-upper}. \hfill$\square$

\paragraph*{Acknowledgement of AI use:} The author used AI tools for some calculations, LaTeX formatting, exposition,  organization, literature search, and for language editing. The author reviewed and revised the manuscript, and takes full responsibility for its content.

% Source: references.tex

\end{document}